\documentclass[reqno]{amsart}

\usepackage{amssymb}
\usepackage{bbm}
\usepackage{mathrsfs}
\usepackage{array}
\renewenvironment{cases}
  {\left\lbrace\renewcommand{\arraystretch}{1.2}
   \begin{array}{@{}l<{,}@{\quad}l@{}}}
  {\end{array}\right.}
\usepackage[expansion=false]{microtype}

\usepackage{tikz-cd}

\usepackage{longtable}
\usepackage{graphicx}
\usepackage{xcolor}
\usepackage{booktabs}
\usepackage[unicode,bookmarksnumbered,bookmarksopen,bookmarksopenlevel=1,
colorlinks,citecolor=blue,linkcolor=green!37!black,backref=page]{hyperref}
\renewcommand*{\backrefalt}[4]{%
  \ifcase#1\relax
  \or Cited on p.~#2.%
  \else Cited on pp.~#2.%
  \fi}

\newcommand{\wq}{\infty}
\newcommand{\n}{\{ }
\newcommand{\nn}{\} }

\newcommand{\z}{\mathbb{Z}}
\numberwithin{equation}{section}

\newtheorem{theorem}{Theorem}[section]
\newtheorem{proposition}[theorem]{Proposition}
\newtheorem{lemma}[theorem]{Lemma}
\newtheorem{corollary}[theorem]{Corollary}

\newtheoremstyle{namedconjecture}
  {6pt plus 2pt minus 2pt}{6pt plus 2pt minus 2pt}
  {\itshape}{}{\bfseries}{.}{.5em}
  {\thmnote{\textbf{#3}}}
\theoremstyle{namedconjecture}
\newtheorem*{conjecture}{Conjecture}

\theoremstyle{definition}
\newtheorem{example}[theorem]{Example}
\theoremstyle{definition}
\newtheorem{notation}{Notation}[section]
\newtheorem{nation}[notation]{Notation}
\theoremstyle{plain}

\counterwithin*{notation}{subsection}
\renewcommand{\thenotation}{%
  \ifnum\value{subsection}=0 \thesection\else\thesubsection\fi
  .\arabic{notation}}

\newtheorem{rem}{Remark}[section]
\theoremstyle{plain}

\counterwithin*{theorem}{subsection}
\counterwithin*{rem}{subsection}
\renewcommand{\thetheorem}{%
  \ifnum\value{subsection}=0 \thesection\else\thesubsection\fi
  .\arabic{theorem}}
\renewcommand{\therem}{%
  \ifnum\value{subsection}=0 \thesection\else\thesubsection\fi
  .\arabic{rem}}

\newtheorem{definition}{Definition}[section]
\counterwithin*{definition}{subsection}
\renewcommand{\thedefinition}{%
  \ifnum\value{subsection}=0 \thesection\else\thesubsection\fi
  .\arabic{definition}}

\newlength{\statementgap}
\AtBeginDocument{\setlength{\statementgap}{\baselineskip}}

\renewcommand{\qed}{%
  \ifmmode
    \mathqed
  \else
    \leavevmode\unskip\nobreak\hfill\quad\hbox{\qedsymbol}%
  \fi}
\makeatletter
\renewcommand{\equation@qed}{%
  \let\plain@tagform\tagform@
  \def\tagform@##1{\plain@tagform{##1}\enspace\hbox{\qedsymbol}}%
}
\AddToHook{env/itemize/begin}{\@beginparpenalty=\@M}
\makeatother

\ExplSyntaxOn
\clist_map_inline:nn { lemma, theorem, proposition, corollary, conjecture }
  { \AddToHook{env/#1/before}{\par\addvspace{\statementgap}} }
\AddToHook{env/conjecture/after}{\par\addvspace{\statementgap}}
\AddToHook{env/proof/after}{\par\addvspace{\statementgap}}
\clist_map_inline:nn { rem, example, definition, notation, nation }
  {
    \AddToHook{env/#1/before}{\par\addvspace{\statementgap}}
    \AddToHook{env/#1/begin}
      {
        \renewcommand{\qedsymbol}{\ensuremath{\triangleleft}}
        \pushQED{\qed}
      }
    \AddToHook{env/#1/end}{\popQED}
    \AddToHook{env/#1/after}{\par\addvspace{\statementgap}}
  }
\ExplSyntaxOff

\makeatletter
\renewcommand{\section}{\@startsection{section}{1}%
  \z@{1.05\linespacing\@plus.35\linespacing}{.5\linespacing}%
  {\normalfont\large\bfseries\centering\color{black}%
   \def\@secnumfont{\bfseries}}}
\renewcommand{\subsection}{\@startsection{subsection}{2}%
  \z@{.8\linespacing\@plus.35\linespacing}{.35\linespacing}%
  {\normalfont\bfseries\color{black}\def\@secnumfont{\bfseries}}}
\renewcommand{\subsubsection}{\@startsection{subsubsection}{3}%
  \z@{.65\linespacing\@plus.3\linespacing}{.22\linespacing}%
  {\normalfont\itshape\color{black}}}
\def\l@section{\@tocline{1}{2pt}{0pt}{1.6em}{\bfseries}}
\def\l@subsection{\@tocline{2}{0pt}{1.7em}{2.4em}{}}
\makeatother
\hypersetup{pdfauthor={Ruizhi Huang, Pengcheng Li, Jie Wu, Juxin
  Yang},pdftitle={Counterexamples to Conjectures of Moore and Barratt at Every Prime}}

\begin{document}

\title[Counterexamples to Conjectures of Moore and Barratt]
{Counterexamples to Conjectures\\
of Moore and Barratt at Every Prime}
\dedicatory{In memory of Frederick Ronald Cohen (1945--2022)}

\author{Ruizhi Huang}
\address{State Key Laboratory of Mathematical Sciences \& Institute of
  Mathematics, Academy of Mathematics and Systems Science, Chinese Academy of
  Sciences, Beijing 100190, China
  \newline
  \indent School of Mathematical Sciences, University of Chinese Academy of
    Sciences, Beijing 100049, China}
\email{huangrz@amss.ac.cn}
   \urladdr{https://sites.google.com/site/hrzsea/}

\author{Pengcheng Li}
\address{Department of Mathematics, School of Sciences, Great Bay University,
  Dongguan 523000, China}
\email{lipcaty@gbu.edu.cn}

\author{Jie Wu}
\address{School of Mathematical Sciences, Hebei Normal University,\newline
  Shijiazhuang 050024, China
  \newline
  \indent Beijing Institute of Mathematical Sciences and Applications, No.~544
    Hefangkou Village, Huaibei Town, Huairou District, Beijing 101408, China}
\email{wujie@bimsa.cn}

\author{Juxin Yang}
\address{School of Mathematical Sciences, Dalian University of Technology, No. 2
  Linggong Road, Ganjingzi District, Dalian, Liaoning 116024, China
  \newline
    \indent Department of Mathematics, Stockholm University, SE-106 91 Stockholm,
      Sweden}
\email{juxinyanghomotopy@gmail.com}

\date{}

\subjclass[2020]{Primary 55Q52, 55Q15; Secondary 55P35, 55P65, 55T15}
\keywords{Moore's conjecture, Barratt's conjecture, homotopy exponent, rationally elliptic space,
  Goodwillie calculus, $(\infty,1)$-category, Moore space}
\begin{abstract}
For each prime, we construct a rationally contractible four-cell double suspension of infinite homotopy exponent at that prime. These examples disprove the conjectures of Moore and Barratt. To deduce the main results, we exploit the actions of elementary abelian \(p\)-subgroups of symmetric groups on the Goodwillie derivatives of the identity; using the Lie representation and Brown–Peterson homology, we obtain a divisibility condition on the product of the exponents of two finite abelian \(p\)-groups.
\end{abstract}

\hypersetup{bookmarksdepth=3}
\begingroup
\renewcommand{\uppercasenonmath}[1]{}
\maketitle
\endgroup
\setcounter{tocdepth}{2}
\begingroup
\small
\setlength{\baselineskip}{10.2pt}
\vspace{-26pt}\tableofcontents
\removelastskip\newpage
\endgroup
\raggedbottom

\section{Introduction}
\label{sec:introduction}
We explain how a question about the orders of maps leads to the conjectures
of Moore and Barratt. We then state our main results and outline the role
of the Goodwillie tower in the construction of the counterexamples.

There are two ways to multiply a map of spheres by an integer. One can
compose with a map of the given degree on the source or on the target. For a
map from a sphere to itself the two prescriptions agree. For the Hopf map
$S^3\to S^2$ they give different answers. Composition with a map of degree
two on $S^3$ gives twice the Hopf map, while composition with a map of
degree two on $S^2$ gives four times the Hopf map.

The familiar calculation of the Hopf invariant explains the difference. In
the first case the top class of the mapping cone is doubled. In the second
it is the class whose square gives the top class that is doubled. The
distinction disappears upon suspension. In fact, for maps between
positive-dimensional spheres one can then let the degree map act on the new
suspension coordinate on either side.

How large can the difference between the two composites be if we keep the
target fixed? We shall consider this question for maps $f\colon\Sigma^2
X\to\Sigma^2 Y$. On either double suspension let $[k]$ denote the self-map
induced by a map of degree $k\in\z$. In the abelian group $[\Sigma^2
X,\Sigma^2 Y]$ we have $f\circ[k]=kf$ by the definition of addition. The
equality $[k]\circ f=kf$ holds when $f$ is a suspension map. It can fail for a general $f$, as illustrated above. That is, in $[\Sigma^2
X,\Sigma^2 Y]$, we have $$ [k]\circ f\neq 
 f\circ [k]\;\;\;\text{in general}.$$
In stable
homotopy theory, such an issue disappears.

This paper brings together our preprints on Moore's conjecture~\cite{HLWY-M}
and Barratt's conjecture~\cite{HLWY-B} and presents the proofs in
substantially greater detail.

For each prime $p$, we construct a finite double suspension
with the following properties. Its reduced integral homology consists of two
cyclic $p$-groups of the same order. That order is the additive order of the
identity map and is also the least positive integer annihilating the image
of suspension in every dimension. In the kernel of suspension every positive
power of $p$ occurs as the order of an element, in infinitely many
dimensions. Thus, with $k$ fixed at the order of the identity of this one
space, the two ways of multiplying a map by $k$ can differ by elements of
arbitrarily large finite order.

It is useful to compare this with the corresponding stable question. For a
finite spectrum with zero rational homology the group of stable self-maps
becomes zero on tensoring with the rationals. By compactness, we see that rationalizing
the group amounts to rationalizing the target. In particular the identity
has finite additive order. By composition, we infer that this order annihilates all the
homotopy groups of the spectrum. For the suspension spectrum of our example
the bound obtained in this way is again sharp, as one sees in bottom
homology.

The exponent problem for spaces has a longer history. Let $X$ be a simply
connected finite CW complex, and define $$\pi_*(X)\otimes\mathbb
Q:=\bigoplus_{j\geq1}\pi_j(X)\otimes\mathbb Q.$$
By Serre's theorem, we know that $\pi_j(X)$ is finitely generated for every $j\geq2$.
If $\pi_*(X)\otimes\mathbb Q=0$, then $\pi_j(X)$ is also torsion and hence finite. Thus in any given
dimension the $p$-primary subgroup has a finite exponent. The question is
whether the powers of $p$ required in different dimensions are bounded.

More generally,  a simply
connected finite CW complex $X$ is called \emph{rationally elliptic} if $\dim_{\mathbb Q}(\pi_*(X)\otimes\mathbb Q)<\infty$. 
For a prime $p$, let  $\exp_p(X)$ be the minimal number in $\z_{>0}$ which annihilates the $p$-primary torsion subgroup$$\mathrm{Tor}_p:=\mathrm{Tor}_p(\bigoplus_{j\geq2}\pi_{j}(X))$$  if $p^{s}\mathrm{Tor}_p=0$ for some $s\geq0$, and be $\wq$ otherwise.

For example, for every odd prime $p$ and every $m\geq1$, we have
\[
 \exp_p(S^{2m+1})=p^m.
\]
The upper bound is due to Cohen, Moore and Neisendorfer, and its sharpness
to Gray (see~\cite[pp.~3, 437--438]{Ne10}).

For a fixed $X$, however, $\exp_p(X)$ may be infinite. As we shall see in
Theorem~\ref{thm:main} and Example~\ref{ex:planes}, for
\[
 X=(S^3\cup_{3^{11}}e^4)\wedge\mathbb HP^2,
\]
each $\pi_j(X)$ is a finite $3$-group, whereas for every $a\geq1$ there are
infinitely many~$j$ for which
\[
 \mathbb Z/3^a\subseteq\pi_j(X).
\]
It follows that $\exp_3(X)=\infty.$

In their report for the 1978 Aarhus symposium, F.~R. Cohen, J.~C. Moore,
and J.~A. Neisendorfer~\cite[Section~5(e)]{CMN79} formulated the
following conjecture.

\begin{conjecture}[Moore's conjecture]\phantomsection\label{conj:moore}
If $X$ is a simply connected, rationally elliptic finite CW complex,
then we have $\exp_p(X)<\infty$ for every prime $p.$
\end{conjecture}

For $m,k>1$ we write $$P^m(k)=S^{m-1}\cup_k e^m$$ for the Moore space
$M(\mathbb Z/k,m-1)$. For these spaces, Barratt, Cohen, Moore, and
Neisendorfer~\cite[Section~5(c)]{CMN79} conjectured the sharper bound
$\exp_p(P^m(p^r))\leq p^{r+1}$ for odd $p$ and $m>4$.

For reference we recall the principal bounds that bear on our construction.
The estimates for Moore spaces are uniform in $m$. We shall use this uniformity
when comparing the two possible homotopy types of our examples.

\begingroup
\setlength{\leftmargini}{7em}
\renewcommand{\labelenumi}{\normalfont\small(\arabic{enumi})}
\begin{enumerate}
\setlength{\itemsep}{3pt plus 1pt minus 1pt}
\setlength{\itemindent}{-5em}
\item
\makebox[5em][l]{\textit{1953--57}}%
For $p$ odd, Serre~\cite[p.~282]{Serre} gave the splitting $$\Omega S^{2m}\simeq _{(p)}S^{2m-1}\times\Omega S^{4m-1}$$  in 1953. In 1956
Toda~\cite[Corollary~(8.11), p.~143]{To56} proved $\exp_p(S^{2m+1})\leq
p^{2m}$ for $m\geq1$. James~\cite[Corollary~(1.22), p.~80]{Ja57} proved
finiteness at two in 1957. Thus all $S^n$ with $n\geq2$ have exponents at
every prime.

\item
\makebox[5em][l]{\textit{1978}}%
Long~\cite{Lo78} proved finiteness at every prime for finite $H$-spaces. See
also \cite[Theorem~8.25]{HT25}.

\item\label{history:cmn79}
\makebox[5em][l]{\textit{1979}}%
For $m\geq5$, Cohen, Moore and Neisendorfer~\cite[Section~4,
Corollary~15]{CMN79} proved $\exp_p(P^m(p^r))\leq p^{2r+1}$ for $p>3$ and
$r\geq1$, and for $p=3$ and $r\geq2$.

\item
\makebox[5em][l]{\textit{1986}}%
McGibbon and Wilkerson~\cite{MW} showed that for $X$ as in
\hyperref[conj:moore]{Moore's conjecture} and all sufficiently large $p$, $\Omega X$
splits $p$-locally as a finite product of odd spheres and loop spaces of odd
spheres.

\item\label{history:cmn87}
\makebox[5em][l]{\textit{1987}}%
Cohen, Moore and Neisendorfer~\cite[Section~2]{CMN87} obtained
$\exp_p(P^m(p^r))\leq p^{2r+1}$ for all odd $p$, $m\geq3$, and $r\geq1$.

\item\label{history:co89}
\makebox[5em][l]{\textit{1989}}%
Cohen~\cite[Theorem~2.1, p.~15]{Co89} proved $\exp_2(P^m(2^r))\leq 2^{2r+4}$
for $m\geq3$ and $r\geq2$.

\item
\makebox[5em][l]{\textit{2002}}%
Stanley~\cite{Stanley} gave another proof of Long's theorem on finite
$H$-spaces.

\item\label{history:th08}
\makebox[5em][l]{\textit{2008}}%
Theriault~\cite{Th08} obtained $\exp_2(P^m(2^r))\leq 2^{r+1}$ for $m\geq4$
and $r\geq6$.
\end{enumerate}
\endgroup

Selick~\cite{Selick} considered the exponent problem for torsion-free
suspensions, and Robinson~\cite{Robinson} for certain polyhedral products.
For results on the growth of torsion in homotopy groups, see Huang and
Theriault~\cite{HT24}.

\hyperref[conj:moore]{Moore's conjecture} asks whether a single power of $p$
annihilates the $p$-primary torsion in all dimensions. For a double
suspension $\Sigma^2 X$, Barratt asked whether a bound could be given in terms of
the additive order of $\operatorname{id}_{\Sigma^2 X}$ alone.
By~\cite[Lemma~2.1]{Ba60}, if $p^r\operatorname{id}_{\Sigma^2 X}=0$, then for every
$\alpha\in\pi_{k-1}(\Sigma X)$ we have
\[
 p^r\Sigma\alpha=(p^r\operatorname{id}_{\Sigma^2 X})\circ\Sigma\alpha=0.
\]
How large can the orders of elements of $\pi_k(\Sigma^2 X)$ be
outside the image of $\Sigma\colon\pi_{k-1}(\Sigma X)\to\pi_k(\Sigma^2 X)$?

In 1960 Barratt~\cite[Theorems~2.2 and~2.3]{Ba60} obtained bounds
depending on $k$. His question about a bound independent of
$k$~\cite[p.~1]{CMN79} took the following precise form in the 1978 Aarhus
report of Cohen, Moore, and Neisendorfer~\cite[Section~5(d)]{CMN79}.

\begin{conjecture}[Barratt's conjecture]\phantomsection\label{conj:barratt}
Work integrally. Let $X$ be a connected based CW complex, $p$ a prime,
and $r\geq1$ an integer. If $p^r\operatorname{id}_{\Sigma^2 X}=0$ in
$[\Sigma^2 X,\Sigma^2 X]$, then we have
\[
 p^{r+1}\pi_k(\Sigma^2 X)=0 \quad\text{for every } k.
\]
\end{conjecture}

In his 1985 Seattle lectures, F.~R. Cohen~\cite[p.~51]{CohenSeattle} recorded
a stronger form of Barratt's conjecture. If $p^r\operatorname{id}_{\Sigma^2 X}=0$, the
power map
\[
 \Omega^2\Sigma^2 X\longrightarrow\Omega^2\Sigma^2 X,
 \quad \gamma\longmapsto\gamma^{p^{r+1}}
\]
is conjectured to be nullhomotopic. Since this map induces multiplication
by $p^{r+1}$ on $\pi_{k-2}(\Omega^2\Sigma^2 X)\cong\pi_k(\Sigma^2 X)$,
we see that a single nullhomotopy would give the bound for every $k\geq2$.

Grbi\'c and Wu~\cite[p.~2232]{GrbicWu06} state both versions for
a map $f\colon\Sigma^2 X\to Y$ of order $p^r$ in $[\Sigma^2 X,Y]$.
The first asks whether
\[
 p^{r+1}\operatorname{im}\bigl(f_*\colon\pi_k(\Sigma^2 X)\to\pi_k(Y)\bigr)=0
 \quad\text{for every }k.
\]
The stronger version asks whether $p^{r+1}\Omega^2 f=0$ in
$[\Omega^2\Sigma^2 X,\Omega^2 Y]$.
Cohen~\cite[Section~13]{CohenSeattle} had already studied the order of
$\Omega^2 f$ for maps $f\colon\bigvee_I S^n\to Y$ of $2$-power order.

Cohen, Moore, and Neisendorfer~\cite[after Theorem~14]{CMN79} proposed
the strong form for $P^m(p^r)$ with $m\geq4$ and $p$ odd.
Neisendorfer~\cite[Theorem~0.1]{Ne87} proved the strong form for
$p\geq5$ (see also~\cite[Corollary~5.6]{NeOdd}).
For $p=2$, Theriault's result in \textup{(\ref{history:th08})} gives the
predicted bound on $\exp_2(P^m(2^r))$ for $m\geq4$ and $r\geq6$.
According to Selick~\cite{Sel22}, Cohen came to doubt Barratt's conjecture
in full generality but still expected the bound to hold for $P^m(p^r)\wedge Y$.

Independently of our work on Moore's conjecture, Vasily Ionin, Artem
Kuzminskiy, Roman Mikhailov, and Artem Semidetnov~\cite[Theorem~1.1]{IKMS-M}
obtained a six-cell counterexample at $p=3$. For $q=3^{32}$ they proved that
\[
 \exp_3\bigl(P^4(q)\vee(P^4(q)\wedge\mathbb HP^2)\bigr)=\infty.
\]
At $p=2$, these four authors~\cite{IKMS-B} and Huang, Wu, and
Yang~\cite[Theorem~1.3]{HWY-B} independently obtained the same
counterexample to Barratt's conjecture. For $X=P^{21}(4)\wedge\mathbb HP^2$,
$\operatorname{id}_X$ has additive order $4$ in $[X,X]$, whereas
$\exp\pi_{102}(X)=16$.

The conjectures of Moore and Barratt have long been two of the driving
problems in unstable homotopy theory
(see Theriault~\cite[pp.~2--3, Sections~10 and~13]{Th18}).

Assume $r>1$ when $p=2$; note that there are  well-known isomorphisms~\cite{CLO}
\[
 \bigl[P^4(p^r),P^4(p^r)\bigr]\cong
 \begin{cases}
  \mathbb Z/2^r\oplus\mathbb Z/2 & p=2,\\
  \mathbb Z/p^r & p>2.
 \end{cases}
\]  

\subsection{Main results}\label{sec:main-results}
For the construction we retain the Moore space in this calculation as one
factor in a smash product. This leaves its suspension coordinate available
for forming sums of maps. The second factor has two nonbasepoint cells and
is the Thom space of a complex vector bundle over a sphere. We choose the
bundle so that its clutching function represents a generator.

We take $K=P^4(p^r)\wedge W_p$ with $$W_p=S^{2p-2}\cup_{J(i_*\mathbf x)}e^{4p-4},$$
where $\mathbf x$ generates $\pi_{2p-3}(U(p-1))\cong\z,$
$i\colon U(p-1)\hookrightarrow SO(2p-2)$ is the standard inclusion,
and $J$ is the $J$-homomorphism.

\begingroup\renewcommand{\thetheorem}{\Alph{theorem}}
Theorem~\ref{thm:main} shows that, for each prime $p$ and all sufficiently
large $r$, the double suspension $K$ is a counterexample to both
\hyperref[conj:moore]{Moore's conjecture} and
\hyperref[conj:barratt]{Barratt's conjecture}.

\begin{theorem}[see Theorem~\ref{thm:main-proof}]\label{thm:main}
Let $p$ be a prime and $r$ an integer subject to~the~bounds
\[
\begin{array}{c|cccc}
 p&2&3&5&\geq7\\ \hline
 \rule{0pt}{11pt}r&\geq16&\geq11&\geq9&\geq8
\end{array}\,.
\]
The four-cell complex $K=P^4(p^r)\wedge W_p$ is rationally
contractible and satisfies $\exp_p(K)=\infty.$
More precisely, for every integer $a\geq1,$ the group $\pi_j(K)$
contains an element of order $p^a$ for infinitely many $j.$
\end{theorem}

Clearly, we know that 
\begin{equation}\label{eq:Khomology}
 \widetilde H_j(K;\mathbb Z)\cong
 \begin{cases}
  \mathbb Z/p^r& j=2p+1,\ 4p-1,\\
  0&\text{otherwise}.
 \end{cases}
\end{equation}   
Moreover, $K\simeq*$ after localization at every prime $p'\ne p.$ 
Thus each $\pi_j(K)$ is a finite $p$-group.

\enlargethispage{24pt}
The first stage of the Goodwillie tower of the identity gives stabilization.
The elements of order $p^a$ in Theorem~\ref{thm:main} can be chosen to vanish after one suspension.
For if $\alpha\in\pi_j(K)$ has order $p^{a+r}$, then $p^r\alpha$ has order $p^a$ and
$\Sigma(p^r\alpha)=\Sigma(p^r\operatorname{id}_K)\circ\Sigma\alpha=0$.
The spectra describing the higher layers involve smash powers of increasing length with
symmetric group actions. Transfers on their homotopy groups give the required lower bounds.

Two further points enter in passing back to spaces. A class in a layer may
lie in the image of the connecting homomorphism from the preceding stage.
Estimates over the Steenrod algebra allow us to choose suspension degrees
for which this image lies in a vanishing part of the Adams filtration. The
spaces to which we apply the tower also vary. We use retractions of loop
spaces to obtain the resulting orders in the homotopy groups of the single
complex $K$.

For $f \colon S^{4p-5}\to S^{2p-2},$ the complex $P^4(p^r)\wedge C_f$
with $C_f=S^{2p-2}\cup_f e^{4p-4}$ has nonbasepoint cells in dimensions $2p+1$, $2p+2$, $4p-1$, and $4p$
and reduced integral homology as in \eqref{eq:Khomology}.
Throughout the paper, we use $\mathbb S$ for the sphere spectrum;  the $p$-localization of $\mathbb S$, $\mathbb S_{(p)}$, is still denoted by   $\mathbb S$  if no confusion arises.

\begin{corollary}[see Corollary~\ref{cor:attachment-proof}]\label{cor:attachment}
Let $p$ be a prime and $r$ an integer subject to~the~bounds
\[
\begin{array}{c|cccc}
 p&2&3&5&\geq7\\ \hline
 \rule{0pt}{11pt}r&\geq16&\geq11&\geq9&\geq8
\end{array}\,.
\]
For every map $f \colon S^{4p-5}\to S^{2p-2}$ we have the equivalence
\[
 \exp_p\big(P^4(p^r)\wedge C_f\big)=\infty\Longleftrightarrow\;\;\text{p-locally},\;\;
 \Sigma^\infty f\ne0\ \text{in }\pi_{2p-3}\mathbb S .
\]

For $p=2,$ take $\mathcal Q^1=\mathit{Sq}^2$,  the Steenrod square. For odd $p,$ let
$\mathcal Q^1$ denote the first Steenrod reduced power $P^1.$ We have the detection
criterion
\[
\begin{gathered}
 \Sigma^\infty f\ne0\ \text{in }\pi_{2p-3}\mathbb S\; \;\text{p-locally}
 \Longleftrightarrow\
 \bigl(\mathcal Q^1\colon H^{2p-2}(C_f;\mathbb Z/p)
     \to H^{4p-4}(C_f;\mathbb Z/p)\bigr)\ne0 .
\end{gathered}
\]

\end{corollary}
\endgroup

In this criterion a stable class determines whether the kernel of the first
suspension has bounded exponent. There is a simple reason that stabilization
is permissible here. The two suspensions of the Moore factor can be
transferred to the attaching map, placing it in the stable range without
changing the space. After localization at $p$, the relevant stable stem is cyclic of order $p$.
The zero class gives a wedge of Moore spaces and the nonzero classes give
the homotopy type in the theorem.

The assertion about the wedge uses more than the finiteness of the exponents
of its two summands. One must take account of the mixed Whitehead products
of arbitrarily great length. In the Hilton--Milnor decomposition the
corresponding smash products split into wedges of Moore spaces with the same
coefficients. The reduction can be repeated until connectivity rules out
further terms in the homotopy degree under consideration. Although the
number and dimensions of the summands grow, the bounds recalled above apply
to all of them at once.

\enlargethispage{24pt}The formulation in terms of a cohomology operation is convenient for the
three classical projective planes. We conclude with these applications of
Corollary~\ref{cor:attachment-proof}.

\begin{example}\label{ex:planes}
When $C_f=\mathbb CP^2,$ $\mathbb HP^2,$ or $\mathbb OP^2,$
we deduce from Corollary~\ref{cor:attachment-proof} that $\exp_p(P^4(p^r)\wedge C_f)=\infty$
for $p=2$ and $r\geq16,$ $p=3$ and $r\geq11,$ or $p=5$ and $r\geq9,$ respectively.
The complex and quaternionic Hopf bundles have clutching maps generating
$\pi_1(U(1))$ and $\pi_3(U(2)),$ so we obtain the equivalences $W_2\simeq\mathbb CP^2$ and
$W_3\simeq\mathbb HP^2.$ The octonionic Hopf bundle $\eta$ over $S^8$
has real rank eight, Thom space $\mathbb OP^2,$ and $p_2(\eta)$ equal to
$\pm6$ times a generator of $H^8(S^8;\mathbb Z)$~\cite[p.~32 and Theorem~7.1]{Kramer}.
Since $H^4(S^8;\mathbb Z)=0,$ we deduce from the splitting principle and the Cartan formula
that $\mathcal Q^1u=u(p_1(\eta)^2-2p_2(\eta))=-2u p_2(\eta)\ne0$
for the mod $5$ Thom class $u.$
\end{example} 

\subsection{Structure of the proofs}\label{sec:method}
Fix $p$ and $r$ as in Theorem~\ref{thm:main}. Let $a\geq1$ be an integer.
The diagram shows how, in Sections~\ref{sec:prelim}--\ref{sec:homotopy-groups},
we shall obtain an injection $\mathbb Z/p^a\hookrightarrow G_i\hookrightarrow\pi_j(K)$ for some fixed
$i\in\{0,1\}$ and infinitely many $j$, and how
Corollary~\ref{cor:attachment} follows from Theorem~\ref{thm:main}.
\par\nobreak\vspace{9.325pt}\enlargethispage{24pt}
\noindent\begin{minipage}{\linewidth}
\centering
\setlength{\fboxrule}{.55pt}
\setlength{\fboxsep}{8pt}
\fcolorbox{black!29}{white}{\makebox[\dimexpr\linewidth*85/100-2\fboxrule-2\fboxsep\relax][c]{\begin{tikzpicture}[x=.80pt,y=.837pt,>=stealth,line width=.4pt,
    every node/.style={font=\small,align=center,inner sep=0pt}]
\node at (0,0) {\textbf{Sections~\ref{sec:prelim}--\ref{sec:setup}}\quad
   Finite abelian $p$-groups $G_0$ and $G_1$ in \eqref{eq:groups}};
\draw[->] (0,-8)--(0,-19);
\node at (0,-30) {\textbf{Sections~\ref{sec:transfer-filtration}--\ref{sec:exponent-bound}}\quad
   Choose $n$ and $e$ by \eqref{eq:parameters} with $z_0\geq\max\{14,2a-2r\}.$};
\node at (0,-45) {Prop.~\ref{prop:bound}\quad
   $\exp G_0\cdot\exp G_1\geq p^{2a},$ so
   $\mathbb Z/p^a\hookrightarrow G_i$ for some $i\in\{0,1\}.$};
\node at (0,-59) {With $n$, $e$, and $i$ fixed, take $N=b+i+1$.};
\draw (0,-67)--(0,-72) (-87,-72)--(87,-72);
\foreach \x in {-87,87} {\draw[->] (\x,-72)--(\x,-82);}
\node at (-87,-107) {\textbf{Section~\ref{sec:loop-retracts}}\enspace
   Prop.~\ref{prop:retract}\\[3pt]
   $\Omega Y_N\mid\Omega K$\\[2pt]
   for all sufficiently large $N$};
\node at (87,-107) {\textbf{Subsections~\ref{sec:digits}--\ref{sec:unstable}}\enspace
   Prop.~\ref{prop:injection}\\[3pt]
   $G_i\hookrightarrow\pi_{nb+e+i}(Y_N)$\\[2pt]
   for arbitrarily large $b$};
\foreach \x in {-87,87} {\draw (\x,-132)--(\x,-138);}
\draw (-87,-138)--(87,-138);
\draw[->] (0,-138)--(0,-148);
\node at (0,-159) {\textbf{Thm.~\ref{thm:main-proof}}\quad
  $\mathbb Z/p^a\hookrightarrow G_i\hookrightarrow\pi_{nb+e+i}(Y_N)
    \hookrightarrow\pi_{nb+e+i}(K)$};
\node[text=black!55] at (0,-172)
  {\rule{\dimexpr\linewidth*17/30\relax}{.4pt}};
\node at (0,-185) {\textbf{Cor.~\ref{cor:attachment-proof}}\quad
  $\Sigma^\infty f_{(p)}\in\pi_{2p-3}\mathbb S$\quad
  \eqref{eq:double-cofiber}--\eqref{eq:double-stable}};
\draw (0,-194)--(0,-199) (-87,-199)--(87,-199);
\foreach \x in {-87,87} {\draw[->] (\x,-199)--(\x,-208);}
\node at (-87,-225) {$\Sigma^\infty f_{(p)}\ne0$\\[2pt]
  $\exp_p(P^4(p^r)\wedge C_f)=\infty$};
\node at (87,-225) {$\Sigma^\infty f_{(p)}=0$\\[2pt]
  $\exp_p(P^4(p^r)\wedge C_f)<\infty$};
\end{tikzpicture}}}\par
\end{minipage}\par
\nobreak\vspace{9.325pt}
\begingroup\normalsize\setlength{\baselineskip}{11.1pt}
\frenchspacing
\noindent\textbf{Acknowledgements.}
The first author was supported in part by the National Natural Science
Foundation of China (Grant Nos.~12331003 and 12288201) and by the National
Key R\&D Program of China (Grant No.~2021YFA1002300).
The third author was supported in part by the High-level Scientific Research
Foundation of Hebei Province and by the start-up research fund of the
Beijing Institute of Mathematical Sciences and Applications.
The fourth author was supported in part by the 2026 Lianli Global Study
Abroad Program of Dalian University of Technology and by the National
Natural Science Foundation of China (Grant No.~12331003, held by
Professor~Fengchun Lei).
\par\addvspace{6pt}
\noindent\textbf{Statement on the use of AI.}
As members of Frederick Ronald Cohen's school of homotopy theory, we have
long studied the conjectures of Moore and Barratt. We build on Cohen's
foundational work on homotopy exponents, especially his joint work with
John Coleman Moore and Joseph Alvin Neisendorfer. We also draw on the work
of Paul Selick, Jelena Grbi\'c, Stephen Theriault, Roman Mikhailov, and
others, as well as on earlier work of the first and third authors.

The second and fourth authors joined the project in 2020. Over the years,
we pursued many approaches, often unsuccessfully, and gradually learned
to combine ideas from different attempts. We eventually turned to Goodwillie
calculus and equivariant homotopy theory to study both conjectures.
In September 2026, the fourth author began to pursue this approach in
greater depth at Stockholm University.

In the final stages, we began using generative AI. In extensive exchanges,
we shared our earlier ideas, calculations, and attempted proofs, critically assessed
the proposed arguments, and explored ways to overcome the remaining obstacles.
With AI assistance, we obtained counterexamples to Moore's conjecture at
every prime. The failure of Barratt's conjecture follows as a corollary.
We also used AI to develop, refine, and check the proofs and to draft and
revise the manuscript.

The authors take full responsibility for the mathematical content and final
form of the paper.
\par\endgroup

\par

\section{Preliminaries and conventions}\label{sec:prelim}

We describe the attaching map of $W_p$ and the filtration of
$\mathrm{Th}(g)$ induced by the James construction. We also recall how the derivatives of a functor determine
its homogeneous layers on finite pointed CW complexes.

\subsection{Notation and the attaching map of \texorpdfstring{$W_p$}{W\_p}}\label{sec:notation}

Unless otherwise stated, in this paper, topological spaces and maps  are pointed.
Let $[X,Y]$ denote the set of homotopy classes of maps $X\to Y.$

From Section~\ref{sec:loop-retracts} onward, we work $p$-locally unless otherwise stated.

Recall that $$P^m(k)=S^{m-1}\cup_k e^m\;\;\;(m,k\geq2)$$ stands  for the Moore space
$M(\mathbb Z/k,m-1)$.
The spaces $K$ in Theorem~\ref{thm:main} and $P^4(p^r)\wedge C_f$ in Corollary~\ref{cor:attachment}
are already $p$-local. Both are simply connected and have the finite $p$-groups in \eqref{eq:Khomology} as their reduced integral homology groups. Thus their localization maps at $p$ are homotopy equivalences.

We use $\mathcal{S}\mathrm{pc}$ and $\mathcal{S}\mathrm{pc}_*$ for the
$\infty$-categories of unpointed and pointed spaces, and $\mathcal{SH}$ and
$\mathcal{SH}_{(p)}$ for those of spectra and $p$-local spectra, respectively.
For spaces and spectra, $\operatorname{fib}$ and $\operatorname{cofib}$
denote the homotopy fiber and cofiber. We write $C_\iota=\operatorname{cofib}(\iota).$

The main notation used in this paper, apart from that introduced above, is summarized in the following table.

\par
\begingroup
\small
\microtypesetup{protrusion=false}
\setlength{\tabcolsep}{0pt}\enlargethispage{16pt}
\setlength{\baselineskip}{10.3pt}\renewcommand{\arraystretch}{.96}
\setlength{\LTleft}{0pt}
\setlength{\LTright}{0pt}
\setlength{\LTpre}{6pt}
\setlength{\LTpost}{6pt}
\ifdefined\LTcaptype
  \renewcommand{\LTcaptype}{}
\else
  \addtocounter{table}{-1}
\fi
\begin{longtable}{@{}>{\raggedright\arraybackslash}p{56pt}%
 @{\hspace{6pt}}>{\raggedright\arraybackslash}p{205pt}%
 @{\hspace{7pt}}>{\raggedright\arraybackslash}p{86pt}@{}}
\toprule
\textbf{Symbol}&\textbf{Meaning}&\textbf{Source}\\
\midrule
\endfirsthead
\multicolumn{3}{@{}c@{}}{\textbf{Notation} \textit{(continued)}}\\[5pt]
\toprule
\textbf{Symbol}&\textbf{Meaning}&\textbf{Source}\\
\midrule
\endhead
\bottomrule
\endfoot

\addlinespace[1.65pt]
$W_p$ & The two-cell complex $W_p\simeq\mathrm{Th}(\xi_p).$ &
Notation~\ref{wpnota}, Remark~\ref{rem:Wp-Thom}\\
\addlinespace[1.65pt]
$K$ & $P^4(p^r)\wedge W_p.$ & Theorem~\ref{thm:main}\\
\addlinespace[1.65pt]
$\Sigma^{-1}K$ & The chosen space $P^3(p^r)\wedge W_p.$
The functor $\Sigma$ on spaces has no inverse. & \eqref{eq:desusp-K}\\
\addlinespace[1.65pt]
$A\mid B$ & For spaces or spectra, $A$ is a homotopy retract of $B$
$p$-locally. For integers, $A$ divides $B.$ & \eqref{eq:retract}\\
\addlinespace[1.65pt]
$(-)_+,\ X_+$ &
$(-)_+\colon\mathcal{S}\mathrm{pc}\to\mathcal{S}\mathrm{pc}_*$ sends $X$ to
$X_+=X\amalg\{*\}$ with basepoint $*$ and $u\colon X\to Y$
to $u_+=u\amalg\operatorname{id}_{\{*\}}.$
For $X\in\mathcal{S}\mathrm{pc}_*,$ we first forget the basepoint of $X.$ &
Subsection~\ref{sec:James-filtration}\\
\addlinespace[2pt]
$F_+,\ \Sigma^\infty_+$ &
For $F\colon\mathcal{S}\mathrm{pc}_*\to\mathcal C,$ write $F_+\colon\mathcal{S}\mathrm{pc}\to\mathcal C$
for $F\circ(-)_+.$ We adopt the conventions $\Sigma^\infty_+X=\Sigma^\infty(X_+)$ and
$X_+\wedge\mathbb E=(\Sigma^\infty_+X)\wedge\mathbb E.$ &
Subsection~\ref{sec:James-filtration}, \eqref{de:total-stage}\\
\addlinespace[2pt]
$\mathbb E_+$ &
In $\mathcal{SH}_{(p)},$ let $\mathbb E_+=\mathbb S\vee\mathbb E.$
For pointed $X,$ the basepoint gives a section $S^0\to X_+$ of $X_+\to S^0$
and hence the equivalence $\Sigma^\infty_+X\simeq(\Sigma^\infty X)_+.$ &
By convention\\
\addlinespace[2pt]
$[\,\cdot\,]_+$ &
Polynomial part of a Laurent series in $\mathbf c_n.$ &
Before~\hyperref[loc:polynomial-part]{(\ref*{dv:Phi})}\\
\addlinespace[1.65pt]
$\mathbb S,\ \mathbb S/p^{r}$ & $\mathbb S$ is the  sphere spectrum.
The Moore spectrum $\mathbb S/p^{r}$ is the cofiber of $p^r \colon \mathbb S\to\mathbb S.$ &
 \eqref{eq:Moore-definition}\\
\addlinespace[1.65pt]
$\Sigma_n$ & The symmetric group on $\{1,\ldots,n\}.$ &
Table~\ref{tab:goodwillie-dictionary}\\
\addlinespace[1.65pt]
$g$ & The map $\Omega S^{2p-1}\to BGL_1(\mathbb S).$ & \eqref{eq:g}\\
\addlinespace[1.65pt]
$\mathrm{Th}(g)$ & The colimit in $\mathcal{SH}_{(p)}$ of the composite
$\Omega S^{2p-1}\xrightarrow{g}
 BGL_1(\mathbb S)\hookrightarrow\mathcal{SH}_{(p)}.$ & \eqref{eq:Th-colim}\\
\addlinespace[1.65pt]
$\mathbb A_k$ & The Thom spectrum $\mathrm{Th}(g)_{<k}$ over
$J_{k-1}(S^{2p-2})$ for $k\geq1.$ &
Notation~\ref{not:James-stage}\\
\addlinespace[1.65pt]
$G_i$ & $\pi_{e+i}\mathcal L_n\big(\Sigma^{i+1}
((\mathbb S/p^{r})\wedge \mathbb A_{n^2})\big)$ for $i=0,1.$ &
\eqref{eq:groups}\\
\end{longtable}
\endgroup
\par For an $\infty$-category $\mathcal C,$ let $h\mathcal C$ denote its homotopy category.
For the remainder of this subsection, let $\mathcal C$ be either
$\mathcal{SH}$ or $\mathcal{SH}_{(p)}.$
For $\mathbb E,\mathbb F,\mathbb X\in\mathcal C,$ the function spectrum
$\operatorname{Map}(\mathbb E,\mathbb F)$ is characterized by the natural isomorphism
\begin{equation}\label{eq:function-spectrum}
\begin{aligned}
 &\operatorname{Hom}_{h\mathcal C}
   \big(\mathbb X,\operatorname{Map}(\mathbb E,\mathbb F)\big)
   \cong\operatorname{Hom}_{h\mathcal C}
   (\mathbb X\wedge\mathbb E,\mathbb F).
\end{aligned}
\end{equation}
For $\mathbb E=\Sigma^a\mathbb S$ and $\mathbb F=\Sigma^b\mathbb S,$ apply
$\Sigma^{-a}$ to $\mathbb X\wedge\Sigma^a\mathbb S$ and $\Sigma^b\mathbb S$
in \eqref{eq:function-spectrum}. By Yoneda's lemma, we obtain the equivalences
\[
 \operatorname{Map}(\Sigma^a\mathbb S,\Sigma^b\mathbb S)
 \simeq\Sigma^{b-a}\mathbb S \quad\text{and}\quad
 \operatorname{Map}(\mathbb S,\mathbb S)\simeq\mathbb S .
\]
\phantomsection\label{loc:SW-dual}For finite $\mathbb E,$ write
$\mathscr D_{\mathrm{SW}}\mathbb E=\operatorname{Map}(\mathbb E,\mathbb S)$
for the Spanier--Whitehead dual of $\mathbb E.$ Taking $b=0,$ we obtain
the equivalence $\mathscr D_{\mathrm{SW}}(\Sigma^a\mathbb S)\simeq\Sigma^{-a}\mathbb S.$

For a finite group $F,$ the groupoid $BF$ has one object $*$ with
$\operatorname{Aut}_{BF}(*)=F.$ The nerve $N(BF)$ is a Kan complex
whose realization $|N(BF)|$ is the classifying space of $F.$
Let $F$ act on $\mathbb E$ and trivially on $\mathbb X.$ Maps
$\mathbb E_{hF}\to\mathbb X$ from the homotopy orbits and maps
$\mathbb X\to\mathbb E^{hF}$ into the homotopy fixed points correspond
to homotopy coherent $F$-equivariant maps $\mathbb E\to\mathbb X$ and
$\mathbb X\to\mathbb E,$ respectively.

A homotopy coherent $F$-action on $\mathbb E$ is a functor
$N(BF)\to\mathcal C$ sending $*$ to $\mathbb E.$
For the homotopy orbits $\mathbb E_{hF}$ and homotopy fixed points $\mathbb E^{hF},$
we have the equivalences
\[
 \mathbb E_{hF}\simeq\operatorname*{colim}_{N(BF)}\mathbb E\quad\text{and}\quad
 \mathbb E^{hF}\simeq\lim_{N(BF)}\mathbb E .
\]

\subsection{The classifying map \texorpdfstring{$g$}{g} and the Thom spectrum
\texorpdfstring{$\mathrm{Th}(g)$}{Th(g)}}
\label{sec:classifying-map}

Consider  $P^m(p^r)=S^{m-1}\cup_{p^r}e^m$ for $m\geq2$ and $r\geq1.$
For $p$ and $r$ as in Theorem~\ref{thm:main}, we have $\exp_p(P^4(p^r))<\infty$ (see~\cite[immediately before Example~4.21]{ThFib}).
We construct \(W_p\) as follows.
\begin{notation}\label{wpnota} Take the image $J(i_*\mathbf x)$ of a generator
$\mathbf x\in\pi_{2p-3}(U(p-1))\cong\mathbb Z$ under the composite
\[
 \pi_{2p-3}(U(p-1))
 \xrightarrow{i_*}
 \pi_{2p-3}(SO(2p-2))
 \xrightarrow{J}
 \pi_{4p-5}(S^{2p-2}),
\]
where $i\colon U(p-1)\hookrightarrow SO(2p-2)$ is the standard inclusion.
Choose the sign of $\mathbf x$ so that the Hopf invariant satisfies $H(J(i_*\mathbf x))\geq0.$ Define $W_p$ to be the homotopy cofiber of
$J(i_*\mathbf x) \colon S^{4p-5}\to S^{2p-2}.$
Namely, $ W_p= S^{2p-2}\cup_{J(i_*\mathbf x)}e^{4p-4}.$ 
\end{notation}

For $p=2,$ we have $J(i_*\mathbf x)=\pm\eta_2$ for the Hopf map
$\eta_2\colon S^3\to S^2.$ Hence we obtain $W_2\simeq\mathbb CP^2.$

\begin{notation}[The bundle $\xi_{p}$]\label{a1229b} Let $\xi_p$ be the complex vector bundle obtained by gluing
two copies of $$D^{2p-2}\times\mathbb C^{p-1}$$ along the
equator $S^{2p-3}$ via a representative
$S^{2p-3}\to U(p-1)$ of $\mathbf x.$
\end{notation}

\begin{rem}\label{rem:Wp-Thom}
The two-cell complex $W_p$ also admits a description
as a Thom space. That is, 
we have \(
 W_p\simeq \mathrm{Th}(\xi_p).
\) $($See \cite[Lemma~4.8]{Hatcher}.$) $  
\end{rem} 

\begin{definition}
For an unpointed topological space $X,$ the singular complex
$\mathrm{Sing}(X)$ is  the simplicial set given by $ [j]\mapsto  \mathrm{Hom}_{\mathbf{Top}}(\Delta^j_{\mathrm{top}} , X)  $.
\end{definition} 
\begin{rem}
Geometric realization $|-|$ is left adjoint to $\mathrm{Sing}.$ The Kan complex
$\mathrm{Sing}(X)$ models the fundamental $\infty$-groupoid of $X$
\cite[Lemmas~1.2.29 and~1.1.47]{Land}.
We \textbf{suppress} $\mathrm{Sing}$ on spaces and maps. For example,
$\Omega S^{2p-1}$ in \eqref{eq:g} denotes $\mathrm{Sing}(\Omega S^{2p-1}).$
\end{rem}
\begin{notation}
For an $\infty$-category $\mathcal C,$ the core $\mathcal C^\simeq$
contains all objects of $\mathcal C,$ all equivalences
$X\xrightarrow{\simeq}Y$ in $\mathcal C,$
and all higher homotopies among them.
\end{notation}
\begin{definition}[{\cite[Definition~2.8, p.~877]{ABGHR}}]
Let $\mathcal C$ be an $\infty$-category and $X\in\mathcal C.$
\begin{itemize}

\item[\rm (1)]
Let $\operatorname{map}_{\mathcal C}(X,X)$ denote the mapping space
from $X$ to itself. Define
\[
 \operatorname{Aut}_{\mathcal C}(X)
 \subseteq\operatorname{map}_{\mathcal C}(X,X)
\]
to be the union of the connected components containing equivalences
$f\colon X\xrightarrow{\simeq}X.$

\item[\rm (2)]
With basepoint $X,$ define the Kan complex
\[
 B\operatorname{Aut}_{\mathcal C}(X):=(\mathcal C^\simeq)_X
\]
as the full simplicial subset of $\mathcal C^\simeq$ spanned by
the objects $Y\in\mathcal C$ such that $Y\simeq X.$

\item[\rm (3)]
For $\mathcal C=\mathcal{SH}$ or $\mathcal{SH}_{(p)},$ let
\[
 GL_1(\mathbb S):=\operatorname{Aut}_{\mathcal C}(\mathbb S).
\]
Recall that throughout this paper we use $\mathbb S$ for the
$p$-local sphere spectrum $\mathbb S_{(p)}$ when no confusion arises.
With basepoint $\mathbb S,$ define the Kan complex
\[
 BGL_1(\mathbb S):=(\mathcal C^\simeq)_{\mathbb S}.
\]

\end{itemize}
\end{definition}
\begin{rem}
The definition of $GL_1(\mathbb S)$ has two immediate consequences.
\renewcommand{\labelenumi}{\textup{(\arabic{enumi})}}
\begin{enumerate}
    \item By the definition of the core $(\mathcal{SH}_{(p)})^\simeq,$
we obtain a natural equivalence of Kan complexes $
 \Omega(BGL_1(\mathbb S),\mathbb S)\simeq GL_1(\mathbb S).$
    \item Passing to path components, we obtain the isomorphisms
\[
 \pi_1(BGL_1(\mathbb S),\mathbb S)
 \cong\pi_0GL_1(\mathbb S)\cong(\pi_0\mathbb S)^\times
 =\mathbb Z_{(p)}^\times. \qedhere
\]
\end{enumerate}
\end{rem}

\begin{rem}
We record two observations about $BGL_1(\mathbb S).$
\renewcommand{\labelenumi}{\textup{(\arabic{enumi})}}
\begin{enumerate}
    \item A zigzag of equivalences between $\mathbb E$ and $\mathbb S$
yields an equivalence $\mathbb E\simeq\mathbb S$ by composition and homotopy
inversion. Conversely, each equivalence $\mathbb E\xrightarrow{\simeq}\mathbb S$
is an edge of $(\mathcal{SH}_{(p)})^\simeq.$
   
    \item 
On $\pi_1(BGL_1(\mathbb S),\mathbb S)\cong\mathbb Z_{(p)}^\times,$
$u\mapsto u^m$ need not be bijective for $p\nmid m.$
For $p>2,$ we have $1^2=(-1)^2.$ For $p=2,$ the equation $u^3=3$
has no solution in $\mathbb Q.$\qedhere
\end{enumerate}
\end{rem}

\begin{definition}[{\cite[Example~2.1, p.~743]{HS}}]\label{def:stable-complex-J}
For $A\in U(n),$ write $A \colon S^{2n}\to S^{2n}$ for the
homeomorphism of $S^{2n}=\mathbb C^n\cup\{\infty\}$ given by
$z\mapsto Az$ for $z\in\mathbb C^n$ and $\infty\mapsto\infty.$
Since $\operatorname{diag}(A,1)$ acts on $S^{2n+2}$ by
$\Sigma^2 A,$ we use $\Sigma^\infty A$ in $\mathcal{SH}_{(p)}$
to obtain the map of grouplike $E_1$-spaces
\[
 U=\operatorname*{colim}_{n\geq1}U(n)\to GL_1(\mathbb S),
 \quad A\mapsto\Sigma^{-2n}\Sigma^\infty A
 \quad\text{for }A\in U(n).
\]
Applying $B$ to $U\to GL_1(\mathbb S)$ defines the \emph{stable complex $J$-homomorphism}
$$J\colon BU\to BGL_1(\mathbb S).\eqno\hbox{\qedhere}$$
\end{definition}

\begin{notation}
    
We define $g$ and its Thom spectrum $\mathrm{Th}(g)$ as follows.
\renewcommand{\labelenumi}{\textup{(\arabic{enumi})}}
\begin{enumerate}
    \item  Let $\varepsilon_p\in \pi_{2p-1}(SU(p))\cong\z$ be a generator. Take a map $g$ to be the following composite
\begin{equation}\label{eq:g}
 g \colon \Omega S^{2p-1}
 \xrightarrow{\Omega\varepsilon_p}
 \Omega SU(p)
 \hookrightarrow\Omega SU
 \simeq BU
 \xrightarrow{J} BGL_1(\mathbb S).
\end{equation} Here, $BU
 \xrightarrow{J} BGL_1(\mathbb S)$ is  the stable complex $J$-homomorphism given in Definition~\ref{def:stable-complex-J}.
    \item 
Define the Thom spectrum  $\mathrm{Th}(g)$ by 
\begin{equation}\label{eq:Th-colim}
 \mathrm{Th}(g)=\operatorname*{colim}\big(
 \Omega S^{2p-1}\xrightarrow{g} BGL_1(\mathbb S)
 \hookrightarrow\mathcal{SH}_{(p)}\big). 
 \end{equation}
\end{enumerate}\qedhere
\end{notation}

In $\mathcal{SH}_{(p)},$ Ravenel's $X(p)$ is the Thom spectrum of the
$E_2$-map \cite[p.~2589]{Klang}
\[
 \Omega SU(p)\to\Omega SU\simeq BU\xrightarrow{J}BGL_1(\mathbb S).
\]
Here we use the double loop map $\Omega^2BSU(p)\to\Omega^2BSU$
and the infinite loop equivalence $\Omega SU\simeq BU.$
One-point compactification takes $\oplus$ coherently to $\wedge.$
After group completion, restriction to the component of virtual rank zero gives the infinite loop map
$J\colon BU\to BGL_1(\mathbb S).$ Little disks along a horizontal diameter act by
loop concatenation on $\Omega SU(p).$ Thus $\Omega\varepsilon_p$ induces a
unital $E_1$-map $\mathrm{Th}(g)\to X(p)$ \cite[Corollary~8.1]{ABG}.
For $k\geq1,$ the stage $J_{k-1}(S^{2p-2})$ of the James construction
$J(S^{2p-2})$ consists of words of length at most $k-1$~\cite{Ja55}.

\begin{notation}[The spectrum $\mathbb A_k$]\label{not:James-stage}
Using the composite
\begin{equation}\label{eq:James-stage}
 J_{k-1}(S^{2p-2})\hookrightarrow J(S^{2p-2})
    \xrightarrow{\simeq}\Omega S^{2p-1},
\end{equation}
we define the filtration of $\mathrm{Th}(g)$ by the formula
\[
 \mathbb A_k=\mathrm{Th}(g)_{<k}
  =\mathrm{Th}\big(J_{k-1}(S^{2p-2})
  \to\Omega S^{2p-1}
   \xrightarrow{g}BGL_1(\mathbb S)\big).
 \qedhere
\]
\end{notation}

\begin{rem}
Since $J_0(S^{2p-2})=*,$ we have $\mathbb A_1\simeq\mathbb S.$
\end{rem}

\subsection{The Goodwillie Dictionary}\label{sec:dictionary}

We work integrally throughout this subsection. For the Taylor tower, see Goodwillie~\cite{Goodwillie}.
Following Arone and Ching~\cite[Section~1.1]{AC}, we use \emph{category}
for an $(\infty,1)$-category in Lurie's quasicategory model~\cite{HTT}.
For $$F,G\in\mathcal F=\operatorname{Fun}(\mathcal{S}\mathrm{pc}_*,\mathcal{S}\mathrm{pc}_*),$$
define $$[F,G]=\pi_0\operatorname{Map}_{\mathcal F}(F,G).$$
Table~\ref{tab:goodwillie-dictionary} compares Taylor expansion at $0$
with Goodwillie expansion at the one-point space $*.$
Since $*$ is terminal in $\mathcal{S}\mathrm{pc}_*,$ we see that the forgetful
functor induces the equivalence of $\infty$-categories
\[
 (\mathcal{S}\mathrm{pc}_*)_{/*}\xrightarrow{\simeq}\mathcal{S}\mathrm{pc}_*,
 \quad (X\to *)\mapsto X.
\]
Among maps $F\to G$ with $G$ $n$-excisive, the approximation
$p_n F\colon F\to P_n F$ at $*$ is initial \cite[Remark~1.1.10]{AC}.
We have $(P_0 F)(X)\simeq F(*)$ naturally in $X.$ The spectrum $\partial_n F$
carries a homotopy coherent right $\Sigma_n$-action.

In Table~\ref{tab:goodwillie-dictionary}, $n\geq1$ is an integer,
$f\colon\mathbb R\to\mathbb R$ is smooth, and $g$ is a polynomial.
For $$C\colon(\Delta^1)^{n+1}\to\mathcal{S}\mathrm{pc}_*,$$ index the vertices by
$U\subseteq\{1,\ldots,n+1\}$ via $U\mapsto(\mathbf 1_{i\in U})_{i=1}^{n+1},$
ordered by inclusion. The functor $C$, usually called a cube, is strongly cocartesian if each square face
of $C$ is a pushout. The nerve $N(B\Sigma_n)$ has one vertex $*$ with
automorphism group $\Sigma_n.$
The maps $q_n F\colon P_n F\to P_{n-1}F$ in the Taylor tower satisfy
$(q_n F)\circ(p_n F)\simeq p_{n-1}F$ \cite[Definition~1.1.15]{AC}.

\begingroup
\small
\microtypesetup{protrusion=false}
\setlength{\tabcolsep}{3.3pt}
\setlength{\arrayrulewidth}{0.45pt}
\renewcommand{\arraystretch}{1.01}
\setlength{\LTleft}{0pt}
\setlength{\LTright}{0pt}
\setlength{\LTpre}{9pt plus 2pt minus 2pt}
\setlength{\LTpost}{6pt plus 2pt minus 1pt}
\addtolength{\linewidth}{-3sp}
\setlength{\LTcapwidth}{\linewidth}
\begin{longtable}{|c|c|@{}l@{}|}
\caption{The Goodwillie Dictionary}\label{tab:goodwillie-dictionary}\\
\noalign{\vskip 0pt}
\hline
\rule[-5pt]{0pt}{17pt}%
\makebox[93pt]{\textbf{Ordinary calculus}} &
\makebox[46pt]{\textbf{Role}} &
\makebox[\dimexpr\linewidth-139pt-4\tabcolsep-4\arrayrulewidth\relax]%
{\textbf{Goodwillie calculus}}\\
\hline
\endfirsthead
\multicolumn{3}{@{}c@{}}{\tablename~\thetable:\enspace
 The Goodwillie Dictionary \textit{(continued)}}\\[5pt]
\hline
\rule[-5pt]{0pt}{17pt}%
\makebox[93pt]{\textbf{Ordinary calculus}} &
\makebox[46pt]{\textbf{Role}} &
\makebox[\dimexpr\linewidth-139pt-4\tabcolsep-4\arrayrulewidth\relax]%
{\textbf{Goodwillie calculus}}\\
\hline
\endhead
$x$ & Input &
\hspace{\tabcolsep}\rule[-8pt]{0pt}{23pt}%
$X\in\mathcal{S}\mathrm{pc}_*.$\\
\hline
$f(x)$ &
\begin{tabular}{@{}c@{}}Value at\\the input\end{tabular} &
\begin{tabular}{>{\raggedright\arraybackslash}p{%
  \dimexpr\linewidth-139pt-6\tabcolsep-4\arrayrulewidth\relax}}
\noalign{\vskip 4pt}
\textbf{Functor of $\infty$-categories}\\[1pt]
$F\colon\mathcal{S}\mathrm{pc}_*\to\mathcal{S}\mathrm{pc}_*,\quad X\mapsto F(X).$\\
\noalign{\vskip 3pt\hrule height \arrayrulewidth\vskip 3pt}
$(u\colon X\to Y)\mapsto(F(u)\colon F(X)\to F(Y)).$\\
\noalign{\vskip 4pt}
\end{tabular}\\
\hline
$\displaystyle g(x)=\sum_{k=0}^n a_kx^k$
& \begin{tabular}{@{}c@{}}Polynomial\\of degree\\ $\leq n$\end{tabular} &
\begin{tabular}{>{\raggedright\arraybackslash}p{%
  \dimexpr\linewidth-139pt-6\tabcolsep-4\arrayrulewidth\relax}}
\noalign{\vskip 4pt}
\textbf{$n$-excisive functor}\quad $F\in\mathcal F$\\[1pt]
For every strongly cocartesian $C,$\\
the cube $F\circ C$ is cartesian.\\
\noalign{\vskip 3pt\hrule height \arrayrulewidth\vskip 3pt}
Equivalently, $F$ induces the equivalence\\[1pt]
$\displaystyle F(C(\varnothing))\xrightarrow{\simeq}
 \lim_{\substack{\varnothing\ne U\\ U   \subseteq\{1,\ldots,n+1\}}} F(C(U)).$\\
\noalign{\vskip 4pt}
\end{tabular}\\
\hline
\begin{tabular}{@{}c@{}}
$(T_nf)(x)$\\[2pt]
$\displaystyle =\sum_{k=0}^n\frac{f^{(k)}(0)}{k!}\,x^k$
\end{tabular}
& \begin{tabular}{@{}c@{}}Taylor\\polynomial\end{tabular} &
\begin{tabular}{>{\raggedright\arraybackslash}p{%
  \dimexpr\linewidth-139pt-6\tabcolsep-4\arrayrulewidth\relax}}
\noalign{\vskip 4pt}
\textbf{$n$-excisive approximation}\\[1pt]
$P_n\colon\mathcal F\to\mathcal F,\quad F\mapsto P_n F.$\\
\noalign{\vskip 3pt\hrule height \arrayrulewidth\vskip 3pt}
$P_n F\colon\mathcal{S}\mathrm{pc}_*\to\mathcal{S}\mathrm{pc}_*,\quad
 X\mapsto(P_n F)(X).$\\[2pt]
$(p_n F)_X\colon F(X)\to(P_n F)(X).$\\
\noalign{\vskip 4pt}
\end{tabular}\\
\hline
\begin{tabular}{@{}c@{}}
$(T_nf)(x)-(T_{n-1}f)(x)$\\[4pt]
$\displaystyle=\frac{f^{(n)}(0)}{n!}\,x^n$
\end{tabular}
& \begin{tabular}{@{}c@{}}Degree-$n$\\term\end{tabular} &
\begin{tabular}{>{\raggedright\arraybackslash}p{%
  \dimexpr\linewidth-139pt-6\tabcolsep-4\arrayrulewidth\relax}}
\noalign{\vskip 4pt}
\textbf{$n$-th homogeneous layer}\\[1pt]
$D_n\colon\mathcal F\to\mathcal F,\quad F\mapsto D_n F.$\\
\noalign{\vskip 3pt\hrule height \arrayrulewidth\vskip 3pt}
$(q_n F)_X\colon(P_n F)(X)\to(P_{n-1}F)(X).$\\[2pt]
$\begin{aligned}
 (D_n F)(X)&=\operatorname{fib}\bigl((q_n F)_X\bigr)\\
 &\simeq *\times_{(P_{n-1}F)(X)}(P_n F)(X).
\end{aligned}$\\[2pt]
$D_n F$ is $n$-excisive and
$P_{n-1}(D_n F)\simeq *.$\\
\noalign{\vskip 4pt}
\end{tabular}\\
\hline
\begin{tabular}{@{}c@{}}
$f^{(n)}(0)$
\end{tabular} &
\begin{tabular}{@{}c@{}} $n$-th \\[1pt]derivative

\end{tabular} &
\begin{tabular}{>{\raggedright\arraybackslash}p{%
  \dimexpr\linewidth-139pt-6\tabcolsep-4\arrayrulewidth\relax}}
\noalign{\vskip 4pt}
\textbf{$n$-th derivative at $*$} \\[1pt]
$\partial_n\colon\mathcal F
 \to\operatorname{Fun}(N(B\Sigma_n)^{\mathrm{op}},\mathcal{SH}),$\\[1pt]
$F\mapsto\partial_n F.$\\
\noalign{\vskip 3pt\hrule height \arrayrulewidth\vskip 3pt}
The right $\Sigma_n$-action on the underlying\\[1pt]
spectrum $(\partial_n F)(*)$ is given by\\[2pt]
$\sigma\mapsto(\partial_n F)(\sigma^{\mathrm{op}})\colon
 (\partial_n F)(*)\to(\partial_n F)(*).$\\
\noalign{\vskip 4pt}
\end{tabular}\\
\hline
\multicolumn{3}{|l|}{%
\begin{tabular}{@{}>{\raggedright\arraybackslash}p{%
  \dimexpr\linewidth-2\tabcolsep-2\arrayrulewidth\relax}@{}}
\noalign{\vskip 3pt}
\textbf{From $\partial_n F$ to $D_n F.$}
For a finite CW complex $X,$ we have the equivalence\\[3pt]
\makebox[\linewidth]{$\displaystyle
 (D_n F)(X)\simeq\Omega^\infty\!\left(
  \big(\partial_n F\wedge(\Sigma^\infty X)^{\wedge n}\big)_{h\Sigma_n}
 \right).$}\\[2pt]
Here $\sigma\in\Sigma_n$ acts on the left by
$(\partial_n F)((\sigma^{-1})^{\mathrm{op}})\wedge\sigma$,
where $\sigma$ moves factor $i$ of $(\Sigma^\infty X)^{\wedge n}$ to position $\sigma(i).$\\
\noalign{\vskip 3pt}
\end{tabular}}\\
\hline
\multicolumn{2}{|l|}{\rule[-4pt]{0pt}{16pt}%
  \text{Suspension spectrum functor}} &
\hspace{\tabcolsep}%
$\Sigma^\infty\colon \mathcal{S}\mathrm{pc}_*\to\mathcal{SH}.$\\
\hline
\multicolumn{2}{|l|}{\rule[-4pt]{0pt}{16pt}%
  \text{Infinite loop space functor}} &
\hspace{\tabcolsep}%
$\Omega^\infty\colon \mathcal{SH}\to\mathcal{S}\mathrm{pc}_*.$\\
\hline
\multicolumn{2}{|l|}{\rule[-4pt]{0pt}{16pt}%
  \text{Homotopy orbit functor}} &
\hspace{\tabcolsep}%
\begin{tabular}{@{}l@{}}
\rule{0pt}{11pt}$(-)_{h\Sigma_n}\colon
 \operatorname{Fun}(N(B\Sigma_n),\mathcal{SH})\to\mathcal{SH},$\\[1pt]
$\mathbb E\mapsto\mathbb E_{h\Sigma_n}
 =\operatorname*{colim}_{N(B\Sigma_n)}\mathbb E.$\rule[-5pt]{0pt}{5pt}
\end{tabular}\\
\hline
\begin{tabular}{@{}c@{}}
$f(x)=x$\\[2pt]
and $(T_1 f)(x)=x$
\end{tabular} & Identity &
\hspace{\tabcolsep}\begin{tabular}{@{}l@{}}
\rule{0pt}{12pt}$\mathrm{id}\colon\mathcal{S}\mathrm{pc}_*\to\mathcal{S}\mathrm{pc}_*,
 \quad X\mapsto X\enspace\text{and}\enspace u\mapsto u.$\\[2pt]
$(P_1\mathrm{id})(X)\simeq\Omega^\infty\Sigma^\infty X.$\rule[-5pt]{0pt}{5pt}
\end{tabular}\\
\hline
\end{longtable}
\endgroup

\section{The Thom spectrum and the groups
\texorpdfstring{$G_0$ and $G_1$}{G₀ and G₁}}\label{sec:setup}

Unless otherwise stated, spectra are $p$-local through the end of Subsection~\ref{sec:Th-homology}.
In Subsections~\ref{sec:James-filtration} and~\ref{sec:Th-homology}, we leave $\Omega S^{2p-1}$ and $J_{k-1}(S^{2p-2})$ unlocalized.

In \eqref{eq:Th-two} we relate the second stage $\mathbb A_2$ of the
filtration of $\mathrm{Th}(g)$ to $W_p$. We then compute the homology of each
stage of this filtration and use $\mathbb A_{n^2}$ to define the finite abelian $p$-groups
$G_0$ and $G_1$ in \eqref{eq:groups}.

Following  standard notation, let $\mathbb S$ be the  sphere spectrum.
Recall the cofiber sequence
\begin{equation}\label{eq:Moore-definition}
 \mathbb S\xrightarrow{p^r}\mathbb S\xrightarrow{i}\mathbb S/p^{r}
    \to\Sigma\mathbb S,
\end{equation} 
which defines the Moore spectrum $\mathbb S/p^{r}$.
Unless otherwise specified, we use reduced homology
$\widetilde H_*(X;\mathbb Z_{(p)})$ for a space $X$ and ordinary homology
$H_*(\mathbb E;\mathbb Z_{(p)})$ for a spectrum $\mathbb E.$

\newpage
\subsection{The filtration of \texorpdfstring{$\mathrm{Th}(g)$}{Th(g)}
induced by the James construction}\label{sec:James-filtration}

The cofiber of $\mathbb A_j\to\mathbb A_{j+1}$ gives the dimension of the cell added at each stage.\par\nobreak

\begin{lemma}\label{lem:James-cofiber}
For $j\geq1,$ the inclusion $J_{j-1}(S^{2p-2})\hookrightarrow J_j(S^{2p-2})$
induces a map $\mathbb A_j\to\mathbb A_{j+1}$ with
$\operatorname{cofib}(\mathbb A_j\to\mathbb A_{j+1})\simeq\Sigma^{(2p-2)j}\mathbb S.$
For $\mathbb A_2,$ we have the equivalence
\begin{equation}\label{eq:Th-two}
 \mathbb A_2\simeq\Sigma^{2-2p}\Sigma^\infty W_p .
\end{equation}
\end{lemma}
\begin{proof}
In this proof write $q=2p-2.$
Consider the homotopy pushout in $\mathcal{S}\mathrm{pc}$
\[
\begin{tikzcd}
 S^{qj-1} \arrow[r] \arrow[d,hook] &
 J_{j-1}(S^q) \arrow[d,hook] \\
 D^{qj} \arrow[r] & J_j(S^q).
\end{tikzcd}
\] 
Since $D^{qj}\simeq *$ and $BGL_1(\mathbb S)$ is connected, we may choose a homotopy from the map 
$$D^{qj}\to J_j(S^q)\to\Omega S^{q+1}\xrightarrow{g}BGL_1(\mathbb S)$$ to the constant map at $\mathbb S.$
Over $X$ the constant diagram at $\mathbb S$ has colimit $\Sigma^\infty_+X.$
On $S^{qj-1}$ this trivialization gives the map $\Sigma^\infty_+S^{qj-1}\to\mathbb A_j.$
By \eqref{eq:Th-colim}, we specify $\mathbb A_{j+1}\to\mathbb E$ by giving the maps
$\mathbb A_j\to\mathbb E,$ $\Sigma^\infty_+D^{qj}\to\mathbb E,$ and a homotopy
between their restrictions to $\Sigma^\infty_+S^{qj-1}.$
Thus we have a homotopy pushout in $\mathcal{SH}_{(p)}$
\[
\begin{tikzcd}[column sep=large]
 \Sigma^\infty_+S^{qj-1} \arrow[r] \arrow[d] &
 \mathbb A_j \arrow[d] \\
 \Sigma^\infty_+D^{qj} \arrow[r] & \mathbb A_{j+1}.
\end{tikzcd}
\]
The vertical cofibers give the equivalences
$$\operatorname{cofib}(\mathbb A_j\to\mathbb A_{j+1})
\simeq\Sigma^\infty(D^{qj}/S^{qj-1})\simeq\Sigma^{qj}\mathbb S.$$
For \eqref{eq:Th-two}, we restrict the composite $\Omega S^{q+1}\to BU$
in \eqref{eq:g} to $J_1(S^q)=S^q$ via \eqref{eq:James-stage}.
Recall that $$\mathbf x\in \pi_{2p-3}(U(p-1))\cong \pi_{2p-3}(U)\cong\z$$ is a generator, and note that $\operatorname{rank}_{\mathbb C}(\xi_p)=p-1$.
 Then, it is easy to infer that the map
$$ \Omega S^{2p-1}\xrightarrow{\Omega\varepsilon_p}
 \Omega SU(p)\to\Omega SU\xrightarrow{\simeq} BU$$ represents $\pm([\xi_p]-(p-1))\in \widetilde K(S^q).$  
For the class $(p-1)-[\xi_p],$ take a based reflection
$\sigma\colon S^q\to S^q.$
By \cite[proof of Proposition~2.14]{Hatcher}, we have the equality
\[
 \sigma^*((p-1)-[\xi_p])=[\xi_p]-(p-1)
 \quad\text{in }\widetilde K(S^q).
\]
Since $\sigma$ is a homeomorphism, we reindex the colimit over $S^q$
along $\sigma$ to obtain the equivalence
$\mathrm{Th}((g|_{S^q})\circ\sigma)\simeq\mathrm{Th}(g|_{S^q})=\mathbb A_2.$
By Definition~\ref{def:stable-complex-J}, we can now compute
$\mathbb A_2$ for either sign as the colimit of the functor
\[
 S^q\to\mathcal{SH}_{(p)},\quad
  y\mapsto
 \Sigma^{-q}\Sigma^\infty\big((\xi_p)_{y}\cup\{\infty\}\big).
\]
Here $-(p-1)$ contributes $\Sigma^{-q}.$ The clutching map
$\mathbf x\colon S^{q-1}\to U(p-1)$ glues two copies of $D^q\times S^q$
by the action on $S^q=\mathbb C^{p-1}\cup\{\infty\}.$ Collapsing
$S^q\times\{\infty\}$ gives the equivalence $\mathrm{Th}(\xi_p)\simeq W_p$
by Remark~\ref{rem:Wp-Thom}. Since $\Sigma^{-q}\Sigma^\infty$ preserves
colimits, we obtain
$\mathbb A_2\simeq\Sigma^{-q}\Sigma^\infty\mathrm{Th}(\xi_p)
\simeq\Sigma^{-q}\Sigma^\infty W_p.$\qedhere
\end{proof}

\subsection{The homology of \texorpdfstring{$\mathrm{Th}(g)$}{Th(g)}
and the attaching map of \texorpdfstring{$\mathbb A_2$}{\unichar{120120}₂}}\label{sec:Th-homology}

For a unital ring $R,$ let $HR$ denote the Eilenberg--Mac Lane spectrum of $R.$
The spectrum $H\mathbb Z_{(p)}$ represents ordinary $\mathbb Z_{(p)}$-homology.
Applying Notation~\hyperlink{notation.2.2.3}{2.2.3} and Definition~\hyperlink{definition.2.2.2}{2.2.2}\textup{(2)}
to $\mathcal C=\operatorname{Mod}_{H\mathbb Z_{(p)}}$ and $X=H\mathbb Z_{(p)},$ we obtain
$$BGL_1(H\mathbb Z_{(p)})=((\operatorname{Mod}_{H\mathbb Z_{(p)}})^\simeq)_{H\mathbb Z_{(p)}},$$
the component of the core of $\operatorname{Mod}_{H\mathbb Z_{(p)}}$ containing $H\mathbb Z_{(p)}.$

Extension of scalars
$\mathcal{SH}_{(p)}\to\operatorname{Mod}_{H\mathbb Z_{(p)}}$ along
$\mathbb S\to H\mathbb Z_{(p)}$ gives the composite
\begin{equation}\label{eq:HZ-class}
 \Omega S^{2p-1}\xrightarrow{g}
 BGL_1(\mathbb S)\xrightarrow{H\mathbb Z_{(p)}\wedge(-)}BGL_1(H\mathbb Z_{(p)}).
\end{equation}

\pagebreak[3]
Pointwise equivalences $H\mathbb Z_{(p)}\wedge g(\gamma)\simeq H\mathbb Z_{(p)}$
alone do not trivialize \eqref{eq:HZ-class}. We use \eqref{eq:HZ-deloop}.

\begin{lemma}\label{lem:Th-homology:3}
Let $B^2GL_1(H\mathbb Z_{(p)}):=B|BGL_1(H\mathbb Z_{(p)})|.$ Then
the following three assertions hold.
\begin{itemize}
\item[\textup{(1)}] The map \eqref{eq:HZ-class} preserves the grouplike
$E_1$-structures and classifies the family of $H\mathbb Z_{(p)}$-modules
$\gamma\mapsto H\mathbb Z_{(p)}\wedge g(\gamma)$ over $\Omega S^{2p-1}.$
\item[\textup{(2)}] Applying $B$ to the realization of \eqref{eq:HZ-class}
gives a nullhomotopic map
\begin{equation}\label{eq:HZ-deloop}
 S^{2p-1}\simeq B\Omega S^{2p-1}\to B^2GL_1(H\mathbb Z_{(p)}).
\end{equation}
\item[\textup{(3)}] In $\operatorname{Fun}(\Omega S^{2p-1},
\operatorname{Mod}_{H\mathbb Z_{(p)}})$ we have a multiplicative natural equivalence
\[
 (\gamma\mapsto H\mathbb Z_{(p)}\wedge g(\gamma))\simeq
 (\gamma\mapsto H\mathbb Z_{(p)}).
\]
\enlargethispage{13pt}
Taking colimits over $\Omega S^{2p-1}$
yields an equivalence of $E_1$-algebras in $\operatorname{Mod}_{H\mathbb Z_{(p)}}$
\[
 H\mathbb Z_{(p)}\wedge\mathrm{Th}(g)
 \simeq\operatorname*{colim}_{\Omega S^{2p-1}}\mathfrak{cons}
 =\operatorname*{colim}_{\Omega S^{2p-1}}H\mathbb Z_{(p)}.
\]
Here $\mathfrak{cons}\colon\Omega S^{2p-1}\to *
\xrightarrow{H\mathbb Z_{(p)}}\operatorname{Mod}_{H\mathbb Z_{(p)}}$
denotes the above constant functor $\gamma\mapsto H\mathbb Z_{(p)}.$
\end{itemize}
\end{lemma}
\begin{proof}
Throughout the proof, let $\mathbb H=H\mathbb Z_{(p)}.$
\begin{itemize}
\item[\textup{(1)}] The functor $\mathbb H\wedge(-)$ sends $g(\gamma)\simeq\mathbb S$
to $\mathbb H\wedge g(\gamma)\simeq\mathbb H$ and preserves transport and
higher homotopies. Thus \eqref{eq:HZ-class} classifies
$\gamma\mapsto\mathbb H\wedge g(\gamma).$ By Subsection~\ref{sec:classifying-map},
we know that $g$ is an $E_1$-map. Since $\mathbb H\wedge(-)$ is symmetric monoidal via
$\mathbb H\wedge\mathbb S\simeq\mathbb H$ and
$$(\mathbb H\wedge\mathbb E)\wedge_{\mathbb H}(\mathbb H\wedge\mathbb F)
\simeq\mathbb H\wedge(\mathbb E\wedge\mathbb F),$$ we obtain by geometric realization a map of grouplike $E_1$-spaces
$$\Omega S^{2p-1}\to |BGL_1(\mathbb H)|$$
via
$|\mathrm{Sing}(\Omega S^{2p-1})|\simeq\Omega S^{2p-1}.$

\item[\textup{(2)}] Since $\mathbb H$ is free on $\mathbb S,$ we obtain by
evaluation at the unit $\mathbb S\to\mathbb H$ the isomorphism
$\operatorname{Hom}_{h\operatorname{Mod}_{\mathbb H}}(\Sigma^i\mathbb H,\mathbb H)
\cong\pi_i\mathbb H.$ We have $\pi_0\mathbb H=\mathbb Z_{(p)}$ and $\pi_i\mathbb H=0$
for $i\ne0.$ Thus the component of $0$ in the space of $\mathbb H$-linear maps
$\mathbb H\to\mathbb H$ is contractible. For $u\in\mathbb Z_{(p)},$ translation by $u\operatorname{id}_{\mathbb H}$
carries the component of $0$ to that of $u\operatorname{id}_{\mathbb H}.$
Multiplication by $u$ is invertible exactly for $u\in\mathbb Z_{(p)}^\times.$ Hence we have the equivalences $$\Omega(BGL_1(\mathbb H),\mathbb H)
\simeq GL_1(\mathbb H)\simeq\mathbb Z_{(p)}^\times$$ with $\mathbb Z_{(p)}^\times$
discrete and abelian.
Since $B^2GL_1(\mathbb H)\simeq K(\mathbb Z_{(p)}^\times,2)$
and $2p-1>2,$ we obtain a pointed nullhomotopy of \eqref{eq:HZ-deloop}.

\item[\textup{(3)}] Under $\Omega B^2GL_1(\mathbb H)\simeq|BGL_1(\mathbb H)|,$
looping the pointed nullhomotopy of \eqref{eq:HZ-deloop} gives an $E_1$-homotopy
from the realization of \eqref{eq:HZ-class} to $\gamma\mapsto\mathbb H.$
By $$BGL_1(\mathbb H)\simeq\mathrm{Sing}|BGL_1(\mathbb H)|,$$ we obtain
a multiplicative nullhomotopy of \eqref{eq:HZ-class}.
Since $BGL_1(\mathbb H)$ is Kan, we deduce
$(\gamma\mapsto\mathbb H\wedge g(\gamma))\simeq\mathfrak{cons}$ naturally.
Here $\mathfrak{cons}$ sends paths to $\operatorname{id}_{\mathbb H}$
and higher simplices to iterated degeneracies of $\mathbb H.$
The functor $\mathbb H\wedge(-)$ is left adjoint to the forgetful functor
$\operatorname{Mod}_{\mathbb H}\to\mathcal{SH}_{(p)}.$
Note that  the functor $\mathbb H\wedge(-)$ preserves colimits. 
By \eqref{eq:Th-colim}, we obtain the $E_1$-equivalence
$$\mathbb H\wedge\mathrm{Th}(g)\simeq\operatorname*{colim}_{\Omega S^{2p-1}}\mathfrak{cons}.\eqno\hbox{\qedhere}$$
\end{itemize}
\end{proof}
Extension along $H\mathbb Z_{(p)}\to H(\mathbb Z/p)$ gives the mod $p$
orientation of $\mathrm{Th}(g).$ We use unreduced homology
$H_*(\Omega S^{2p-1};R)$ with the Pontryagin product and its unit in degree $0.$

\pagebreak[3]
The multiplicative Thom isomorphism reduces the calculation of $H_*(\mathrm{Th}(g);R)$ to that of $H_*(\Omega S^{2p-1};R)$.\par\nobreak

\begin{lemma}\label{lem:Th-homology:4} Suppose  $R\in\n\z_{(p)}, \z/p\nn.$ Then there is an   algebra isomorphism
\[
 H_*(\mathrm{Th}(g);R)\cong H_*(\Omega\Sigma
   S^{2p-2};R).
\] 
\end{lemma}\begin{proof}
Apply $\pi_*$ to the multiplicative Thom equivalence
\cite[Theorem~8.4, p.~3816]{ABG}
associated with the orientation in Lemma~\ref{lem:Th-homology:3}.
\end{proof} 

\pagebreak[3]
We compute the homology algebra of $\mathrm{Th}(g)$ and the image of each map $H_*(\mathbb A_k;R)\to H_*(\mathrm{Th}(g);R)$.\par\nobreak

\begin{proposition}\label{lem:Th-homology}
Let $\mathbf v$ be a generator of $H_{2p-2}(\mathrm{Th}(g);\mathbb Z_{(p)})$.
We use the same symbol $\mathbf v$ for its reduction modulo $p$ in
$H_{2p-2}(\mathrm{Th}(g);\mathbb Z/p)$.
For $R=\mathbb Z_{(p)}$ or $\mathbb Z/p$, multiplication on $\mathrm{Th}(g)$ induces an isomorphism of graded $R$-algebras
\[
 H_*(\mathrm{Th}(g);R)\cong R[\mathbf v]\quad\text{with}\quad |\mathbf v|=2p-2.
\]
We will specify the normalization of $\mathbf v$ immediately after \eqref{de:coaction}.
For $k\geq1,$ the map $\mathbb A_k\to\mathrm{Th}(g)$ induces the inclusion
\[
 H_*(\mathbb A_k;R)\cong\bigoplus_{j=0}^{k-1}R\{\mathbf v^j\}
 \hookrightarrow R[\mathbf v].
\]
\end{proposition}
\begin{proof}
In view of Lemma~\ref{lem:Th-homology:4} and the Bott--Samelson theorem~\cite{BS53}, we obtain the result. 
\end{proof}
Recall that 
Serre's famous calculation~\cite{Serre} tells us that the stable homotopy groups are given by
\begin{equation}\label{eq:first-stem}
 \pi_{2p-3}\mathbb S\cong\mathbb Z/p\quad\text{and}\quad
 \pi_i\mathbb S=0\quad\text{for }0<i<2p-3.
\end{equation}

For Chern roots $\mathbf x_i$ and classes $c_j,$ see
\cite[Theorem~3.9]{Hatcher}, \cite[Theorem~4.57]{Ha02}. In addition, we know the following standard facts.

\begin{lemma}\label{a1227}
The following statements hold for every prime $p.$
\renewcommand{\labelenumi}{\textup{(\arabic{enumi})}}
\begin{enumerate}
\item Applying the classifying space functor $B$ to the block diagonal
inclusion
\[
 \bigl(U(1)\bigr)^{\times(p-1)}\to U(p-1),\quad
 (z_1,\ldots,z_{p-1})\mapsto\operatorname{diag}(z_1,\ldots,z_{p-1})
\]
gives the Whitney sum map
\[
 \oplus\colon\bigl(BU(1)\bigr)^{\times(p-1)}
 \simeq B\Bigl(\bigl(U(1)\bigr)^{\times(p-1)}\Bigr)
 \to BU(p-1).
\]
For $1\leq i<p,$ the composite
\[
 \bigl(BU(1)\bigr)^{\times(p-1)}
 \xrightarrow{\operatorname{pr}_i}BU(1)\xrightarrow[\simeq]{c_1}K(\mathbb Z,2)
\]
represents the \emph{Chern root} $\mathbf x_i$ of degree two.
Here $\operatorname{pr}_i$ projects onto the $i$th factor, and $c_1$
represents the first Chern class of the universal complex line bundle.

\item For $1\leq j<p,$ we have the isomorphisms
\[
\begin{aligned}
 \bigl[BU(p-1),K(\mathbb Z,2j)\bigr]
 &\xrightarrow[\cong]{(-)\circ\oplus}
 \left[\bigl(BU(1)\bigr)^{\times(p-1)},
 K(\mathbb Z,2j)\right]^{\Sigma_{p-1}}\\
 &\cong H^{2j}\bigl(\bigl(BU(1)\bigr)^{\times(p-1)};
 \mathbb Z\bigr)^{\Sigma_{p-1}}\\
 &\cong
 \bigl(\mathbb Z[\mathbf x_1,\ldots,\mathbf x_{p-1}]
 ^{\Sigma_{p-1}}\bigr)_{2j}.
\end{aligned}
\]
Here $\Sigma_{p-1}$ permutes the factors $BU(1)$ and the variables
$\mathbf x_i,$ and $2j$ denotes cohomological degree.
The composite isomorphism sends the $j$th \emph{universal Chern class}
$c_j\colon BU(p-1)\to K(\mathbb Z,2j)$ to the
$j$th elementary symmetric polynomial
\[
 \sum_{1\leq i_1<\cdots<i_j\leq p-1}
 \mathbf x_{i_1}\cdots\mathbf x_{i_j}.
\]
The same isomorphisms and correspondence hold with $\mathbb Z/p$
in place of $\mathbb Z.$

\item For $\mathbf x$ in Notation~\ref{wpnota} and $\xi_p$ in Notation~\ref{a1229b},
the composite
\[
 S^{2p-2}\xrightarrow{\operatorname{adj}(\mathbf x)}BU(p-1)
 \xrightarrow{c_j}K(\mathbb Z,2j)
\]
represents the $j$th \emph{Chern class}
$c_j(\xi_p)\in H^{2j}(S^{2p-2};\mathbb Z).$

For any CW complex $X,$ reduction modulo $p$ in degree $2j$
is given by the homomorphism
\[
\begin{aligned}
 \bigl[X,K(\mathbb Z,2j)\bigr]&\to\bigl[X,K(\mathbb Z/p,2j)\bigr],\\
 f&\mapsto
 \bigl(X\xrightarrow{f}K(\mathbb Z,2j)\to K(\mathbb Z/p,2j)\bigr),
\end{aligned}
\]
where the quotient map $\mathbb Z\to\mathbb Z/p$ induces
$K(\mathbb Z,2j)\to K(\mathbb Z/p,2j).$
We retain the notation $\mathbf x_i,$ $c_j,$ and $c_j(\xi_p)$
after reduction modulo $p.$

In \eqref{eq:Th-operation}, we shall substitute $c_j(\xi_p)$ for the
$j$th elementary symmetric polynomial in the $\mathbf x_i$ modulo $p.$
For example, when $p=3,$ the substitutions are
\[
 \mathbf x_1+\mathbf x_2\mapsto c_1(\xi_3)
 \quad\text{and}\quad
 \mathbf x_1\mathbf x_2\mapsto c_2(\xi_3).
 \tag*{\(\square\)}
\]
\end{enumerate}
\end{lemma}

For the mod $p$ Thom class $u$ of $\xi_p$ and
$\mathcal Q^1$ in Corollary~\ref{cor:attachment}, we have the formula
\begin{equation}\label{eq:Th-operation}
 \mathcal Q^1u=(-1)^{p-2}(p-1)u\,c_{p-1}(\xi_p)\ne0.
\end{equation}
For a complex line bundle with first Chern class $\mathbf x_i,$ the operation
$\mathcal Q^1$ multiplies the Thom class by $\mathbf x_i^{p-1}.$
For $\oplus$ in Lemma~\ref{a1227}\textup{(1)}, the Cartan formula gives the coefficient
$\sum_{i=1}^{p-1}\mathbf x_i^{p-1}.$ Since $c_j(\xi_p)=0$ for $0<j<p-1,$
we obtain the coefficient $$(-1)^{p-2}(p-1)c_{p-1}(\xi_p)$$ by Newton's identities
and Lemma~\ref{a1227}\textup{(3)}. By Bott's integrality theorem \cite[Theorem~3.1]{NT},
we know that $c_{p-1}(\xi_p)$ equals $\pm(p-2)!$ times a generator of
$H^{2p-2}(S^{2p-2};\mathbb Z).$ Thus \eqref{eq:Th-operation} follows from
$p\nmid(p-1)!.$ Since $\mathcal Q^1=0$ on $$H^0(\mathbb S\vee\Sigma^{2p-2}\mathbb S;\mathbb Z/p),$$
we deduce from \eqref{eq:Th-two} and \eqref{eq:Th-operation} that
$\mathbb A_2\not\simeq\mathbb S\vee\Sigma^{2p-2}\mathbb S.$ By Notation~\ref{wpnota},
we conclude that $\Sigma^\infty J(i_*\mathbf x)\ne0.$

\pagebreak[3]
We next determine the attaching map of $W_p$ in terms of its Hopf invariant and its stabilization.\par\nobreak

\begin{lemma}\label{lem:Wp-attaching}
For the sign of $\mathbf x$ chosen in Notation~\ref{wpnota},
we have $H(J(i_*\mathbf x))=(p-2)!.$ For odd $p>2,$ work $p$-locally
and use Toda's generator $\alpha_1(3)\in\pi_{2p}(S^3)$ to define
$\alpha_1(n)=\Sigma^{n-3}\alpha_1(3)$ for $n\geq3$ and
$\alpha_1=\Sigma^{-3}\Sigma^\infty\alpha_1(3)$
\cite{To62}.
Set $\iota_n=\operatorname{id}_{S^n}.$  Then we have the formula
\[
 J(i_*\mathbf x)=
 \begin{cases}
  \eta_2&p=2,\\[4pt]
  \displaystyle\pm\frac{(p-2)!}{2}[\iota_{2p-2},\iota_{2p-2}]
     +m\alpha_1(2p-2)&p\geq3.
 \end{cases}
\]
Here, in the case  $p>2,$ the integer $m$ satisfies $1\leq m<p$ and
$\Sigma^{2-2p}\Sigma^\infty J(i_*\mathbf x)=m\alpha_1$ in $\pi_{2p-3}\mathbb S.$ 
\end{lemma}
\begin{proof} Note that for even $n\geq2,$ we have $H([\iota_n,\iota_n])=\pm2.$
By the Thom isomorphism~\cite[pp.~91--93]{Hatcher} and Bott's integrality theorem~\cite[Theorem~3.1]{NT},
we obtain $H(J(i_*\mathbf x))=\pm(p-2)!.$ For $p=2,$ use $H(\eta_2)=1.$
For odd $p,$ we have $\Sigma^\infty J(i_*\mathbf x)\ne0$ by \eqref{eq:Th-operation}.
Toda's $\alpha_1$ generates $\pi_{2p-3}\mathbb S\cong\mathbb Z/p$
in \eqref{eq:first-stem}, so $m$ exists and is unique.
By \cite[pp.~473--474]{Ha02}, we deduce that
$J(i_*\mathbf x)-m\alpha_1(2p-2)\in\mathbb Z_{(p)}\{[\iota_{2p-2},\iota_{2p-2}]\}.$
Apply $H$ and use $H(\alpha_1(2p-2))=0.$
\end{proof} 

For odd $p,$ we have $\Sigma^{2-2p}\Sigma^\infty J(i_*\mathbf x)=m\alpha_1$
by Lemma~\ref{lem:Wp-attaching}. The degree-$m$ map
$m \colon \Sigma^{2p-3}\mathbb S\to\Sigma^{2p-3}\mathbb S$ is a   homotopy equivalence since $p\nmid m.$
From $m\alpha_1=\alpha_1\circ m$ we deduce the equivalence
$\operatorname{cofib}(m\alpha_1)\simeq\operatorname{cofib}(\alpha_1).$
For $p=2,$ write $\alpha_1=\Sigma^{-2}\Sigma^\infty\eta_2.$
Thus \eqref{eq:Th-two} gives the cofiber sequence
\begin{equation}\label{eq:Th-attaching}
 \Sigma^{2p-3}\mathbb S\xrightarrow{\alpha_1}\mathbb S
    \to \mathbb A_2
    \to\Sigma^{2p-2}\mathbb S ,
\end{equation}
where $\alpha_1$ generates $\pi_{2p-3}\mathbb S.$

\subsection{The Goodwillie layers of \texorpdfstring{$\mathrm{id}$}{id} and the groups
\texorpdfstring{$G_0$ and $G_1$}{G₀ and G₁}}
\label{sec:layers}

We begin working integrally.
For $j\geq1,$ Table~\ref{tab:goodwillie-dictionary} describes the $j$th
derivative of $\mathrm{id}$ on $\mathcal{S}\mathrm{pc}_*$ at $*$ as a functor
$\partial_j\mathrm{id}\colon N(B\Sigma_j)^{\mathrm{op}}\to\mathcal{SH}.$
\enlargethispage{24pt}
By~\cite[Example~1.2.5]{AC}, we have the nonequivariant equivalence
$$(\partial_j\mathrm{id})(*)\simeq\bigvee_{(j-1)!}\Sigma^{1-j}\Sigma^\infty S^0.$$
For simply connected finite $Y,$ the spectrum
$$(\partial_j\mathrm{id}\wedge(\Sigma^\infty Y)^{\wedge j})_{h\Sigma_j}$$
is $j$-connected since $1-j+2j=j+1.$ Hence $(D_j\mathrm{id})(Y)$ is
simply connected~\cite[Theorem~1.2.3 and Example~1.2.4]{AC}.
We now apply objectwise localization $\mathcal{SH}\to\mathcal{SH}_{(p)}$ and use $p$-local spectra for the rest of this subsection unless otherwise stated.
We retain the notation $\partial_j\mathrm{id}$ and $\Sigma^\infty Y$ after localization. Thus we have the nonequivariant equivalence
\begin{equation}\label{eq:derivative-wedge}
 (\partial_j\mathrm{id})(*)
    \simeq\bigvee_{(j-1)!}\Sigma^{1-j}\mathbb S .
\end{equation}
For $\mathbb E\in\mathcal{SH}_{(p)},$ define
$\mathcal L_j\mathbb E=(\partial_j\mathrm{id}\wedge\mathbb E^{\wedge j})_{h\Sigma_j},$
where $\sigma\in\Sigma_j$ acts by
$$(\partial_j\mathrm{id})((\sigma^{-1})^{\mathrm{op}})\wedge
(\sigma\colon\mathbb E^{\wedge j}\to\mathbb E^{\wedge j}).$$
Since $p$-localization commutes with $(-)_{h\Sigma_j},$ we apply
$\Omega^\infty$ to the localization map of the integral spectrum
$(\partial_j\mathrm{id}\wedge(\Sigma^\infty Y)^{\wedge j})_{h\Sigma_j}.$
Comparing $\pi_i$ for $i\geq1$ gives the $p$-local equivalence
$$(D_j\mathrm{id})(Y)\simeq\Omega^\infty\mathcal L_j(\Sigma^\infty Y).$$

For each power $n>1$ of $p$ and each $e\geq n,$ define $G_0$ and $G_1$ by the formulas
\begin{equation}\label{eq:groups}
 G_i=\pi_{e+i}\mathcal L_n
   \big(\Sigma^{i+1}((\mathbb S/p^{r})\wedge \mathbb A_{n^2})\big)
 \quad\text{for }i=0,1.
\end{equation}
Both $G_0$ and $G_1$ are finite abelian $p$-groups since
$(\mathbb S/p^r)\wedge\mathbb A_{n^2}$ is finite and rationally trivial
and only a finite skeleton of $|N(B\Sigma_n)|$ contributes to \eqref{eq:groups}.
For $r\geq2$ and fixed $n$, $e$, and $i,$ we shall take the suspension degree $b$ in
Proposition~\ref{prop:injection} arbitrarily large and apply Proposition~\ref{prop:retract}
with $N=b+i+1$ to obtain injections $G_i\hookrightarrow\pi_{nb+e+i}(K).$
For $p$ and $r$ as in Theorem~\ref{thm:main}, we will prove in Proposition~\ref{prop:bound}
that $\exp G_0\cdot\exp G_1$ is unbounded as $n$ and $e$ vary.

\section{Homotopy retracts of \texorpdfstring{$\Omega K$}{ΩK}}
\label{sec:loop-retracts}

Unless otherwise stated, we work $p$-locally throughout this section.
Finiteness and cell dimensions of spaces refer to CW models before localization.

Suppose $r\geq2$. For each power $n>1$ of $p$ and all sufficiently
large $N$, we construct a finite CW complex $Y_N$ with $\Omega Y_N\mid\Omega K$.
Together with Proposition~\ref{prop:injection}, these retractions will
give embeddings of $G_0$ and $G_1$ into homotopy groups of $K$.

\subsection{Stable splittings and Lie summands}
\label{sec:retract}

Fix $r\geq2$ and a power $n>1$ of $p.$ For $K=P^4(p^r)\wedge W_p$ we use the notation
\begin{equation}\label{eq:desusp-K}
 \Sigma^{-1}K:=P^3(p^r)\wedge W_p\quad\text{and}\quad
 \Sigma(\Sigma^{-1}K)\simeq K .
\end{equation}
Here $\Sigma^{-1}K\simeq\Sigma(P^2(p^r)\wedge W_p)$ is our chosen desuspension of $K.$
The functor $\Sigma$ has no inverse on spaces since $\Sigma X$ is connected
but $S^0$ is not.
By \eqref{eq:Moore-definition} and \eqref{eq:Th-two}, we obtain the equivalences
\begin{equation}\label{eq:K-spectrum}
\begin{aligned}
 \Sigma^\infty(\Sigma^{-1}K)
 &\simeq\Sigma^{2p}((\mathbb S/p^{r})\wedge \mathbb A_2)\enspace\text{and}\enspace
 \Sigma^\infty K
 \simeq\Sigma^{2p+1}((\mathbb S/p^{r})\wedge \mathbb A_2).
\end{aligned}
\end{equation}

\subsubsection{Product and wedge decompositions induced by retractions}
\label{sec:split-retract} 

\begin{notation}[Homotopy retracts]
We use $A\mid B$ for a homotopy retraction
\begin{equation}\label{eq:retract}
 A\xrightarrow{\iota}B\xrightarrow{\operatorname{pr}}A
 \quad\text{such that}\quad
 \operatorname{pr}\circ\iota\simeq\operatorname{id}_A.
\end{equation}
Thus we have $\operatorname{pr}_*\iota_*=\operatorname{id}_{\pi_q(A)}$ and
$(\iota\operatorname{pr})^2\simeq\iota\operatorname{pr},$ although
$\iota\operatorname{pr}$ need not be homotopic to $\operatorname{id}_B.$
We use $\mathbb E\mid\mathbb F$ analogously in $\mathcal{SH}_{(p)}.$
For integers, $A\mid B$ means that $A$ divides $B.$
\end{notation}
\begin{rem}\label{rem:retract-splittings}
For \eqref{eq:retract} we have the following splittings.
\renewcommand{\labelenumi}{\textup{(\arabic{enumi})}}
\settowidth{\leftmargini}{\labelenumi\hspace{\labelsep}}
\begin{enumerate}
\setlength{\itemsep}{.5\baselineskip plus 1pt minus 1pt}

\item \textbf{Products.}
For a connected $H$-space $B,$ we have the splitting
\begin{equation}\label{eq:retract-product}
 B\simeq A\times\operatorname{fib}(\operatorname{pr}).
\end{equation}

\item \textbf{Wedges.}
For a simply connected co-$H$-space $B,$ we have the splitting
\begin{equation}\label{eq:retract-wedge}
 B\simeq A\vee C_\iota.
\end{equation}
For connected $A$ and $B,$ we obtain the homotopy equivalence
$\Sigma B\simeq\Sigma A\vee\Sigma C_\iota.$

\item \textbf{Spectra.}
For $\mathbb E\mid\mathbb F$ via $\iota$ and $\operatorname{pr},$
we have the stable splitting $\mathbb F\simeq\mathbb E\vee C_\iota.$\qedhere
\end{enumerate}
\end{rem}
\subsubsection{Stable splittings of
\texorpdfstring{$(\mathbb S/p^r)^{\wedge2}$}{(\unichar{120138}/p\string^r)\string^(∧2)} and
\texorpdfstring{$\mathbb A_2^{\wedge(n^2-1)}$}{\unichar{120120}₂\string^(∧(n²−1))}}
\label{sec:splittings}

The splitting of $(\mathbb S/p^r)^{\wedge2}$ will allow us to vary the suspension degree in Subsection~\ref{sec:realization}.\par\nobreak

\begin{lemma}\label{lem:moore}
For $r\geq2,$ we have the following
\begin{equation}\label{eq:Moore-split}
 p^r\operatorname{id}_{\mathbb S/p^{r}}=0\quad\text{and}\quad
 (\mathbb S/p^{r})^{\wedge2}\simeq
 (\mathbb S/p^{r})\vee\Sigma(\mathbb S/p^{r}).
\end{equation}
\end{lemma}
\begin{proof}
Apply $\Sigma^{-8}\Sigma^\infty$ to the splitting of
$P^5(p^r)^{\wedge2}$ in \cite[Lemma~4.20]{ThFib}.
Since $\operatorname{id}_{\mathbb S/p^r}\wedge i$ then admits
a left inverse, we obtain
$p^r\operatorname{id}_{\mathbb S/p^r}=0.$ 
\end{proof}
For $R=\mathbb Z_{(p)}$ or $\mathbb Z/p,$ write $\mathbf u=1.$
In $H_*(\mathbb A_2^{\wedge k};R)$ we omit $\otimes,$ e.g.,
$\mathbf u\mathbf v=\mathbf u\otimes\mathbf v$ for $k=2.$
Powers $\mathbf v^j$ use the product on $H_*(\mathrm{Th}(g);R).$
\pagebreak[3]

We use multiplication on $\mathrm{Th}(g)$ to exhibit $\mathbb A_{n^2}$ as a retract of $\mathbb A_2^{\wedge(n^2-1)}$.\par\nobreak

\begin{proposition}\label{lem:words}
Let $n>1$ be a power of $p.$ Multiplication on $\mathrm{Th}(g)$ restricts to
$\mathbb A_2^{\wedge(n^2-1)}\to\mathrm{Th}(g)$ and lifts along
$\mathbb A_{n^2}\to\mathrm{Th}(g)$ to a map
$\mu\colon\mathbb A_2^{\wedge(n^2-1)}\to\mathbb A_{n^2}$ with section $s_\mu.$
For $I\subseteq\{1,\ldots,n^2-1\},$ write $X_I$ for the tensor with
$\mathbf v$ in positions $i\in I$ and $\mathbf u$ in positions $i\notin I.$
On mod $p$ homology, $(s_\mu)_*$ acts by the formula
\begin{equation}\label{eq:word-sum}
 \mathbf v^j\mapsto
 \binom{n^2-1}{j}^{-1}\sum
 X_I\quad\text{for }0\leq j<n^2.
\end{equation}
Here, $\sum X_I$ denotes the sum over all subsets
$I   \subseteq\{1,\ldots,n^2-1\}$ satisfying $|I|=j.$ 
\end{proposition}
\begin{proof}
Let $q=2p-2$ and $m=n^2-1.$ Applying $\Sigma^q\mathscr D_{\mathrm{SW}}$
to \eqref{eq:Th-attaching} gives the attaching map
$\pm\alpha_1\colon\Sigma^{q-1}\mathbb S\to\mathbb S$
of $\Sigma^q\mathscr D_{\mathrm{SW}}\mathbb A_2.$
Changing the sign by $-\operatorname{id}_{\Sigma^{q-1}\mathbb S}$ if necessary,
we obtain the equivalence
\begin{equation}\label{eq:two-dual}
 \zeta_{<2}\colon\Sigma^q \mathscr{D}_{\mathrm{SW}} \mathbb A_2
    \xrightarrow{\;\sim\;} \mathbb A_2.
\end{equation}
The lift $\mu$ exists since $\mathbb A_2^{\wedge m}$ has a top cell in dimension $qm$
and $\operatorname{cofib}(\mathbb A_{n^2}\to\mathrm{Th}(g))$ has a bottom cell
in dimension $qn^2>qm.$ Duality and \eqref{eq:two-dual} give the equivalence
\begin{equation}\label{eq:word-pairing}
 \zeta_{\wedge,n}\colon
 \Sigma^{qm}\mathscr{D}_{\mathrm{SW}}(\mathbb A_2^{\wedge m})
 \simeq\bigwedge_{i=1}^m\Sigma^q \mathscr{D}_{\mathrm{SW}} \mathbb A_2
 \xrightarrow[\simeq]{\;\zeta_{<2}^{\wedge m}\;} \mathbb A_2^{\wedge m}.
\end{equation}
Use \eqref{eq:word-pairing} to form the composite
\begin{equation}\label{eq:word-duality}
 \zeta_{<n^2}\colon
 \Sigma^{qm}\mathscr{D}_{\mathrm{SW}} \mathbb A_{n^2}
 \xrightarrow{r}
 \mathbb A_2^{\wedge m}\xrightarrow{\;\mu\;} \mathbb A_{n^2}.
\end{equation}
Here we have $r=\zeta_{\wedge,n}\circ\Sigma^{qm}\mathscr{D}_{\mathrm{SW}}\mu.$
By Proposition~\ref{lem:Th-homology}, we have $\mu_*(X_I)=\mathbf v^{|I|}.$
By Spanier--Whitehead duality, we see that $(\Sigma^{qm}\mathscr{D}_{\mathrm{SW}}\mu)_*$ in degree $qj$ is the transpose of $\mu_*$ in degree $q(m-j).$ Thus we obtain the formula
$$(\Sigma^{qm}\mathscr{D}_{\mathrm{SW}}\mu)_*((\mathbf v^{m-j})^\vee)
=\sum_{|I|=m-j}X_I^\vee.$$  Up to units, $(\zeta_{<2})_*$
sends $\mathbf u^\vee$ and $\mathbf v^\vee$ to $\mathbf v$ and $\mathbf u,$ respectively.
Since $|\mathbf u|=0$ and $|\mathbf v|=q$ are even, we see that
$(\zeta_{\wedge,n})_*$ sends $X_I^\vee$ to $X_{\{1,\ldots,m\}\setminus I}$
times a unit depending only on $|I|.$ Thus $(\zeta_{<n^2})_*$
sends $(\mathbf v^{m-j})^\vee$ to a unit times $\binom mj\mathbf v^j.$
Comparing coefficients in $$(1+\mathbf x)^m=(1+\mathbf x^{m+1})/(1+\mathbf x)$$
over $\mathbb Z/p,$ we obtain $$\binom mj\equiv(-1)^j\pmod{p}$$ for $0\leq j\leq m.$
Hence $\zeta_{<n^2}$ in \eqref{eq:word-duality} is a mod $p$ homology
isomorphism between finite $p$-local spectra and therefore an equivalence.
We obtain the section
\begin{equation}\label{eq:word-section}
 s_\mu=\zeta_{\wedge,n}\circ
   \big(\Sigma^{qm}\mathscr{D}_{\mathrm{SW}}\mu\big)
       \circ\zeta_{<n^2}^{-1}.
\end{equation}
By \eqref{eq:word-duality}, we have $\mu s_\mu\simeq\operatorname{id}_{\mathbb A_{n^2}}.$
The $\binom mj$ coefficients of $X_I$ with $|I|=j$ in $(s_\mu)_*(\mathbf v^j)$
agree. Since $\mu_*(X_I)=\mathbf v^j$ for $|I|=j,$ we obtain
$\binom mj^{-1}$ for each coefficient, as in \eqref{eq:word-sum}.
\end{proof}

For $p=n=2,$ we have $(s_\mu)_*(\mathbf v)=
\mathbf v\mathbf u\mathbf u+\mathbf u\mathbf v\mathbf u+\mathbf u\mathbf u\mathbf v$
and $\mu_*(s_\mu)_*(\mathbf v)=3\mathbf v=\mathbf v$ modulo $2.$

For $(u-1)$-connected $Y,$ $u\geq2,$ Freudenthal's theorem gives the $(2u-1)$-connected map
\begin{equation}\label{eq:Freudenthal}
 Y\to\Omega^\infty\Sigma^\infty Y.
\end{equation}
For finite $A$ with $\dim A\leq 2u-2,$ we have the bijections
$$[A,Y]\cong[A,\Omega^\infty\Sigma^\infty Y]\cong
\operatorname{Hom}_{h\mathcal{SH}_{(p)}}(\Sigma^\infty A,\Sigma^\infty Y).$$
For a finite CW spectrum $\mathbb E$ with cell dimensions in $[u,2u-2],$ start with $Y=*.$
Given $\Sigma^\infty Y\simeq\operatorname{sk}_{j-1}\mathbb E,$ lift each
attaching map $\Sigma^\infty S^{j-1}\to\Sigma^\infty Y$ to $S^{j-1}\to Y.$
Choose $p\nmid m$ so that $S^{j-1}\xrightarrow{m}S^{j-1}\to Y$
has an integral representative, and use it to attach the cell before localization. Since $m$ and $\operatorname{id}_Y$ induce a
$p$-local equivalence on cofibers, we obtain by induction a finite $Y$ with
$\Sigma^\infty Y\simeq\mathbb E$ and the cell dimensions of $\mathbb E.$
Suppose $\mathbb E\mid\mathbb F$ and both finite CW spectra have cell dimensions in $[u,2u-2].$
Choose finite complexes $A$ and $Y$ with nonbasepoint cells in this range such that
$\Sigma^\infty A\simeq\mathbb E$ and $\Sigma^\infty Y\simeq\mathbb F$.
By \eqref{eq:Freudenthal}, we lift the retraction to
$A\xrightarrow{\iota}Y\xrightarrow{\operatorname{pr}}A$ in the $p$-local homotopy category.
By injectivity of $\Sigma^\infty$ on $[A,A],$ we have $\operatorname{pr}\iota\simeq\operatorname{id}_A.$

\subsubsection{Lie summands and retracts of \texorpdfstring{$\Omega K$}{ΩK}}

In the tensor algebra of a graded $\mathbb Z/p$-vector space $V,$ set
$$[u,v]:=u\otimes v-(-1)^{|u||v|}v\otimes u$$ for homogeneous $u$ and $v.$
For a prime $k\ne p,$ the Dynkin--Specht--Wever operator $\beta_k$
is the left-normed commutator
\[
\begin{aligned}
 \beta_k \colon V^{\otimes k}
 &\to V^{\otimes k},\quad
 a_1\otimes\cdots\otimes a_k
 \mapsto [\ldots[[a_1,a_2],a_3],\ldots,a_k].
\end{aligned}
\]Since $\Sigma^{-1}K$ is a suspension, we see that the signed sum of
permutations defining $\beta_k$ can be realized by a map
\[
 \widetilde\beta_k\colon
 (\Sigma^{-1}K)^{\wedge k}\longrightarrow
 (\Sigma^{-1}K)^{\wedge k}
\]
with $(\widetilde\beta_k)_*=\beta_k$ on mod $p$ homology.
Following \cite[Notation~1.5]{Wu}, define
\begin{equation}\label{eq:Lie-project}
 L_k(\Sigma^{-1}K)=
 \operatorname*{hocolim}\big(
 (\Sigma^{-1}K)^{\wedge k}
 \xrightarrow{k^{-1}\widetilde\beta_k}
 (\Sigma^{-1}K)^{\wedge k}
 \xrightarrow{k^{-1}\widetilde\beta_k}\cdots\big).
\end{equation}

\pagebreak[3]
The telescope \eqref{eq:Lie-project} gives a homological criterion for $\Omega\Sigma Y\mid\Omega K$.\par\nobreak

\begin{lemma}\label{lem:jh}
Suppose a simply connected finite complex $Y$ admits maps
$$Y\xrightarrow{a}(\Sigma^{-1}K)^{\wedge k}\xrightarrow{b}Y$$
such that $b_*\beta_k a_*$ is an isomorphism on
$\widetilde H_*(Y;\mathbb Z/p).$
Then we have the retraction $\Omega\Sigma Y\mid\Omega K.$
\end{lemma}
\begin{proof}
By \cite[Section~3]{HW20}, we know that $\Sigma(k^{-1}\widetilde\beta_k)$
factors through $\Sigma L_k(\Sigma^{-1}K).$
Since $$\Sigma(b\circ(k^{-1}\widetilde\beta_k)\circ a)$$
is a homotopy equivalence by hypothesis,
we obtain the relation $\Sigma Y\mid\Sigma L_k(\Sigma^{-1}K).$
Applying $\Omega$ and using \cite[Theorem~1.6]{Wu}, we obtain the retractions
\begin{equation}\label{eq:loop-retracts}
 \Omega\Sigma Y\mid\Omega\Sigma L_k(\Sigma^{-1}K)
 \mid\Omega K.
\end{equation}\qedhere
\end{proof}  

For $\Omega\Sigma Y\mid\Omega K$ in \eqref{eq:loop-retracts},
Remark~\ref{rem:retract-splittings} gives the splittings
$\Omega K\simeq\Omega\Sigma Y\times\operatorname{fib}(\operatorname{pr})$
and $\Sigma\Omega K\simeq\Sigma\Omega\Sigma Y\vee\Sigma C_\iota$
by \eqref{eq:retract-product} and \eqref{eq:retract-wedge}.
For $i$ in \eqref{eq:Moore-definition}, consider the maps
\begin{equation}\label{eq:Moore-bottom}
 \mathbb S/p^{r}\xrightarrow{a_M}(\mathbb S/p^{r})^{\wedge k}\xrightarrow{b_M}\mathbb S/p^{r},
\end{equation}
where $a_M=\operatorname{id}_{\mathbb S/p^{r}}\wedge i^{\wedge(k-1)}.$
By \eqref{eq:Moore-split}, we have $p^r\operatorname{id}_{\mathbb S/p^r}=0.$
Extending $\operatorname{id}_{\mathbb S/p^r}$ successively along
$\operatorname{id}_{(\mathbb S/p^r)^{\wedge j}}\wedge i$ for $1\leq j<k,$
we obtain $b_M$ with $b_Ma_M\simeq\operatorname{id}_{\mathbb S/p^r}.$
For $1\leq j\leq k,$ form the composite
\begin{equation}\label{eq:Moore-slot}
 \Theta_{M,j}\colon \mathbb S/p^{r}
 \xrightarrow{h}
 (\mathbb S/p^{r})^{\wedge k}\xrightarrow{b_M}\mathbb S/p^{r}.
\end{equation}
Here $h=i^{\wedge(j-1)}\wedge\operatorname{id}\wedge i^{\wedge(k-j)},$
so we have $$\Theta_{M,j}i\simeq b_Mi^{\wedge k}=b_Ma_Mi\simeq i.$$
Thus $(\Theta_{M,j})_*$ fixes the generator $i_*(1)$ of
$H_0(\mathbb S/p^r;\mathbb Z_{(p)})\cong\mathbb Z/p^r.$
By naturality of the universal coefficient theorem, we also have
$(\Theta_{M,j})_*=\operatorname{id}$ on $$H_1(\mathbb S/p^r;\mathbb Z/p)\cong
\operatorname{Tor}_1^{\mathbb Z_{(p)}}(\mathbb Z/p^r,\mathbb Z/p).$$
For $q\geq2,$ we have $H_q(\mathbb S/p^r;\mathbb Z/p)=0.$

Dualizing \eqref{eq:Moore-definition} gives the equivalence
$\mathscr{D}_{\mathrm{SW}}(\mathbb S/p^r)\simeq\Sigma^{-1}(\mathbb S/p^r).$
Applying $\Sigma^k\mathscr D_{\mathrm{SW}}$ to \eqref{eq:Moore-bottom} gives the maps
\begin{equation}\label{eq:Moore-top}
 \Sigma^{k-1}(\mathbb S/p^{r})\xrightarrow{\beta}
 (\mathbb S/p^{r})^{\wedge k}\xrightarrow{\alpha}
 \Sigma^{k-1}(\mathbb S/p^{r}),
\end{equation}
where $\beta=\Sigma^k\mathscr{D}_{\mathrm{SW}}b_M$
and $\alpha=\Sigma^k\mathscr{D}_{\mathrm{SW}}a_M.$
On $(\Sigma^{-1}\mathbb S)^{\wedge2}\simeq\Sigma^{-2}\mathbb S$ the transposition
$(1\,2)$ has degree $(-1)^{(-1)(-1)}=-1.$ For $\sigma\in\Sigma_k,$
permuting the factors of $(\mathbb S/p^{r})^{\wedge k}$ in \eqref{eq:Moore-bottom}
and \eqref{eq:Moore-top} yields the identities on $\mathbb Z/p$-homology
\begin{equation}\label{eq:Moore-sign}
\begin{aligned}
 (b_M)_*\sigma&=(b_M)_*\\
 \text{and}\quad \sigma(\Sigma^k\mathscr{D}_{\mathrm{SW}}b_M)_*
 &=\mathrm{sgn}(\sigma)(\Sigma^k\mathscr{D}_{\mathrm{SW}}b_M)_* .
\end{aligned}
\end{equation}
The composites in \eqref{eq:Moore-bottom} and \eqref{eq:Moore-top} satisfy
$$\Theta_{M,1}=b_Ma_M\simeq\operatorname{id}_{\mathbb S/p^r}$$ and
$\alpha\beta\simeq\operatorname{id}_{\Sigma^{k-1}(\mathbb S/p^r)}.$
Permutations of the $\mathbb A_2$ factors reorder homology tensors without
Koszul signs since $|\mathbf u|=0,$ $|\mathbf v|=2p-2,$ and the suspension degree
$2p$ in \eqref{eq:K-spectrum} are even. For example, $(1\,2)$ interchanges
$\mathbf u\mathbf v$ and $\mathbf v\mathbf u.$

For the Hilton--Milnor splitting of $\Omega\Sigma Y,$ see \cite[Theorem~2.3]{BH}.
\pagebreak[3]

We record which Lyndon words yield the factors needed in the proof of Proposition~\ref{prop:retract}.\par\nobreak

\begin{lemma}
For a wedge $Y=Y_1\vee Y_2$ of connected CW complexes, label $Y_1$ and $Y_2$
by $x$ and $y,$ respectively, with $x<y.$ For $\ell,t\geq1,$ the Lyndon word
$x^\ell y^t$ indexes the factor $\Omega\Sigma(Y_1^{\wedge\ell}\wedge Y_2^{\wedge t})$
in the Hilton--Milnor decomposition of $\Omega\Sigma Y.$ \hfill $\square$
\end{lemma}

\subsection{The construction of \texorpdfstring{$Y_N$}{Y\_N} for large
\texorpdfstring{$N$}{N}}
\label{sec:realization}

We shall use Lemmas~\ref{lem:odd-shifts} and~\ref{lem:two-shifts} to prove that $\Omega Y_N\mid\Omega K$ for all sufficiently large $N.$
\subsubsection{Odd primes}

For $p>2$, we first construct a wedge $Y_1\vee Y_2$ to which we can apply the Hilton--Milnor theorem.\par\nobreak

\begin{lemma}\label{lem:odd-wedge}
For $p>2,$ there is a wedge $Y=Y_1\vee Y_2$ of simply connected finite complexes
with $\Sigma^\infty Y_1$ and $\Sigma^\infty Y_2$ in the order shown in the splitting
\begin{equation}\label{eq:odd-summands}
 \Sigma^\infty Y\simeq\Sigma^{6p-2}(\mathbb S/p^{r})\vee
 \Sigma^{4p+1}((\mathbb S/p^{r})\wedge \mathbb A_3).
\end{equation}
Moreover, we can choose $Y$ so that $\Omega\Sigma Y\mid\Omega K.$
\end{lemma}
\begin{proof}
To apply Lemma~\ref{lem:jh} with $k=2,$ we split the product
\begin{equation}\label{eq:odd-product}
 \mu_2\colon \mathbb A_2^{\wedge2}\to \mathbb A_3.
\end{equation}
Since $p>2,$ we have $\binom2j\in\mathbb Z_{(p)}^\times$ for $0\leq j\leq2.$
Applying the proof of Proposition~\ref{lem:words} to $\mathbb A_2^{\wedge2},$
we obtain from \eqref{eq:word-duality} and \eqref{eq:word-section} a section
\begin{equation*}
 s_{\mu_2}\colon \mathbb A_3\to \mathbb A_2^{\wedge2}
 \tag{\theequation a}\label{eq:odd-section}
\end{equation*}
with $\mu_2s_{\mu_2}\simeq\operatorname{id}_{\mathbb A_3}.$
By Proposition~\ref{lem:Th-homology}, we have $\ker((\mu_2)_*)=
\mathbb Z_{(p)}\{\mathbf u\mathbf v-\mathbf v\mathbf u\}$ in degree $2p-2.$
The stable Hurewicz and Whitehead theorems give the equivalence
$\operatorname{fib}(\mu_2)\simeq\Sigma^{2p-2}\mathbb S.$

For the rest of the proof, take $\mathbb M=\mathbb S/p^r.$
By \eqref{eq:K-spectrum} and \eqref{eq:odd-section}, we have the splitting
\[
 \Sigma^\infty((\Sigma^{-1}K)^{\wedge2})\simeq
 \Sigma^{4p}\big(\mathbb M^{\wedge2}\wedge
 (\operatorname{fib}(\mu_2)\vee\mathbb A_3)\big).
\]
Take $k=2.$ Under $\mathbb A_2^{\wedge2}\simeq\operatorname{fib}(\mu_2)\vee\mathbb A_3,$
smash \eqref{eq:Moore-bottom} termwise with
$$\operatorname{fib}(\mu_2)\to\mathbb A_2^{\wedge2}\to\operatorname{fib}(\mu_2)$$
and \eqref{eq:Moore-top} with $\mathbb A_3\xrightarrow{s_{\mu_2}}\mathbb A_2^{\wedge2}
\xrightarrow{\mu_2}\mathbb A_3.$ Thus we have the zero composites
$$\operatorname{fib}(\mu_2)\xrightarrow{0}\mathbb A_3\quad\text{and}\quad \mathbb A_3\xrightarrow{0}\operatorname{fib}(\mu_2).$$
Since $b_Ma_M\simeq\operatorname{id}_{\mathbb M}$ and
$\alpha\beta\simeq\operatorname{id}_{\Sigma\mathbb M},$ we obtain by
\eqref{eq:K-spectrum} the stable retraction
\[
 \Sigma^{6p-2}\mathbb M\vee\Sigma^{4p+1}(\mathbb M\wedge\mathbb A_3)
 \mid\Sigma^\infty((\Sigma^{-1}K)^{\wedge2}).
\]
Since the cell dimensions of $\Sigma^\infty((\Sigma^{-1}K)^{\wedge2})$ and of the
summands in \eqref{eq:odd-summands} lie in $[4p,8p-2],$
we use \eqref{eq:Freudenthal} with $u=4p$ to realize the stable retraction by
$$Y=Y_1\vee Y_2\xrightarrow{a}(\Sigma^{-1}K)^{\wedge2}\xrightarrow{b}Y$$
with $ba\simeq\operatorname{id}_Y.$ After desuspending by $4p,$ the $Y_1$ components
of $\Sigma^\infty a$ and $\Sigma^\infty b$ are given by $a_M$ and $b_M$ smashed with the
inclusion and projection of $\operatorname{fib}(\mu_2)$, respectively.
The $Y_2$ components then become $\beta\wedge s_{\mu_2}$ and $\alpha\wedge\mu_2.$

In mod $p$ homology, the argument for \eqref{eq:word-sum} gives the equality
$$\operatorname{im}((s_{\mu_2})_*)=(\mathbb Z/p)
\{\mathbf u\mathbf u,\mathbf u\mathbf v+\mathbf v\mathbf u,\mathbf v\mathbf v\}.$$
Thus $\tau=(1\,2)$ acts by $+1$ on $\operatorname{im}((s_{\mu_2})_*)$
and by $-1$ on $$\ker((\mu_2)_*)=(\mathbb Z/p)\{\mathbf u\mathbf v-\mathbf v\mathbf u\}.$$
By \eqref{eq:Moore-sign}, we have
$(b_M)_*\tau(a_M)_*=\operatorname{id}$ on $H_*(\mathbb M;\mathbb Z/p)$ and
$\alpha_*\tau\beta_*=-\operatorname{id}$ on $H_*(\Sigma\mathbb M;\mathbb Z/p).$
Hence $b_*\tau a_*$ acts by $(+1)(-1)=-1$ on $\widetilde H_*(Y_1;\mathbb Z/p)$
and by $(-1)(+1)=-1$ on $\widetilde H_*(Y_2;\mathbb Z/p).$
On $\widetilde H_*(Y;\mathbb Z/p)$ we therefore have
$$b_*\beta_2a_*=b_*a_*-b_*\tau a_*=2\operatorname{id}.$$
Lemma~\ref{lem:jh} now gives the retraction $\Omega\Sigma Y\mid\Omega K.$
\end{proof}
\pagebreak[3]

We determine a range of $N$ for which $\Sigma^N((\mathbb S/p^r)\wedge\mathbb A_{n^2})$ occurs as a stable retract.\par\nobreak

\begin{lemma}\label{lem:odd-shifts}
For $p>2,$ $t=(n^2-1)/2,$ and $\ell\geq1,$ define
$$N_\ell=1+(6p-2)\ell+(4p+1)t.$$
If $0\leq N-N_\ell<\ell+t,$ there is a stable retraction of
\begin{equation}\label{eq:odd-interval}
 \Sigma^{N_\ell}\big((\mathbb S/p^{r})^{\wedge(\ell+t)}
    \wedge \mathbb A_3^{\wedge t}\big)
\end{equation}
onto $\Sigma^N((\mathbb S/p^{r})\wedge \mathbb A_{n^2}).$
\end{lemma}
\begin{proof}
Modulo $p,$ $(s_{\mu_2}\mu_2)_*$ fixes $\mathbf u\mathbf u$ and $\mathbf v\mathbf v$
and sends $\mathbf u\mathbf v$ and $\mathbf v\mathbf u$ to
$(\mathbf u\mathbf v+\mathbf v\mathbf u)/2.$ Since each $(2i-1\;2i)$
permutes the subsets $I$ in \eqref{eq:word-sum}, we have
$$((s_{\mu_2}\mu_2)^{\wedge t})_*(s_\mu)_*=(s_\mu)_*.$$
Thus the composite
\begin{equation*}
 \Theta_{\mu,t}\colon \mathbb A_{n^2}
 \xrightarrow{h}
 \mathbb A_3^{\wedge t}
 \xrightarrow{h'}
 \mathbb A_{n^2}
 \tag{\theequation a}\label{eq:odd-composite}
\end{equation*}
induces the identity $(\Theta_{\mu,t})_*=\mu_*(s_\mu)_*=\operatorname{id}$
on $H_*(\mathbb A_{n^2};\mathbb Z/p).$ Here
$h=\mu_2^{\wedge t}s_\mu$ and $h'=\mu s_{\mu_2}^{\wedge t}$
by \eqref{eq:odd-product} and \eqref{eq:odd-section}.
Since $\mathbb A_{n^2}$ is finite and $p$-local, we deduce that
$\Theta_{\mu,t}$ is an equivalence with $\Theta_{\mu,t}^{-1}h'h\simeq\operatorname{id}.$
For $0\leq N-N_\ell<\ell+t,$ smash the stable retraction
$$\Sigma^{N-N_\ell}(\mathbb S/p^r)\mid(\mathbb S/p^r)^{\wedge(\ell+t)}$$
from $\ell+t-1$ iterations of \eqref{eq:Moore-split} with $\mathbb A_{n^2}\mid\mathbb A_3^{\wedge t}.$
Applying $\Sigma^{N_\ell}$ to the smash product gives the stable retraction
$\Sigma^N((\mathbb S/p^r)\wedge\mathbb A_{n^2})\mid\Sigma^{N_\ell}((\mathbb S/p^r)^{\wedge(\ell+t)}\wedge\mathbb A_3^{\wedge t}).$
\end{proof}

\subsubsection{The prime two}

At $p=2$, duality allows us to increase the number of factors $\mathbb A_2$ by two at a time.\par\nobreak

\begin{lemma}\label{lem:two-pairing}
For $p=2,$ use the equivalence
$\zeta_{<2}\colon\Sigma^2\mathscr D_{\mathrm{SW}}\mathbb A_2\xrightarrow{\sim}\mathbb A_2$
of \eqref{eq:two-dual} to transport duality and form the composite
\begin{equation}\label{eq:two-prime}
 \Theta_{\triangle}\colon\Sigma^2 \mathbb A_2
    \xrightarrow{\operatorname{id}\wedge\operatorname{coev}_{<2}}
      \mathbb A_2^{\wedge3}
    \xrightarrow{\operatorname{ev}_{<2}\wedge\operatorname{id}}
      \Sigma^2 \mathbb A_2.
\end{equation}
In \eqref{eq:two-prime} we use the composites
\begin{align*}
 \operatorname{coev}_{<2}\colon\Sigma^2\mathbb S
   &\to (\Sigma^2\mathscr{D}_{\mathrm{SW}}\mathbb A_2)\wedge\mathbb A_2
   \xrightarrow{\zeta_{<2}\wedge\operatorname{id}}\mathbb A_2^{\wedge2}
 \tag{\theequation a}\label{eq:two-coevaluation}\\
 \text{and}\quad \operatorname{ev}_{<2}\colon\mathbb A_2^{\wedge2}
   &\xrightarrow{\operatorname{id}\wedge\zeta_{<2}^{-1}}
     \mathbb A_2\wedge(\Sigma^2\mathscr{D}_{\mathrm{SW}}\mathbb A_2)
     \to\Sigma^2\mathbb S .
 \tag{\theequation b}\label{eq:two-evaluation}
\end{align*}
Then we have $\Theta_{\triangle}\simeq\operatorname{id}_{\Sigma^2\mathbb A_2},$
and on $H_*(\Sigma^2\mathbb A_2;\mathbb Z/2)$ we obtain the identity
\[
 ((\operatorname{ev}_{<2})_*\otimes\operatorname{id})\,
 \beta_3\,(\operatorname{id}\otimes(\operatorname{coev}_{<2})_*)=\operatorname{id}.
\]
For every odd $t\geq n^2-1,$ we also have the stable retraction
$\Sigma^{t-n^2+1}\mathbb A_{n^2}\mid\mathbb A_2^{\wedge t}.$
\end{lemma}
\begin{proof}
Interchanging $\Sigma^2\mathbb S$ and $\mathbb A_2$ in \eqref{eq:two-prime}
gives the triangle identity $\Theta_{\triangle}\simeq\operatorname{id}_{\Sigma^2\mathbb A_2}.$
By degree and nonsingularity over $\mathbb Z/2,$ we have
$$(\operatorname{ev}_{<2})_*(\mathbf u\mathbf v)=
(\operatorname{ev}_{<2})_*(\mathbf v\mathbf u)=1$$ and
$(\operatorname{ev}_{<2})_*(\mathbf u\mathbf u)=
(\operatorname{ev}_{<2})_*(\mathbf v\mathbf v)=0.$
Since $\mathit{Sq}^1_*=0$ by degree and $\mathit{Sq}^2_*\mathbf v=\mathbf u$
by \eqref{eq:Th-operation}, we have
$$\mathit{Sq}^2_*(\mathbf u\mathbf v)=\mathit{Sq}^2_*(\mathbf v\mathbf u)=\mathbf u\mathbf u.$$
Naturality and $\Theta_{\triangle}\simeq\operatorname{id}$ give the formula
$(\operatorname{coev}_{<2})_*(1)=\mathbf u\mathbf v+\mathbf v\mathbf u,$
the unique nonzero element of $\ker\mathit{Sq}^2_*$ in degree $2.$
For $(a,b)=(\mathbf u,\mathbf v)$ or $(\mathbf v,\mathbf u),$ we have
$[a,a]=0$ and $[a,b]=ab+ba.$ Thus we obtain $$\beta_3(a(ab+ba))=baa+aab$$
and $((\operatorname{ev}_{<2})_*\otimes\operatorname{id})(baa+aab)=a.$

By \eqref{eq:word-section}, we have $\mathbb A_{n^2}\mid\mathbb A_2^{\wedge(n^2-1)}$
via $s_\mu$ and $\mu.$ Smashing \eqref{eq:two-prime} with $\mathbb A_2^{\wedge(j-1)}$
gives the stable retraction $\Sigma^2(\mathbb A_2^{\wedge j})\mid\mathbb A_2^{\wedge(j+2)}.$
Starting at $j=n^2-1$ and increasing $j$ by $2$ at each step, we obtain
after $(t-n^2+1)/2$ steps the retraction
\enlargethispage{24pt}
$$\Sigma^{t-n^2+1}\mathbb A_{n^2}\mid\mathbb A_2^{\wedge t}.\eqno\hbox{\qedhere}$$
\end{proof}

\pagebreak[3]
We combine the splitting of $(\mathbb S/2^r)^{\wedge2}$ in \eqref{eq:Moore-split} with Lemma~\ref{lem:two-pairing} to obtain the required suspension degrees.\par\nobreak

\begin{lemma}\label{lem:two-shifts}
Suppose $p=2$. Let
\[
 Y_1=\Sigma^9K,\qquad Y_2=\Sigma^{11}K,\quad\text{and}\quad
 Y=\Sigma^{10}(\Sigma^{-1}K)\vee\Sigma^{12}(\Sigma^{-1}K).
\]
Then we have the splitting $Y\simeq Y_1\vee Y_2$ and the retraction $\Omega\Sigma Y\mid\Omega K$.

Let $t\geq n^2-1$ be odd and let $i$ be an integer with $0\leq i<t$. Define
\[
 N=15t+4-n^2+i.
\]
Then $\Sigma^N((\mathbb S/2^r)\wedge\mathbb A_{n^2})$ is a stable retract of the spectrum
\begin{equation}\label{eq:two-interval}
 \Sigma^{14t+3}\big((\mathbb S/2^r)^{\wedge t}\wedge\mathbb A_2^{\wedge t}\big).
\end{equation}
The dimensions of the cells of \eqref{eq:two-interval} and of
$\Sigma^N((\mathbb S/2^r)\wedge\mathbb A_{n^2})$ lie in $[14t+3,17t+3].$
\end{lemma}
\begin{proof}
Write $\mathbb X=\mathbb S/2^r$ and use mod $2$ homology.
For $k=3,$ we combine \eqref{eq:Moore-bottom} and \eqref{eq:Moore-top}
to form the composite
\begin{equation*}
 \mathbb X\vee\Sigma^2\mathbb X
 \xrightarrow{\begin{pmatrix}a_M&\Sigma^3\mathscr{D}_{\mathrm{SW}}b_M\end{pmatrix}}
 \mathbb X^{\wedge3}\xrightarrow{\begin{pmatrix}b_M\\\Sigma^3\mathscr{D}_{\mathrm{SW}}a_M\end{pmatrix}}
 \mathbb X\vee\Sigma^2\mathbb X.\tag{\theequation a}\label{eq:Moore3}
\end{equation*}
In \eqref{eq:Moore3}, we have $\beta=\Sigma^3\mathscr D_{\mathrm{SW}}b_M$ and
$\alpha=\Sigma^3\mathscr D_{\mathrm{SW}}a_M.$
In \eqref{eq:Moore3}, smash the row $(a_M,\beta)$ with
$\operatorname{id}\wedge\operatorname{coev}_{<2}$ and the column
$\left(\begin{smallmatrix}b_M\\\alpha\end{smallmatrix}\right)$ with
$\operatorname{ev}_{<2}\wedge\operatorname{id}$ from \eqref{eq:two-prime}.
Apply $\Sigma^{12}$ to both maps.
Since the nonbasepoint cells of $Y$ and $(\Sigma^{-1}K)^{\wedge3}$ have
dimensions in $[12,21]\subseteq[12,22],$ we obtain maps
$Y\xrightarrow{a}(\Sigma^{-1}K)^{\wedge3}\xrightarrow{b}Y$
by \eqref{eq:Freudenthal} with $u=12.$ Under \eqref{eq:K-spectrum},
the maps $\Sigma^\infty a$ and $\Sigma^\infty b$ give the diagram
\[\begin{tikzcd}
 \underbrace{\Sigma^{12}((\mathbb X\vee\Sigma^2\mathbb X)\wedge\Sigma^2\mathbb A_2)}
 _{\simeq\Sigma^\infty(\Sigma^9K\vee\Sigma^{11}K)}
 \arrow[r,shift left,"\Sigma^\infty a"] &
 \underbrace{\Sigma^{12}(\mathbb X^{\wedge3}\wedge\mathbb A_2^{\wedge3})}
 _{\simeq\Sigma^\infty((\Sigma^{-1}K)^{\wedge3})}
 \arrow[l,shift left,"\Sigma^\infty b"]
\end{tikzcd}.\]

Each $\sigma\in\Sigma_3$ acts by $\sigma\otimes\sigma$ on
$H_*(\mathbb X^{\wedge3})\otimes H_*(\mathbb A_2^{\wedge3}).$
Since $H_*(\mathbb X)$ and $H_*(\Sigma^2\mathbb X)$ are supported in
degrees $\{0,1\}$ and $\{2,3\},$ respectively, we have
$(b_M)_*\sigma\beta_*=0$ and $\alpha_*\sigma(a_M)_*=0.$
As $\mathrm{sgn}(\sigma)\equiv1\pmod{2\mathbb Z},$ we deduce from \eqref{eq:Moore-sign}
the identities
\[
 (b_M)_*\sigma(a_M)_*=\operatorname{id}_{H_*(\mathbb X)}\quad\text{and}\quad
 \alpha_*\sigma\beta_*=\operatorname{id}_{H_*(\Sigma^2\mathbb X)}.
\]
By Lemma~\ref{lem:two-pairing} for $(\operatorname{ev}_{<2})_*$
and $(\operatorname{coev}_{<2})_*,$ we obtain $b_*\beta_3a_*=\mathrm{id}\oplus\mathrm{id}$
on $$\widetilde H_*(Y)=\widetilde H_*(\Sigma^9K)\oplus\widetilde H_*(\Sigma^{11}K).$$
By Lemma~\ref{lem:jh}, we obtain $\Omega\Sigma Y\mid\Omega K.$

For $0\leq i<t,$ smash $\Sigma^i\mathbb X\mid\mathbb X^{\wedge t}$
from $t-1$ iterations of \eqref{eq:Moore-split} with
$$\Sigma^{t-n^2+1}\mathbb A_{n^2}\mid\mathbb A_2^{\wedge t}$$
from Lemma~\ref{lem:two-pairing}. Applying $\Sigma^{14t+3}$ to the stable retraction
\[
 \Sigma^{i+t-n^2+1}(\mathbb X\wedge\mathbb A_{n^2})
 \mid\mathbb X^{\wedge t}\wedge\mathbb A_2^{\wedge t}
\]
yields the stable retraction
\[
 \Sigma^N(\mathbb X\wedge\mathbb A_{n^2})
 \mid\Sigma^{14t+3}(\mathbb X^{\wedge t}\wedge\mathbb A_2^{\wedge t}),
\]
where $N=14t+3+i+t-n^2+1=15t+4-n^2+i.$
Since $0\leq i<t$ and $t\geq n^2-1,$ we have
$[N,N+1+2(n^2-1)]\subseteq[14t+3,17t+3].$
\end{proof}
\subsubsection{The retraction
\texorpdfstring{$\Omega Y_N\mid\Omega K$}{ΩY\_N \textbar{} ΩK} for all sufficiently large
\texorpdfstring{$N$}{N}}

\enlargethispage{21pt}

The Freudenthal suspension theorem allows us to realize the stable retractions in Lemmas~\ref{lem:odd-shifts} and~\ref{lem:two-shifts} by maps of spaces.\par\nobreak

\begin{proposition}\label{prop:retract}
Let $r\geq2$ and $K=P^4(p^r)\wedge W_p.$ For every power $n>1$ of $p$ and every
sufficiently large integer $N,$ there is an ordinary finite CW complex $Y_N$ with bottom
cell in dimension $N$ such that, after localization at $p$, we have
\[
 \Sigma^\infty Y_N\simeq\Sigma^N((\mathbb S/p^{r})\wedge \mathbb A_{n^2})
 \quad\text{and}\quad \Omega Y_N\mid\Omega K .
\]
\end{proposition}
\begin{proof}
In Lemmas~\ref{lem:odd-wedge} and~\ref{lem:two-shifts}, label
$Y_1$ and $Y_2$ in $Y\simeq Y_1\vee Y_2$ by $x$ and $y,$ respectively, with $x<y.$
For odd $p,$ take $t=(n^2-1)/2$ and $\ell\geq1.$ The Lyndon word
$x^\ell y^t$ yields the retraction
$$\Omega\Sigma(Y_1^{\wedge\ell}\wedge Y_2^{\wedge t})\mid\Omega\Sigma Y.$$
By \eqref{eq:odd-summands}, we obtain the equivalence
$$\Sigma^\infty\Sigma(Y_1^{\wedge\ell}\wedge Y_2^{\wedge t})\simeq
\Sigma^{N_\ell}((\mathbb S/p^r)^{\wedge(\ell+t)}\wedge\mathbb A_3^{\wedge t}),$$ where the right-hand side is the spectrum in \eqref{eq:odd-interval}.
\setlength{\abovedisplayskip}{7pt}\setlength{\belowdisplayskip}{7pt}\setlength{\abovedisplayshortskip}{5pt}\setlength{\belowdisplayshortskip}{5pt}
The cells of \eqref{eq:odd-interval} have dimensions in $[N_\ell,N_\ell+\ell+(4p-3)t]$,
and those of $\Sigma^N((\mathbb S/p^r)\wedge\mathbb A_{n^2})$ in $$[N,N+1+(2p-2)(n^2-1)].$$
For $0\leq N-N_\ell<\ell+t,$ both ranges lie in $[N_\ell,2N_\ell-2]$ since
$$N_\ell\leq N\leq N+1+(2p-2)(n^2-1)\leq N_\ell+\ell+(4p-3)t\leq2N_\ell-2.$$
The last inequality follows from $N_\ell-2-\ell-(4p-3)t=(6p-3)\ell+4t-1>0.$
Here $[a,b]$ denotes $\{j\in\mathbb Z\mid a\leq j\leq b\}.$ For $\ell+t\geq6p-2=N_{\ell+1}-N_\ell,$ we obtain the equality
\begingroup\postdisplaypenalty=10000
\setlength{\belowdisplayskip}{-\baselineskip}
\setlength{\belowdisplayshortskip}{-\baselineskip}
$$[N_\ell,N_\ell+\ell+t-1]\cup[N_{\ell+1},N_{\ell+1}+\ell+t]
=[N_\ell,N_{\ell+1}+\ell+t].$$\hspace*{.882\linewidth}\footnote{For $p=n=3,$
we have $t=4$ and $N_\ell=16\ell+53.$ The choices $\ell=12$ and $\ell=13$
give $$[245,260]\cup[261,277]=[245,277].$$}
\par\endgroup\smallskip

For $p=2$, take $Y_1$ and $Y_2$ as in Lemma~\ref{lem:two-shifts} and choose an odd integer $t\geq n^2-1$.
The word $x^{t-1}y$ yields the retractions
$\Omega\Sigma(Y_1^{\wedge(t-1)}\wedge Y_2)\mid\Omega\Sigma Y\mid\Omega K.$
By \eqref{eq:K-spectrum} and $1+14(t-1)+16=14t+3,$ we have the equivalence
$$\Sigma^\infty\Sigma(Y_1^{\wedge(t-1)}\wedge Y_2)\simeq
\Sigma^{14t+3}((\mathbb S/2^r)^{\wedge t}\wedge\mathbb A_2^{\wedge t}),$$ where the right-hand side is the spectrum in \eqref{eq:two-interval}.
We have $17t+3\leq2(14t+3)-2.$ Let $\alpha(t)=15t+4-n^2$ and
$\beta(t)=16t+3-n^2.$ For $t\geq30,$ we have
$$\alpha(t+2)=\alpha(t)+30\leq\beta(t)+1.$$ Hence we obtain
$[\alpha(t),\beta(t)]\cup[\alpha(t+2),\beta(t+2)]=[\alpha(t),\beta(t+2)].$\footnote{For $n=2,$
the choices $t=31$ and $t=33$
give $[465,495]\cup[495,527]=[465,527].$}

By \eqref{eq:Freudenthal} with $u=N_\ell$ or $14t+3,$ we realize
$\Sigma^N((\mathbb S/p^r)\wedge\mathbb A_{n^2})$ by a finite $Y_N$
with bottom cell in dimension $N.$ The retractions in Lemmas~\ref{lem:odd-shifts}
and~\ref{lem:two-shifts} lift to $Y_N\mid\Sigma(Y_1^{\wedge\ell}\wedge Y_2^{\wedge t})$
for odd $p$ and $$Y_N\mid\Sigma(Y_1^{\wedge(t-1)}\wedge Y_2)$$ for $p=2.$
Applying $\Omega$ to the retractions onto $Y_N$ and using $x^\ell y^t$ or $x^{t-1}y,$ respectively, we obtain $\Omega Y_N\mid\Omega\Sigma Y\mid\Omega K.$
\end{proof}

\section{Transfer maps and divided powers}
\label{sec:transfer-filtration}

We continue to work $p$-locally unless otherwise indicated.

We construct a functional $\lambda_0\colon P\to\mathbb Z_{(p)}$ on the
torsion-free quotient $P$ in \eqref{eq:transfer-quotient}. To study its
values on the image $\Lambda$ of the composite in \eqref{eq:transfer-image},
we describe the transfer on chains and use the action of the divided
power algebra $\Gamma$.

The right branch of the diagram below uses the $\mathbb Q/\mathbb Z_{(p)}$-valued dual $Z_{\bullet,*}$
of the cobar complex $C^\bullet(\mathrm{Th}(g))/p^c$, taken in each weight as in
\eqref{dv:dual}. The functional $\chi\in Z_{0,h_0}$ in \eqref{dv:chi} has order $p^a.$
\par\pagebreak[3]
To help the reader follow the proof of
$\lambda_0(\Lambda)\subseteq p^{z_0}\mathbb Z_{(p)}$ in Subsection~\ref{sec:transfer-image},
we outline the two branches of the argument in the following diagram.
\par\nobreak\addvspace{9pt}\enlargethispage{22pt}
\noindent\begin{minipage}{\linewidth}
\centering
\setlength{\fboxrule}{.55pt}
\setlength{\fboxsep}{8pt}
\fcolorbox{black!29}{white}{\makebox[\dimexpr\linewidth*85/100-2\fboxrule-2\fboxsep\relax][c]{\begin{tikzpicture}[x=1pt,y=1pt,>=stealth,line width=.4pt,
    every node/.style={font=\small,align=center,inner sep=0pt}]
\node at (0,0) {\textbf{Subsection~\ref{sec:transfer}}\quad
   Choose $n$ and $e$ by \eqref{eq:parameters} and define $\Lambda\subseteq P$ by \eqref{eq:transfer-image}.};
\draw[->] (0,-9)--(0,-19);
\node at (0,-36) {\textbf{Subsection~\ref{sec:detect}}\quad
   $P\cong B_*\otimes\mathbb Z_{(p)}[\mathbf b,\mathbf z]_k$ by \eqref{de:coordinates}\\[3pt]
   Choose $\phi\in\operatorname{End}_{\mathbb Z_{(p)}[\mathcal G]}(B_*)$
   with $\operatorname{tr}\phi\in\mathbb Z_{(p)}^\times$ by Proposition~\ref{de:trace}.};
\draw[->] (0,-54)--(0,-64);
\node at (0,-82) {\textbf{Subsection~\ref{sec:functional}}\quad
   Take $\gamma\in P^{\Sigma_n}$ as in \eqref{eq:gamma-invariant} and define $\lambda_0$ by \eqref{eq:lambda}.\\[3pt]
   $\lambda_0(\gamma)=\operatorname{tr}\phi\in\mathbb Z_{(p)}^\times
    \ \Longrightarrow\ \lambda_0(P^{\Sigma_n})=\mathbb Z_{(p)}$};
\draw[black!55] (-.28333\linewidth,-104pt)--(.28333\linewidth,-104pt);
\node at (-74,-132) {\textbf{Proposition~\ref{de:transfer}}\\[3pt]
   For $y\in\Lambda,$ take\\[1pt]
   $x_0,\ldots,x_D$ as in \eqref{de:chains}.\\[2pt]
   $N_{\mathcal G}\varepsilon x_0=p^\rho y$};
\node at (74,-132) {\textbf{Subsection~\ref{sec:divided}}\quad Prop.~\ref{dv:cones}\\[3pt]
   $I_0\to Z_{\bullet,*},\quad 1\mapsto\chi$\\[2pt]
   Filter $E_v$ by \eqref{dv:filtration}\\[1pt]
   for Prop.~\ref{dv:extension}.};
\draw (-74,-159)--(-74,-165)--(74,-165)--(74,-159);
\draw[->] (0,-165)--(0,-175);
\node at (0,-197) {\textbf{Subsection~\ref{sec:transfer-image}}\\[2pt]
   Evaluate the homotopy identity \eqref{dv:homotopy} on the chains in \eqref{de:chains}.\\[3pt]
   \textbf{Goal}\quad $\lambda_0(\Lambda)\subseteq p^{z_0}\mathbb Z_{(p)}$
   \quad(Proposition~\ref{prop:functional})};
\end{tikzpicture}}}\par
\end{minipage}\par\addvspace{9pt}

For the reader's convenience, the following table summarizes the main notation
used in this section. We omit entries from the notation table in
Section~\ref{sec:prelim}. As a rule, we also omit notation already
highlighted under the heading \textbf{Notation}.
\par
\begingroup
\small
\microtypesetup{protrusion=false}
\setlength{\tabcolsep}{0pt}
\setlength{\baselineskip}{10pt}\renewcommand{\arraystretch}{.90}
\setlength{\LTleft}{0pt}
\setlength{\LTright}{0pt}
\setlength{\LTpre}{9pt}
\setlength{\LTpost}{0pt}
\ifdefined\LTcaptype
  \renewcommand{\LTcaptype}{}
  \stepcounter{LT@tables}
\else
  \addtocounter{table}{-1}
\fi
\begin{longtable}{@{}>{\raggedright\arraybackslash}p{47pt}%
 @{\hspace{6pt}}>{\raggedright\arraybackslash}p{218pt}%
 @{\hspace{7pt}}>{\raggedright\arraybackslash}p{82pt}@{}}
\multicolumn{3}{@{}c@{}}{%
  \textbf{Notation for Section~\ref*{sec:transfer-filtration}}}\\[5pt]
\toprule
\textbf{Symbol} & \textbf{Meaning} & \textbf{Source}\\
\midrule
\endfirsthead
\multicolumn{3}{@{}c@{}}{%
  \textbf{Notation for Section~\ref*{sec:transfer-filtration}}
  \textit{(continued)}}\\[5pt]
\toprule
\textbf{Symbol} & \textbf{Meaning} & \textbf{Source}\\
\midrule
\endhead
\bottomrule
\endfoot

\addlinespace[2.55pt]
$\mathbbm{t}$ &
  $\mathrm{Th}(g)^{\wedge n}$ with $\Sigma_n$ permuting the factors. &
  \eqref{eq:transfer-spectra}\\
\addlinespace[2.55pt]
$\mathbb B_{\mathrm{Lie}}$ &
  $\Sigma^{-n-1}\partial_n\mathrm{id}\wedge S^{2\rho_n}$, where $\rho_n$ is
  the permutation representation of $\Sigma_n$. &
  \eqref{eq:transfer-spectra}\\
\addlinespace[2.55pt]
$e$ &
  $n+(2p-2)k$, where $k=\ell+h_0$ and $h_0=p^{a-1}-1$. &
  \eqref{eq:parameters}\\
\addlinespace[2.55pt]
$a$ &
  $\rho+z_0+3(N+\lfloor D/3\rfloor)$ for $p=2$ and
  $\rho+z_0+2(N+\lfloor D/(2p-4)\rfloor)$ for $p>2$, where $N=D+1$. &
  \eqref{eq:costs}\\
\addlinespace[2.55pt]
$P$ &
  The torsion-free quotient of
  $\pi_e(\Sigma^n\mathbb B_{\mathrm{Lie}}\wedge\mathbbm{t})$. &
  \eqref{eq:transfer-quotient}\\
\addlinespace[2.55pt]
$\mathbf b_i$ &
  $\mathbf a_i-\mathbf a_n$ for $1\leq i\leq n$. In particular,
  $\mathbf b_n=0$. &
  \eqref{de:variables}\\
\addlinespace[2.55pt]
$B_*$ &
  The $\mathbb Z_{(p)}[\Sigma_n]$-module $\pi_0\mathbb B_{\mathrm{Lie}}$. &
  \eqref{eq:transfer-spectra}\\
\addlinespace[2.55pt]
$(-)_{hF}$ &
  Homotopy orbits for the action of $F$, given by
  $\mathbb E_{hF}\simeq\operatorname*{colim}_{N(BF)}\mathbb E$. &
  Subsection~\ref{sec:notation}\\
\addlinespace[2.55pt]
$\mathscr D_i$ &
  The operator extracting the coefficient of $\mathbf x^i$ after the
  substitution $\mathbf a\mapsto\mathbf a+\mathbf x$, with $\mathbf v_j$ and
  $\mathbf t_j$ fixed. &
  Before~\eqref{dv:dual}\\
\addlinespace[2.55pt]
$\mathbf z$ &
  The coordinate $\mathbf v_1+p\mathbf a_n$ in $\mathrm{BP}_*(\mathbbm{t})$. &
  \eqref{de:variables}\\
\addlinespace[2.55pt]
$\lambda_0$ &
  The functional $\lambda_0\colon P\to\mathbb Z_{(p)}$ given by
  $\lambda_0(y)=\lambda(\mathrm{coet}(\mathbf z^{h_0})(y))$. &
  \eqref{eq:lambda}\\
\addlinespace[2.55pt]
$\ell$ &
  $\binom{n-1}{2}$, the degree of $\mathscr P_\sigma(\mathbf y)$. &
  \eqref{eq:parameters} and before Lemma~\ref{de:paths:1}\\
\addlinespace[2.55pt]
$\rho$ &
  $\sum_{j=1}^M\mathrm{val}_p(\mathrm{q}^j-1)$. &
  \eqref{eq:costs}\\
\addlinespace[2.55pt]
$C^L(\mathbb E)_w$ &
  The weight-$w$ cobar term
  $\pi_{(2p-2)w}(\mathrm{BP}^{\wedge(L+1)}\wedge\mathbb E)$. &
  \eqref{de:cobar}\\
\addlinespace[2.55pt]
$Z_{j,w}$ &
  The $\mathbb Q/\mathbb Z_{(p)}$-valued dual of $C^j(\mathrm{Th}(g))_w/p^c$.
  &
  \eqref{dv:dual}\\
\addlinespace[2.55pt]
$D$ &
  $(2p-2)M$, the dimension of the skeleton $Q=\mathrm{sk}_D E(\mathcal G)$. &
  Before Notation~\ref{not:valuation} and in Notation~\ref{not:Q}\\
\addlinespace[2.55pt]
$c$ &
  $a+5z_0$, the exponent in the modulus $p^c$. &
  \eqref{eq:parameters}\\
\addlinespace[2.55pt]
$\Lambda$ &
  The image in $P$ of the composite induced by $Q\to *$, the transfer
  $\mathrm{tr}_{\mathcal G}$, and the quotient map. &
  \eqref{eq:transfer-image}\\
\addlinespace[2.55pt]
$\chi$ &
  The functional in $Z_{0,h_0}$ obtained by setting $\mathbf a=0$ and $\mathbf
  v_j=0$ for $j>1$, multiplying any lift of the coefficient of $\mathbf v_1^{h_0}$
  by $p^{-a}$, and reducing modulo~$\mathbb Z_{(p)}$. &
  \eqref{dv:chi}\\
\addlinespace[2.55pt]
$E_v$ &
  The cone of $T_v\xrightarrow{\xi_0}T_v$ for $v>0$. &
  Proposition~\ref{dv:cones}\\
\addlinespace[2.55pt]
$M$ &
  $p^{4z_0}-1$, the number of weights $w$ with $k-M\leq w<k$. &
  Before Notation~\ref{not:valuation}\\
\addlinespace[2.55pt]
$\mathrm{val}_p$ &
  The $p$-adic valuation on $\mathbb Q$ with $\mathrm{val}_p(p)=1$ and
  $\mathrm{val}_p(0)=+\infty$. &
  Notation~\ref{not:valuation}\\
\addlinespace[2.55pt]
$\mathrm q$ &
  $(1+p)^{p-1}$. &
  \eqref{eq:costs}\\
\addlinespace[2.55pt]
$\ell_j$ &
  The coefficient of $\mathbf x^{p^j}$ in $\log_F\mathbf x$ for the universal
  $p$-typical formal group law $F$. In Lemma~\ref{de:paths:2}, $\ell_n$ instead
  denotes $\prod_{j=2}^n\mathbf u_j^{-1}$. &
  Before~\eqref{de:units} and in Lemma~\ref{de:paths:2}\\
\addlinespace[2.55pt]
$\delta$ &
  The alternating sum of unit insertions
  $\delta\colon C^L(\mathbb E)_w\to C^{L+1}(\mathbb E)_w$. &
  \eqref{de:delta}\\
\addlinespace[2.55pt]
$T_v$ &
  The free $\Gamma$-resolution of $\Gamma_v$ on exterior generators $e_i$ and
  divided power generators $f_i$ for $i\geq v$. &
  Lemma~\ref{dv:resolution}\textup{(2)}\\
\addlinespace[2.55pt]
$\Gamma$ &
  The divided power algebra $\bigoplus_{i\geq0}\mathbb Z_{(p)}\mathscr D_i$
  with $\mathscr D_i\mathscr D_j=\binom{i+j}{i}\mathscr D_{i+j}$. &
  Lemma~\ref{dv:resolution}\\
\addlinespace[2.55pt]
$\mathbb E_I$ &
  The vertex at $I$ in the external smash product of $n$ copies of
  $\mathbb S\xrightarrow{p^r}\mathbb S$. &
  \eqref{eq:Moore-external}\\
\addlinespace[2.55pt]
$\iota$ &
  The map $\iota\colon B_*^\vee\to\mathbb Z_{(p)}[\mathbf b]_\ell$ given by
  $\varepsilon_\sigma\otimes 1\mapsto\mathscr P_\sigma(\mathbf y)$. &
  Lemma~\ref{de:paths:1}\\
\addlinespace[2.55pt]
$\xi_i$ &
  In $\Gamma\otimes\mathbb Q$, $\xi_0=\mathscr D_1$ and $\xi_{i+1}=\xi_i^p/p$ for
  $i\geq0$. &
  Lemma~\ref{dv:resolution}\\
\addlinespace[2.55pt]
$\mathbf u_j$ &
  $\mathbf b_1-\mathbf b_{\sigma(j)}$ for $\sigma\in\Sigma_n$ with
  $\sigma(1)=1$. &
  Lemma~\ref{de:paths:2}\\
\addlinespace[2.55pt]
$\Psi$ &
  The $\mathcal G$-equivariant endomorphism of the diagram in \eqref{de:semi}
  acting by $\mathrm{q}^w$ on $\pi_{(2p-2)w}$. &
  Lemma~\ref{de:weights}\textup{(2)}\\
\addlinespace[2.55pt]
$\partial$ &
  The differential on $T_v$ with $\partial e_i=\xi_i$ and
  $\partial f_i^{[j]}=(pe_{i+1}-\xi_i^{p-1}e_i)f_i^{[j-1]}$ for $j>0$. &
  \eqref{dv:T-diff}\\
\addlinespace[2.55pt]
$L_j$ &
  $\ell_j+\ell_{j-1}\mathbf x^{p^{j-1}}$, the coefficient of $\mathbf y^{p^j}$
  in $\log_{F_{\mathbf x}}\mathbf y$ for $j\geq1$. &
  Lemma~\ref{dv:translation}\textup{(2)}\\
\addlinespace[2.55pt]
$\Gamma_v$ &
  The quotient $\Gamma/(\xi_i:i\geq v)$. &
  Lemma~\ref{dv:resolution}\textup{(1)}\\
\addlinespace[2.55pt]
$p_j$ &
  Evaluation at the vertex $\{j\}$, given by
  $p_j\colon\mathbb W^\vee\to\mathbb E_{\{j\}}\simeq\mathbb S$. &
  \eqref{eq:Moore-cube}\\
\addlinespace[2.55pt]
$W$ &
  The ring $\mathbb Q[\mathbf b,(\mathbf y_{ij})^{-1}:i<j]$. &
  Lemma~\ref{de:paths:2}\\
\addlinespace[2.55pt]
$\xi^\vee$ &
  The dual $\xi^\vee\colon\mathbb S\to\mathbb W^\vee$ of
  $\xi\colon\mathbb W\to\mathbb S$. &
  Lemma~\ref{lem:Moore-cube}\textup{(2)}\\
\end{longtable}
\endgroup

\subsection{Transfer maps and the Moore cube}
\label{sec:transfer}

Fix $p$ and $r$ as in Theorem~\ref{thm:main}. For any integer $z_0\geq14,$
we seek $n$ and $e$ in \eqref{eq:groups} with $\exp G_0\cdot\exp G_1\geq p^{2r+z_0}.$

\subsubsection{Parameters and the image of the transfer}

In Sections~\ref{sec:transfer-filtration}--\ref{sec:exponent-bound}, take
$M=p^{4z_0}-1,$ $D=(2p-2)M,$ and $N=D+1.$
We will use the $M$ weights $k-M\leq w<k$ in Lemma~\ref{de:weight-lift}\textup{(1)}
and the differential $\partial\colon(E_b)_N\to(E_b)_D$ in Proposition~\ref{dv:extension}.

\begin{nation}\label{not:valuation}
For $j\in\mathbb Z$ and $u\in\mathbb Z_{(p)}^\times,$ the $p$-adic
valuation $\mathrm{val}_p$ has the formula
\[
 \mathrm{val}_{p}\colon\mathbb Q\to\mathbb Z\cup\{+\infty\},\quad
 p^j u\mapsto j\quad\text{and}\quad 0\mapsto+\infty.
\]
For example, we have $\mathrm{val}_{2}(40)=3,$ $\mathrm{val}_{3}(40)=0,$
and $\mathrm{val}_{5}(2/25)=-2.$\qedhere
\end{nation}

For \eqref{de:weight-project} in Lemma~\ref{de:weight-lift}\textup{(2)}
and $C_v$ in Proposition~\ref{dv:cones}\textup{(1)}, we shall take
\begin{equation}\label{eq:costs}
\begin{aligned}
 \mathrm{q}&=(1+p)^{p-1},\quad
 \rho=\sum_{j=1}^M\mathrm{val}_{p}(\mathrm{q}^j-1),\\
 \text{and}\quad (t_*,a-\rho-z_0)&=
 \begin{cases}
 (3,3(N+\lfloor D/3\rfloor))&p=2,\\
 (2,2(N+\lfloor D/(2p-4)\rfloor))&p>2 .
 \end{cases}
\end{aligned}
\end{equation}
In Proposition~\ref{prop:functional} we will obtain $p^\rho$ from \eqref{de:weight-project},
$p^{a-\rho-z_0}$ from $C_{a+4}\cdots C_{b-1}$, and $p^{-a}$ from \eqref{dv:chi},
with product $p^{-z_0}.$ From \eqref{eq:costs} we choose the parameters
\begin{equation}\label{eq:parameters}
\begin{aligned}
 b&=2a-\rho-z_0+4,\quad c=a+5z_0,\quad s=b+c,\quad n=p^s,\\
 h&=p^{a-1},\quad h_0=h-1,\quad \ell=\binom{n-1}{2},\\
 k&=\ell+h_0,\quad\text{and}\quad e=n+(2p-2)k.
\end{aligned}
\end{equation}
For $P$ as in \eqref{eq:transfer-quotient} and $y\in P$, we shall see from \eqref{de:coordinates} that
$\mathrm{coet}(\mathbf z^{h_0})(y)$ in \eqref{eq:lambda} has weight $k-h_0=\ell$.
The equality $\deg\mathscr P_\sigma(\mathbf y)=\ell$ will be proved just before Lemma~\ref{de:paths:1}.
Only \eqref{lf:denominator} in dimension $D$ requires more than $r\geq4.$

\begin{notation}\leavevmode\label{not:Q}\ignorespaces
Write $\mathcal G=(\mathbb Z/p)^s$ multiplicatively, with $1$ denoting the zero tuple.
For $n=p^s$ in \eqref{eq:parameters}, left multiplication gives the embedding
$$\mathcal G\hookrightarrow\Sigma_n,\ \sigma\mapsto(\sigma_0\mapsto\sigma\sigma_0).$$

For a finite group $F,$ use $E(F)\to |N(BF)|$ for the universal principal $F$-bundle.
In Sections~\ref{sec:transfer-filtration}--\ref{sec:homotopy-groups}, we take $E(F)$, $|N(BF)|$, and their skeleta before localization.
Take $Q=\operatorname{sk}_D E(\mathcal G).$
In \eqref{eq:transfer-image}, $\mathcal G$ acts freely on $Q$ and fixes $*\in Q_+=Q\amalg\{*\}.$
\end{notation}

Use the contractible homogeneous bar model $E(\mathcal G)=|[j]\mapsto\mathcal G^{j+1}|$
with diagonal translation. The face $d_i$ deletes entry $i$ and the degeneracy $s_i$ repeats entry $i.$
Write $S^{\rho_n}$ for the one-point compactification of the real permutation
representation $\rho_n$ of $\Sigma_n.$ For $\partial_n\mathrm{id}$ via the partition poset $\Pi_n,$
see \cite[Section~1.16]{AD}. Use the notation
\begin{equation}\label{eq:transfer-spectra}
 \mathbb B_{\mathrm{Lie}}:=\Sigma^{-n-1}\partial_n \mathrm{id}\wedge S^{2\rho_n},
 \quad B_*:=\pi_0\mathbb B_{\mathrm{Lie}},\quad\text{and}\quad
 \mathbbm{t}:=\mathrm{Th}(g)^{\wedge n}.
\end{equation}
In \eqref{eq:transfer-spectra} we use the left action of $\sigma\in\Sigma_n$ on
$\partial_n\mathrm{id}$ by $(\partial_n\mathrm{id})((\sigma^{-1})^{\mathrm{op}})$
as in Subsection~\ref{sec:layers} after \eqref{eq:derivative-wedge}.

Let $\operatorname{tors}\bigl(\pi_e(\Sigma^n \mathbb B_{\mathrm{Lie}}\wedge \mathbbm{t})\bigr)$
denote the torsion subgroup of $\pi_e(\Sigma^n \mathbb B_{\mathrm{Lie}}\wedge \mathbbm{t}).$
Define the torsion-free quotient
\begin{equation*}
 P:=\frac{\pi_e(\Sigma^n \mathbb B_{\mathrm{Lie}}\wedge \mathbbm{t})}
         {\operatorname{tors}\bigl(\pi_e(\Sigma^n \mathbb B_{\mathrm{Lie}}\wedge \mathbbm{t})\bigr)}.
 \tag{\theequation a}\label{eq:transfer-quotient}
\end{equation*}
Since $S^{2\rho_n}\simeq S^{2n}$ nonequivariantly, we obtain from \eqref{eq:derivative-wedge} the equivalence
\begin{equation}\label{eq:B-wedge}
 \mathbb B_{\mathrm{Lie}}\simeq\bigvee_{(n-1)!}\mathbb S.
\end{equation}
For a finite group $F$ acting on $\mathbb E,$ let $\mathrm{tr}_F$ denote the composite
$\mathbb E_{hF}\xrightarrow{\mathrm{norm}}\mathbb E^{hF}\xrightarrow{\mathrm{ev}}\mathbb E.$
Define $\Lambda\subseteq P$ to be the image of the composite
\begin{equation}\label{eq:transfer-image}
  \pi_e\bigl((Q_+\wedge \Sigma^n \mathbb B_{\mathrm{Lie}}\wedge \mathbbm{t})_{h\mathcal G}\bigr)
  \to\pi_e\bigl((\Sigma^n \mathbb B_{\mathrm{Lie}}\wedge \mathbbm{t})_{h\mathcal G}\bigr)
  \xrightarrow{\mathrm{tr}_{\mathcal G}}\pi_e(\Sigma^n \mathbb B_{\mathrm{Lie}}\wedge \mathbbm{t})\to P.
\end{equation}
In \eqref{eq:transfer-image}, the collapse $Q\to *$ induces the map
\[
 \pi_e\bigl((Q_+\wedge \Sigma^n \mathbb B_{\mathrm{Lie}}\wedge \mathbbm{t})_{h\mathcal G}\bigr)
 \to\pi_e\bigl((\Sigma^n \mathbb B_{\mathrm{Lie}}\wedge \mathbbm{t})_{h\mathcal G}\bigr),
\]
and $\pi_e(\Sigma^n \mathbb B_{\mathrm{Lie}}\wedge \mathbbm{t})\to P$
kills torsion. Proposition~\ref{prop:transfer} gives the inclusion
\[
  (\exp G_0\cdot\exp G_1)P^{\Sigma_n}\subseteq p^{2r}\Lambda.
\]
Applying $\lambda_0$ of \eqref{eq:lambda} to both sides and using Proposition~\ref{prop:functional},
we shall deduce the lower bound $\exp G_0\cdot\exp G_1\geq p^{2r+z_0}.$

\enlargethispage{-2\baselineskip}
\subsubsection{The Moore cube and two exact sequences}

For $i\colon\mathbb S\to\mathbb S/p^r$ as in \eqref{eq:Moore-definition}, let
\[
 \mathbb W=\operatorname{fib}\bigl(i^{\wedge n}\colon
 \mathbb S^{\wedge n}\to(\mathbb S/p^r)^{\wedge n}\bigr)
 \quad\text{and}\quad
 \mathbb W^\vee=\mathscr D_{\mathrm{SW}}\mathbb W.
\]
We shall compute $\mathbb W^\vee$ using the cube \eqref{eq:Moore-external}.
\begin{lemma}\label{lem:Moore-cube}
For $i$ in \eqref{eq:Moore-definition}, consider the fiber sequence and duals
\begin{equation}\label{eq:Moore-fiber}
\begin{gathered}
 \mathbb W\xrightarrow{\xi}\mathbb S\simeq\mathbb S^{\wedge n}
    \xrightarrow{i^{\wedge n}}(\mathbb S/p^{r})^{\wedge n},\\
 \mathbb W^\vee=\mathscr{D}_{\mathrm{SW}}\mathbb W,\enspace\text{and}\enspace
 (\mathbb S/p^{r})^\vee=\mathscr{D}_{\mathrm{SW}}(\mathbb S/p^{r})\simeq
    \operatorname{fib}(\mathbb S\xrightarrow{p^r}\mathbb S).
\end{gathered}
\end{equation}

Let $(\mathcal{SH}_{(p)})^k$ be the
$k$-fold Cartesian product of the $\infty$-category $\mathcal{SH}_{(p)}.$ 
Define $(\mathbb E_I)_{I   \subseteq\{1,\ldots,n\}}$ by the composite
\begin{equation}\label{eq:Moore-external}
 (\Delta^1)^n
 \xrightarrow{h}
 (\mathcal{SH}_{(p)})^n
 \xrightarrow{\;\wedge\;}\mathcal{SH}_{(p)} .
\end{equation}
Here $h$ is the $n$-fold Cartesian power of the functor
$\mathbb S\xrightarrow{p^r}\mathbb S.$ 
The cube \eqref{eq:Moore-external} has two properties.
\begin{itemize}
\item[\textup{(1)}] Each $\mathbb E_I$ equals $\mathbb S^{\wedge n}.$
For $I\subseteq I'$ we have the formula
\begin{equation}\label{eq:Moore-edge}
 (\mathbb E_I\to\mathbb E_{I'})
 \simeq\bigwedge_{j=1}^n
 \begin{cases}
   (\mathbb S\xrightarrow{p^r}\mathbb S)&j\in I'\setminus I,\\
   (\mathbb S\xrightarrow{\operatorname{id}}\mathbb S)&j\notin I'\setminus I .
 \end{cases}
\end{equation}
Under $\mathbb S^{\wedge n}\simeq\mathbb S,$ \eqref{eq:Moore-edge} has degree
$p^{r|I'\setminus I|},$ hence $p^r$ on edges with $|I'\setminus I|=1$ and $p^{rn}$
on the diagonal $\mathbb E_\varnothing\to\mathbb E_{\{1,\ldots,n\}}.$
The $n$-fold external smash product of the fiber square
\begin{equation}\label{eq:Moore-square}
\begin{tikzcd}[column sep=2em,row sep=1em]
 \operatorname{fib}(\mathbb S\xrightarrow{p^r}\mathbb S)
   \arrow[r]\arrow[d] & 0\arrow[d]\\
 \mathbb S\arrow[r,"p^r"']&\mathbb S
\end{tikzcd}
\end{equation}
gives the $\Sigma_n$-equivariant map of cubes with target \eqref{eq:Moore-external}
\begin{equation}\label{eq:Moore-compare}
(\wedge)\circ(\operatorname{fib}(p^r)\to0)^{\times n}
 \Longrightarrow
 (\wedge)\circ(\mathbb S\xrightarrow{p^r}\mathbb S)^{\times n} .
\end{equation}

\item[\textup{(2)}] The vertexwise cofibers in \eqref{eq:Moore-compare} form a $\Sigma_n$-equivariant
limit cone over $(\mathbb E_I)_{I\ne\varnothing}.$ The cofiber maps take the form
$\xi^\vee\colon\mathbb S\to \mathbb W^\vee$ at $\varnothing$ and $\operatorname{id}_{\mathbb E_I}$ at $I\ne\varnothing.$
For $1\leq j\leq n,$ we have the formulas
\begin{equation}\label{eq:Moore-cube}
\begin{aligned}
 \mathbb W^\vee&\simeq\operatorname*{holim}_{\varnothing\ne
   I   \subseteq\{1,\ldots,n\}} \mathbb E_I,\\
 p_j&\colon \mathbb W^\vee\to\mathbb E_{\{j\}}\simeq\mathbb S,\enspace\text{and}\enspace
 p_j\circ\xi^\vee\simeq p^r\operatorname{id}_{\mathbb S}.
\end{aligned}
\end{equation}
Evaluation $p_j$ at $\{j\}$ satisfies $p_{\sigma(j)}\circ\sigma\simeq p_j$ for $\sigma\in\Sigma_n.$
\end{itemize}
\end{lemma}
\begin{proof}
In \eqref{eq:Moore-external}, let $I$ index the entries equal to $1.$
\begin{itemize}
\item[\textup{(1)}] By functoriality of $\wedge,$ we obtain \eqref{eq:Moore-edge} with $p^r$ in positions
$j\in I'\setminus I$ and $\operatorname{id}_{\mathbb S}$ elsewhere.
Permuting the $n$ copies of \eqref{eq:Moore-square} preserves the canonical nullhomotopies
of $\operatorname{fib}(p^r)\to\mathbb S\xrightarrow{p^r}\mathbb S,$ proving $\Sigma_n$-equivariance of \eqref{eq:Moore-compare}.

\item[\textup{(2)}] For $I\ne\varnothing,$ the zero spectrum in every position $j\in I$
gives the map $0\to\mathbb E_I$ in \eqref{eq:Moore-compare}. At $\varnothing,$ we obtain
$(\mathscr D_{\mathrm{SW}}i)^{\wedge n}\simeq\mathscr D_{\mathrm{SW}}(i^{\wedge n})$
with cofiber map $\xi^\vee$ by \eqref{eq:Moore-definition} and finite duality.
By \cite[Proposition~2.11 and (2.12)--(2.13)]{MNN}, we obtain the limit in \eqref{eq:Moore-cube}.
Naturality tells us that  $$p_j\circ\xi^\vee\simeq(\mathbb E_\varnothing\to\mathbb E_{\{j\}})$$
in \eqref{eq:Moore-edge}, and permuting coordinates gives $p_{\sigma(j)}\circ\sigma\simeq p_j$ for every $\sigma\in\Sigma_n.$
\qedhere
\end{itemize}
\end{proof}

\pagebreak[3]
The next two exact sequences explain why the lifts in \eqref{eq:lifts} involve $\exp G_0$ and $\exp G_1$.\par\nobreak

\begin{lemma}\label{lem:orbit-exact}
Take $n$ and $e$ as in \eqref{eq:parameters}.
\begin{itemize}
\item[\textup{(1)}] Taking $\Sigma_n$-homotopy orbits gives the equivalences
\begin{equation}\label{eq:orbit-layers}
\begin{gathered}
 \bigl(\Sigma^n \mathbb B_{\mathrm{Lie}}\wedge \mathbbm{t}\wedge((\mathbb S/p^{r})^\vee)^{\wedge n}\bigr)_{h\Sigma_n}
    \simeq\Sigma^{-1}\mathcal L_n
        \big(\Sigma((\mathbb S/p^{r})\wedge\mathrm{Th}(g))\big)\\
 \text{and}\quad \bigl(\Sigma^n \mathbb B_{\mathrm{Lie}}\wedge \mathbbm{t}\wedge(\mathbb S/p^{r})^{\wedge n}\bigr)_{h\Sigma_n}
    \simeq\Sigma^{-1}\mathcal L_n
        \big(\Sigma^2((\mathbb S/p^{r})\wedge\mathrm{Th}(g))\big).
\end{gathered}
\end{equation}
In both equivalences of \eqref{eq:orbit-layers}, the inclusion
$\mathbb A_{n^2}^{\wedge n}\to \mathbbm{t}$
induces isomorphisms on $\pi_{e-1}$ and $\pi_e.$

\item[\textup{(2)}] For $G_0$ and $G_1$ in \eqref{eq:groups}, we have the isomorphisms
\begin{equation}\label{eq:orbit-groups}
\begin{aligned}
 G_0&\cong\pi_{e-1}\big((\Sigma^n \mathbb B_{\mathrm{Lie}}\wedge \mathbbm{t}\wedge((\mathbb S/p^{r})^\vee)^{\wedge n})_{h\Sigma_n}\big)\\
 \text{and}\quad G_1&\cong\pi_e\big((\Sigma^n \mathbb B_{\mathrm{Lie}}\wedge \mathbbm{t}\wedge (\mathbb S/p^{r})^{\wedge n})_{h\Sigma_n}\big).
\end{aligned}
\end{equation}
From the maps $\xi^\vee\colon\mathbb S\to \mathbb W^\vee$ and $\xi\colon \mathbb W\to\mathbb S$
associated with \eqref{eq:Moore-fiber}, we obtain the exact sequences
\begin{equation}\label{eq:two-sequences}
\begin{gathered}
 \pi_e\bigl((\Sigma^n \mathbb B_{\mathrm{Lie}}\wedge \mathbbm{t})_{h\Sigma_n}\bigr)
    \xrightarrow{\xi^\vee_*}
    \pi_e\bigl((\Sigma^n \mathbb B_{\mathrm{Lie}}\wedge \mathbbm{t}\wedge \mathbb W^\vee)_{h\Sigma_n}\bigr)\to G_0,\\
\pi_e\bigl((\Sigma^n \mathbb B_{\mathrm{Lie}}\wedge \mathbbm{t}\wedge \mathbb W)_{h\Sigma_n}\bigr)
    \xrightarrow{\xi_*}
    \pi_e\bigl((\Sigma^n \mathbb B_{\mathrm{Lie}}\wedge \mathbbm{t})_{h\Sigma_n}\bigr)\to G_1 .
\end{gathered}
\end{equation}
The maps $\operatorname{id}_{\Sigma^n \mathbb B_{\mathrm{Lie}}\wedge \mathbbm{t}}\wedge\xi^\vee$ and $\operatorname{id}_{\Sigma^n \mathbb B_{\mathrm{Lie}}\wedge \mathbbm{t}}\wedge\xi$
induce the homomorphisms $\xi^\vee_*$ and $\xi_*,$ respectively.
\end{itemize}
\end{lemma}
\begin{proof}
We use the conventions of Subsection~\ref{sec:dictionary} \cite{AC,HTT} for actions and homotopy orbits.
For this proof only, let
\[
 \mathbb M=\mathbb S/p^r\quad\text{and}\quad
 \mathbb E=\Sigma^n\mathbb B_{\mathrm{Lie}}\wedge\mathbbm{t}.
\]
\begin{itemize}
\item[\textup{(1)}] With $\Sigma_n$ permuting the copies of $\Sigma^{-1}\mathbb S,$ we obtain the equivalence
$(\Sigma^{-1}\mathbb S)^{\wedge n}\simeq S^{-\rho_n}.$
Thus $\mathbb M^\vee\simeq\Sigma^{-1}\mathbb M$ gives the equivalence
$$(\mathbb M^\vee)^{\wedge n}\simeq S^{-\rho_n}\wedge\mathbb M^{\wedge n}.$$
Since $\Sigma^n \mathbb B_{\mathrm{Lie}}\simeq\Sigma^{-1}\partial_n\mathrm{id}\wedge S^{2\rho_n},$ we obtain
\eqref{eq:orbit-layers} by definition of $\mathcal L_n.$

The bottom cells of $\operatorname{cofib}(\mathbb A_{n^2}^{\wedge n}\to \mathbbm{t})$ lie in dimension $(2p-2)n^2.$
By \eqref{eq:B-wedge}, we find bottom cells of dimensions $0$ and $n$ after smashing $\Sigma^n \mathbb B_{\mathrm{Lie}}$
with $(\mathbb M^\vee)^{\wedge n}$ and $\mathbb M^{\wedge n},$ respectively.
The functor $(-)_{h\Sigma_n}$ preserves cofibers and connectivity.
Since $h<n$ in \eqref{eq:parameters}, we have $k<(n^2-n)/2$ and $e+1<(2p-2)n^2,$ as required.

\item[\textup{(2)}] By \textup{(1)} and \eqref{eq:groups}, we obtain the isomorphisms
\eqref{eq:orbit-groups} on taking $\pi_{e-1}$ and $\pi_e$ in \eqref{eq:orbit-layers}.
Apply $(\mathbb E\wedge(-))_{h\Sigma_n}$ to the dual sequence
$(\mathbb M^\vee)^{\wedge n}\to\mathbb S\xrightarrow{\xi^\vee}\mathbb W^\vee$
and to \eqref{eq:Moore-fiber}. We obtain the exact sequences \eqref{eq:two-sequences}.
The dual sequence gives the boundary $\pi_e((\mathbb E\wedge \mathbb W^\vee)_{h\Sigma_n})\to G_0,$
and $\operatorname{id}_{\mathbb E}\wedge i^{\wedge n}$ induces the homomorphism $\pi_e(\mathbb E_{h\Sigma_n})\to G_1.$
Since $(\exp G_i)G_i=0,$ we obtain by exactness that 
$$
\begin{aligned}[b]
 (\exp G_0)\pi_e((\mathbb E\wedge \mathbb W^\vee)_{h\Sigma_n})
 &\subseteq\operatorname{im}\xi^\vee_*\\
 \text{and}\quad (\exp G_1)\pi_e(\mathbb E_{h\Sigma_n})
 &\subseteq\operatorname{im}\xi_*.
\end{aligned}\eqno\hbox{\qedhere}
$$
\end{itemize}
\end{proof}

Given $x$ as in Proposition~\ref{lem:classes}, we shall solve the equations \eqref{eq:lifts} in the proof of
Proposition~\ref{prop:transfer}, first $\xi^\vee_* z=(\exp G_0)x$ and then $\xi_*\widetilde z=(\exp G_1)z$.

\subsection{The \texorpdfstring{$\mathrm{BP}$}{BP}-Hurewicz map and the Lie representation}
\label{sec:detect}

In proving Proposition~\ref{prop:functional}, we will use the coordinates \eqref{de:coordinates} on $P$
and
$$\phi\in\operatorname{End}_{\mathbb Z_{(p)}[\mathcal G]}(B_*)\quad\text{with}\quad \operatorname{tr}\phi\in\mathbb Z_{(p)}^\times.$$

\subsubsection{The image of the \texorpdfstring{$\mathrm{BP}$}{BP}-Hurewicz map
\texorpdfstring{\mbox{$\pi_e(\Sigma^n \mathbb B_{\mathrm{Lie}}\wedge \mathbbm{t})\to \mathrm{BP}_e(\Sigma^n \mathbb B_{\mathrm{Lie}}\wedge \mathbbm{t})$}}{π\_e(Σ\string^n \unichar{120121}\_Lie ∧ \unichar{120165}) → BP\_e(Σ\string^n \unichar{120121}\_Lie ∧ \unichar{120165})}}

Degree $(2p-2)w$ has weight $w.$ For the universal $p$-typical formal group law $F,$ write
$\log_F\mathbf x=\sum_{j\geq0}\ell_j\mathbf x^{p^j}.$
Distinguish $\mathbf v$ of Proposition~\ref{lem:Th-homology} from the Hazewinkel
generators $\mathbf v_j$ of $$\mathrm{BP}_*=\mathbb Z_{(p)}[\mathbf v_1,\mathbf v_2,\ldots].$$
Both $\mathbf v_j$ and $\mathbf t_j$ in $$\mathrm{BP}_*\mathrm{BP}=\mathrm{BP}_*[\mathbf t_1,\mathbf t_2,\ldots]$$
have weight $w_j=(p^j-1)/(p-1)$
\cite[Theorems~4.1.18--4.1.19, (A2.2.1) and Theorem~A2.2.3]{Ravenel}.
With $\ell_0=\mathbf t_0=1,$ the Hazewinkel recursion and the right unit
$\eta_r\colon \mathrm{BP}_*\to \mathrm{BP}_*\mathrm{BP}$ give the identities over $\mathbb Q$ for $j>0$
\begin{equation}\label{de:units}
 p\ell_j=\sum_{0\leq i<j}\ell_i\mathbf v_{j-i}^{p^i}\quad\text{and}\quad
 \eta_{r} \ell_j=\sum_{0\leq i\leq j}\ell_i\mathbf t_{j-i}^{p^i}.
\end{equation}
In particular, we have $\eta_r\mathbf v_1=\mathbf v_1+p\mathbf t_1.$
The strict isomorphism $\eta_r F\to F$ has expansion
$\mathbf x+_F\mathbf t_1\mathbf x^p+_F\mathbf t_2\mathbf x^{p^2}+_F\cdots.$

By Lemma~\ref{lem:James-cofiber} and $\mathbb A_1\simeq\mathbb S,$
we find one cell of $\mathrm{Th}(g)$ in each dimension $(2p-2)j,$ $j\geq0.$
Parity gives free successive quotients $\Sigma^{(2p-2)j}\mathrm{BP}_*,$ so the cellular
filtration of $\mathrm{BP}_*\mathrm{Th}(g)$ splits noncanonically over $\mathrm{BP}_*.$
On the associated graded, concatenation in $J(S^{2p-2})$ before localization sends the product of
the cellular generators for lengths $i$ and $j$ to the generator for $i+j.$
Thus any lift $\mathbf a$ of a generator of $H_{2p-2}(\mathrm{Th}(g);\mathbb Z_{(p)})$
generates the polynomial algebra $\mathrm{BP}_*\mathrm{Th}(g)=\mathrm{BP}_*[\mathbf a].$
By degree and the counit axiom, we have
$\psi\mathbf a=1\otimes\mathbf a+\alpha\mathbf t_1\otimes1.$
If $p\mid\alpha,$ then we would find that $(\mathrm{BP}\to H(\mathbb Z/p))_*(\mathbf a)$ is primitive
by naturality, contrary to \eqref{eq:Th-operation}. Hence we have $\alpha\in\mathbb Z_{(p)}^\times.$
Rescaling $\mathbf a$ by $\alpha^{-1}$ gives the coaction
\begin{equation}\label{de:coaction}
 \psi \mathbf a=1\otimes \mathbf a+\mathbf t_1\otimes1 .
\end{equation}
With $\mathbf a$ normalized by \eqref{de:coaction}, we choose the generator $\mathbf v$ in Proposition~\ref{lem:Th-homology} to be
\[
 \mathbf v=(\mathrm{BP}\longrightarrow H\mathbb Z_{(p)})_*(\mathbf a).
\]
By the K\"unneth formula, we have $\mathrm{BP}_*(\mathbbm{t})=\mathrm{BP}_*[\mathbf a_1,\ldots,\mathbf a_n]$
with $$\mathbf a_i=1^{\otimes(i-1)}\otimes\mathbf a\otimes1^{\otimes(n-i)}.$$
Setting $\mathbf v_j=0$ for $j>0$ gives the maps
\begin{equation}\label{de:ordinary}
\begin{aligned}
 \mathrm{BP}_*(\mathbbm{t})&\to
   \mathbb Z_{(p)}\otimes_{\mathrm{BP}_*}\mathrm{BP}_*(\mathbbm{t})\xrightarrow{\cong}H_*(\mathbbm{t};\mathbb Z_{(p)}),\\
 \mathbf a_i&\mapsto 1\otimes\mathbf a_i
   \mapsto 1^{\otimes(i-1)}\otimes\mathbf v\otimes1^{\otimes(n-i)} .
\end{aligned}
\end{equation}
In $\mathrm{BP}_*(\mathbbm{t})$ use the coordinates
\begin{equation}\label{de:variables}
 \mathbf b_i=\mathbf a_i-\mathbf a_n,\quad
   \mathbf z=\mathbf v_1+p\mathbf a_n,\quad\text{and}\quad \mathbf z_i=\mathbf z+p\mathbf b_i.
\end{equation}
Here we have $\mathbf b_n=0.$ Subscripts on
$\mathbb Z_{(p)}[\mathbf b]=\mathbb Z_{(p)}[\mathbf b_1,\ldots,\mathbf b_{n-1}]$
denote weights.

\pagebreak[3]
Polynomial coordinates on $P$ will let us extract the coefficient of $\mathbf z^{h_0}$ in \eqref{eq:lambda}.\par\nobreak

\begin{lemma}\label{lem:coordinates}
The Hurewicz map
\[
 \pi_e(\Sigma^n \mathbb B_{\mathrm{Lie}}\wedge \mathbbm{t})\to \mathrm{BP}_e(\Sigma^n \mathbb B_{\mathrm{Lie}}\wedge \mathbbm{t})
\]
induces a $\mathbb Z_{(p)}[\Sigma_n]$-isomorphism
\begin{equation}\label{de:coordinates}
    P\cong B_*\otimes \mathbb Z_{(p)}[\mathbf b,\mathbf z]_k .
\end{equation}
In \eqref{de:ordinary}, we have $\mathbf b_i\mapsto1\otimes(\mathbf a_i-\mathbf a_n)$
and $\mathbf z\mapsto1\otimes p\mathbf a_n.$
\end{lemma}
\begin{proof}
In $\mathrm{BP}_*\mathrm{BP}\otimes_{\mathrm{BP}_*}\mathrm{BP}_*(\mathbbm{t}),$
let $\mathbf a'=1\otimes\mathbf a_n$ be the source coordinate.
By \eqref{de:coaction}, the target coordinate is
\[
 \psi(\mathbf a_n)=\mathbf t_1\otimes 1+1\otimes\mathbf a_n=\mathbf t_1+\mathbf a'.
\]
Thus $\mathrm M\in\mathrm{BP}_*[\mathbf b,\mathbf a_n]$ is primitive if and only if
\[
 \mathrm M((\mathbf v_j)_{j\geq1},\mathbf b,\mathbf t_1+\mathbf a')
  =\mathrm M((\eta_{r}\mathbf v_j)_{j\geq1},\mathbf b,\mathbf a').
\]
Translation $\mathbf a_i\mapsto\mathbf a_i+\mathbf t_1$ fixes $\mathbf b_i,$ and
$$\mathbf v_1+p(\mathbf t_1+\mathbf a')=\eta_r\mathbf v_1+p\mathbf a'.$$
Thus $\mathbf b_i$ and $\mathbf z$ are primitive. Over $\mathbb Q$ take
$\mathbf a'=0$ and $\mathbf t_1=\mathbf a_n.$
By \eqref{de:units}, we can solve $\eta_r\mathbf v_j=0$ successively for
$j>1$ since $\eta_r\mathbf v_j-p\mathbf t_j\in \mathrm{BP}_*[\mathbf t_1,\ldots,\mathbf t_{j-1}].$
Thus every primitive satisfies $\mathrm M=\mathrm M((\mathbf z,0,\ldots),\mathbf b,0)$ over $\mathbb Z_{(p)}.$

Using \eqref{eq:Th-attaching} on each $\mathbb S^{\wedge(i-1)}\wedge\mathbb A_2\wedge\mathbb S^{\wedge(n-i)}$ in $\mathbbm{t},$
we obtain the exact sequence
\[
 \pi_{2p-2}(\operatorname{sk}_{2p-2}(\mathbbm{t}))\to
 H_{2p-2}(\mathbbm{t};\mathbb Z_{(p)})\to\pi_{2p-3}\mathbb S .
\]
Since each $\mathbf a_i$ uses $\mathbf a$ from \eqref{de:coaction}, we can compare
$1\otimes\mathbf a_i$ with the cellular generator in \eqref{eq:Th-attaching}
using a common unit $u\in\mathbb Z_{(p)}^\times.$ We obtain the boundary map
\[
 H_{2p-2}(\mathbbm{t};\mathbb Z_{(p)})\to\pi_{2p-3}\mathbb S,\quad
 1\otimes\mathbf a_i\mapsto u\alpha_1 .
\]
In the basis $(1\otimes\mathbf a_i),$ the images of $\mathbf b_i$ for $i<n$ and of $\mathbf z$
in \eqref{de:ordinary} have determinant $p.$ Since $u\alpha_1-u\alpha_1=p u\alpha_1=0$ and $u\alpha_1$ has order $p,$
we obtain a basis of $\ker(H_{2p-2}(\mathbbm{t};\mathbb Z_{(p)})\to\pi_{2p-3}\mathbb S).$
Hence \eqref{de:ordinary} is injective on primitives of weight one.
Lifts to $\pi_{2p-2}(\mathbbm{t})$ realize $\mathbf b_i$ and $\mathbf z$ in $\mathrm{BP}_{2p-2}(\mathbbm{t}),$
and products realize all of $\mathbb Z_{(p)}[\mathbf b,\mathbf z].$

By \eqref{eq:B-wedge}, we have the isomorphism $$\mathrm{BP}_*(\mathbb B_{\mathrm{Lie}}\wedge \mathbbm{t})\cong B_*\otimes \mathrm{BP}_*(\mathbbm{t}).$$
Since $e=n+(2p-2)k,$ we obtain all primitives
in $\mathrm{BP}_e(\Sigma^n \mathbb B_{\mathrm{Lie}}\wedge \mathbbm{t})$ as Hurewicz images. Rational injectivity and torsion-freeness of $\mathrm{BP}_e(\Sigma^n \mathbb B_{\mathrm{Lie}}\wedge \mathbbm{t})$
\mbox{give the equality}
\[
  \ker\bigl(\pi_e(\Sigma^n \mathbb B_{\mathrm{Lie}}\wedge \mathbbm{t})\to \mathrm{BP}_e(\Sigma^n \mathbb B_{\mathrm{Lie}}\wedge \mathbbm{t})\bigr)
  =\operatorname{tors}\bigl(\pi_e(\Sigma^n \mathbb B_{\mathrm{Lie}}\wedge \mathbbm{t})\bigr),
\]
proving \eqref{de:coordinates}.
\end{proof}

\subsubsection{A
\texorpdfstring{$\mathcal G$}{\unichar{119970}}-equivariant endomorphism of
\texorpdfstring{$B_*$}{B\_*} with invertible trace}

For the spectral Lie operad, we have $\pi_0(S^{\rho_n-1}\wedge\partial_n\mathrm{id})\cong\mathfrak l(n),$
the multilinear part of the free Lie algebra on $n$ letters over
$\mathbb Z_{(p)}$ \cite[Definition~4.20 and Corollary~4.26]{AB}.
Since $S^{\rho_n-1}$ has orientation character $\mathrm{sgn},$ we obtain the isomorphisms
$$B_*\cong\widetilde H^{n-3}(|\Pi_n|;\mathbb Z_{(p)})\cong\mathfrak l(n)\otimes\mathrm{sgn}$$
for the poset $\Pi_n$ of proper nontrivial partitions \cite[Section~1.16]{AD}.
We take $|\Pi_n|$ and the fixed point decompositions below before localization.
Since
$$p\mid\operatorname{tr}(\operatorname{id}_{B_*})=(n-1)!$$
by \eqref{eq:parameters},
we restrict $B_*$ to $\mathcal G.$

Use augmented simplicial cochains $C_*=\widetilde C^{-*}(|\Pi_n|;\mathbb Z_{(p)}),$
including the empty flag, and put $\overline C_*=C_*/pC_*.$
For $H'\leq\mathcal G,$ let
$$\overline C_*(H')=\overline C_*^{H'}/\sum_{F<H'}\operatorname{im}\mathrm{tr}^{H'}_F$$
be the Brauer quotient, using the transfers
$\mathrm{tr}^{H'}_F\colon\overline C_*^F\to\overline C_*^{H'},$
$\mathbf x\mapsto\sum_{\sigma F\in H'/F}\sigma\mathbf x.$

\pagebreak[3]
To construct $\phi$, we first lift endomorphisms of $H_*(\overline C_*(\mathcal G))$ to $\mathcal G$-equivariant chain maps over $\mathbb Z/p$.\par\nobreak

\begin{lemma}\label{de:brauer-quotients}
The Brauer quotients of $\overline C_*$ have the following properties.
\begin{itemize}
\item[\textup{(1)}] For $H'\leq\mathcal G$ of rank $t,$ we have
$H_j(\overline C_*(H'))\ne0$ if and only if $j=3-t-n/p^t.$
\item[\textup{(2)}] Passage from $\overline C_*$ to $\overline C_*(\mathcal G)$
on $\mathcal G$-equivariant chain maps induces the surjection
\[
 H_0(\operatorname{End}_{\mathbb Z/p}(\overline C_*)^{\mathcal G})
 \twoheadrightarrow\operatorname{End}_{\mathbb Z/p}H_*(\overline C_*(\mathcal G)).
\]
In degree $-1$ we have $H_{-1}(\operatorname{End}_{\mathbb Z/p}(\overline C_*)^{\mathcal G})=0.$
\end{itemize}
\end{lemma}
\begin{proof}\leavevmode
\begin{itemize}
\item[\textup{(1)}] In this part take $N=\sum_{F<H'}\operatorname{im}\mathrm{tr}^{H'}_F.$
The orbit sums $\sum_{\mathbf y\in H'\mathbf x}\mathbf y$ of cochains $\mathbf x$ dual to flags
form a basis of $\overline C_*^{H'}.$ For $|H'\mathbf x|>1,$ we have
$$\sum_{\mathbf y\in H'\mathbf x}\mathbf y=\mathrm{tr}^{H'}_{\operatorname{Stab}_{H'}(\mathbf x)}(\mathbf x)\in N.$$
At fixed flags $\mathrm{tr}^{H'}_F$ multiplies coefficients by $[H':F]\equiv0\pmod{p}.$
Each invariant flag is fixed vertexwise by order preservation. Restriction kills
nontrivial orbit sums and sends the remaining basis
elements to the dual basis on $|\Pi_n|^{H'}.$ Hence restriction has kernel $N$ and
$$\overline C_*(H')=\overline C_*^{H'}/N
\cong\widetilde C^{-*}(|\Pi_n|^{H'};\mathbb Z/p).$$ 
Since $H'$ acts freely on $\{1,\ldots,n\}$ with $n/p^t$ orbits, we obtain a homotopy equivalence
$$|\Pi_n|^{H'}\simeq\bigvee S^{n/p^t+t-3}$$ with at least one summand
by \cite[Corollary~6.8(1)]{AB}.

\item[\textup{(2)}] The $\mathcal G$-equivariant endomorphisms of $\overline C_*$
commute with $\mathrm{tr}^{H'}_F.$ By \textup{(1)} and Miller's criterion
\cite[Remark~3.2 and Proposition~3.3]{Miller} for bounded complexes of permutation modules,
we obtain a $\mathcal G$-equivariant chain homotopy equivalence of
$\operatorname{End}_{\mathbb Z/p}(\overline C_*)$ with
$H_0(\operatorname{End}_{\mathbb Z/p}(\overline C_*))$ in degree zero.
Orbit sums of matrix units indexed by flag pairs give bases of invariants over
$\mathbb Z_{(p)}$ and $\mathbb Z/p.$ Only $\mathcal G$-fixed pairs survive in
$\operatorname{End}_{\mathbb Z/p}(\overline C_*)(\mathcal G),$ giving the isomorphisms
\begin{equation}\label{de:Brauer}
\begin{aligned}
 \operatorname{End}_{\mathbb Z_{(p)}}(C_*)^{\mathcal G}\otimes_{\mathbb Z_{(p)}}\mathbb Z/p
 &\cong\operatorname{End}_{\mathbb Z/p}(\overline C_*)^{\mathcal G}\\
 \text{and}\quad \operatorname{End}_{\mathbb Z/p}(\overline C_*)(\mathcal G)
 &\cong\operatorname{End}_{\mathbb Z/p}(\overline C_*(\mathcal G)).
\end{aligned}
\end{equation}
Apply $(-)^{\mathcal G}$ and $(-)(\mathcal G)$ to the $\mathcal G$-equivariant chain homotopy equivalence of $\operatorname{End}_{\mathbb Z/p}(\overline C_*)$ with $H_0(\operatorname{End}_{\mathbb Z/p}(\overline C_*)).$
Since $(-)^{\mathcal G}\to(-)(\mathcal G)$ is surjective in degree zero, we obtain
the surjection on $H_0$ and vanishing of $H_{-1}$ in \textup{(2)}.
Here \eqref{de:Brauer}, \textup{(1)}, and splitting over $\mathbb Z/p$ give the isomorphism
$$H_0\operatorname{End}_{\mathbb Z/p}(\overline C_*(\mathcal G))\cong
\operatorname{End}_{\mathbb Z/p}H_*(\overline C_*(\mathcal G)).$$ \qedhere
\end{itemize}
\end{proof}

\pagebreak[3]
We need $\operatorname{tr}\phi$ to be a unit so that $\lambda_0(P^{\Sigma_n})=\mathbb Z_{(p)}$.\par\nobreak

\begin{proposition}\label{de:trace}
There exists $\phi\in\operatorname{End}_{\mathbb Z_{(p)}[\mathcal G]}(B_*)$
with $\operatorname{tr}\phi\in \mathbb Z_{(p)}^\times.$
\end{proposition}
\begin{proof}
By the orbit-sum bases for \eqref{de:Brauer}, we obtain finite freeness of
$\operatorname{End}_{\mathbb Z_{(p)}}(C_*)^{\mathcal G}$ in each degree.
By reduction modulo $p$ and Lemma~\ref{de:brauer-quotients}\textup{(2)}, we find that
$p$ acts surjectively on $H_{-1}(\operatorname{End}_{\mathbb Z_{(p)}}(C_*)^{\mathcal G}),$
which vanishes by Nakayama's lemma. By \eqref{de:Brauer}, we have
$\operatorname{End}_{\mathbb Z_{(p)}}(C_*)^{\mathcal G}/p
\cong\operatorname{End}_{\mathbb Z/p}(\overline C_*)^{\mathcal G}.$
Thus we obtain the first surjection below from the long exact homology sequence for
multiplication by $p$ on $\operatorname{End}_{\mathbb Z_{(p)}}(C_*)^{\mathcal G}$
and the second from Lemma~\ref{de:brauer-quotients}\textup{(2)}.
\begin{equation}\label{de:trace-lifts}
\begin{aligned}
 H_0(\operatorname{End}_{\mathbb Z_{(p)}}(C_*)^{\mathcal G})
 &\to H_0(\operatorname{End}_{\mathbb Z/p}(\overline C_*)^{\mathcal G})\to\operatorname{End}_{\mathbb Z/p} H_*(\overline C_*(\mathcal G)).
\end{aligned}
\end{equation}
Since the Tits building satisfies $\widetilde H^{s-2}(|\Pi_n|^{\mathcal G};\mathbb Z/p)\ne0,$
we can lift a rank-one projection on $H_*(\overline C_*(\mathcal G))$
via \eqref{de:trace-lifts} to a $\mathcal G$-equivariant chain map $C_*\to C_*$
inducing $\phi$ on $H_{3-n}(C_*)\cong B_*.$
The diagonal entries of the lift agree on $\mathcal G$-orbits of flags.
Thus its alternating trace modulo $p$ equals that of the induced map on
$\overline C_*(\mathcal G),$ where only fixed flags remain.
Comparing the alternating traces of $\phi$ on $H_{3-n}(C_*)$ and of the rank-one projection on
$H_{2-s}(\overline C_*(\mathcal G)),$ we obtain the congruence
$(-1)^{3-n}\operatorname{tr}\phi\equiv(-1)^{2-s}\pmod{p\mathbb Z_{(p)}}.$
\end{proof}

\subsection{The functional \texorpdfstring{$\lambda_0$}{λ₀}
and the transfer on chains}
\label{sec:functional}

For $\phi$ in Proposition~\ref{de:trace}, we shall construct $\gamma\in P^{\Sigma_n}$
and $\lambda_0\colon P\to\mathbb Z_{(p)}$ with $\lambda_0(\gamma)=\operatorname{tr}\phi,$
and then bound $\lambda_0(\Lambda)$ using $Q$ and the cobar complex \eqref{de:cobar}.

\subsubsection{Construction of \texorpdfstring{$\gamma$}{γ}
and \texorpdfstring{$\lambda_0$}{λ₀}}

\begin{notation}[Coefficient extraction]\label{not:coet}
For a commutative ring $R$ and a word or monomial $w,$ we use the $R$-linear map
\[
 \mathrm{coet}(w)\colon\bigoplus_u R u\to R,\quad
 \sum_u c_u u\mapsto c_w .
\]
Here $u$ runs over distinct words or monomials, and $c_w=0$ if $w$ is absent.
For series we specify the expansion. For example, we have
$\mathrm{coet}(\mathbf z^2)(5+3\mathbf z^2)=3,$
$\mathrm{coet}(\mathbf z)(5+3\mathbf z^2)=0,$
$\mathrm{coet}(xy)(xy-yx)=1,$ and $\mathrm{coet}(yx)(xy-yx)=-1.$
\end{notation}

For $\sigma\in\Sigma_n,$ let $\varepsilon_\sigma$ extract the coefficient of
$\sigma(1)\cdots\sigma(n)$ on $\mathfrak l(n)$ in the free associative algebra over $\mathbb Z_{(p)}.$
Define the differences and path polynomials
\[
 \mathbf y_{ij}=\mathbf b_i-\mathbf b_j\quad\text{and}\quad
 \mathscr{P}_\sigma(\mathbf y)=
  \frac{\prod_{i<j}\mathbf y_{ij}}{\prod_{j<n}\mathbf y_{\sigma(j),\sigma(j+1)}}.
\]
Since the pairs $\{\sigma(j),\sigma(j+1)\}$ are distinct, we can cancel
$\mathbf y_{\sigma(j),\sigma(j+1)}$ up to sign, leaving $\deg\mathscr P_\sigma=\binom n2-(n-1)=\ell.$
We use $(-)^\vee$ for the $\mathbb Z_{(p)}$-linear dual.

\pagebreak[3]
The construction of $\gamma$ in \eqref{eq:gamma-invariant} starts with a $\Sigma_n$-equivariant map defined by the path polynomials.\par\nobreak

\begin{lemma}\label{de:paths:1}
The rule $\varepsilon_\sigma\otimes1\mapsto\mathscr P_\sigma(\mathbf y)$ defines a
$\mathbb Z_{(p)}[\Sigma_n]$-map $\iota\colon B_*^\vee\to\mathbb Z_{(p)}[\mathbf b]_\ell.$
\end{lemma}
\begin{proof}
Antisymmetry and the Jacobi identity give generators $$[\ldots[[1,w_1],w_2],\ldots,w_{n-1}]$$
of $\mathfrak l(n)$ as $w=w_1\cdots w_{n-1}$ permutes $2,\ldots,n.$
Expansion gives the dual basis $\varepsilon_{1w}$ and the identity
\[
 \varepsilon_{A'1B'}=(-1)^{|A'|}
   \sum_{w\in\operatorname{Sh}(\operatorname{rev}(A'),B')}\varepsilon_{1w}.
\]
To obtain $A'1B',$ insert the letters of $A'$ on the left in reverse order
with sign $-1$ per letter and those of $B'$ on the right with sign $+1.$
Thus $\operatorname{Sh}(\operatorname{rev}(A'),B')$ interleaves $\operatorname{rev}(A')$
and $B'$ in order. Since $\mathbf y_{ji}=-\mathbf y_{ij},$ we obtain the same sign
$(-1)^{|A'|}$ on reversing $A'1.$ At each vertex with outgoing edges $a\to b$ and $a\to c$, use the identity
\begin{equation}\label{de:branch}
 \frac{1}{\mathbf y_{ab}\mathbf y_{ac}}
 =\frac{1}{\mathbf y_{ab}\mathbf y_{bc}}+\frac{1}{\mathbf y_{ac}\mathbf y_{cb}}.
\end{equation}
Iterating \eqref{de:branch} merges $1\operatorname{rev}(A')$ and $1B'$ into paths $1w.$
Multiplying by $\prod_{i<j}\mathbf y_{ij}$ gives the identity
$$\mathscr P_{A'1B'}=(-1)^{|A'|}\sum_{w\in\operatorname{Sh}(\operatorname{rev}(A'),B')}\mathscr P_{1w},$$
so $\iota$ is well defined. Since $\prod_{i<j}\mathbf y_{ij}$ alternates,
we have $\tau\mathscr P_\sigma=\mathrm{sgn}(\tau)\mathscr P_{\tau\sigma}$ as required by
$B_*^\vee\cong\mathfrak l(n)^\vee\otimes\mathrm{sgn}.$
\end{proof}

To split $\iota,$ expand $\mathscr P_\sigma(\mathbf y)/\prod_{i<j}\mathbf y_{ij}$
using \cite[Definition~1, p.~5]{Draxl} with automorphism $\mathrm{id}_{\mathbb Q}$
and the recursion in \cite[Definition~3.15, p.~113]{Melczer}.

\begin{notation}\label{qgjs}
For a commutative ring $R,$ let $R((\mathbf u_j))$ denote the ring of formal Laurent series.
For $d\in\mathbb Z,$ the coefficient map
$\mathrm{coet}(\mathbf u_j^d)\colon R((\mathbf u_j))\to R$ sends
$\sum_{m\geq m_0}c_m\mathbf u_j^m$ to $c_d,$ with $c_d=0$ for $d<m_0.$
Form Laurent series fields over $\mathbb Q$ in the order $\mathbf u_n,\ldots,\mathbf u_2.$
For $\ell_n=\prod_{j=2}^n\mathbf u_j^{-1},$ reverse the order for coefficient extraction
\[
 \begin{aligned}
 \mathrm{coet}(\ell_n)&\colon
 \mathbb Q((\mathbf u_n))\cdots((\mathbf u_2))\to\mathbb Q,\\
 \mathrm{coet}(\ell_n)&=
 \mathrm{coet}(\mathbf u_n^{-1})\circ\cdots\circ
 \mathrm{coet}(\mathbf u_2^{-1}).
 \end{aligned}
\]
On the subring $\mathbb Z_{(p)}((\mathbf u_n))\cdots((\mathbf u_2)),$
the map $\mathrm{coet}(\ell_n)$ takes values in $\mathbb Z_{(p)}.$

\smallskip
\noindent\textbf{Example.} In $\mathbb Q((\mathbf u_3))((\mathbf u_2)),$
the geometric series in $\mathbf u_2/\mathbf u_3$ gives the expansion
\[
 \frac{1}{\mathbf u_2(\mathbf u_3-\mathbf u_2)}
 =\sum_{m\geq0}\mathbf u_3^{-m-1}\mathbf u_2^{m-1}
 =\frac{1}{\mathbf u_2\mathbf u_3}+\frac{1}{\mathbf u_3^2}
   +\frac{\mathbf u_2}{\mathbf u_3^3}+\cdots .
\]
The $\mathbf u_2$-exponents are bounded below by $-1,$ whereas the $\mathbf u_3$-exponents
are unbounded below. The term $m=0$ gives the coefficients
\[
 \begin{aligned}[b]
 \mathrm{coet}(\mathbf u_2^{-1})
 \left(\frac{1}{\mathbf u_2(\mathbf u_3-\mathbf u_2)}\right)
 &=\mathbf u_3^{-1}\\
 \text{and}\quad \mathrm{coet}(\mathbf u_3^{-1})(\mathbf u_3^{-1})&=1 .
 \end{aligned}
 \qedhere
\]
\end{notation}

Varying the coordinates with $\sigma(1)=1,$ we distinguish the fractions $\mathscr P_\sigma/\prod_{i<j}\mathbf y_{ij}$ modulo derivatives.

\begin{lemma}\label{de:paths:2}
In this lemma and in the proof of Lemma~\ref{de:paths}, we use the notation
\[
 W=\mathbb Q[\mathbf b,(\mathbf y_{ij})^{-1}:i<j].
\]
Let $S\subseteq W$ be the $\mathbb Q$-linear span of the fractions
\[
 \prod_{j<n}(\mathbf y_{\sigma(j),\sigma(j+1)})^{-1}
 \qquad(\sigma\in\Sigma_n,\ \sigma(1)=1).
\]
We have the $\Sigma_n$-invariant decomposition
$$W=\left(\sum_{i=1}^{n-1}\partial W/\partial\mathbf b_i\right)\oplus S.$$
For each such $\sigma,$ take $\mathbf u_j=\mathbf b_1-\mathbf b_{\sigma(j)},$ whence we have $\mathbf u_1=0.$
In $\mathbb Q((\mathbf u_n))\cdots((\mathbf u_2)),$ the coefficient of
$\ell_n=\prod_{j=2}^n\mathbf u_j^{-1}$ vanishes on $\sum_{i<n}\partial W/\partial\mathbf b_i.$
Use the order $\mathbf u_2,\ldots,\mathbf u_n$ of Notations~\ref{not:coet} and~\ref{qgjs}.
\end{lemma}
\begin{proof}
By \cite[Proposition~7]{BV}, we can complement $\sum_{i<n}\partial W/\partial\mathbf b_i$
by the span of simple fractions, products of reciprocals of $n-1$ independent
differences $\mathbf y_{ij}$ for $i<j.$ The chain rule gives $\Sigma_n$-invariance of
$\sum_{i<n}\partial W/\partial\mathbf b_i,$ while $\mathbf y_{ji}=-\mathbf y_{ij}$
ensures invariance of the span of simple fractions.
Independence of the $\mathbf y_{ij}$ means that the edges $\{i,j\}$ form a spanning tree.
Root the tree at $1.$ For children $b$ and $c$ of $a,$ \eqref{de:branch} moves the subtree at $c$
under $b$ or the subtree at $b$ under $c.$ Each move increases the sum of depths,
bounded by $n(n-1)/2.$ Thus we reach paths $1\to\sigma(2)\to\cdots\to\sigma(n),$
which themselves give spanning trees. Hence the complement equals $S.$

\rightskip=0pt plus 2em\relax For $i<j,$ expand $$1/\mathbf y_{\sigma(i),\sigma(j)}=1/(\mathbf u_j-\mathbf u_i)$$
in powers of $\mathbf u_i/\mathbf u_j.$ Thus all $\mathbf y_{ij}^{-1}$ and all simple fractions
belong to $\mathbb Z_{(p)}((\mathbf u_n))\cdots((\mathbf u_2)).$
For $j\geq2,$ we have $$\mathrm{coet}(\mathbf u_j^{-1})\circ(\partial/\partial\mathbf u_j)=0$$
since $\partial/\partial\mathbf u_j$ kills the constant term.
By the chain rule, we obtain
\hfil\break $\mathrm{coet}(\ell_n)(\partial\mathrm M/\partial\mathbf b_i)=0$
for $\mathrm M\in W$ and $i<n.$
\end{proof}

We use $\mathrm{coet}(\ell_n)$ in each coordinate system of Lemma~\ref{de:paths:2} to split $\iota$.

\begin{lemma}\label{de:paths}
The map $\iota\colon B_*^\vee=\mathfrak l(n)^\vee\otimes\mathrm{sgn}\to\mathbb Z_{(p)}[\mathbf b]_\ell$
of Lemma~\ref{de:paths:1} is a split injection over $\mathbb Z_{(p)}[\Sigma_n].$
\end{lemma}
\begin{proof}
\raggedbottom
For $\mathrm M\in\mathbb Z_{(p)}[\mathbf b]_\ell$ and $\sigma(1)=1,$ use
$\mathbf u_j$ of Lemma~\ref{de:paths:2} and define
$$a_n(\sigma)=\mathrm{coet}(\ell_n)(\mathrm M/\prod_{i<j}\mathbf y_{ij}).$$
Since $\mathbf b_i=\mathbf u_{\sigma^{-1}(n)}-\mathbf u_{\sigma^{-1}(i)},$
we have $a_n(\sigma)\in\mathbb Z_{(p)}.$
For $\mathrm M=\mathscr P_\sigma(\mathbf y),$ successive extraction in
$\mathbf u_2,\ldots,\mathbf u_n$ from $\prod_{j=2}^n(\mathbf u_j-\mathbf u_{j-1})^{-1}$
gives the value $a_n(\sigma)=1$ (Notation~\ref{qgjs}).
For $\mathrm M=\mathscr P_\tau(\mathbf y)$ with $\tau(1)=1$ and $\tau\ne\sigma,$
take $j=\min\{i:\tau(i)\ne\sigma(i)\}.$ Then we have $\tau^{-1}(\sigma(j))>j,$
so no neighbor of $\sigma(j)$ in $\tau$ lies in $\{\sigma(1),\ldots,\sigma(j-1)\}.$
Thus $\mathscr P_\tau/\prod_{i<j}\mathbf y_{ij}$ has no negative powers of $\mathbf u_j,$
so we have $a_n(\sigma)=0.$ Recovering the coefficients of $\varepsilon_\sigma\otimes1$
now gives the projection
\begin{equation}\label{de:path-project}
  \mathbb Z_{(p)}[\mathbf b]_\ell\to\operatorname{im}\iota,\quad
  \mathrm M\mapsto\sum_{\substack{\sigma\in \Sigma_n\\ \sigma(1)=1}}
 a_n(\sigma)\mathscr{P}_\sigma(\mathbf y).
\end{equation}
By Lemmas~\ref{de:paths:1} and~\ref{de:paths:2}, we see that division by
$\prod_{i<j}\mathbf y_{ij}$ intertwines \eqref{de:path-project} over $\mathbb Q$
with the projection $W\to S$ of \cite[Proposition~7]{BV}.
For $\tau\in\Sigma_n,$ the signs from division and multiplication by $\prod_{i<j}\mathbf y_{ij}$ cancel since $\mathrm{sgn}(\tau)^2=1,$ giving
$\Sigma_n$-equivariance of \eqref{de:path-project} over $\mathbb Z_{(p)}.$
\end{proof}

For $\mathbf z_i=\mathbf z+p\mathbf b_i$ and $\mathbf b_n=0$ in \eqref{de:variables},
use the derivation of weight $h-1=k-\ell$
\begin{equation}\label{de:derivative}
 \mathcal D \colon \mathbb Z_{(p)}[\mathbf b]\to
   \mathbb Z_{(p)}[\mathbf b,\mathbf z],
 \quad
 \mathbf b_i\mapsto\frac{(\mathbf z_i)^h-(\mathbf z_n)^h}{ph}.
\end{equation}
Since $\mathrm{val}_p(v)\leq v-1$ for $1\leq v\leq h,$ we obtain the coefficient
$$\frac{p^{v-1}}{h}\binom hv=\frac{p^{v-1}}v\binom{h-1}{v-1}\in\mathbb Z_{(p)}$$
of $\mathbf z^{h-v}\mathbf b_i^v$ in $\mathcal D(\mathbf b_i)$ for $i<n.$
Each $\sigma\in\Sigma_n$ sends $\mathbf z_i$ to $\mathbf z_{\sigma(i)}$ and
$\mathbf b_i$ to $\mathbf b_{\sigma(i)}-\mathbf b_{\sigma(n)},$
so $\mathcal D$ is equivariant. Since $p^2\mid n,$ we have $\ell\equiv1\pmod{p}.$
By \eqref{de:coordinates}, we have the natural isomorphism
\[
 P\cong\operatorname{Hom}_{\mathbb Z_{(p)}}\bigl(B_*^\vee,\mathbb Z_{(p)}[\mathbf b,\mathbf z]_k\bigr).
\]
Since $\ell\in\mathbb Z_{(p)}^\times,$ we may define $\gamma\in P$ under this isomorphism by
\begin{equation*}
 \gamma:=\ell^{-1}\mathcal D\circ\iota.
 \tag{\theequation a}\label{eq:gamma-invariant}
\end{equation*}
The $\Sigma_n$-equivariance of $\mathcal D$ and $\iota$ shows that $\gamma\in P^{\Sigma_n}.$
From the term $\mathbf z^{h_0}\mathbf b_i$ in \eqref{de:derivative} we obtain the identity
$$\mathrm{coet}(\mathbf z^{h_0})(\mathcal D(\mathrm M))
=\sum_{i<n}\mathbf b_i\,\partial\mathrm M/\partial\mathbf b_i=\ell\mathrm M$$
in degree $\ell.$ Thus we have $\mathrm{coet}(\mathbf z^{h_0})(\gamma)=\iota.$

By Lemma~\ref{de:paths}, we can choose a $\Sigma_n$-equivariant projection
$\operatorname{pr}\colon\mathbb Z_{(p)}[\mathbf b]_\ell\to B_*^\vee$
with $\operatorname{pr}\circ\iota=\operatorname{id}_{B_*^\vee}.$
Define $\lambda\colon B_*\otimes\mathbb Z_{(p)}[\mathbf b]_\ell\to\mathbb Z_{(p)}$
and $\lambda_0\colon P\to\mathbb Z_{(p)}$ by the formulas
\begin{equation}\label{eq:lambda}
 \lambda(b\otimes \mathrm M)=\operatorname{pr}(\mathrm M)(\phi b)\quad\text{and}\quad
 \lambda_0(y)=\lambda\bigl(\mathrm{coet}(\mathbf z^{h_0})(y)\bigr)
\end{equation}
for $b\in B_*,$ $\mathrm M\in\mathbb Z_{(p)}[\mathbf b]_\ell,$ and $y\in P.$
Here $\mathrm{coet}(\mathbf z^{h_0})$ takes values in $B_*\otimes\mathbb Z_{(p)}[\mathbf b]_\ell$
(Notation~\ref{not:coet}). Since $\sigma(\mathbf z)=\mathbf z+p\mathbf b_{\sigma(n)},$
we cannot assume $\Sigma_n$-equivariance of $\mathrm{coet}(\mathbf z^{h_0}).$
We need only $\mathcal G$-invariance of $\lambda.$ For $\sigma\in\mathcal G,$
we deduce from Proposition~\ref{de:trace} that $$\lambda(\sigma b\otimes\sigma\mathrm M)
=\operatorname{pr}(\mathrm M)(\sigma^{-1}\phi\sigma b)=\lambda(b\otimes\mathrm M).$$
Since $\operatorname{pr}\circ\iota=\operatorname{id},$ we contract with $\phi$ in
\eqref{eq:lambda} to obtain the equality
$$\lambda_0(\gamma)=\operatorname{tr}\phi\in\mathbb Z_{(p)}^\times.$$

\subsubsection{The norm \texorpdfstring{$N_{\mathcal G}$}{N\_\unichar{119970}}
and the cobar differential}

Since $\lambda_0(\gamma)\in\mathbb Z_{(p)}^\times,$ we have $\lambda_0(P^{\Sigma_n})=\mathbb Z_{(p)}.$
To bound $\lambda_0(\Lambda),$ we will isolate weight $k$ using $\Psi$ in Lemma~\ref{de:weights}\textup{(2)}
and compute \eqref{eq:transfer-image} on chains.
Recall from \eqref{eq:transfer-spectra} that $\mathbbm{t}=\mathrm{Th}(g)^{\wedge n}$.
For $\mathbb E=\mathbbm{t}$ or $\mathrm{Th}(g),$ use the unnormalized cobar complex
\begin{equation}\label{de:cobar}
 C^L(\mathbb E)_w=\pi_{(2p-2)w}(\mathrm{BP}^{\wedge(L+1)}\wedge\mathbb E)
 \quad\text{for } L,w\geq0.
\end{equation}
Inserting the unit $\mathbb S\to \mathrm{BP}$ defines the differential
\begin{equation}\label{de:delta}
\begin{aligned}
 \delta&\colon C^L(\mathbb E)_w\to C^{L+1}(\mathbb E)_w,\\
 \delta&=\sum_{i=0}^{L+1}(-1)^i\pi_{(2p-2)w}
 \big(\operatorname{id}_{\mathrm{BP}^{\wedge i}}
  \wedge(\mathbb S\to \mathrm{BP})
  \wedge\operatorname{id}_{\mathrm{BP}^{\wedge(L+1-i)}\wedge\mathbb E}\big).
\end{aligned}
\end{equation}

For $F\in\{\mathcal G,\Sigma_n\},$ degreewise coinvariants compute $(-)_{hF}$ on bounded-below
complexes of $\mathbb Z_{(p)}[F]$-projectives. Here $\mathrm{tr}_F$ of Subsection~\ref{sec:transfer} acts by the norm
\begin{equation}\label{de:norm}
    [x]\mapsto N_Fx=\sum_{\sigma\in F}\sigma x .
\end{equation}
Apply $(-)_{hF}$ to the unit $\mathbb E\to\operatorname{Map}(\Sigma^\infty_+F,\mathbb E)$
of the adjunction between the forgetful functor and coinduction.
Under the equivalence $\operatorname{Map}(\Sigma^\infty_+F,\mathbb E)\simeq\Sigma^\infty_+F\wedge\mathbb E,$
the group $F$ acts by left translation on the index set $F$ alone.
By Shapiro's isomorphisms, we obtain $\operatorname{id}_{\mathbb E}$ for the norm
on $\Sigma^\infty_+F\wedge\mathbb E$ \cite[p.~232, proof of Lemma~I.3.8(i)]{NS}.
Naturality gives \eqref{de:norm} since the unit sends $x$ to
$\sum_{\sigma\in F}\sigma\otimes\sigma^{-1}x.$

Return to the formal group law $F$ in \eqref{de:units}. For $u\in\mathbb Z_{(p)}^\times,$
the stable Adams operation $\Psi^u \colon \mathrm{BP}\to \mathrm{BP}$ acts by $u^m$ on $\pi_{2m}\mathrm{BP}$
\cite[Definition~2 and Lemma~3]{GW}. Since $\Psi^u$ fixes $1\in\pi_0 \mathrm{BP},$
we can choose a path in $\Omega^\infty\operatorname{Map}(\mathbb S,\mathrm{BP})$
from the composite $\mathbb S\to\mathrm{BP}\xrightarrow{\Psi^u}\mathrm{BP}$
to the unit $\mathbb S\to\mathrm{BP}.$
Here $[u]_F$ denotes multiplication by $u.$ The inverse of the change of orientation
$[u]_F(\mathbf x)/u$ is the strict isomorphism \cite[Proposition~2.1]{Araki}
\begin{equation}\label{de:strict}
 [u^{-1}]_F(u\mathbf x) \colon F(u\mathbf x,u\mathbf y)/u\to F .
\end{equation}
The law $F(u\mathbf x,u\mathbf y)/u$ has logarithm $\log_F(u\mathbf x)/u.$
By \eqref{de:units}, we obtain
$$\eta_r\mathbf v_j\mapsto u^{p^j-1}\mathbf v_j$$
on evaluating $\mathbf t_i$ at the strict isomorphism \eqref{de:strict}.

Use normalized bar chains $(C_*(Q;\mathbb Z_{(p)}),\partial_Q)$ with augmentation
$\varepsilon$ sending vertices to $1.$ In degree zero we have
$\delta\mathrm M=1\otimes\mathrm M-\psi\mathrm M$ by \eqref{de:delta}.
From the primitive calculation in Lemma~\ref{lem:coordinates} and \eqref{de:coordinates},
we obtain $\Lambda\subseteq P=\ker(1\otimes\delta)$ in $B_*\otimes C^0(\mathbbm{t})_k.$
For $y\in\Lambda,$ seek $$x_j\in(C_j(Q;\mathbb Z_{(p)})\otimes B_*\otimes C^j(\mathbbm{t})_k)_{\mathcal G}$$
satisfying the equations for $0\leq j\leq D$
\begin{equation}\label{de:chains}
 \partial_Qx_{j+1}=(-1)^{j+1}\delta x_j,\quad
 x_{D+1}=0,\quad\text{and}\quad N_{\mathcal G}\varepsilon x_0=p^\rho y.
\end{equation}
\enlargethispage{21pt}
Write $\operatorname{Map}_{E_1}$ and $\operatorname{Map}_*$ for the derived
spaces of unital $E_1$-maps and pointed maps, respectively, and
$\operatorname{Map}$ for the spectrum in \eqref{eq:function-spectrum}.
In Sections~\ref{sec:transfer-filtration}--\ref{sec:homotopy-groups}, we use
$BGL_1(\mathbb S)=((\mathcal{SH}_{(p)})^\simeq)_{\mathbb S}$ without further localization.

\pagebreak[3]
To isolate weight $k$ in \eqref{de:chains}, we construct $\Psi$ with $\Psi_*=\mathrm q^w\operatorname{id}$ on $\pi_{(2p-2)w}$.\par\nobreak

\begin{lemma}\label{de:weights}
In \textup{(1)} and its proof we take spheres, loop spaces, and James constructions before localization.
\begin{itemize}
\item[\textup{(1)}] The maps
$g\circ\Omega(S^{2p-1}\xrightarrow{\mathrm q}S^{2p-1})$ and $g$
are homotopic through unital $E_1$-maps into $|BGL_1(\mathbb S)|.$
\item[\textup{(2)}] The map $\mathrm{Th}(g)\to\mathrm{Th}(g)$ induced by \textup{(1)}
acts on homology by the formula
\begin{equation}\label{de:Th-kappa}
  H_{(2p-2)w}(\mathrm{Th}(g);\mathbb Z_{(p)})
  \to H_{(2p-2)w}(\mathrm{Th}(g);\mathbb Z_{(p)}),\quad
  \mathbf v^w\mapsto\mathrm q^w\mathbf v^w .
\end{equation}
For $0\leq L\leq N,$ each term in the semicosimplicial diagram
$$[L]\mapsto \mathrm{BP}^{\wedge(L+1)}\wedge \mathbb B_{\mathrm{Lie}}\wedge \mathbbm{t}$$ has homotopy groups free over
$\mathbb Z_{(p)}$ and concentrated in degrees $(2p-2)w.$
There is a $\mathcal G$-equivariant endomorphism $\Psi$ of the diagram
with $\Psi_*=\mathrm q^w\operatorname{id}$ on $\pi_{(2p-2)w}.$
\end{itemize}
\end{lemma}
\begin{proof}\leavevmode
\begin{itemize}
\item[\textup{(1)}] By \eqref{eq:James-stage}, we have the composite on the bottom cell
\begin{equation}\label{de:bottom-g}
 S^{2p-2}\to
 \Omega S^{2p-1}\xrightarrow{g}BGL_1(\mathbb S).
\end{equation}
For $j\geq2,$ delooping grouplike $E_1$-spaces and using the suspension--loop adjunction give the equivalences
\[
\begin{aligned}
\operatorname{Map}_{E_1}(\Omega S^{2j-1},|BGL_1(\mathbb S)|)
 &\simeq\operatorname{Map}_*(S^{2j-1},B|BGL_1(\mathbb S)|)\\
 &\simeq\operatorname{Map}_*(S^{2j-2},|BGL_1(\mathbb S)|).
\end{aligned}
\]
The composite sends each $E_1$-map to its restriction along
$$S^{2j-2}\hookrightarrow J(S^{2j-2})\simeq\Omega S^{2j-1},$$ adjoint to $\operatorname{id}_{S^{2j-1}}.$
For $j=p,$ restricting $g\circ\Omega(S^{2p-1}\xrightarrow{\mathrm q}S^{2p-1})$ to $S^{2p-2}$
gives $\mathrm q$ times the class of \eqref{de:bottom-g}
in $\pi_{2p-2}BGL_1(\mathbb S)\cong\pi_{2p-3}\mathbb S\cong\mathbb Z/p,$ where $\mathrm q\equiv1\pmod{p}$
by \eqref{eq:costs} and \eqref{eq:first-stem}.

\item[\textup{(2)}] Under the Thom isomorphism, $\mathrm{Th}(g)\to\mathrm{Th}(g)$
from \textup{(1)} sends $\mathbf v$ to $\mathrm q\mathbf v$ in degree $2p-2.$
Multiplicativity and Proposition~\ref{lem:Th-homology} give \eqref{de:Th-kappa}. On the diagram
\begin{equation}\label{de:semi}
 \mathrm{BP}^{\wedge(L+1)}\wedge \mathbb B_{\mathrm{Lie}}\wedge \mathbbm{t}\quad\text{for }0\leq L\leq N,
\end{equation}
take $\Psi=(\Psi^{1+p})^{\wedge(L+1)}\wedge\operatorname{id}_{\mathbb B_{\mathrm{Lie}}}\wedge
(\mathrm{Th}(g)\to\mathrm{Th}(g))^{\wedge n}$ using \textup{(1)}.
For $u=1+p,$ the chosen path from $\mathbb S\to\mathrm{BP}\xrightarrow{\Psi^{1+p}}\mathrm{BP}$
to the unit $\mathbb S\to\mathrm{BP}$ makes $\Psi^{1+p}\colon\mathrm{BP}\to\mathrm{BP}$ a map under $\mathbb S.$
In \eqref{de:semi} the $i$th coface inserts the unit after the first $i$ copies of
$\mathrm{BP}$ and acts trivially on $\mathbb B_{\mathrm{Lie}}\wedge\mathbbm{t}.$
By functoriality for maps under $\mathbb S,$ we obtain an endomorphism $\Psi$ of the
semicosimplicial diagram. Thus $\Psi_*$ commutes with $1\otimes\delta$ on
$B_*\otimes C^\bullet(\mathbbm{t})_w$ in degrees $0\leq L<N$ by \eqref{de:delta}.
On $\mathbbm{t},$ $(\mathrm{Th}(g)\to\mathrm{Th}(g))^{\wedge n}$ commutes with $\mathcal G.$
By \eqref{eq:B-wedge} and the monomial bases of $\mathrm{BP}_*\mathrm{BP}$ and $\mathrm{BP}_*\mathrm{Th}(g),$ we obtain
freeness and concentration in degrees $(2p-2)w.$ The rational K\"unneth formula gives the identity
$\Psi_*=\mathrm q^w\operatorname{id}$ on $\pi_{(2p-2)w}$ by addition of weights,
hence also over $\mathbb Z_{(p)}$ by torsion-freeness. \qedhere
\end{itemize}
\end{proof}

To isolate weight $k,$ we use the following notation for \eqref{de:semi} and a $\mathcal G$-spectrum $\mathbb E$
\begin{equation}\label{de:total-stage}
\begin{aligned}
 \mathbb T_w&=\operatorname{Tot}_{0\leq L\leq N}
    \tau_{\leq(2p-2)w}(\mathrm{BP}^{\wedge(L+1)}\wedge \mathbb B_{\mathrm{Lie}}\wedge \mathbbm{t})\\
 \text{and}\quad \mathcal T(\mathbb E)&=(Q_+\wedge\mathbb E)_{h\mathcal G}.
\end{aligned}
\end{equation}
For the homotopy fibers of the truncation maps in \eqref{de:total-stage}, we use the notation
\begin{equation*}
 \mathbbm{a}_i:=\operatorname{fib}(\mathbb T_i\to\mathbb T_{i-1}).
 \tag{\theequation a}\label{de:stage-fiber}
\end{equation*}

\pagebreak[3]
We use a polynomial in $\Psi$ to annihilate the obstruction to lifting along the top arrow of \eqref{de:lift-transfer}.\par\nobreak

\begin{lemma}\label{de:weight-lift}
Let $\Psi$ be as in Lemma~\ref{de:weights}\textup{(2)}.
\begin{itemize}
\item[\textup{(1)}] On $\mathbbm{a}_w,$ the map $\Psi$ is $\mathcal G$-equivariantly homotopic to $\mathrm q^w\operatorname{id}.$
Moreover, $\prod_{j=1}^M(\Psi-\mathrm{q}^{k-j})$ annihilates
$\pi_{(2p-2)k}\mathcal T(\mathbb T_{k-1}).$
\item[\textup{(2)}] Inserting $L+1$ units $\mathbb S\to \mathrm{BP}$ and truncating as in
\eqref{de:total-stage} yields the coaugmentation $\mathbb B_{\mathrm{Lie}}\wedge \mathbbm{t}\to \mathbb T_k.$ Consider the composite
\begin{equation}\label{de:weight-project}
\begin{aligned}
  \pi_{(2p-2)k}\mathcal T(\mathbb B_{\mathrm{Lie}}\wedge \mathbbm{t})
  &\to\pi_{(2p-2)k}\mathcal T(\mathbb T_k)\\
  &\xrightarrow{\prod_{j=1}^M(\Psi-\mathrm{q}^{k-j})}
  \pi_{(2p-2)k}\mathcal T(\mathbb T_k).
\end{aligned}
\end{equation}
The maps $\mathbbm{a}_k\to \mathbb T_k$ and $Q\to *$ induce the commutative diagram
\begin{equation}\label{de:lift-transfer}
\begin{tikzcd}[column sep=2.4em,row sep=2em]
 \pi_{(2p-2)k}\mathcal T(\mathbbm{a}_k)\arrow[r]\arrow[d] &
 \pi_{(2p-2)k}\mathcal T(\mathbb T_k)\arrow[d]\\
 \pi_{(2p-2)k}((\mathbbm{a}_k)_{h\mathcal G})
   \arrow[r]\arrow[d,"\mathrm{tr}_{\mathcal G}"'] &
 \pi_{(2p-2)k}((\mathbb T_k)_{h\mathcal G})\arrow[d,"\mathrm{tr}_{\mathcal G}"]\\
 \pi_{(2p-2)k}\mathbbm{a}_k\arrow[r,"\cong"] & \pi_{(2p-2)k}\mathbb T_k .
\end{tikzcd}
\end{equation}
For any preimage of $y\in\Lambda$ in
\[
 \pi_e\mathcal T(\Sigma^n \mathbb B_{\mathrm{Lie}}\wedge \mathbbm{t})\cong\pi_{(2p-2)k}\mathcal T(\mathbb B_{\mathrm{Lie}}\wedge \mathbbm{t})
\]
under \eqref{eq:transfer-image}, the image under \eqref{de:weight-project} lifts along
$$\pi_{(2p-2)k}\mathcal T(\mathbbm{a}_k)\to\pi_{(2p-2)k}\mathcal T(\mathbb T_k).$$
All lifts have the same image in $\pi_{(2p-2)k}\mathbbm{a}_k$ via \eqref{de:lift-transfer}.
\end{itemize}
\end{lemma}
\begin{proof}\leavevmode
\begin{itemize}
\item[\textup{(1)}] By Lemma~\ref{de:weights}\textup{(2)} and \eqref{de:cobar},
we obtain $\Sigma^{(2p-2)w}H(B_*\otimes C^L(\mathbbm{t})_w)$ as the fiber of truncation
in degree $L.$ Mapping spaces between Eilenberg--Mac Lane spectra in one
degree are homotopy discrete. Thus we have $\Psi\simeq\mathrm q^w\operatorname{id}$
on the $\mathcal G$-diagram of fibers and on its totalization $\mathbbm{a}_w.$

Each free $\mathcal G$-cell of dimension $j$ in $Q$ gives a wedge summand $\Sigma^j \mathbb T_w$ in the $j$th filtration quotient of
$\mathcal T(\mathbb T_w).$ Thus we find $\pi_i\mathcal T(\mathbb T_w)=0$ for $i>(2p-2)w+D,$
in particular for $i=(2p-2)k$ and $w=k-M-1$ since $D=(2p-2)M.$
Exactness for the fiber $\mathcal T(\mathbbm{a}_w)$ shows that $\Psi-\mathrm q^w$ kills
$$\ker(\pi_{(2p-2)k}\mathcal T(\mathbb T_w)\to\pi_{(2p-2)k}\mathcal T(\mathbb T_{w-1})).$$
By induction from $w=k-M$ to $k-1,$ we see that
$\prod_{j=k-w}^M(\Psi-\mathrm q^{k-j})$ kills $\pi_{(2p-2)k}\mathcal T(\mathbb T_w).$

\item[\textup{(2)}] Naturality of $Q\to *$ and $\mathrm{tr}_{\mathcal G}$ gives \eqref{de:lift-transfer}.
Since
$$\pi_i \mathbb T_{k-1}=0\quad\text{for}\quad i>(2p-2)(k-1),$$
we obtain the isomorphism $\pi_{(2p-2)k}\mathbbm{a}_k\cong\pi_{(2p-2)k}\mathbb T_k.$
Compose \eqref{de:weight-project} with the truncation map
$\pi_{(2p-2)k}\mathcal T(\mathbb T_k)\to\pi_{(2p-2)k}\mathcal T(\mathbb T_{k-1}).$
Since truncation commutes with $\Psi,$ we conclude from \textup{(1)} that this composite vanishes.
Choose any preimage of $y$ under \eqref{eq:transfer-image}. By exactness, we can lift its image under
\eqref{de:weight-project} along the top arrow of \eqref{de:lift-transfer}.
By commutativity and the bottom isomorphism, we see that all lifts of this image agree in
$\pi_{(2p-2)k}\mathbbm{a}_k$ under the collapse $Q\to *$ followed by $\mathrm{tr}_{\mathcal G}.$\qedhere
\end{itemize}
\end{proof}
\pagebreak[3]
To represent the lifts in Lemma~\ref{de:weight-lift}\textup{(2)} by cycles,
we express $\pi_{(2p-2)k}\mathcal T(\mathbbm{a}_k)$ as the zeroth homology of a total complex.
\begin{lemma}\label{de:transfer-chains}
We compute the multiple of $y\in\Lambda$ needed in \eqref{de:chains}.
\begin{itemize}
\enlargethispage{16pt}\item[\textup{(1)}] For $y\in\Lambda,$ apply
\[
  \pi_{(2p-2)k}\mathcal T(\mathbbm{a}_k)
  \longrightarrow\pi_{(2p-2)k}((\mathbbm{a}_k)_{h\mathcal G})
  \xrightarrow{\mathrm{tr}_{\mathcal G}}\pi_{(2p-2)k}\mathbbm{a}_k
\]
in \eqref{de:lift-transfer} to any lift in Lemma~\ref{de:weight-lift}\textup{(2)}.
Projecting to $B_*\otimes C^0(\mathbbm{t})_k$ at $L=0,$ we obtain
$\prod_{j=1}^M(\mathrm q^k-\mathrm q^{k-j})y,$ where
$\sum_{j=1}^M\mathrm{val}_p(\mathrm q^k-\mathrm q^{k-j})=\rho.$
\item[\textup{(2)}] There is an isomorphism
\[
  \pi_{(2p-2)k}\mathcal T(\mathbbm{a}_k)
  \cong H_0\!\left(\operatorname{Tot}
 \big(C_j(Q;\mathbb Z_{(p)})\otimes B_*\otimes C^L(\mathbbm{t})_k\big)_{\mathcal G}\right).
\]
A term of bar degree $j$ and cobar degree $L$ has total degree $j-L,$
where $0\leq j\leq D$ and $0\leq L\leq N.$
\end{itemize}
\end{lemma}
\begin{proof}\leavevmode
\begin{itemize}
\item[\textup{(1)}] In $\mathbbm{a}_k,$ the term of cobar degree $L$ has total degree $(2p-2)k-L.$
At $L=0,$ \eqref{de:delta} gives the isomorphism
\[
  \pi_{(2p-2)k}\mathbbm{a}_k
  \cong\ker\big(1\otimes\delta\colon
 B_*\otimes C^0(\mathbbm{t})_k\to B_*\otimes C^1(\mathbbm{t})_k\big).
\]
At $L=0$ in \eqref{de:semi}, the coaugmentation for \eqref{de:weight-project}
inserts the unit of $\mathrm{BP}$ via
$\mathbb B_{\mathrm{Lie}}\wedge\mathbbm{t}\to\mathrm{BP}\wedge\mathbb B_{\mathrm{Lie}}\wedge\mathbbm{t}.$
Since truncation at $(2p-2)k$ preserves $\pi_{(2p-2)k},$
we obtain the $\mathrm{BP}$-Hurewicz map
$$\pi_{(2p-2)k}(\mathbb B_{\mathrm{Lie}}\wedge \mathbbm{t})\to B_*\otimes C^0(\mathbbm{t})_k.$$ By naturality of
$\mathrm{tr}_{\mathcal G}$ in \eqref{de:lift-transfer} and Lemma~\ref{de:weights}\textup{(2)},
we obtain $$\prod_{j=1}^M(\mathrm q^k-\mathrm q^{k-j})y$$ in \eqref{de:coordinates}.
Since $\mathrm q\in\mathbb Z_{(p)}^\times,$ we have
$\mathrm{val}_p(\mathrm q^k-\mathrm q^{k-j})=\mathrm{val}_p(\mathrm q^j-1)$ as in \eqref{eq:costs}.

\item[\textup{(2)}] By \eqref{de:total-stage}, we obtain $\Sigma^{-(2p-2)k}\mathbbm{a}_k$
by totalizing $[L]\mapsto H(B_*\otimes C^L(\mathbbm{t})_k)$ in $H\mathbb Z_{(p)}$-modules.
On $[0],\ldots,[N]$ with increasing injections, resolve the constant
$\mathbb Z_{(p)}$-diagram by $C_*(\Delta^L;\mathbb Z_{(p)})$ with trivial $\mathcal G$-action.
Degree $i$ is free on the representable $[L]\mapsto\{[i]\hookrightarrow[L]\}.$
Take the $\operatorname{Hom}$ complex from $[L]\mapsto C_*(\Delta^L;\mathbb Z_{(p)})$ to
$[L]\mapsto B_*\otimes C^L(\mathbbm{t})_k$ in this category of $\mathbb Z_{(p)}$-module diagrams.
It inherits the $\mathcal G$-action on the target. We take coinvariants only after tensoring
with $C_*(Q;\mathbb Z_{(p)}).$ By \eqref{de:delta}, we obtain the differential
$(-1)^{L+1}(1\otimes\delta)$ in degree $-L,$ zero at $L=N.$
Scaling degree $-L$ by $(-1)^{L(L+1)/2}$ removes the sign and fixes degree zero.
All sums are finite. Tensor on the left with $C_*(Q;\mathbb Z_{(p)}),$ free over $\mathbb Z_{(p)}[\mathcal G].$
Since $B_*\otimes C^L(\mathbbm{t})_k$ is free over $\mathbb Z_{(p)},$ we obtain a free
$\mathbb Z_{(p)}[\mathcal G]$-module in each bidegree $(j,L),$ so $(-)_{\mathcal G}$ computes $(-)_{h\mathcal G}.$\qedhere
\end{itemize}
\end{proof}
We solve \eqref{de:chains} by rescaling the components of a cycle
representing a lift from Lemma~\ref{de:weight-lift}\textup{(2)}.
\begin{proposition}\label{de:transfer}
In \eqref{de:coordinates}, each $y\in\Lambda$ admits a solution $(x_j)_{j=0}^D$ of \eqref{de:chains}.
\end{proposition}
\begin{proof}
By Lemma~\ref{de:transfer-chains}\textup{(2)}, we can choose a cycle $(x_j)_{j=0}^D$
in bidegrees $(j,j)$ representing a lift in $\pi_{(2p-2)k}\mathcal T(\mathbbm{a}_k)$
from Lemma~\ref{de:weight-lift}\textup{(2)}.
With $x_{D+1}=0,$ the total differential in bidegree $(j,j+1)$ gives the relation
$\partial_Qx_{j+1}+(-1)^j\delta x_j=0,$ including $\delta x_D=0$ since $N=D+1.$
By naturality, we may apply $\mathrm{tr}_{\mathcal G}$ before the collapse $Q\to *.$
The norm in \eqref{de:norm} followed by the augmentation kills all positive bar degrees
and leaves $N_{\mathcal G}\varepsilon x_0.$
Since $B_*\otimes C^\bullet(\mathbbm{t})_k$ has no coboundaries in degree zero,
we obtain from Lemma~\ref{de:transfer-chains}\textup{(1)} the equality
$$N_{\mathcal G}\varepsilon x_0=\prod_{j=1}^M(\mathrm q^k-\mathrm q^{k-j})y.$$
Dividing each $x_j$ by the unit $p^{-\rho}\prod_{j=1}^M(\mathrm q^k-\mathrm q^{k-j})$
gives the identities \eqref{de:chains}.
\end{proof}

\subsection{The cobar complex and the divided power algebra}
\label{sec:divided}

For $y\in\Lambda,$ take $x_0$ from \eqref{de:chains} and $\chi$ of order $p^a$ from \eqref{dv:chi}.
To prove $p^{z_0}\mid\lambda_0(y),$ we shall use \eqref{dv:pair} to pair
$\varepsilon x_0$ with $\chi\otimes\omega,$ or equivalently
$N_{\mathcal G}\varepsilon x_0$ with $\chi\otimes\omega_n$ by \eqref{dv:omega}.
In Proposition~\ref{dv:extension} we will extend
$1\mapsto p^{a-\rho-z_0}\chi$ from $I_0$ to $(E_b)_{\leq N}.$
With $p^\rho$ from Proposition~\ref{de:transfer}, we obtain $p^{a-\rho-z_0}p^\rho=p^{a-z_0}.$

In Subsections~\ref{sec:divided} and~\ref{sec:transfer-image}--\ref{sec:lifting}
use $\mathbb Z_{(p)}/p^c\mathbb Z_{(p)}\cong\mathbb Z/p^c$
with \eqref{eq:costs}--\eqref{eq:parameters}.
For $j\geq1,$ the binomial theorem gives the valuation
$\mathrm{val}_p(\mathrm q^j-1)=1+\mathrm{val}_p(j)$ except for $p=2$ and even $j,$
when $\mathrm{val}_2(3^2-1)=3$ gives the valuation $2+\mathrm{val}_2(j).$
Legendre's formula $\mathrm{val}_{p}(M!)=M/(p-1)-4z_0$ gives the componentwise bounds
\begin{equation}\label{eq:losses}
 (\rho+4z_0,a-\rho-z_0)\leq
 \begin{cases}
  (5M/2,4D+3)&p=2,\\
  (pM/(p-1),(2+1/(p-2))D+2)&p>2 .
 \end{cases}
\end{equation}
We deduce $$2D\leq a-\rho-z_0\leq4pM+3.$$ Since $z_0\geq14,$ we obtain
$$c<(4p+4)p^{4z_0}<p^{c-a},$$ $c<2a\leq(p-1)h,$ and $h_0+c<p^a.$

\subsubsection{The functional \texorpdfstring{$\chi$}{χ} and composition with
\texorpdfstring{$\mathscr{D}_i$}{\unichar{119967}\_i}}

For $w,i\geq0$ define $\mathscr D_i\colon C^j(\mathrm{Th}(g))_{w+i}\to C^j(\mathrm{Th}(g))_w$
by $$\mathscr D_i\mathrm M=\mathrm{coet}(\mathbf x^i)(\mathrm M(\mathbf a+\mathbf x))$$
(see Notation~\ref{not:coet}), fixing $\mathbf v_j$ and $\mathbf t_j$ in \eqref{de:cobar}.
Since $\mathbf a\mapsto\mathbf a+\mathbf x$ commutes with $\mathbf a\mapsto\mathbf a+\mathbf t_1,$
we have $\mathscr D_i\delta=\delta\mathscr D_i$ by \eqref{de:coaction}.
Define $Z_{\bullet,*}$ in degree $j$ and weight $w$ by the formulas
\begin{equation}\label{dv:dual}
\begin{aligned}
 Z_{j,w}&=\operatorname{Hom}_{\mathbb Z_{(p)}}\big(
    C^j(\mathrm{Th}(g))_w/p^c,\mathbb Q/\mathbb Z_{(p)}\big)\\
 \text{and}\quad \partial&=\operatorname{Hom}_{\mathbb Z_{(p)}}(\delta,\mathbb Q/\mathbb Z_{(p)}) \colon 
   Z_{j+1,w}\to Z_{j,w}.
\end{aligned}
\end{equation}
In \eqref{dv:dual}, $(-)\circ\mathscr D_i$ raises weight by $i.$
Define $\chi\in Z_{0,h_0}$ by the formula
\begin{equation}\label{dv:chi}
 \chi(\mathrm M)=p^{-a}\mathrm{coet}(\mathbf v_1^{h_0})
    \Bigl(\left.\mathrm M\right|_{\mathbf a=0,\;\mathbf v_j=0\;(j>1)}\Bigr)\pmod{\mathbb Z_{(p)}} .
\end{equation}
Since $c>a,$ we see that $\chi$ is well defined.
The equalities $p^a\chi=0$ and $\chi(\mathbf v_1^{h_0})=p^{-a}$
show that $\chi$ has order $p^a.$

\pagebreak[3]
To start the extension in Proposition~\ref{dv:extension}, we show that $\chi\mathscr D_1$ is a boundary.\par\nobreak

\begin{lemma}\label{dv:functional}
We have $\chi \mathscr{D}_1\in\partial Z_{1,h}.$ For $i>0,$ we have $\chi\mathscr D_i(\mathrm M)=0$
for every primitive
$\mathrm M\in\ker\big(\delta \colon C^0(\mathrm{Th}(g))_{h_0+i}\to
 C^1(\mathrm{Th}(g))_{h_0+i}\big)$ with coefficients in $\mathbb Z_{(p)}.$
\end{lemma}
\begin{proof}
View $\mathrm M\in\mathrm{BP}_*[\mathbf a]$ in the last factor via $\mathbf a\mapsto\mathbf a_n.$
For $\delta\mathrm M=0,$ we deduce from the primitive calculation in the proof of
Lemma~\ref{lem:coordinates} that $$\mathrm M=\mathrm M((\mathbf v_1+p\mathbf a,0,\ldots),0).$$
Thus for $i>0$ we obtain the formula
$$\ker\delta=\mathbb Z_{(p)}\{(\mathbf v_1+p\mathbf a)^{h_0+i}\}$$ in weight $h_0+i.$
The $\mathbf v_1^{h_0}\mathbf a^i$-coefficient
$$p^i\binom{h-1+i}{i}=p^i\frac hi\binom{h-1+i}{i-1}$$ has valuation
$\geq i+a-1-\mathrm{val}_p(i)\geq a.$ By \eqref{dv:chi}, we obtain
$\chi\mathscr D_i((\mathbf v_1+p\mathbf a)^{h_0+i})=0.$

For $\mathrm M\in C^0(\mathrm{Th}(g))_h$ with $$\delta\mathrm M\equiv0\pmod{p^c C^1(\mathrm{Th}(g))_h},$$
we take $\mathbf a'=0$ at the source and $\mathbf a=\mathbf t_1$ at the target to obtain the congruence
$$\mathrm M((\mathbf v_j),\mathbf t_1)\equiv\mathrm M((\eta_r\mathbf v_j),0)\pmod{p^c\mathrm{BP}_*\mathrm{BP}}.$$
For $u=1+p^2t$ with $t\in\mathbb Z_{\geq0},$ the linear coefficient
$u\in\mathbb Z_{(p)}^\times$ of $[u]_F$ lets us compute $[u^{-1}]_F$ recursively over $\mathrm{BP}_*.$
Thus \eqref{de:strict} has parameters $\mathbf t_j\in \mathrm{BP}_*$ by representability
\cite[Appendix~A2]{Ravenel}. Specializing $(\mathbf v_j)=(1,0,\ldots)$
preserves the congruence and gives the formula
$$(\eta_r\mathbf v_j)=((1+p^2t)^{p-1},0,\ldots)$$ with
$\eta_r\mathbf v_1=1+p\mathbf t_1$ by \eqref{de:units}.
By homogeneity of weight $h,$ we find that $F_0(t)\in p^c\mathbb Z_{(p)}$ for the polynomial
\begin{equation}\label{dv:finite-difference}
\begin{aligned}
 F_0(\mathbf x)
 &=\mathrm M\left((1,0,\ldots),\frac{(1+p^2\mathbf x)^{p-1}-1}{p}\right)-S.
\end{aligned}
\end{equation}
Here $S$ denotes $(1+p^2\mathbf x)^{(p-1)h} \mathrm M((1,0,\ldots),0).$
By binomial expansion in \eqref{dv:finite-difference}, we have
$F_0\in\mathbb Z_{(p)}[p\mathbf x].$ Terms of degree $\geq c$ in $F_0$ vanish modulo $p^c\mathbb Z_{(p)}[\mathbf x].$
Expand the truncation of $F_0$ through degree $c-1$ as $\sum_{0\leq j<c}b_j\binom{\mathbf x}j.$
Taking finite differences at zero, we find $$b_j\equiv\sum_{t=0}^j(-1)^{j-t}\binom jt F_0(t)
\equiv0\pmod{p^c\mathbb Z_{(p)}}.$$ For $1\leq j<c<p^{c-a},$ we have
$\mathrm{val}_p(j)\leq c-a-1,$ so we obtain
$$\mathrm{coet}(\mathbf x)(F_0)=\sum_{1\leq j<c}(-1)^{j-1}b_j/j\in p^{a+1}\mathbb Z_{(p)}.$$
The linear terms in \eqref{dv:finite-difference} give the identity
\[
 \mathrm{coet}(\mathbf x)(F_0)
 =p(p-1)\mathrm{coet}(\mathbf v_1^{h-1}\mathbf a)(\mathrm M)
   -p^2(p-1)h \mathrm M((1,0,\ldots),0).
\]
Since $p^2h=p^{a+1}$ and $p-1\in\mathbb Z_{(p)}^\times,$ we obtain
$\mathrm{coet}(\mathbf v_1^{h-1}\mathbf a)(\mathrm M)\in p^a\mathbb Z_{(p)}.$
Thus we obtain $\chi\mathscr D_1(\mathrm M)=0$ for every
$$\mathrm M\in\ker(\delta\colon C^0(\mathrm{Th}(g))_h/p^c\to C^1(\mathrm{Th}(g))_h/p^c).$$
Since $\mathbb Q/\mathbb Z_{(p)}$ is injective, we can extend
$\delta\mathrm M\mapsto\chi\mathscr D_1(\mathrm M)$ to $C^1(\mathrm{Th}(g))_h/p^c,$
so we deduce that $\chi\mathscr D_1\in\partial Z_{1,h}$ by \eqref{dv:dual}.
\end{proof}

In the groupoid of pairs $(F,\mathbf a),$ the arrows
$(\eta_r F,\mathbf a')\to(F,\mathbf a)$ are strict isomorphisms with $\mathbf a=\mathbf t_1+\mathbf a'.$
The coordinate rings of the nerve of the opposite groupoid form a cosimplicial ring.
By \eqref{de:units} and \eqref{de:coaction}, we recover $C^\bullet(\mathrm{Th}(g))$ as the unnormalized cochain complex of this cosimplicial ring.
Number vertices from target $(F,\mathbf a)$ to source $(\eta_r F,\mathbf a')$ starting at $0.$
For $\mathrm M\in C^0(\mathrm{Th}(g))_w,$ \eqref{de:delta} gives the difference
\[
 \delta \mathrm M=\mathrm M((\eta_{r}\mathbf v_j)_{j\geq1},\mathbf a')
           -\mathrm M((\mathbf v_j)_{j\geq1},\mathbf t_1+\mathbf a').
\]

To study $\mathscr D_i$ modulo $p^c$ in \eqref{dv:dual}, take a monomial $\mathrm M$ of weight $w$
in the variables $\mathbf v_j$ for $j\geq1$ and the variables $\mathbf t_j$ for $j\geq2$ on each arrow $(\eta_r F,\mathbf a')\to(F,\mathbf a).$
For $b'\in\mathbb Q^\times,$ define $\mu$ on monomials by the formula \[ \mu(b'\mathbf x^i\mathrm M)=(p+1)(w+\mathrm{val}_p(b'))-i. \]
For polynomials, take the minimum of $\mu$ over nonzero terms, with $\mu(0)=\infty.$ By additivity on nonzero monomials and the ultrametric inequality for $\mathrm{val}_p,$ we obtain the bound
$\mu(\mathrm M\mathrm M')\geq\mu(\mathrm M)+\mu(\mathrm M').$

\pagebreak[3]
Translation by $\mathbf x$ will show when $(-)\circ\mathscr D_i$ vanishes on $H_*Z_{\bullet,w}$.\par\nobreak

\begin{lemma}\label{dv:translation}
We compare restriction to $\mathbf a=0$ with translation $\mathbf a\mapsto\mathbf a+\mathbf x.$
\begin{itemize}
\item[\textup{(1)}] Restriction of $C^\bullet(\mathrm{Th}(g))$ to the full subgroupoid
on $(F,0)$ is a weight-preserving cochain homotopy equivalence over $\mathbb Z_{(p)}$
and modulo $p^c.$ Restriction sets $\mathbf a=\mathbf t_1=0$ on every arrow.
\item[\textup{(2)}] For $(\eta_r F,0)\to(F,0)$ write
$$\log_F\mathbf y=\sum_{j\geq0}\ell_j\mathbf y^{p^j}$$ and
$\delta\ell_j=(\eta_r\ell_j-\ell_j)|_{\mathbf t_1=0}.$
Translate $\mathbf a$ by $\mathbf x,$ set $\mathbf a=0,$ and use
$$(F_{\mathbf x},0)\to(F,\mathbf x)$$
with $\mathbf t_1=\mathbf x$
and $\mathbf t_j=0$ for $j>1.$ For $j\geq1$ the logarithms in $\mathbf y$
give the identities
\[
\begin{aligned}
 L_j&=\mathrm{coet}(\mathbf y^{p^j})(\log_{F_{\mathbf x}}\mathbf y)
     =\ell_j+\ell_{j-1}\mathbf x^{p^{j-1}}\\
 \text{and}\quad \delta L_j&=\mathrm{coet}(\mathbf y^{p^j})
    (\log_{(\eta_r F)_{\mathbf x}}\mathbf y)-L_j
    =\delta\ell_j+(\delta\ell_{j-1})\mathbf x^{p^{j-1}} .
\end{aligned}
\]
We have $\mu(pL_j)\geq1,$ $\mu(\delta L_j)\geq1,$ and $\mu(L_j)+p^j\geq1.$
\end{itemize}
\end{lemma}
\begin{proof}
Use the strict isomorphism
\begin{equation}\label{dv:arrow}
 \theta_{(F,\mathbf a)}\colon(F_{\mathbf a},0)\to(F,\mathbf a)
\end{equation}
with
 $\mathbf t_1=\mathbf a$ and $\mathbf t_j=0\;\text{for }j>1.$ Here,  $F_{\mathbf a}$ is the formal group law
$$
F_{\mathbf a}
=\left.\eta_r F\right|_{\mathbf t_1=\mathbf a,\,
\mathbf t_j=0\ (j>1)}.
$$
\begin{itemize}
\item[\textup{(1)}] We have $\delta\mathbf v_1=p\mathbf t_1,$
$\delta\mathbf a=-\mathbf t_1,$ and $\delta(\mathbf v_1+p\mathbf a)=0.$
For $\mathbf a=\mathbf a'=0$ we obtain $\mathbf t_1=0.$
Each $(\eta_r F,\mathbf a')\to(F,\mathbf a)$ determines
$((\eta_r F)_{\mathbf a'},0)\to(F_{\mathbf a},0)$ uniquely in the commutative square
\[
\begin{tikzcd}[row sep=2em,column sep=3em]
 ((\eta_r F)_{\mathbf a'},0)
    \arrow[r]\arrow[d,"{\theta_{(\eta_r F,\mathbf a')}}"'] &
    (F_{\mathbf a},0)\arrow[d,"{\theta_{(F,\mathbf a)}}"]\\
 (\eta_r F,\mathbf a')\arrow[r] & (F,\mathbf a).
\end{tikzcd}
\]
The strict isomorphism $((\eta_r F)_{\mathbf a'},0)\to(F_{\mathbf a},0)$ has $\mathbf t_1$-coordinate
$\mathbf a'+\mathbf t_1-\mathbf a=0.$ Since $\theta_{(F,0)}=\operatorname{id},$ we obtain
the retraction $(F,\mathbf a)\mapsto(F_{\mathbf a},0).$
Insert the natural isomorphism $\theta^{\mathrm{op}}_{(F,\mathbf a)}\colon(F,\mathbf a)\to(F_{\mathbf a},0)$
in the opposite groupoid at successive vertices with alternating signs.
Naturality cancels interior faces, leaving $\operatorname{id}$ and restriction to
$\mathbf a=0$ followed by pullback along $(F,\mathbf a)\mapsto(F_{\mathbf a},0).$ Let $R$ be the endofunctor of the opposite groupoid induced by
$(F,\mathbf a)\mapsto(F_{\mathbf a},0)$ and the commutative
square above. We have the natural isomorphism
$$
 \theta^{\mathrm{op}}\colon\operatorname{id}\xrightarrow{\cong}R
$$
whose component at $(F,\mathbf a)$ is given by the arrow
$$
 \theta^{\mathrm{op}}_{(F,\mathbf a)}
 \colon(F,\mathbf a)\longrightarrow(F_{\mathbf a},0).
$$
For $s\geq1,$ define
$$
 \mathfrak{f}\colon C^s(\mathrm{Th}(g))
 \longrightarrow C^{s-1}(\mathrm{Th}(g))
$$
as follows. For $\mathrm M\in C^s(\mathrm{Th}(g))$
and each $(s-1)$-simplex
$$
 \sigma=\bigl(
 X_0\xrightarrow{\alpha_1}X_1
 \longrightarrow\cdots
 \xrightarrow{\alpha_{s-1}}X_{s-1}
 \bigr)
$$
in the nerve of the opposite groupoid, define
$$
\begin{aligned}
 (\mathfrak{f}\mathrm M)(\sigma)
 =\sum_{i=0}^{s-1}(-1)^i
 \mathrm M\bigl(&\alpha_1,\ldots,\alpha_i,
 \theta^{\mathrm{op}}_{X_i},R(\alpha_{i+1}),\ldots,R(\alpha_{s-1})\bigr).
\end{aligned}
$$
In particular, for $s=1,$ we have
$$
 (\mathfrak{f}\mathrm M)(F,\mathbf a)
 =\mathrm M(\theta^{\mathrm{op}}_{(F,\mathbf a)}).
$$
Take $\mathfrak{f}=0$ on $C^0(\mathrm{Th}(g)).$
By naturality of $\theta^{\mathrm{op}},$ we see that the interior
faces cancel in pairs, yielding the identity
$$
 \delta\mathfrak{f}+\mathfrak{f}\delta
 =R^*-\operatorname{id}.
$$
Here $R^*$ is restriction to the full subgroupoid on $(F,0)$
followed by pullback along $(F,\mathbf a)\mapsto(F_{\mathbf a},0).$
Since composition and inversion preserve weights and
$\mathbf t_1$ and $\mathbf a$ both have weight one,
we find that the substitution
$$
 \mathbf t_1\mapsto\mathbf a\quad\text{and}\quad
 \mathbf t_j\mapsto0\quad\text{for }j>1
$$
in \eqref{dv:arrow} preserves weights. Thus, for every $w$
and $s\geq1,$ we have the inclusion
$$
 \mathfrak{f}\bigl(C^s(\mathrm{Th}(g))_w\bigr)
 \subseteq C^{s-1}(\mathrm{Th}(g))_w.
$$
Both $\delta\mathfrak{f}+\mathfrak{f}\delta
=R^*-\operatorname{id}$ and the above inclusion hold over
$\mathbb Z_{(p)}$ and after reduction modulo $p^c.$

\item[\textup{(2)}] In \eqref{dv:arrow} take $\mathbf a=\mathbf x.$
The series $\mathbf y+_F\mathbf x\mathbf y^p$ gives the identity
$$\log_{F_{\mathbf x}}\mathbf y=\log_F\mathbf y+\log_F(\mathbf x\mathbf y^p).$$
Comparing $\mathbf y^{p^j}$-coefficients for $F$ and $\eta_r F$ yields the formulas for $L_j$ and $\delta L_j.$
By \eqref{de:units}, we have $p^j\ell_j\in \mathrm{BP}_*,$ $\delta\ell_0=\delta\ell_1=0,$
and $\delta\ell_j=\sum_{i=0}^{j-2}\ell_i\mathbf t_{j-i}^{p^i}$ for $j\geq2,$
so $p^{j-2}\delta\ell_j$ has coefficients in $\mathbb Z_{(p)}.$
From the weights preceding \eqref{de:units} and the recursion there, we see that
$\ell_j$ has weight
$$w_j=(p^j-1)/(p-1),$$
with $w_0=0.$ Hence we obtain the bounds
$$\mu(\ell_j)\geq(p+1)(w_j-j)
\quad\text{and}\quad \mu(\delta\ell_j)\geq(p+1)(w_j-j+2).$$
Since $w_j-w_{j-1}=p^{j-1}$ and $\mathbf x^{p^{j-1}}$ lowers $\mu$ by $p^{j-1},$
we obtain $$\mu(L_j)\geq A_j\quad\text{and}\quad \mu(\delta L_j)\geq A_j+2(p+1)$$ for
$A_j=(p+1)(w_{j-1}-j+1)-p^{j-1}.$
We compute $A_1=-1,$ $A_2=-p,$ and $A_{j+1}-A_j=2p^{j-1}-(p+1)>0$ for $j\geq2.$
Hence $A_j\geq-p$ and $A_j+p^j\geq1$ imply the bounds in \textup{(2)}
since $\mu(pL_j)=\mu(L_j)+p+1.$ \qedhere
\end{itemize}
\end{proof}

\pagebreak[3]
The next vanishing result will remove the obstructions to extending the chain map in Proposition~\ref{dv:extension}.\par\nobreak

\begin{lemma}\label{dv:slope}
For $i>(p+1)(w+c-1),$ we have the zero map $$(-)\circ\mathscr D_i\colon H_*Z_{\bullet,w}\xrightarrow{0}H_*Z_{\bullet,w+i}.$$
\end{lemma}
\begin{proof}
By Lemma~\ref{dv:translation}\textup{(1)}, we compute $\mathscr D_i$ on cohomology by
pullback along $(F,\mathbf a)\mapsto(F_{\mathbf a},0),$ substitution $\mathbf a\mapsto\mathbf a+\mathbf x,$
restriction to $\mathbf a=\mathbf t_1=0$, and extraction of the $\mathbf x^i$-coefficient.
Let $a_j$ denote $\mathbf v_j$ of $F_{\mathbf x}$ or $\mathbf t_j$ of
$((\eta_r F)_{\mathbf x},0)\to(F_{\mathbf x},0).$ By \eqref{de:units}, we obtain
$pL_j$ or $\delta L_j,$ respectively, for $a_j+\sum_{0<m<j}L_m(a_{j-m})^{p^m}.$
Since $$\mu(pL_j)\geq1,\quad \mu(\delta L_j)\geq1,\quad\text{and}\quad \mu(L_m)+p^m\geq1$$ by
Lemma~\ref{dv:translation}\textup{(2)}, we deduce $\mu(a_j)\geq1$ by induction.
At each intermediate vertex, the untranslated $\mathbf v_j$ are homogeneous polynomials
over $\mathbb Z_{(p)}$ in the initial $\mathbf v_j$ and earlier $\mathbf t_j.$
Substitution preserves weight and $\mathbf x$-degree without lowering valuations.
Thus we have $\mu(b'\mathbf x^i\mathrm M)\geq0$ for each term in a cochain over $\mathbb Z_{(p)}$ after substitution.
If $\mathrm M$ has weight $w$ and $b'\notin p^c\mathbb Z_{(p)},$ we obtain the bound
$$i\leq(p+1)(w+\mathrm{val}_p(b'))\leq(p+1)(w+c-1).$$
For $i>(p+1)(w+c-1),$ dualize $\mathscr D_i=0$ on cohomology modulo $p^c$
by \eqref{dv:dual} and injectivity of $\mathbb Q/\mathbb Z_{(p)}.$
\end{proof}

\subsubsection{A free resolution of \texorpdfstring{$\Gamma_v$}{Γ\_v} and a filtration of \texorpdfstring{$E_v$}{E\_v}}

In Proposition~\ref{dv:extension} we start at $v=a+4$ and use the extensions of
\eqref{dv:Cv} from the resolutions $T_v$ to the cones $E_v.$ At each step we compose
the map on the preceding filtration stage of $(E_v)_{\leq N}$ with the restriction of
$C_v\cdots C_{v+t_*-1}\colon E_{v+t_*}\to E_v$ to the same stage.
We extend the composite to the next stage and increase $v$ by $t_*.$

\begin{lemma}\label{dv:resolution}
Fix $v>0.$ The divided power algebra $\Gamma=\bigoplus_{i\geq0}\mathbb Z_{(p)}\mathscr D_i$
has unit $\mathscr D_0,$ weight $i$ on $\mathscr D_i,$ and
$\mathscr D_i\mathscr D_j=\binom{i+j}{i}\mathscr D_{i+j}.$
Over $\mathbb Q$ take $\xi_0=\mathscr D_1$ and $\xi_{i+1}=(\xi_i)^p/p.$
\begin{itemize}

\item[\textup{(1)}] The maps $(-)\circ\mathscr D_i \colon Z_{j,w}\to Z_{j,w+i}$
define a graded right $\Gamma$-action on $Z_{\bullet,*}.$
For each $i\geq0,$ we have $\xi_i\in\mathbb Z_{(p)}^\times\mathscr D_{p^i}.$
Define the quotient algebra
\[
 \Gamma_v:=\Gamma/(\xi_i:i\geq v).
\]
The quotient map $\Gamma\to\Gamma_v$ restricts to an isomorphism of $\mathbb Z_{(p)}$-modules
\[
 \bigoplus_{0\leq j<p^v}\mathbb Z_{(p)}\mathscr D_j \xrightarrow{\cong}\Gamma_v.
\]
\item[\textup{(2)}] Form $T_v$ over $\Gamma$ by adjoining exterior generators $e_i$ of degree $1$ and weight $p^i$
and divided power generators $f_i$ of degree $2$ and weight $p^{i+1}$
for $i\geq v.$ Define the graded $\Gamma$-linear derivation $\partial$ by the formulas
\begin{equation}\label{dv:T-diff}
 \partial e_i=\xi_i\quad\text{and}\quad
 \partial f_i^{[j]}=\bigl(pe_{i+1}-(\xi_i)^{p-1}e_i\bigr)f_i^{[j-1]}
    \quad\text{for }j>0.
\end{equation}
The augmentation $\Gamma\to\Gamma_v$ makes $T_v$ a free resolution of $\Gamma_v.$
\end{itemize}
\end{lemma}
\begin{proof}
\leavevmode
\begin{itemize}
\item[\textup{(1)}] Comparing $\mathbf x^i\mathbf y^j$-coefficients in
$\mathrm M((\mathbf a+\mathbf x)+\mathbf y)=\mathrm M(\mathbf a+(\mathbf x+\mathbf y))$
gives the identity $\mathscr D_i\mathscr D_j=\binom{i+j}{i}\mathscr D_{i+j}.$
Since $\mathscr D_i\delta=\delta\mathscr D_i,$ we obtain the right $\Gamma$-action in \eqref{dv:dual}.
By induction using $\mathrm{val}_p((p^{i+1})!)-p\,\mathrm{val}_p((p^i)!)=1,$
we find that $\xi_i\in\mathbb Z_{(p)}^\times\mathscr D_{p^i}.$
Reduce powers by $(\xi_i)^p=p\xi_{i+1}.$ For $j=\sum a_ip^i$ with $0\leq a_i<p,$
we have $$\prod_i(\xi_i)^{a_i}=\frac{j!}{\prod_i((p^i)!)^{a_i}}\mathscr D_j$$
up to a unit. By Legendre's formula, we have
$$\mathrm{val}_p(j!/\prod_i((p^i)!)^{a_i})=0.$$ Also, we have $j\geq p^v$
if and only if $a_i>0$ for some $i\geq v.$
\item[\textup{(2)}] In \eqref{dv:T-diff}, we have $(\partial f_i)^2=0$
and $\partial^2f_i=p\xi_{i+1}-(\xi_i)^p=0,$ so we obtain $\partial^2=0.$
From \textup{(1)} we have the isomorphism $$\Gamma/p\Gamma\cong\bigotimes_{i\geq0}(\mathbb Z/p)[\xi_i]/((\xi_i)^p).$$
For $i\geq v,$ \eqref{dv:T-diff} alternates modulo $p$ between multiplication by
$\xi_i$ and $-(\xi_i)^{p-1},$ with kernels $((\xi_i)^{p-1})$ and $(\xi_i).$
By the K\"unneth formula, we obtain exactness of $T_v/p\to\Gamma_v/p$ after tensoring
over $\mathbb Z/p$ with $\bigotimes_{i<v}(\mathbb Z/p)[\xi_i]/((\xi_i)^p).$
In each weight $T_v$ is bounded and finite free, so the universal coefficient theorem and Nakayama's
lemma give exactness of $T_v\to\Gamma_v$ over $\mathbb Z_{(p)}.$\qedhere
\end{itemize}
\end{proof}

\pagebreak[3]
We filter the cones $E_v$ to bound the number of extension steps in Proposition~\ref{dv:extension}.\par\nobreak

\begin{proposition}
\setlength{\abovedisplayskip}{5pt plus 1pt minus 2pt}
\setlength{\belowdisplayskip}{\abovedisplayskip}
\leavevmode\label{dv:cones}\ignorespaces
For $v>0$ form the cone $E_v=C_{\xi_0}$ of $T_v\xrightarrow{\xi_0}T_v.$
The map $y\mapsto\widehat y$ raises degree and weight by one, with
$\partial\widehat y=\xi_0y-\widehat{\partial y}.$
Take $I_0=\Gamma\{1,\widehat1\}$ with $\partial\widehat1=\xi_0.$
\begin{itemize}
\item[\textup{(1)}] There exists a $\Gamma$-linear chain map $I_0\to Z_{\bullet,*}$
of weight $h_0$ sending $1$ to $\chi.$ In each nonconstant basis monomial
of $T_{v+1},$ choose $i$ maximal with $e_i$ or $f_{i-1}$ present.
Move $e_i$ and $f_{i-1}^{[j]},$ when present, to the left with the graded
sign, leaving $z'.$
Define $H'\colon T_{v+1}\to T_v$ $\Gamma$-linearly by
$$H'(e_i f_{i-1}^{[j]}z')=f_{i-1}^{[j+1]}z'$$ for $j\geq0$ and zero otherwise.
For $\operatorname{incl}\colon T_{v+1}\hookrightarrow T_v,$ define the chain map
\begin{equation}\label{dv:Cv}
 C_v=p\operatorname{incl}-\partial H'-H'\partial \colon T_{v+1}\to T_v.
\end{equation}
The rule $C_v(\widehat y)=\widehat{C_v(y)}$ extends \eqref{dv:Cv}
to a weight-preserving $\Gamma$-linear chain map $C_v \colon E_{v+1}\to E_v$
with $C_v|_{I_0}=p\operatorname{id}_{I_0}.$

\item[\textup{(2)}] Take a basis monomial $y\in E_v$ outside $I_0$ of degree
$r'$ and weight $w,$ ignoring $\Gamma$-coefficients. For $j\geq v,$ write the factors of $y$ as
$e_j^{\varepsilon_j}$ and $f_{j-1}^{[a_j]}$ with $\varepsilon_j\in\{0,1\}$ and $a_v=0.$
For $i=\max\{j:a_j+\varepsilon_j>0\},$ define $\bar w$, $\theta$, and $\sigma$ by the formulas
\begin{equation}\label{dv:weights}
 \begin{aligned}
 \bar w&=\sum_{j\leq i}(a_j+\varepsilon_j)p^j,\quad
 \theta=2a_i+\varepsilon_i+\sum_{j<i}(2a_j+p\varepsilon_j)p^{j-i},\\
 \text{and}\quad \sigma&=\lfloor\theta+1/2\rfloor .
 \end{aligned}
\end{equation}
We have $1\leq\theta\leq r'$ and $1\leq\sigma\leq r'.$ For $y\in T_v$ we have
$r'=\sum_{j\leq i}(2a_j+\varepsilon_j)$ and $w=\bar w.$
Passing from $y$ to $\widehat y$ preserves $\bar w$ and $\theta.$

\item[\textup{(3)}] Assign filtration degree zero to $1$ and $\widehat1$
and the following degree to $y$ in \textup{(2)}
\begin{equation}\label{dv:filtration}
 \begin{cases}
 r'+\lfloor(r'-\sigma)/3\rfloor & p=2,\\
 r'+\lfloor(r'-\sigma)/(2p-4)\rfloor & p>2 .
 \end{cases}
\end{equation}
For $r'\leq N,$ the filtration degree in \eqref{dv:filtration} lies in $[1,(a-\rho-z_0)/t_*].$
For $v\geq a+4,$ let basis monomials $y\in E_{v+t_*}$ and $y_j\in E_v$ of weights $w$ and $w'$
have equal positive filtration degree. If $y_j$ has nonzero coefficient $A_j$ in
$C_v\cdots C_{v+t_*-1}(y),$ then we have $w\geq w'$ and $A_j\in\mathbb Z_{(p)}\mathscr D_{w-w'}.$
If $w$ and $w'$ also satisfy the bound
\begin{equation}\label{dv:loss}
 w-w'>(p+1)(w'+h_0+c-1),
\end{equation}
then we have the zero map $(-)\circ A_j\colon H_*Z_{\bullet,w'+h_0}\xrightarrow{0}H_*Z_{\bullet,w+h_0}.$
\end{itemize}
\end{proposition}
\begin{proof}
\leavevmode
\begin{itemize}
\item[\textup{(1)}] By Lemma~\ref{dv:functional}, we can send $1$ to $\chi$ and
$\widehat1$ to a chain in $Z_{1,h}$ with boundary $\chi\mathscr D_1.$
Replacing $e_i f_{i-1}^{[j]}$ by $f_{i-1}^{[j+1]}$ in $H'$ raises degree by one and
preserves weight $(j+1)p^i,$ even for $H'(e_{v+1})=f_v.$
Since $\partial^2=0,$ we obtain $\partial C_v=C_v\partial$ from \eqref{dv:Cv}. By $\Gamma$-linearity, we have
$$\partial\widehat{C_v(y)}=\xi_0 C_v(y)-\widehat{C_v(\partial y)}=C_v(\partial\widehat y).$$
Since $H'(1)=\partial1=0,$ we have $C_v|_{I_0}=p\operatorname{id}_{I_0}.$
\item[\textup{(2)}] For $y\in T_v,$ we obtain $r'$ and $w$ by adding the degrees and weights
of $e_j^{\varepsilon_j}f_{j-1}^{[a_j]}$ in Lemma~\ref{dv:resolution}\textup{(2)}.
The map $y\mapsto\widehat y$ increases $r'$ and $w$ by one and fixes $a_j$ and $\varepsilon_j.$
For $j<i,$ we have $p^{j-i}\leq p^{j+1-i}\leq1,$ so we obtain the bounds
$$1\leq2a_i+\varepsilon_i\leq\theta\leq\sum_{j\leq i}(2a_j+\varepsilon_j)\leq r'.$$
Therefore we have $1\leq\lfloor\theta+1/2\rfloor=\sigma\leq r'.$

\item[\textup{(3)}] For $r'\leq D+1,$ use $0\leq r'-\sigma\leq D$ in
\eqref{dv:filtration} and \eqref{eq:costs}.
By \textup{(1)}, we find that $A_j$ has weight $w-w'\geq0,$ so we have
$A_j\in\mathbb Z_{(p)}\mathscr D_{w-w'}.$
Under \eqref{dv:loss}, apply Lemma~\ref{dv:slope} with $i=w-w'$ in weight $w'+h_0.$\qedhere
\end{itemize}
\end{proof}

\section{A lower bound for \texorpdfstring{$\exp G_0\cdot\exp G_1$}%
 {exp G₀ · exp G₁}}
\label{sec:exponent-bound}

Except where otherwise specified, we work $p$-locally in this section.

For $p$ and $r$ as in Theorem~\ref{thm:main} and each integer $z_0\geq14$,
we choose $n$ and $e$ as in \eqref{eq:parameters}. We prove the lower bound
$\exp G_0\cdot\exp G_1\geq p^{2r+z_0}$ by comparing the values of the
functional $\lambda_0$ in \eqref{eq:lambda} on the subgroup $P^{\Sigma_n}$ and on $\Lambda$.

In \eqref{eq:transfer-image} we collapse $Q$ to a point, apply $\mathrm{tr}_{\mathcal G}$, and
project to the torsion-free quotient $P$ of \eqref{eq:transfer-quotient}. This composite has image $\Lambda.$
In \eqref{eq:gamma-invariant} we compose the split injection $\iota$ of Lemma~\ref{de:paths}
with the derivation $\mathcal D$ of weight $h_0$ in \eqref{de:derivative}.
\par\smallskip
For the reader's convenience, the following diagram shows how
Propositions~\ref{prop:functional} and~\ref{prop:transfer} yield
the lower bound in Proposition~\ref{prop:bound}.
\par\nobreak\addvspace{9pt}\enlargethispage{24pt}
\noindent\begin{minipage}{\linewidth}
\centering
\setlength{\fboxrule}{.55pt}
\setlength{\fboxsep}{8pt}
\fcolorbox{black!29}{white}{\makebox[\dimexpr\linewidth*85/100-2\fboxrule-2\fboxsep\relax][c]{\begin{tikzpicture}[x=1pt,y=.97pt,>=stealth,line width=.4pt,
    every node/.style={font=\small,align=center,inner sep=0pt}]
\node at (0,0) {\textbf{Subsection~\ref{sec:transfer-image}}\quad
  For $y\in\Lambda,$ take $x_0,\ldots,x_D$ as in \eqref{de:chains}.};
\node at (0,-16) {$0=p^{a-\rho-z_0}(\chi\otimes\omega)\varepsilon x_0
    =p^{-z_0}\lambda_0(y)$ in $\mathbb Q/\mathbb Z_{(p)}$};
\draw[->] (0,-26)--(0,-44);
\node[anchor=west] at (6,-35) {Use also\\[1pt]
  $\lambda_0(\ell^{-1}\mathcal D\circ\iota)=\operatorname{tr}\phi\in\mathbb Z_{(p)}^\times.$};
\node at (0,-55) {\textbf{Proposition~\ref{prop:functional}}\quad
  $\lambda_0(P^{\Sigma_n})=\mathbb Z_{(p)}\enspace\text{and}\enspace
   \lambda_0(\Lambda)\subseteq p^{z_0}\mathbb Z_{(p)}$};
\draw[black!55] (-.28333\linewidth,-70pt)--(.28333\linewidth,-70pt);
\node at (0,-83) {\textbf{Subsections~\ref{sec:models}--\ref{sec:lifting}}};
\node at (0,-97) {For $\gamma\in P^{\Sigma_n},$ take the classes of \eqref{lf:classes} from Proposition~\ref{lem:classes}};
\node at (0,-112) {$x\in\pi_e((\Sigma^n\mathbb B_{\mathrm{Lie}}\wedge\mathbbm{t}\wedge\mathbb W^\vee)_{h\Sigma_n})
  \quad\text{and}\quad c(1)\in\pi_0((Q_+\wedge\mathbb W^\vee)_{h\mathcal G}).$};
\node at (0,-133) {Use \eqref{eq:two-sequences} to find $z$, then $\widetilde z$, in \eqref{eq:lifts}\\[1pt]
  with $\xi^\vee_*z=(\exp G_0)x$ and $\xi_*\widetilde z=(\exp G_1)z.$};
\node at (0,-154) {Apply $\mathrm{tr}_{\mathcal G}$ and then the collapse $Q\to *$ to $c(1)$ to obtain $\bar c.$};
\node at (0,-175) {Pair $\mathrm{tr}_{\Sigma_n}\widetilde z$ with $\bar c$ and project to $P$ to obtain $y\in\Lambda$\\[1pt]
  with $p^{2r}y=(\exp G_0\cdot\exp G_1)\gamma.$};
\draw[->] (0,-190)--(0,-200);
\node at (0,-211) {\textbf{Proposition~\ref{prop:transfer}}\quad
   $(\exp G_0\cdot\exp G_1)P^{\Sigma_n}\subseteq p^{2r}\Lambda$};
\draw[->] (0,-222)--(0,-245);
\node[anchor=west] at (6,-233) {Apply $\lambda_0$ and use Prop.~\ref{prop:functional}.};
\node at (0,-257) {$(\exp G_0\cdot\exp G_1)\mathbb Z_{(p)}
  \subseteq p^{2r}\lambda_0(\Lambda)\subseteq p^{2r+z_0}\mathbb Z_{(p)}$};
\draw[->] (0,-268)--(0,-279);
\node at (0,-292) {\textbf{Proposition~\ref{prop:bound}}\quad
  $\exp G_0\cdot\exp G_1\geq p^{2r+z_0}$ for arbitrarily large $z_0$};
\end{tikzpicture}}}\par
\end{minipage}\par

\par\pagebreak
For ease of reference, we collect the principal notation of this section
in the table below. We do not repeat entries from the notation tables in
Sections~\ref{sec:prelim} and~\ref{sec:transfer-filtration}.
We generally omit symbols already singled out under the heading
\textbf{Notation}.
\par
\begingroup
\small
\microtypesetup{protrusion=false}
\setlength{\tabcolsep}{0pt}
\setlength{\baselineskip}{10.35pt}
\renewcommand{\arraystretch}{0.98}
\setlength{\LTleft}{0pt}
\setlength{\LTright}{0pt}
\setlength{\LTpre}{7pt}
\setlength{\LTpost}{0pt}
\ifdefined\LTcaptype
  \renewcommand{\LTcaptype}{}
  \stepcounter{LT@tables}
\else
  \addtocounter{table}{-1}
\fi
\begin{longtable}{@{}>{\raggedright\arraybackslash}p{47pt}%
 @{\hspace{6pt}}>{\raggedright\arraybackslash}p{218pt}%
 @{\hspace{7pt}}>{\raggedright\arraybackslash}p{82pt}@{}}
\multicolumn{3}{@{}c@{}}{%
  \textbf{Notation for Section~\ref*{sec:exponent-bound}}}\\[5pt]
\toprule
\textbf{Symbol} & \textbf{Meaning} & \textbf{Source}\\
\midrule
\endfirsthead
\multicolumn{3}{@{}c@{}}{%
  \textbf{Notation for Section~\ref*{sec:exponent-bound}}
  \textit{(continued)}}\\[5pt]
\toprule
\textbf{Symbol} & \textbf{Meaning} & \textbf{Source}\\
\midrule
\endhead
\bottomrule
\endfoot

\addlinespace[1.82pt]
$b$ &
  $2a-\rho-z_0+4$. &
  \eqref{eq:parameters}\\
\addlinespace[1.82pt]
$\tau$ &
  $\tau(0)=0$ and $\tau(\ell)=\ell+\lfloor\ell/(2p-2)\rfloor+1$ for
  $\ell\geq1$. &
  \eqref{lf:tau}\\
\addlinespace[1.82pt]
$J_0$ &
  The $\mathbb Z_{(p)}$-span of $1\otimes(\mathbf a_i-\mathbf a_j)$ and $1\otimes
  p\mathbf a_i$ in $H_{2p-2}(\mathbbm{t};\mathbb Z_{(p)})$ for $1\leq i,j\leq n$. &
  \eqref{lf:J}\\
\addlinespace[1.82pt]
$\mathcal R$ &
  $\mathbb Z_{(p)}[\mathbf c_1,\ldots,\mathbf c_n]
  =\mathbb Z_{(p)}[\mathbf b,\mathbf c_n]$. &
  \eqref{dv:variables}\\
\addlinespace[1.82pt]
$\mathbb O'_\ell$ &
  $\tau_{\geq0}\mathbb O_{\tau(\ell)}\times^h_{H(\pi_0\mathbb O_{\tau(\ell)})}
  H(p^{\tau(\ell)}\mathbb Z_{(p)})$ with lower map induced by
  $p^{\tau(\ell)}u\mapsto u\alpha^{\tau(\ell)}$ for a lift $\alpha\in\pi_0\mathbb
  O_1$ of $p$. &
  \eqref{lf:pullback}\\
\addlinespace[1.82pt]
$\mathbb Y_{\mathrm{conf}}$ &
  The $\Sigma_n$-spectrum $\mathbb B_{\mathrm{Lie}}\wedge\Sigma^{-(2p-2)k}
  \allowbreak \bigl(\mathcal C_2(k)_+
  \wedge(\Sigma^{2p-2}\mathbb X)^{\wedge k}\bigr)_{h\Sigma_k}$. &
  \eqref{lf:Z}\\
\addlinespace[1.82pt]
$\mathsf D_t$ &
  $\bigoplus_{\substack{m_1+\cdots+m_u=k\\m_i>0}}\bigotimes_{i=1}^{u}\Lambda^{m_i}J_0$
  for $0\leq t<k$ and $u=k-t$, and zero otherwise. &
  \eqref{lf:blocks}\\
\addlinespace[1.82pt]
$\mathbb W^\vee$ &
  The Spanier--Whitehead dual of $\operatorname{fib}(i^{\wedge n})$. &
  \eqref{eq:Moore-fiber}\\
\addlinespace[1.82pt]
$\mathbf b$ &
  $(\mathbf b_1,\ldots,\mathbf b_{n-1})$ with
  $\mathbf b_j=\mathbf c_j-\mathbf c_n$ in $\mathcal R$. &
  After~\eqref{de:variables} and~in~\eqref{dv:variables}\\
\addlinespace[1.82pt]
$\mathscr P_{p^b}$ &
  $\bigoplus_{j=0}^{p^b-1}\mathbb Z_{(p)}[\mathbf b]\, \mathbf c_n^j
  \subseteq\mathcal R$. &
  After~\eqref{dv:variables}\\
\addlinespace[1.82pt]
$V_0$ &
  $\bigoplus_{i=1}^n\mathbb Z_{(p)}\{u_i\}$ with $\sigma u_i=u_{\sigma(i)}$. &
  Before~\eqref{lf:tau}\\
\addlinespace[1.82pt]
$\mathbf a_i$ &
  $1^{\otimes(i-1)}\otimes\mathbf a\otimes 1^{\otimes(n-i)}$ in
  $\mathrm{BP}_*(\mathbbm{t})$. &
  Before~\eqref{de:ordinary}\\
\addlinespace[1.82pt]
$\mathbb O_t$ &
  $\mathbb S\times^h_{\mathbb B_0}\mathbb B_t$ with
  $\mathbb B_t=\operatorname{Tot}(\tau_{\geq t}\mathbb D^\bullet)$. &
  \eqref{lf:F}\\
\addlinespace[1.82pt]
$N_*$ &
  $C_*(\operatorname{Conf}_k(\mathbb C);\mathbb Z_{(p)})
  \otimes_{\mathbb Z_{(p)}[\Sigma_k]}J_0^{\otimes k}$. &
  \eqref{lf:N}\\
\addlinespace[1.82pt]
$\theta$ &
  $2a_i+\varepsilon_i+\sum_{j<i}(2a_j+p\varepsilon_j)p^{j-i}$, where $i$ is
  maximal with $a_i+\varepsilon_i>0$. &
  \eqref{dv:weights}\\
\addlinespace[1.82pt]
$\Phi_j$ &
  $\Phi_j(\mathrm{M})=-\operatorname{Res}\bigl(S(\mathbf
  c_n)d_{j-1}\mathrm{M}\bigr)$ in $(\mathbb Z/p^c)[\mathbf b]$ for
  $\mathrm{M}\in\mathscr P_{p^b}$ and $1\leq j<p^b$. &
  \eqref{dv:Phi} and Lemma~\ref{dv:decompose:1}\textup{(1)}\\
\addlinespace[1.82pt]
$X(p)$ &
  Ravenel's $\mathrm{Th}\bigl(\Omega SU(p)\to\Omega SU\simeq
  BU\xrightarrow{J}BGL_1(\mathbb S)\bigr)$. &
  After~\eqref{eq:Th-colim}\\
\addlinespace[1.82pt]
$P^{\Sigma_n}$ &
  The subgroup of $\Sigma_n$-invariants in $P$. &
  After~\eqref{eq:transfer-image}\\
\addlinespace[1.82pt]
$x_j$ &
  The component of bidegree $(j,j)$ of a total cycle satisfying $N_{\mathcal
  G}\varepsilon x_0=p^\rho y$ for $y\in\Lambda$. &
  \eqref{de:chains}\\
\addlinespace[1.82pt]
$\mathbb X$ &
  The fiber of
  $\bigvee_{i=1}^n\mathbb S\xrightarrow{\mathrm{fold}}\mathbb S\to\mathbb S/p$.
  &
  \eqref{lf:J}\\
\addlinespace[1.82pt]
$y_v$ &
  For $F=\mathcal G$ and $0\leq v<n$, the average $p^{-s}\sum_{\sigma\in\mathcal
  G}\sigma L_v\sigma^{-1}$ with $[y_0(u_i)]=1$. &
  \eqref{lf:aveE} and Lemma~\ref{lem:classes:3}\textup{(1)}\\
\addlinespace[1.82pt]
$\beta_1$ &
  A $\mathcal G$-invariant functional $B_*\otimes(\mathscr
  P_{p^b})_{\ell-1}\to\mathbb Z/p^c$. In \eqref{dv:sum} we use a linear lift to
  $\mathbb Z_{(p)}$. &
  Lemma~\ref{dv:decompose:1}\textup{(2)}\\
\addlinespace[1.82pt]
$\widetilde\beta_i$ &
  A $\mathcal G$-invariant lift of an extension of $\lambda\Phi_i$ to
  $B_*\otimes\mathcal R_{\ell-i}$ for $0<i<p^b$ with $p\mid i$. &
  Lemma~\ref{dv:decompose}\\
\addlinespace[1.82pt]
$s_i$ &
  For $1\leq i\leq n$ and $v\geq-1$, a
  $\operatorname{Stab}_{\Sigma_n}(i)$-equivariant section of $\partial$ on
  $(\ker\partial)_v$. &
  Lemma~\ref{lem:classes:1}\textup{(1)}\\
\addlinespace[1.82pt]
$y_v$ &
  For $F=\Sigma_n$ and $0\leq v<n$, an equivariant map
  $y_v\colon\Lambda^{v+1}V_0\to C'_v\otimes\mathbb Q$ with $[y_0(u_i)]=w$. &
  Lemma~\ref{lem:classes:1}\textup{(2)}\\
\addlinespace[1.82pt]
$\partial$ &
  The differential with $H_0\mathbb Y_{\mathrm{conf}}$ in degree $-1$. &
  \eqref{lf:aug}\\
\end{longtable}
\endgroup

\nobreak\vspace{4pt}
\subsection{The inclusion
\texorpdfstring{$\lambda_0(\Lambda)\subseteq p^{z_0}\mathbb Z_{(p)}$}%
 {λ₀(Λ) ⊆ p\string^z₀ Z\_(p)}}
\label{sec:transfer-image}

We shall use the filtration of $E_v$ in Proposition~\ref{dv:cones}\textup{(3)} to construct
$$(E_b)_{\leq N}\to Z_{\bullet,*}$$
in Proposition~\ref{dv:extension}.

\subsubsection{Extending a \texorpdfstring{$\Gamma$}{Γ}-linear chain map to
\texorpdfstring{$(E_b)_{\leq N}$}{(E\_b)\_≤N}}

We compare weights under $C_v$ in \eqref{dv:Cv} to prove \eqref{dv:loss}.

\begin{lemma}\label{dv:level:1}
The filtration \eqref{dv:filtration} has the following properties.
\begin{itemize}
\item[\textup{(1)}] Outside $I_0,$ $\partial$ strictly lowers filtration degree.
For a nonconstant basis monomial $y\in T_{v+1},$ choose $i$ as in the definition of $H'$ and move
$e_i$ and $f_{i-1}^{[j]},$ when present, to the left with the graded sign. Using \eqref{dv:weights} for $y$
and the values of $i'$ and $\theta'$ for each nonzero term of $C_v(y),$ we obtain the table
\begin{equation}\label{dv:comparison}
\begin{array}{c|c|c}
  y & \text{term of } C_v(y)&\theta\\ \hline
 \rule{0pt}{13pt}e_i z'&(\xi_{i-1})^{p-1}e_{i-1}z' &1+(\theta'-1)/p\\
 f_{i-1} z'&(\xi_{i-1})^{p-1}H'(e_{i-1}z')&2+(\theta'-2)/p\\
 e_i z'&-\xi_i H'(z')&1+p^{i'+1-i}+p^{i'-i}(\theta'-2)
\end{array}
\end{equation}
\item[\textup{(2)}] For each basis monomial $y\in E_{v+1},$ we have the following bound in \eqref{dv:filtration}.
No basis monomial with nonzero coefficient in $C_v(y)$ has higher filtration degree than $y.$
For basis monomials $y\in E_{v+t_*}$ and $y_j\in E_v$ outside $I_0,$ assume
$y_j$ occurs in $C_v\cdots C_{v+t_*-1}(y)$ with nonzero coefficient.
Use $i$, $\varepsilon_i$, $\theta$, $\bar w$, and $w$ in \eqref{dv:weights} for $y$
and $i'$, $\varepsilon'_{i'}$, $\theta'$, $\bar w'$, and $w'$ for $y_j.$
For $B_0=2-\varepsilon'_{i'}$ and $x=\theta'-B_0,$ we have the bounds
\[
 \theta\leq B_0+x/p^{t_*},\quad
 x\geq2(\bar w'/p^{i'}-1),\enspace\text{and}\enspace w-w'\geq(p^{t_*}-1)p^{i'}.
\]
\end{itemize}
\end{lemma}
\begin{proof}
With $i$ as in \eqref{dv:comparison}, let $\varphi=(\xi_{i-1})^{p-1}.$
\begin{itemize}
\item[\textup{(1)}] In \eqref{dv:weights}, only $a_i$ has coefficient $>1$ in $\theta.$
When $\partial$ lowers $a_i$ by one, $e_i$ or $e_{i-1}$ contributes one by \eqref{dv:T-diff}.
Decreasing $i$ cannot lower the contributions to $\theta$ from $j<i,$
and $\xi_0y$ in $\partial\widehat y$ preserves $\theta.$ Thus $\theta$ and $\sigma$ decrease by at most one
outside $I_0.$ Since $r'$ drops by one, we see that $r'-\sigma$ cannot increase.
Hence $\partial$ strictly lowers \eqref{dv:filtration}, even on entering $I_0$ of filtration degree zero.

Write $g_j=f_{i-1}^{[j]}.$
For $j>0,$ we have $$H'(g_jz')=H'(g_je_{i-1}z')=0.$$
By the Leibniz rule we obtain the identities
\[
 \begin{aligned}
 H'\partial(e_i g_jz')&=\varphi e_{i-1}g_jz'-g_{j+1}\partial z'\\
 \text{and}\quad H'\partial(g_{j+1}z')&=p g_{j+1}z'.
 \end{aligned}
\]
Since $$H'\partial(e_i g_jz')+\partial(g_{j+1}z')=pe_i g_jz',$$ we deduce from \eqref{dv:Cv} that
$$C_v(e_i g_jz')=C_v(g_{j+1}z')=0.$$
For $j=0,$ we have $g_0=1$ and $$\partial g_1=pe_i-\varphi e_{i-1}.$$
Cancelling the terms in $\partial z'$ gives the identities
$$C_v(e_i z')=\varphi e_{i-1}z'-\xi_i H'(z')$$ and, for $i>v+1,$
$C_v(g_1z')=\varphi H'(e_{i-1}z').$
For nonzero $\varphi e_{i-1}z'$ and $\varphi H'(e_{i-1}z')$ in \eqref{dv:comparison},
we have $e_{i-1}z'\ne0$ and $i'=i-1.$ Thus $z'$ contributes $p$ times as much to $\theta'$ as to $\theta,$
and $e_{i-1}$ or the increase in $a_{i-1}$ adds $1$ or $2,$ respectively.
For $-\xi_iH'(z'),$ $H'$ replaces $e_{i'}f_{i'-1}^{[a_{i'}]}$ by $f_{i'-1}^{[a_{i'}+1]}.$
By \eqref{dv:weights}, we find that $e_i$ and $e_{i'}$ contribute $1+p^{i'+1-i}$ to $\theta,$
giving the formula $$\theta=1+p^{i'+1-i}+p^{i'-i}(\theta'-2).$$

\item[\textup{(2)}] We have $C_v|_{I_0}=p\operatorname{id}_{I_0}.$
For one step, take $i'$, $\theta'$, and $w'$ from the basis monomial in a nonzero term of $C_v(y),$
omitting the $\Gamma$-coefficient of weight $w-w'$ as in Proposition~\ref{dv:cones}\textup{(2)}.
Passing to $\widehat y$ adds one to $w$ and $w'$ and preserves $\theta$ and $\theta'.$
In \eqref{dv:comparison} we have $i'<i.$ For $\varphi e_{i-1}z'$ we have $$p(\theta-1)=\theta'-1\geq0.$$
For $\varphi H'(e_{i-1}z')$ and $-\xi_iH'(z'),$ $H'$ raises $a_{i'}$ by one, so we have $\theta'\geq2.$
Since $p^{i'+1-i}\leq1,$ we obtain $$p(\theta-2)\leq\theta'-2$$ and $\theta'\geq\theta$ in all cases.
Rounding as in \eqref{dv:weights} gives the inequality $\sigma'\geq\sigma.$ Since $C_v$ preserves $r',$
we see that \eqref{dv:filtration} cannot increase.
By Proposition~\ref{dv:cones}\textup{(1)}, we have $$w-w'=p^i-p^{i-1}$$ for the coefficient
$\varphi$ and $w-w'=p^i$ for $-\xi_i.$ After $t_*$ steps the final index $i'$ satisfies $i-i'\geq t_*.$
Summing the weight losses gives the bound $$w-w'\geq p^i-p^{i'}\geq(p^{t_*}-1)p^{i'}.$$
For $B_0=1,$ only $\varphi e_{i-1}z'$ can have $\varepsilon'_{i'}=1,$
which forces $\varepsilon_i=1.$ By backward induction, we obtain $p(\theta-1)=\theta'-1$ at each step.
For $B_0=2,$ iterate $$p(\theta-2)\leq\theta'-2.$$ In either case we have
$p^{t_*}(\theta-B_0)\leq x.$ Comparing coefficients in \eqref{dv:weights},
we find that $x+2=\theta'+\varepsilon'_{i'}\geq2\bar w'/p^{i'}.$\qedhere
\end{itemize}
\end{proof}

\pagebreak[3]
The estimate \eqref{dv:loss} will allow us to apply Lemma~\ref{dv:slope} to the coefficients $A_j$ in \eqref{dv:extend}.\par\nobreak

\begin{lemma}\label{dv:level}
Suppose $v\geq a+4.$ If $y$ and $y_j$ in Lemma~\ref{dv:level:1}\textup{(2)}
have equal positive filtration degree, then we find that $w$ and $w'$ satisfy \eqref{dv:loss}.
\end{lemma}
\begin{proof}
Since $C_v\cdots C_{v+t_*-1}$ preserves $r',$ we obtain from \eqref{dv:filtration}
$\sigma'-\sigma\leq2$ for $p=2$ and $\sigma'-\sigma\leq2p-5$ for $p>2.$
By Lemma~\ref{dv:level:1}\textup{(2)}, we have
$$(1-p^{-t_*})x\leq\theta'-\theta<\sigma'-\sigma+1.$$
We infer that $x/p^{t_*}<3/7$ for $p=2$ and $x/p^{t_*}<(2p-4)/(p^2-1)$ for $p>2.$
In either case $\theta\leq B_0+x/p^{t_*}<B_0+1/2$ implies $\sigma\leq B_0.$
From $\sigma'=B_0+\lfloor x+1/2\rfloor$ we obtain $x<5/2$ for $p=2$
and $x<2p-9/2$ for $p>2.$ We obtain the estimate
\[
 \frac{\bar w'}{p^{i'}}+\frac1{16}
  \leq1+\frac x2+\frac1{16}<
  \begin{cases}
    9/4+1/16<7/3 & p=2,\\
    p-5/4+1/16<p-1 & p>2.
  \end{cases}
\]
By \eqref{eq:costs}, we have $(p^{t_*}-1)/(p+1)=7/3$ for $p=2$ and $p-1$ for $p>2.$
Since $i'\geq v\geq a+4,$ we deduce $h_0+c<p^a\leq p^{i'}/16$ from the estimate following \eqref{eq:losses}.
By \eqref{dv:weights}, we have $w'-\bar w'=0$ for $y_j\in T_v$ and $1$ otherwise.
Using Lemma~\ref{dv:level:1}\textup{(2)} for $w-w',$ we obtain the inequality
\[
 w'+h_0+c-1\leq\bar w'+h_0+c
    <\frac{p^{t_*}-1}{p+1}p^{i'}\leq\frac{w-w'}{p+1}.\qedhere
\]
\end{proof}

\pagebreak[3]
We now extend a multiple of $\chi$ through degree $N$ by induction on the filtration \eqref{dv:filtration}.\par\nobreak

\begin{proposition}\label{dv:extension}
There exists a $\Gamma$-linear chain map
$(E_b)_{\leq N}\to Z_{\bullet,*}$ of weight $h_0$
with $1\mapsto p^{a-\rho-z_0}\chi.$ Here $(E_b)_{\leq N}$ denotes the subcomplex through degree $N.$
\end{proposition}
\begin{proof}
Argue by induction on \eqref{dv:filtration} through chain degree $N.$
Start on $I_0\subseteq E_{a+4}$ with $1\mapsto\chi$ by Proposition~\ref{dv:cones}\textup{(1)}.
Given $F$ on the preceding filtration stage of $E_v,$ use $FC_v\cdots C_{v+t_*-1}$
on the same stage of $E_{v+t_*}$ by Lemma~\ref{dv:level:1}\textup{(2)}.
For a generator $y$ of weight $w$ in the next filtration degree, use the decomposition
\begin{equation}\label{dv:extend}
 C_v\cdots C_{v+t_*-1}y=z'+\sum_j A_j y_j ,
\end{equation}
with $A_j\in\Gamma,$ $y_j$ of the same filtration degree as $y,$ and $z'$ of lower filtration degree.
By Lemma~\ref{dv:level:1}\textup{(1)}, we have $\partial y_j\in\operatorname{dom}F.$ Applying $F\partial$ to \eqref{dv:extend} gives the identity
$$FC_v\cdots C_{v+t_*-1}\partial y=\partial Fz'+\sum_j F(\partial y_j)\circ A_j.$$
Since $\partial^2 y_j=0,$ we see that $F(\partial y_j)$ is a cycle of weight $w'+h_0$ for $y_j$ of weight $w'.$
Extend $FC_v\cdots C_{v+t_*-1}$ to the next filtration stage of $(E_{v+t_*})_{\leq N}.$
By Lemma~\ref{dv:level} and Proposition~\ref{dv:cones}\textup{(3)}, we may send each new basis monomial
$y$ of degree $r'$ and weight $w$ to $Fz'$ plus a chain in $Z_{r',w+h_0}$ with boundary
$\sum_j F(\partial y_j)\circ A_j.$ Extend this assignment $\Gamma$-linearly.
Use $C_v\cdots C_{v+t_*-1}$ in filtration degrees $1$ through $$(a-\rho-z_0)/t_*$$ in Proposition~\ref{dv:cones}\textup{(3)}, including empty degrees.
By \eqref{eq:costs} and \eqref{eq:parameters}, we reach $E_b$ after applying $a-\rho-z_0=b-(a+4)$ maps $C_v.$
Since $C_v(1)=p,$ we obtain $1\mapsto p^{a-\rho-z_0}\chi\in Z_{0,h_0}.$
\end{proof}

\subsubsection{Decomposing the norm
\texorpdfstring{$\omega=N_{\mathcal G}\omega_n$}{ω = N\_\unichar{119970} ω\_n} modulo
\texorpdfstring{$p^c$}{p\string^c}}

To study $\omega=N_{\mathcal G}\omega_n$ in \eqref{dv:omega}, we shall use $\mathcal R$ and $\mathscr{D}_i^{\mathcal R}$ defined by
\begin{equation}\label{dv:variables}
\begin{gathered}
 \mathcal R=\mathbb Z_{(p)}[\mathbf c_1,\ldots,\mathbf c_n]
   =\mathbb Z_{(p)}[\mathbf b,\mathbf c_n],\quad
 \mathbf b_j=\mathbf c_j-\mathbf c_n\quad\text{for }1\leq j\leq n,\\
 \text{and}\quad \mathscr{D}_i^{\mathcal R}\colon\mathcal R\to\mathcal R\quad\text{for }i\geq0,\quad
 \mathrm M\mapsto\mathrm{coet}(\mathbf x^i)
 \bigl(\mathrm M(\mathbf b,\mathbf c_n+\mathbf x)\bigr).
\end{gathered}
\end{equation}
Substituting $\mathbf a_i\mapsto\mathbf a+\mathbf c_i$ in \eqref{de:variables}
gives the substitutions
$$\mathbf b_i\mapsto\mathbf c_i-\mathbf c_n\quad\text{and}\quad \mathbf z\mapsto\mathbf v_1+p\mathbf a+p\mathbf c_n.$$
The translation $\mathbf c_j\mapsto\mathbf c_j+\mathbf x$ for all $j$ fixes $\mathbf b.$
Here $\Sigma_n$ permutes the weight-one variables $\mathbf c_j.$
In the coordinates $(\mathbf b,\mathbf c_n)$ of \eqref{dv:variables}, define the $\mathbb Z_{(p)}[\mathbf b]$-submodule
\[
 \mathscr P_{p^b}:=\bigoplus_{j=0}^{p^b-1}\mathbb Z_{(p)}[\mathbf b]\,\mathbf c_n^j\subseteq\mathcal R.
\]
For $\sigma\in\Sigma_n,$ we have $\sigma\mathbf b_i=\mathbf b_{\sigma(i)}-\mathbf b_{\sigma(n)}$
and $\sigma\mathbf c_n=\mathbf c_n+\mathbf b_{\sigma(n)}.$ Hence we have $\sigma\mathscr P_{p^b}=\mathscr P_{p^b}.$
Recall from \eqref{eq:lambda} that $\lambda_0$ applies the $\mathcal G$-invariant functional
$\lambda$ on $B_*\otimes\mathbb Z_{(p)}[\mathbf b]_\ell$ to the coefficient of $\mathbf z^{h_0}.$
Using evaluation $\operatorname{ev}_v$ at $\mathbf c_n=v,$ define functionals on $B_*\otimes\mathcal R_\ell$
\begin{equation}\label{dv:omega}
 \omega_n=\lambda\operatorname{ev}_0\quad\text{and}\quad
 \omega=\lambda\sum_{i=1}^n\operatorname{ev}_{-\mathbf b_i}=N_{\mathcal G}\omega_n .
\end{equation}
We obtain $\omega=N_{\mathcal G}\omega_n$ from the regular action of $\mathcal G$ on $\{1,\ldots,n\},$
$\mathcal G$-invariance of $\lambda,$ and $\operatorname{ev}_0\sigma^{-1}=\sigma^{-1}\operatorname{ev}_{-\mathbf b_{\sigma(n)}}$ for $\sigma\in\mathcal G.$
For any linear lift of $\beta_1$ to $\mathbb Z_{(p)},$ we will establish the congruence
\begin{equation}\label{dv:sum}
 \omega\equiv\beta_1 \mathscr{D}_1^{\mathcal R}+
   \sum_{\substack{0<i<p^b\\p\mid
    i}}\widetilde\beta_i\mathscr{D}_i^{\mathcal R} \pmod{p^c\bigl(B_*\otimes(\mathscr P_{p^b})_\ell\bigr)^\vee}.
\end{equation}
We require $\beta_1 \colon B_*\otimes(\mathscr{P}_{p^b})_{\ell-1}\to\mathbb Z/p^c$
and $\widetilde\beta_i \colon B_*\otimes\mathcal R_{\ell-i}\to\mathbb Z_{(p)}.$

\phantomsection\label{loc:polynomial-part}Use Laurent expansions at infinity over $\mathbb Z/p^c.$
\begin{notation}[The symbols $\operatorname{Res}$ and ${[}\;\cdot\;{]}_+$]
Write $\operatorname{Res}=\mathrm{coet}(\mathbf c_n^{-1})$
for the map extracting the coefficient of $\mathbf c_n^{-1}$ and $[\;\cdot\;]_+$
for the polynomial part in $\mathbf c_n.$
\end{notation}

For $1\leq j<p^b$ and $\mathrm M\in \mathscr{P}_{p^b},$ define $S,$ $d_{j-1},$ and
$\Phi_j(\mathrm M)$ by the formulas
\begin{equation}\label{dv:Phi}
 \begin{aligned}
 S(\mathbf c_n)&=\prod_i(1+\mathbf b_i/\mathbf c_n),\\
 d_{j-1}&=\mathrm{coet}(\mathbf x^{1-j})
              \bigl(S(\mathbf x+\mathbf c_n)^{-1}\bigr),\\
 \text{and}\quad \Phi_j(\mathrm M)&=-\operatorname{Res} S(\mathbf c_n)d_{j-1}\mathrm M .
 \end{aligned}
\end{equation}

The maps $\Phi_j$ with $p\nmid j$ determine $\beta_1$ in \eqref{dv:sum}.

\begin{lemma}\label{dv:decompose:1}
For $1\leq j<p^b,$ the maps $\Phi_j$ have the following properties.
In both congruences, use any lifts of the values of $\Phi_j$ to $\mathbb Z_{(p)}[\mathbf b].$
\begin{itemize}
\item[\textup{(1)}] Each $\Phi_j\colon\mathscr{P}_{p^b}\to(\mathbb Z/p^c)[\mathbf b]$
in \eqref{dv:Phi} raises weight by $j.$
For $\mathrm M\in\mathscr{P}_{p^b},$ we have the congruence
\[
 \sum_{j=1}^{p^b-1}\Phi_j \mathscr{D}_j^{\mathcal R}\mathrm M
 \equiv\sum_i \mathrm M(-\mathbf b_i)\pmod{p^c\mathbb Z_{(p)}[\mathbf b]}.
\]
\item[\textup{(2)}] For $\sigma\in\mathcal G$ and $\mathrm M\in\mathscr{P}_{p^b},$ we have $\Phi_j(\sigma\mathrm M)\equiv\sigma\Phi_j(\mathrm M)\pmod{p^c\mathbb Z_{(p)}[\mathbf b]}.$
There is a $\mathcal G$-invariant $\mathbb Z_{(p)}$-linear map
$\beta_1 \colon B_*\otimes(\mathscr{P}_{p^b})_{\ell-1}\to\mathbb Z/p^c$
satisfying $$\sum_{0<j<p^b,\,p\nmid j}\lambda\Phi_j\mathscr{D}_j^{\mathcal R}
=\beta_1\mathscr{D}_1^{\mathcal R}$$ on $B_*\otimes(\mathscr{P}_{p^b})_\ell.$
\end{itemize}
\end{lemma}
\begin{proof}\leavevmode
\begin{itemize}
\item[\textup{(1)}] In \eqref{dv:Phi}, $S(\mathbf x+\mathbf c_n)^{-1}$ has weight zero
and leading term $1$ at infinity. Thus $d_{j-1}\in(\mathbb Z/p^c)[\mathbf b,\mathbf c_n]$
has weight $j-1,$ and $\operatorname{Res}$ raises weight by one.
Multiply the Taylor expansion $\mathrm M(\mathbf x+\mathbf c_n)=
\sum_{j=0}^{p^b-1}(\mathscr D_j^{\mathcal R}\mathrm M)\mathbf x^j$
by the Laurent expansion of $S(\mathbf x+\mathbf c_n)^{-1}$ at $\mathbf x=\infty.$
Comparing coefficients of $\mathbf x,$ we obtain the identity
\[
 \sum_{j=1}^{p^b-1}d_{j-1}\mathscr{D}_j^{\mathcal R}\mathrm M
   =\mathrm{coet}(\mathbf x)\left(
      \frac{\mathrm M(\mathbf x+\mathbf c_n)}{S(\mathbf x+\mathbf c_n)}
      \right)
   =([\mathrm M/S]_+)'(\mathbf c_n) .
\]
Only $[\mathrm M/S]_+$ contributes since $(\mathbf x+\mathbf c_n)^i$ has no linear term at infinity for $i<0.$
We have $\operatorname{Res}\circ(\partial/\partial\mathbf c_n)=0$ and $S'(\mathbf c_n)=O(\mathbf c_n^{-2}).$
Integration by parts gives the identity in $(\mathbb Z/p^c)[\mathbf b]$
\begingroup
\setlength{\abovedisplayskip}{7pt plus .75pt minus 1pt}
\setlength{\belowdisplayskip}{7pt plus .75pt minus 1pt}
\setlength{\abovedisplayshortskip}{5pt plus .75pt minus 1pt}
\setlength{\belowdisplayshortskip}{7pt plus .75pt minus 1pt}
\begin{equation}\label{dv:residue}
 \begin{aligned}
  \sum_{j=1}^{p^b-1}\Phi_j \mathscr{D}_j^{\mathcal R} \mathrm M
    &=\operatorname{Res} S'[\mathrm M/S]_+
    =\operatorname{Res}\frac{S'}{S}\mathrm M\\
    &=\sum_i \mathrm M(-\mathbf b_i)-n\mathrm M(0)=\sum_i \mathrm M(-\mathbf b_i),
 \end{aligned}
\end{equation}
\endgroup
since $S'/S=\sum_i(\mathbf c_n+\mathbf b_i)^{-1}-n/\mathbf c_n$ and $p^c\mid n.$
\item[\textup{(2)}] For $\sigma\in\mathcal G,$ take $w=\mathbf b_{\sigma(n)}.$
Let $\sigma_0$ act as $\sigma$ on $\mathbf b$ and fix $\mathbf x$ and $\mathbf c_n.$
Modulo $p^c\mathbb Z_{(p)}[\mathbf b][[\mathbf x^{-1}]]$ we obtain the expansion
\begingroup
\setlength{\abovedisplayskip}{7pt plus .75pt minus 1pt}
\setlength{\belowdisplayskip}{7pt plus .75pt minus 1pt}
\setlength{\abovedisplayshortskip}{5pt plus .75pt minus 1pt}
\setlength{\belowdisplayshortskip}{7pt plus .75pt minus 1pt}
\begin{equation}\label{dv:translate}
 (\sigma_0 S)(\mathbf x+w)
 =S(\mathbf x)(1+w/\mathbf x)^{-n}
 =S(\mathbf x)+O(\mathbf x^{-2p^b}),
\end{equation}
\endgroup
since $\binom{-n}t=(-n/t)\binom{-n-1}{t-1}$ has valuation at least
$s-\mathrm{val}_p(t)\geq s-b=c$ for $0<t<2p^b\leq p^{b+1}.$
Substitute $\mathbf x+\mathbf c_n$ for $\mathbf x$ in \eqref{dv:translate} and take reciprocals.
Since $\sigma\mathbf c_n=\mathbf c_n+w,$ we obtain $\sigma d_{j-1}=d_{j-1}$
by comparing coefficients of $\mathbf x^{1-j}.$ Translation $\mathbf c_n\mapsto\mathbf c_n+w$ preserves
$\operatorname{Res}$ since $\mathrm{coet}(\mathbf c_n^{-1})((\mathbf c_n+w)^i)$ equals $1$ for $i=-1$ and $0$ otherwise
(Notation~\ref{not:coet}). For the residue, substitute $\mathbf x=\mathbf c_n$ directly in \eqref{dv:translate}.
Modulo $p^c,$ we obtain the expansion
\[
 \sigma(S(\mathbf c_n))=(\sigma_0 S)(\mathbf c_n+w)
   =S(\mathbf c_n)+O(\mathbf c_n^{-2p^b}).
\]
Since $d_{j-1}\sigma\mathrm M$ has degree at most $j+p^b-2$ in $\mathbf c_n,$
we find that the error contributes only powers of degree at most $j-p^b-2\leq-3.$
Thus we have $\Phi_j\sigma=\sigma\Phi_j.$
Apply $\lambda$ to \eqref{dv:residue}. As
$\mathscr{D}_{j-1}^{\mathcal R}\mathscr{D}_1^{\mathcal R}=j\mathscr{D}_j^{\mathcal R},$
we may take $$\beta_1=\sum_{0<j<p^b,\,p\nmid j}j^{-1}\lambda\Phi_j\mathscr{D}_{j-1}^{\mathcal R}.$$
Since $\mathscr D_{j-1}^{\mathcal R}\sigma=\sigma\mathscr D_{j-1}^{\mathcal R}$ by \eqref{dv:variables},
we deduce $\beta_1\sigma=\beta_1$ from $\lambda\sigma=\lambda$ in \eqref{eq:lambda}.\qedhere
\end{itemize}
\end{proof}

For $p\mid i$ in \eqref{dv:sum}, we extend and lift $\lambda\Phi_i$ to $\widetilde\beta_i.$

\begin{lemma}\label{dv:decompose}
On $B_*\otimes(\mathscr{P}_{p^b})_\ell,$ \eqref{dv:sum} holds with
$\beta_1$ from Lemma~\ref{dv:decompose:1}\textup{(2)} and $\mathcal G$-invariant $\mathbb Z_{(p)}$-linear maps
$\widetilde\beta_i \colon B_*\otimes\mathcal R_{\ell-i}\to\mathbb Z_{(p)}$
for $0<i<p^b$ with $p\mid i.$
\end{lemma}
\begin{proof}
Applying Lemma~\ref{dv:decompose:1} to \eqref{dv:omega} gives the congruence \eqref{dv:sum} with
$\lambda\Phi_i$ in place of $\widetilde\beta_i.$ By \eqref{dv:variables}, we have
$$\mathrm{coet}(\mathbf b^\alpha\mathbf c_n^0)\circ\mathscr{D}_j^{\mathcal R}
=\mathrm{coet}(\mathbf b^\alpha\mathbf c_n^j).$$
To act by $\mathscr D_j$ on $\mathcal R^\vee$, compose each functional with $\mathscr D_j^{\mathcal R}.$
By \eqref{dv:variables}, we see that this action commutes with the dual $\mathcal G$-action.
The functionals $\mathrm{coet}(\mathbf b^\alpha\mathbf c_n^0)$ form a $\Gamma$-basis of the graded dual $\mathcal R^\vee.$
Restriction to $\mathscr{P}_{p^b}$ retains exactly the coefficients with $j<p^b.$
By Lemma~\ref{dv:resolution}\textup{(1)}, we obtain
$\Gamma_b\otimes_\Gamma\mathcal R^\vee\cong\mathscr{P}_{p^b}^\vee.$
Give $T_b$ and $\Gamma_b$ the trivial $\mathcal G$-action.
Tensor $T_b\to\Gamma_b$ in Lemma~\ref{dv:resolution}\textup{(2)} with
$\mathcal R^\vee$ over $\Gamma$ and dualize over $\mathbb Z_{(p)}$ in weight $\ell-i.$
The resulting finite $\mathcal G$-equivariant exact sequence begins with the canonical maps $0\to(\mathscr{P}_{p^b})_{\ell-i}\to\mathcal R_{\ell-i}$
and continues with sums of $\mathcal R_{\ell-i-jp^b}$ for $j>0$
since $p^b$ divides the weight of each $\Gamma$-basis monomial of $T_b.$
By \eqref{eq:parameters}, we have $p^2\mid n$ and $$\ell=\binom{n-1}{2}\equiv1\pmod p.$$
Since $p\mid i,$ we obtain $\ell-i-jp^b\equiv1\pmod p$ for $j\geq0.$
Each nonidentity element of $\mathcal G$ permutes the $\mathbf c_i$ in $p$-cycles
and hence fixes no monomial of this weight.
Thus every term to the right of $(\mathscr P_{p^b})_{\ell-i}$ is free over $\mathbb Z_{(p)}[\mathcal G].$
Splitting from the right gives a $\mathcal G$-retraction $\mathcal R_{\ell-i}\to(\mathscr{P}_{p^b})_{\ell-i}$
along which we extend $\lambda\Phi_i.$
Since $B_*$ is $\mathbb Z_{(p)}$-free, we obtain a free $\mathbb Z_{(p)}[\mathcal G]$-module $B_*\otimes\mathcal R_{\ell-i}$ with diagonal action.
Lift the values of $\lambda\Phi_i$ on a $\mathbb Z_{(p)}[\mathcal G]$-basis to obtain $\widetilde\beta_i$ over $\mathbb Z_{(p)}.$
The maps $\widetilde\beta_i$ satisfy \eqref{dv:sum} since $\mathscr{D}_i^{\mathcal R}$ preserves $\mathscr{P}_{p^b}.$
\end{proof}

\subsubsection{The pairing with \texorpdfstring{$\chi\otimes\omega$}{χ ⊗ ω}
and the divisibility of \texorpdfstring{$\lambda_0(y)$}{λ₀(y)}}

For $y\in\Lambda,$ take the classes
$x_j\in(C_j(Q;\mathbb Z_{(p)})\otimes B_*\otimes C^j(\mathbbm{t})_k)_{\mathcal G}$
from Proposition~\ref{de:transfer}.
Using \eqref{dv:variables} and the invariant lifts $\widetilde\beta_i$ of Lemma~\ref{dv:decompose},
define
$$\omega'\colon B_*\otimes\mathcal R_\ell\to\mathbb Z_{(p)}$$
and $\mathcal U$ by the formulas
\begin{equation}\label{dv:Xi}
\begin{aligned}
 \omega'&=\omega-\sum_{\substack{0<i<p^b\\p\mid
   i}}\widetilde\beta_i\mathscr{D}_i^{\mathcal R}\\
 \text{and}\quad \mathcal U&=(B_*^\vee\otimes E_b\otimes_\Gamma
   \mathcal R^\vee)_\ell/p^c .
\end{aligned}
\end{equation}
On reducing $\omega'$ modulo $p^c$, we recover
$\beta_1\mathscr D_1^{\mathcal R}$ on $B_*\otimes(\mathscr P_{p^b})_\ell$ by \eqref{dv:sum}.

Use the augmentation $\varepsilon\colon C_*(Q;\mathbb Z_{(p)})\to\mathbb Z_{(p)}$ and the unit $1\in T_b$ in degree zero.

\pagebreak[3]
To prove that $p^{z_0}$ divides $\lambda_0(y)$, we treat $\omega'$ and the correction terms in \eqref{dv:Xi} separately.\par\nobreak

\begin{lemma}\label{prop:functional:1}
The following assertions relate $(1\otimes\omega')\varepsilon$ to \eqref{de:chains}.
\begin{itemize}
\item[\textup{(1)}] The map $(1\otimes\omega')\varepsilon \colon C_*(Q;\mathbb Z_{(p)})\to\mathcal U$
sending $\mathbf x$ to $\varepsilon(\mathbf x)(1\otimes\omega')$
admits a $\mathcal G$-equivariant chain homotopy to zero.
$\mathbf a_i\mapsto\mathbf a+\mathbf c_i$ induces a cochain map
$C^\bullet(\mathbbm{t})\to C^\bullet(\mathrm{Th}(g))\otimes\mathcal R.$
Dualizing in weight $k$ yields the $\Gamma$-balanced pairing
\begin{equation}\label{dv:pair}
 (B_*^\vee\otimes Z_{\bullet,*}\otimes_\Gamma
   \mathcal R^\vee)_k
   \to
 \operatorname{Hom}_{\mathbb Z_{(p)}}(B_*\otimes
   C^\bullet(\mathbbm{t})_k,\mathbb Q/\mathbb Z_{(p)}).
\end{equation}
\item[\textup{(2)}] For $x_0,\ldots,x_D$ satisfying \eqref{de:chains}, we have
$p^{a-\rho-z_0}(\chi\otimes\omega')\varepsilon x_0=0$ in $\mathbb Q/\mathbb Z_{(p)}.$
For $0<i<p^b$ with $p\mid i$, we have
$$
\begin{aligned}
 &(1\otimes\widetilde\beta_i)((\varepsilon x_0|_{\mathbf a_j=\mathbf a+\mathbf c_j})_{h_0+i,\ell-i})\\
 &\qquad\in\ker\bigl(\delta\colon C^0(\mathrm{Th}(g))_{h_0+i}\to C^1(\mathrm{Th}(g))_{h_0+i}\bigr)
\end{aligned}
$$
over $\mathbb Z_{(p)}.$ The weights $h_0+i$ and $\ell-i$ refer to $C^0(\mathrm{Th}(g))$ and $\mathcal R,$ respectively.
\end{itemize}
\end{lemma}
\begin{proof}
Let $\mathcal K=C_*(Q;\mathbb Z_{(p)}).$ Give $E_b$ and $Z_{\bullet,*}$ the trivial $\mathcal G$-action.
\begin{itemize}
\item[\textup{(1)}] In \eqref{dv:Xi}, replace $E_b$ by $\Gamma_b\{1\}\xrightarrow{\xi_0}\Gamma_b$
to obtain $\overline{\mathcal U},$ where $\{1\}$ raises weight by one.
By Lemma~\ref{dv:resolution}\textup{(2)} and $\Gamma$-freeness of $\mathcal R^\vee,$
we see that $T_b\to\Gamma_b$ induces a quasi-isomorphism before reduction modulo $p^c.$
Since the complexes in \eqref{dv:Xi} for $E_b$ and $\Gamma_b\{1\}\xrightarrow{\xi_0}\Gamma_b$ are
bounded and finite free over $\mathbb Z_{(p)}$ in each weight before reduction,
we obtain a quasi-isomorphism $\mathcal U\to\overline{\mathcal U}$ modulo $p^c.$
Since $\mathcal K$ is bounded and degreewise $\mathbb Z_{(p)}[\mathcal G]$-free,
we obtain the quasi-isomorphism
\begin{equation}\label{dv:quasi}
 \operatorname{Hom}_{\mathbb Z_{(p)}[\mathcal G]}(\mathcal K,\mathcal U)
    \to
 \operatorname{Hom}_{\mathbb Z_{(p)}[\mathcal G]}(\mathcal K,\overline{\mathcal U}).
\end{equation}
By restriction as in Lemma~\ref{dv:decompose}, we may view $\overline{\mathcal U}_1$ as the module of
$\mathbb Z/p^c$-valued functionals on $B_*\otimes(\mathscr P_{p^b})_{\ell-1}.$
Since $\xi_0=\mathscr D_1,$ we have $\partial\beta_1=\beta_1\circ\mathscr D_1^{\mathcal R}$
for the invariant functional $\beta_1$ modulo $p^c.$
By Lemma~\ref{dv:decompose}, we deduce that
\eqref{dv:quasi} sends $(1\otimes\omega')\varepsilon$ to $\partial(\beta_1\varepsilon).$
Using the full complex $E_b$ in \eqref{dv:quasi}, we obtain a null-homotopy of
$(1\otimes\omega')\varepsilon$ by injectivity on $H_0.$
Since $\mathcal K_j=0$ for $j>D,$ we need only $(E_b)_{\leq D+1}=(E_b)_{\leq N}$
for its components $\mathcal K_j\to\mathcal U_{j+1}$ with $0\leq j\leq D.$
By \eqref{de:coaction}, we see that $\mathbf a_i\mapsto\mathbf a+\mathbf c_i$ fixes both
$\mathbf v_j$ and $\mathbf t_j$ and commutes with $\delta.$
Translating $\mathbf a$ or all $\mathbf c_i$ adds $\mathbf x$ to $\mathbf a+\mathbf c_i.$
Comparing coefficients of $\mathbf x^j$ gives the equality $\mathscr D_j\otimes1=1\otimes\mathscr D_j^{\mathcal R}$
on the image of $C^\bullet(\mathbbm{t}),$ proving that \eqref{dv:pair} is balanced over $\Gamma.$
\item[\textup{(2)}] By \eqref{dv:dual}, we have $p^cZ_{\bullet,*}=0.$
Apply the equivariant map $(E_b)_{\leq N}\to Z_{\bullet,*}$ of Proposition~\ref{dv:extension}
to the $E_b$-factor in the homotopy of \textup{(1)}, raising weight from $\ell$ to $\ell+h_0=k.$
Since $\mathcal G$ fixes $\mathbf a$ and permutes the $\mathbf c_i,$ we see that substitution sends
$\sigma\mathbf a_i$ to $\mathbf a+\mathbf c_{\sigma(i)}$ for $\sigma\in\mathcal G.$
Applying the equivariant pairing \eqref{dv:pair}, we obtain the $\mathcal G$-equivariant homotopy
$$\eta_j \colon \mathcal K_j\to\operatorname{Hom}_{\mathbb Z_{(p)}}(B_*\otimes C^{j+1}(\mathbbm{t})_k,\mathbb Q/\mathbb Z_{(p)})$$
for $0\leq j\leq D$ satisfying the identity
\begin{equation}\label{dv:homotopy}
    \partial\eta_*+\eta_*\partial_Q
      =p^{a-\rho-z_0}(\chi\otimes\omega')\varepsilon .
\end{equation}
Here we use $j+1\leq D+1=N$ as required in Proposition~\ref{dv:extension}.
Equivariance of $\eta_j$ gives the pairing $\langle\eta_j,-\rangle=\operatorname{ev}\circ(\eta_j\otimes\operatorname{id})$
on $(\mathcal K_j\otimes B_*\otimes C^{j+1}(\mathbbm{t})_k)_{\mathcal G}$ with values in $\mathbb Q/\mathbb Z_{(p)}.$
Evaluate \eqref{dv:homotopy} on $x_0$ and then on $x_{j+1}$ for $0\leq j<D.$
Since $\varepsilon x_{j+1}=0$ and $\partial_Qx_{j+1}=(-1)^{j+1}\delta x_j$ by \eqref{de:chains},
we obtain the identities
\[
 \begin{aligned}
  p^{a-\rho-z_0}(\chi\otimes\omega')\varepsilon x_0&=\langle\eta_0,\delta x_0\rangle\\
 \text{and}\quad \langle\eta_j,\delta x_j\rangle&=(-1)^j\langle\eta_{j+1},\delta x_{j+1}\rangle
    \quad\text{for }0\leq j<D.
 \end{aligned}
\]
By backward induction from $\delta x_D=0,$ we obtain $\langle\eta_0,\delta x_0\rangle=0.$
Since $k=h_0+\ell$ and $\mathcal G$ fixes $\widetilde\beta_i,$ we may apply
$1\otimes\widetilde\beta_i$ to the coinvariants in bidegree $(h_0+i,\ell-i)$ after substituting $\mathbf a_j\mapsto\mathbf a+\mathbf c_j.$
From $\varepsilon\delta x_0=-\varepsilon\partial_Qx_1=0$ we obtain
$(1\otimes\widetilde\beta_i)((\varepsilon x_0|_{\mathbf a_j=\mathbf a+\mathbf c_j})_{h_0+i,\ell-i})\in\ker\delta$
over $\mathbb Z_{(p)}.$\qedhere
\end{itemize}
\end{proof}

\pagebreak[3]
We now compare $\lambda_0(P^{\Sigma_n})$ and $\lambda_0(\Lambda)$ to obtain the factor $p^{z_0}$ in the lower bound.\par\nobreak

\begin{proposition}\label{prop:functional}
For $\lambda_0\colon P\to\mathbb Z_{(p)}$ in \eqref{eq:lambda}, we have the relations
\[
    \lambda_0(P^{\Sigma_n})=\mathbb Z_{(p)}\quad\text{and}\quad
    \lambda_0(\Lambda) \subseteq p^{z_0}\mathbb Z_{(p)} .
\]
\end{proposition}
\begin{proof}
For $y\in\Lambda,$ take $x_0,\ldots,x_D$ from Proposition~\ref{de:transfer}.
For $0<i<p^b$ with $p\mid i,$ Lemma~\ref{prop:functional:1}\textup{(2)} places
$(1\otimes\widetilde\beta_i)((\varepsilon x_0|_{\mathbf a_j=\mathbf a+\mathbf c_j})_{h_0+i,\ell-i})$
in $\ker\delta$ over $\mathbb Z_{(p)}$ in weight $h_0+i.$ By \eqref{dv:pair} and Lemma~\ref{dv:functional}, we obtain
$(\chi\otimes\widetilde\beta_i\mathscr{D}_i^{\mathcal R})\varepsilon x_0
=(\chi\mathscr{D}_i\otimes\widetilde\beta_i)\varepsilon x_0=0.$
By \eqref{dv:Xi}, we may replace $\omega'$ by $\omega$ in Lemma~\ref{prop:functional:1}\textup{(2)}.
\enlargethispage{11pt}
By \eqref{dv:omega} and \eqref{de:chains}, we obtain
$$(\chi\otimes\omega)\varepsilon x_0=(\chi\otimes\omega_n)N_{\mathcal G}\varepsilon x_0
=(\chi\otimes\omega_n)(p^\rho y).$$
On $p^\rho y,$ $\operatorname{ev}_0$ sends $\mathbf z$ to $\mathbf v_1+p\mathbf a$ and fixes $\mathbf b.$
Setting $\mathbf a=0$ and $\mathbf v_j=0$ for $j>1$ as in \eqref{dv:chi} gives the equality $\mathbf z=\mathbf v_1.$
By Notation~\ref{not:coet}, we have
$$\mathrm{coet}(\mathbf v_1^{h_0})(y|_{\mathbf z=\mathbf v_1})=\mathrm{coet}(\mathbf z^{h_0})(y).$$
We deduce the congruence
\[
 0=p^{a-\rho-z_0}(\chi\otimes\omega)\varepsilon x_0
   =p^{-z_0}\lambda\bigl(\mathrm{coet}(\mathbf z^{h_0})(y)\bigr)\pmod{\mathbb Z_{(p)}} .
\]
Here we use $p^\rho p^{a-\rho-z_0}p^{-a}=p^{-z_0}$ from \eqref{de:chains}, \eqref{dv:homotopy}, and \eqref{dv:chi}.
By \eqref{eq:lambda}, we have $p^{-z_0}\lambda_0(y)\in\mathbb Z_{(p)},$
equivalently $\lambda_0(y)\in p^{z_0}\mathbb Z_{(p)}.$
For $\gamma$ defined in \eqref{eq:gamma-invariant}, we have
$\lambda_0(\gamma)=\operatorname{tr}\phi\in\mathbb Z_{(p)}^\times.$
Thus we conclude that $\lambda_0(P^{\Sigma_n})=\mathbb Z_{(p)}.$
\end{proof}

\subsection{Chain models for the lifting problem}
\label{sec:models}

We shall prove in Proposition~\ref{lem:classes} that there exist $x$ and $c(1)$ satisfying \eqref{lf:classes}
for all $p_i\colon \mathbb W^\vee\to\mathbb S$ in \eqref{eq:Moore-cube}. Use the left action $\sigma\mapsto(\partial_n\mathrm{id})((\sigma^{-1})^{\mathrm{op}})$
of Subsection~\ref{sec:layers} in \eqref{eq:transfer-spectra} and the conventions of
Subsection~\ref{sec:dictionary} \cite{AC,HTT} for actions and homotopy orbits.
Filtering $\mathbb S$ offsets the shift $1-|I|$ for each $I\ne\varnothing$ in \eqref{eq:Moore-cube}.

\subsubsection{A criterion for simultaneous lifts along
\texorpdfstring{$(1\wedge p_i)_*\mathrm{tr}_F$}{(1 ∧ p\_i)\_* tr\_F}}
Let $V_0$ be the free $\mathbb Z_{(p)}$-module with basis $u_1,\ldots,u_n,$ so that
\[
 V_0=\bigoplus_{i=1}^n\mathbb Z_{(p)}\{u_i\}.
\]
For $F\in\{\Sigma_n,\mathcal G\},$ let $F$ act on $V_0$ by $\sigma u_i=u_{\sigma(i)}$
for $\sigma\in F$ and $1\leq i\leq n.$ For the simplex on $\{1,\ldots,n\},$ the boundary
$\partial_\Delta\colon\Lambda^{v+1}V_0\to\Lambda^vV_0$ sends
$u_{i_0}\wedge\cdots\wedge u_{i_v}$ to $$\sum_{j=0}^v(-1)^j u_{i_0}\wedge\cdots\wedge\widehat{u_{i_j}}\wedge\cdots\wedge u_{i_v}.$$
Therefore we have $\partial_\Delta(u_i)=1.$ Define $\tau$ on $\mathbb Z_{\geq0}$ by the formulas
\begin{equation}\label{lf:tau}
 \tau(0)=0\quad\text{and}\quad \tau(\ell)=\ell+\lfloor \ell/(2p-2)\rfloor+1
 \quad\text{for }\ell\geq1.
\end{equation}
By \eqref{lf:tau}, we have $\tau(\ell)\leq2\ell$ and $\tau(\ell+\ell')\leq\tau(\ell)+\tau(\ell').$
In Lemma~\ref{lf:filtration} use Day convolution on $\mathbb N^{\rm op}$-filtered spectra from $0.$
Let $H(-)$ denote the Eilenberg--Mac Lane functor.

\pagebreak[3]
The filtration of $\mathbb S$ constructed below provides the connectivity estimate needed for \eqref{lf:truncate}.\par\nobreak

\begin{lemma}\label{lf:filtration}
In the cosimplicial resolution $\mathbb D^j=H(\mathbb Z/p)^{\wedge(j+1)}$ of $\mathbb S,$
apply $\tau_{\geq t}$ degreewise for $t\geq0.$ Define $\mathbb B_t$ and $\mathbb O_t$ by the formulas
\begin{equation}\label{lf:F}
 \mathbb B_t=\operatorname{Tot}(\tau_{\geq t}\mathbb D^\bullet)
 \quad\text{and}\quad \mathbb O_t=\mathbb S\times^h_{\mathbb B_0}\mathbb B_t.
\end{equation}
\begin{itemize}
\item[\textup{(1)}] The filtered commutative ring spectrum $\mathbb O_\bullet$
satisfies
$$\mathbb O_0=\mathbb S\quad\text{and}\quad \mathbb O_0/\mathbb O_1\simeq H(\mathbb Z/p).$$
For the mod~$p$ Steenrod algebra $\mathcal A$ and $i\leq t,$ we have the isomorphism
\[
 \pi_i(\mathbb O_t/\mathbb O_{t+1})\cong\operatorname{Ext}_{\mathcal A}^{t-i,t}(\mathbb Z/p,\mathbb Z/p).
\]

\item[\textup{(2)}] For $\ell\geq0$,
we have $\pi_i \mathbb O_{\tau(\ell)}=0$ whenever $0<i<\ell.$

\item[\textup{(3)}] Choose $\alpha\in\pi_0 \mathbb O_1$ lifting $p\in\pi_0\mathbb S.$
Define $\mathbb O'=(\mathbb O'_\ell)_{\ell\geq0}$ by the pullback of filtered commutative ring spectra
whose square in degree $\ell\geq0$ takes the form
\begin{equation}\label{lf:pullback}
 \begin{tikzcd}
 \mathbb O'_\ell\arrow[r]\arrow[d]&\tau_{\geq0} \mathbb O_{\tau(\ell)}\arrow[d]\\
 H(p^{\tau(\ell)}\mathbb Z_{(p)})\arrow[r]&H(\pi_0 \mathbb O_{\tau(\ell)})
 \end{tikzcd}
\end{equation}
The bottom map is obtained by applying $H(-)$ to the homomorphism
\[
 p^{\tau(\ell)}\mathbb Z_{(p)}\longrightarrow\pi_0 \mathbb O_{\tau(\ell)},
 \qquad p^{\tau(\ell)}u\longmapsto u\alpha^{\tau(\ell)}.
\]
We have $\mathbb O'_0=\mathbb S,$ and the map $\mathbb O'_\ell\to \mathbb O'_0$ induces the inclusion
$$\pi_0 \mathbb O'_\ell=p^{\tau(\ell)}\mathbb Z_{(p)}\hookrightarrow\mathbb Z_{(p)}.$$
In \eqref{lf:pullback}, for $q<\max(1,\ell),$ we have
$$\pi_q\operatorname{fib}\big(\mathbb O'_\ell\to H(p^{\tau(\ell)}\mathbb Z_{(p)})\big)=0.$$
\end{itemize}
\end{lemma}
\begin{proof}
\leavevmode
\begin{itemize}
\item[\textup{(1)}] The Whitehead tower $\tau_{\geq\bullet}$ \cite[Proposition~2.19]{Keenan} and
$\operatorname{Tot}$ are lax symmetric monoidal. With constant filtrations on $\mathbb S$ and $\mathbb B_0$
in \eqref{lf:F}, we obtain commutative filtered ring spectra $\mathbb B_\bullet$ and $\mathbb O_\bullet$
with $\mathbb O_0=\mathbb S.$ By exactness of $\operatorname{Tot}$ and the Postnikov equivalence
$\operatorname{cofib}(\tau_{\geq t+1}\mathbb D^j\to\tau_{\geq t}\mathbb D^j)
\simeq\Sigma^tH(\pi_t\mathbb D^j),$ we obtain the equivalences
$$\mathbb O_t/\mathbb O_{t+1}\simeq\mathbb B_t/\mathbb B_{t+1}\simeq\operatorname{Tot}(\Sigma^t H(\pi_t\mathbb D^\bullet)).$$
Since $\pi_0\mathbb D^\bullet$ is constant at $\mathbb Z/p,$ we have $\mathbb O_0/\mathbb O_1\simeq H(\mathbb Z/p).$
By the K\"unneth formula, we see that normalizing $\pi_t\mathbb D^\bullet$ gives the internal degree-$t$ part
of the cobar complex of the graded dual of $\mathcal A.$ In cohomological degree $t-i$ we obtain the isomorphism $$\pi_i(\mathbb O_t/\mathbb O_{t+1})\cong
\operatorname{Ext}_{\mathcal A}^{t-i,t}(\mathbb Z/p,\mathbb Z/p).$$

\item[\textup{(2)}] For $0<i<\ell$ and $t\geq\tau(\ell),$ we have
$0<t-i<t$ and $$(2p-2)t>(2p-1)\ell\geq(2p-1)i+3.$$ Hence we have $t<(2p-1)(t-i)-3.$
By \textup{(1)} and \cite[Proposition~3.3]{Mathew}, we have $\pi_i(\mathbb O_t/\mathbb O_{t+1})=0,$
giving a surjection $\pi_i \mathbb O_{t+1}\twoheadrightarrow\pi_i \mathbb O_t.$
Interchanging $\lim_t$ and $\operatorname{Tot}$ in \eqref{lf:F} gives the equalities
$$\lim_t\mathbb B_t=0\quad\text{and}\quad \lim_t \mathbb O_t=\operatorname{fib}(\mathbb S\to\mathbb B_0).$$
The $H(\mathbb Z/p)$-nilpotent completion $\mathbb B_0$ of $\mathbb S$
\cite[Proposition~2.14]{MNN} agrees with the $p$-completion of $\mathbb S$ by
\cite[Example~7.9.21 and Proposition~7.9.23]{Lawson}, since $H(\mathbb Z/p)$
has finite type and $\mathbb S$ and $\operatorname{fib}(\mathbb S\to H(\mathbb Z/p))$ are connective.
Since $\pi_i\mathbb S$ and $\pi_{i+1}\mathbb S$ are finite $p$-groups,
we have $\pi_i\lim_t \mathbb O_t=0.$ By the Milnor exact sequence and surjectivity of
$\pi_i\mathbb O_{t+1}\to\pi_i \mathbb O_t,$ we obtain the surjections
$0=\pi_i\lim_t \mathbb O_t\twoheadrightarrow\lim_t\pi_i \mathbb O_t\twoheadrightarrow\pi_i \mathbb O_{\tau(\ell)}.$

\item[\textup{(3)}] Subadditivity of $\tau$ makes $\ell\mapsto \mathbb O_{\tau(\ell)}$ multiplicative.
For the lift $\alpha$ in \textup{(3)}, the bottom map in \eqref{lf:pullback} respects products and
transitions since $\alpha^t\mapsto p^{t-t'}\alpha^{t'}$ for $t\geq t'.$
The projections $\tau_{\geq0} \mathbb O_{\tau(\ell)}\to H(\pi_0 \mathbb O_{\tau(\ell)})$ respect products since maps from
connective spectra to spectra concentrated in degree zero form discrete spaces determined by $\pi_0.$
By \eqref{lf:pullback}, we get $\mathbb O'_0=\mathbb S$ and $$\pi_0 \mathbb O'_\ell=p^{\tau(\ell)}\mathbb Z_{(p)}\subseteq\pi_0\mathbb O'_0.$$
For $q<\max(1,\ell),$ we obtain from \textup{(2)}
$$\pi_q\operatorname{fib}(\mathbb O'_\ell\to H(p^{\tau(\ell)}\mathbb Z_{(p)}))=\pi_q\tau_{\geq1} \mathbb O_{\tau(\ell)}=0.$$\qedhere
\end{itemize}
\end{proof}

Suppose $r\geq2.$ Let $\mathbb Y$ be a connective spectrum with an $F$-action. Let
$C'_*$ be a nonnegative complex of projective $\mathbb Z_{(p)}[F]$-modules
representing $H\mathbb Z_{(p)}\wedge \mathbb Y.$ Assume $\mathbb Z_{(p)}[F]$-linear maps
$y_v \colon \Lambda^{v+1}V_0\to C'_v\otimes\mathbb Q$ for $0\leq v<n$
satisfy the conditions
\begin{equation}\label{lf:chains}
 \partial y_v=y_{v-1}\partial_\Delta\quad\text{for }v>0\quad\text{and}\quad
 p^{rv}\operatorname{im}(y_v) \subseteq p^{\tau(v)}C'_v .
\end{equation}

Let $\mathbb O'\{a\}$ be the free $\mathbb O'$-module on the presheaf of $p$-local spectra
$$\ell\mapsto\Sigma^\infty_+\operatorname{Hom}_{\mathbb N}(\ell,a).$$
By Lemma~\ref{lf:filtration}\textup{(3)} and $\tau(1)=2\leq r,$ we choose
$\mathbb O'\{1\}\to \mathbb O'$ representing
$$p^r\in\pi_0\mathbb O'_1=p^2\mathbb Z_{(p)}.$$
Form the external tensor product
\begin{equation}\label{lf:filtered-external}
 (\Delta^1)^n
 \xrightarrow{h}
 (\operatorname{Mod}_{\mathbb O'})^n
 \xrightarrow{\;\otimes_{\mathbb O'}\;}\operatorname{Mod}_{\mathbb O'} .
\end{equation}
Take $h=(\mathbb O'\{1\}\to \mathbb O')^{\times n}.$ Compare levels $0$ and $n-1$ of \eqref{lf:filtered-external}
to compute $p_i$ in \eqref{eq:Moore-cube}.

\begin{lemma}\label{lf:lift:1}
The cube \eqref{lf:filtered-external} has the following properties.
\begin{itemize}
\item[\textup{(1)}] Level $0$ recovers \eqref{eq:Moore-external} equivariantly.
The transition $n-1\to0$ induces the $F$-equivariant map of diagrams
\begin{equation}\label{lf:cube}
 \mathbb O'_{|I|-1}=\mathbb O'\{n-|I|\}_{n-1}\to
 \mathbb O'\{n-|I|\}_0\simeq\mathbb E_I\quad\text{for }I\ne\varnothing.
\end{equation}
For $I=\{i\},$ \eqref{lf:cube} induces the identity $\operatorname{id}_{\mathbb S}$ under
$\mathbb O'_0=\mathbb S\simeq\mathbb E_{\{i\}}.$
\item[\textup{(2)}] For $I\ne\varnothing$ and $i\notin I,$ the edge
$I\subseteq I\cup\{i\}$ at level $n-1$ of \eqref{lf:filtered-external} induces
multiplication by $p^r$ from $\pi_0 \mathbb O'_{|I|-1}=p^{\tau(|I|-1)}\mathbb Z_{(p)}$
to $\pi_0 \mathbb O'_{|I|}=p^{\tau(|I|)}\mathbb Z_{(p)}.$ To compute $\operatorname{holim}_{I\ne\varnothing}\mathbb O'_{|I|-1},$
resolve the constant diagram at $\mathbb S$ by
$$I\mapsto\Sigma^\infty\Delta[I]_+.$$
Each $\Delta[I]$ contributes the factor $S^{1-\mathbb R[I]}$ for the real permutation representation
$\mathbb R[I]$ of $\operatorname{Stab}_F(I).$
\end{itemize}
\end{lemma}
\begin{proof}\leavevmode
\begin{itemize}
\item[\textup{(1)}] The presheaf generating $\mathbb O'\{a\}$ takes the value $\mathbb S$ for $\ell\leq a$
and $0$ otherwise. Day convolution adds indices, and the free $\mathbb O'$-module functor
is symmetric monoidal \cite[Lemma~2.7 and Proposition~2.12]{Keenan}.
Thus we have
\[
 \mathbb O'\{a\}_\ell=\mathbb O'_{\max(0,\ell-a)}\quad\text{and}\quad \mathbb O'\{a\}\otimes_{\mathbb O'} \mathbb O'\{b\}\simeq \mathbb O'\{a+b\}
\]
with canonical symmetries.
At $I$ in \eqref{lf:filtered-external}, we have $n-|I|$ copies of $\mathbb O'\{1\}$ outside $I$
and $|I|$ copies of $\mathbb O'$ in $I,$ with tensor product $\mathbb O'\{n-|I|\}.$
Evaluation at the terminal object $0$ computes colimits and preserves relative tensor
products \cite[Proposition~2.13]{Keenan}. Thus the external $n$-fold smash product of
$(\mathbb O'\{1\}_0\to \mathbb O'_0)\simeq(\mathbb S\xrightarrow{p^r}\mathbb S)$
recovers the $F$-equivariant cube \eqref{eq:Moore-external}.
Naturality and symmetry give \eqref{lf:cube}, with $\operatorname{id}_{\mathbb O'_0}$ for $|I|=1.$
\item[\textup{(2)}] By \eqref{eq:Moore-edge} and the inclusions on $\pi_0$ in \eqref{lf:cube},
we obtain $\pi_0 \mathbb O'_{|I|-1}\xrightarrow{p^r}\pi_0 \mathbb O'_{|I|}$ by restricting
$$\pi_0\mathbb E_I\xrightarrow{p^r}\pi_0\mathbb E_{I\cup\{i\}}.$$
On $I\mapsto\Sigma^\infty\Delta[I]_+,$ let $F$ relabel the vertices.
At $I'\ne\varnothing,$ $\operatorname{Stab}_F(I')$ permutes the summands
of the skeletal quotient $\bigvee_{I\subseteq I',\,|I|=j} S^{\mathbb R[I]-1}$ of
$\Sigma^\infty\Delta[I']_+$ in dimension $j-1.$
For each $I,$ the equivalence
$$\Sigma^\infty(\Delta[I]_+/(\partial\Delta[I])_+)\simeq S^{\mathbb R[I]-1}$$
respects the action of $$\operatorname{Stab}_F(I)=\{\sigma\in F:\sigma I=I\}.$$
For $j=1,$ each vertex contributes $S^0.$
As $I'$ varies, the translates of
$\Sigma^\infty\operatorname{Hom}(I,-)_+\wedge S^{\mathbb R[I]-1}$
form an $F$-equivariant diagram.
By Yoneda's lemma, we evaluate \eqref{lf:cube} at $I$ and smash with
$\mathscr{D}_{\mathrm{SW}}(S^{\mathbb R[I]-1})\simeq S^{1-\mathbb R[I]}.$\qedhere
\end{itemize}
\end{proof}

For $\tau_{\leq0}\mathbb O'_{|I|-1},$ compare $\dim\Delta[I]=|I|-1$ with the bound in Lemma~\ref{lf:filtration}\textup{(3)}.

\begin{lemma}\label{lf:lift:3}
For connective $\mathbb Y$ and $\ell=|I|-1\geq0,$ the maps $\mathbb O'_\ell\to H(p^{\tau(\ell)}\mathbb Z_{(p)})$
in \eqref{lf:pullback} induce the surjection
\begin{equation}\label{lf:truncate}
\begin{aligned}
 &\pi_0\big((\mathbb Y\wedge\operatorname*{holim}_{I\ne\varnothing}
   \mathbb O'_{|I|-1})_{hF}\big)\twoheadrightarrow
 \pi_0\big((\mathbb Y\wedge\operatorname*{holim}_{I\ne\varnothing}
   H(p^{\tau(|I|-1)}\mathbb Z_{(p)}))_{hF}\big).
\end{aligned}
\end{equation}
For $I=\{i\},$ the map
$$\pi_0(\mathbb Y\wedge \mathbb O'_0)\to\pi_0(\mathbb Y\wedge H\mathbb Z_{(p)})$$ is an
isomorphism before taking homotopy orbits. For $I\ne\varnothing,$
$\mathbb Y\wedge H(p^{\tau(|I|-1)}\mathbb Z_{(p)})$ is represented by $p^{\tau(|I|-1)}C'_*.$
Barycentric subdivision gives a natural chain map
$$C_*^{\rm cell}(\Delta[I];\mathbb Z_{(p)})\to C_*(N(\mathcal P(I)\setminus\{\varnothing\});\mathbb Z_{(p)})$$
to normalized chains on flags. For distinct $i_1,\ldots,i_j\in I,$ subdivision sends
$u_{i_1}\wedge\cdots\wedge u_{i_j}$ to the signed sum
\[
 \sum_{\sigma\in\Sigma_j}\mathrm{sgn}(\sigma)
 \big(\{i_{\sigma(1)},\ldots,i_{\sigma(a)}\}\big)_{a=1}^j .
\]
\end{lemma}
\begin{proof}
Apply $\tau_{\leq0}$ to $I\mapsto \mathbb O'_{|I|-1}$ in \eqref{lf:cube} before smashing with $\mathbb Y.$
For $\varnothing\ne I\subseteq I',$ Lemma~\ref{lf:lift:1}\textup{(2)} gives multiplication by
$p^{r(|I'|-|I|)}$ on $\pi_0.$ According to \eqref{lf:tau}, we have
$$\tau(|I'|-1)-\tau(|I|-1)\leq2(|I'|-|I|)\leq r(|I'|-|I|),$$
so multiplication by $p^{r(|I'|-|I|)}$ carries $p^{\tau(|I|-1)}\mathbb Z_{(p)}$ into $p^{\tau(|I'|-1)}\mathbb Z_{(p)}.$
Maps between the spectra $H(p^{\tau(|I|-1)}\mathbb Z_{(p)})$ form homotopically discrete spaces
determined by $\pi_0,$ compatibly with composition and relabeling.
Since $\operatorname{holim}$ preserves fibers, we filter the fiber of
$$\operatorname*{holim}_{I\ne\varnothing}(\mathbb O'_{|I|-1}\to\tau_{\leq0}\mathbb O'_{|I|-1})$$ using Lemma~\ref{lf:lift:1}\textup{(2)}.
For $|I|=j$ and $q<\max(1,j-1)+1-j,$ we obtain from Lemma~\ref{lf:filtration}\textup{(3)} the vanishing for the associated graded summand indexed by $I$
\[
 \pi_q\big(S^{1-\mathbb R[I]}\wedge\operatorname{fib}(\mathbb O'_{j-1}\to H(p^{\tau(j-1)}\mathbb Z_{(p)}))\big)=0 .
\]
Since $\max(1,j-1)+1-j\geq0,$ we see that each summand for $|I|=j\geq1$ is connective.
For $|I|=1$ we also have $\pi_0\operatorname{fib}(\mathbb O'_0\to H\mathbb Z_{(p)})=0.$
Since $\mathbb Y\wedge(-)$ preserves finite limits and $(-)_{hF}$ preserves connectivity and fiber sequences,
we obtain \eqref{lf:truncate} and, before taking homotopy orbits under $F,$ $\pi_0(\mathbb Y\wedge \mathbb O'_0)\cong\pi_0(\mathbb Y\wedge H\mathbb Z_{(p)}).$
Tensoring $p^{\tau(|I|-1)}\mathbb Z_{(p)}$ with $C'_*$ over $\mathbb Z_{(p)}$ gives the complex
$p^{\tau(|I|-1)}C'_*$ with edge maps given by multiplication by $p^r.$
Subdivision orders the $j$ vertices by $\sigma\in\Sigma_j$ with sign $\mathrm{sgn}(\sigma).$
\end{proof}

For $v\in\mathbb Z,$ take the graded $\mathbb Z_{(p)}[F]$-module with degree-$v$ term
\begin{equation}\label{lf:total}
 \bigoplus_{j=1}^n
 \operatorname{Hom}_{\mathbb Z_{(p)}}(\Lambda^j V_0,p^{\tau(j-1)}C'_{v+j-1}).
\end{equation}
On \eqref{lf:total}, $\sigma\in F$ acts by $f_j\mapsto\sigma f_j\sigma^{-1}.$
The differential takes $(f_j)_j$ to degree $v-1$ with components $\partial f_1$ and
$$\partial f_j-(-1)^vp^r f_{j-1}\partial_\Delta$$ for $2\leq j\leq n.$
We omit $\Lambda^0 V_0$ since $I\ne\varnothing$ in \eqref{lf:cube}.

\pagebreak[3]
Projectivity allows us to compute the target of \eqref{lf:truncate} as the zeroth homology of the coinvariant complex of \eqref{lf:total}.\par\nobreak

\begin{lemma}\label{lf:lift:4}
Before applying $(-)_{hF}$ in \eqref{lf:truncate}, \eqref{lf:total} models
$$\operatorname*{holim}_{I\ne\varnothing}(\mathbb Y\wedge H(p^{\tau(|I|-1)}\mathbb Z_{(p)})).$$
Each summand in \eqref{lf:total} is degreewise $\mathbb Z_{(p)}[F]$-projective.
\end{lemma}
\begin{proof}
By \eqref{lf:tau}, we have $\tau(j-1)-\tau(j-2)\leq2\leq r$ for $j\geq2,$ so
$p^r f_{j-1}\partial_\Delta$ lands in $$p^{r+\tau(j-2)}C'_{v+j-2}\subseteq p^{\tau(j-1)}C'_{v+j-2}.$$
The differential in \eqref{lf:total} squares to zero since $\partial^2=\partial_\Delta^2=0$ and $$-(-1)^v-(-1)^{v-1}=0.$$
Ignoring $F,$ we resolve the constant diagram at $\mathbb Z_{(p)}$ by the bounded projective complexes
$C_*^{\mathrm{cell}}(\Delta[I];\mathbb Z_{(p)})$ and $$C_*(N(\mathcal P(I)\setminus\{\varnothing\});\mathbb Z_{(p)})$$ of Lemma~\ref{lf:lift:3}.
Each face $I$ or flag ending in $I$ contributes the representable summand
$\mathbb Z_{(p)}[\operatorname{Hom}(I,-)],$ and $\Delta[I]$ is contractible.
Subdivision preserves augmentations, hence gives a chain homotopy equivalence.
Applying $\operatorname{Hom}$ into
$$I\mapsto p^{\tau(|I|-1)}C'_*$$
gives
an $F$-equivariant quasi-isomorphism from the model for \eqref{lf:truncate} using
$$C_*(N(\mathcal P(I)\setminus\{\varnothing\});\mathbb Z_{(p)})$$ to \eqref{lf:total}.
Oriented $(j-1)$-faces give the term indexed by $\Lambda^j V_0,$ with sign $-(-1)^v$ from $\operatorname{Hom}.$
By Lemma~\ref{lf:lift:1}\textup{(2)}, we obtain the factor $p^r$ in the differential of \eqref{lf:total}
from each edge $I\subseteq I\cup\{i\}$ at level $n-1$ of \eqref{lf:filtered-external}.
At fixed $I,$ the comparison \eqref{lf:cube} induces the inclusion
$p^{\tau(|I|-1)}\mathbb Z_{(p)}\hookrightarrow\mathbb Z_{(p)}$ on $\pi_0.$
Multiplication by $p^{\tau(j-1)}$ gives the $F$-equivariant isomorphism
\[
 (\Lambda^j V_0)^\vee\otimes C'_{v+j-1}\xrightarrow{\cong}
 \operatorname{Hom}_{\mathbb Z_{(p)}}(\Lambda^j V_0,p^{\tau(j-1)}C'_{v+j-1})
\]
onto the $j$th summand of \eqref{lf:total}.
Since $(\Lambda^j V_0)^\vee$ is free over $\mathbb Z_{(p)}$
and $C'_{v+j-1}$ is projective over $\mathbb Z_{(p)}[F],$ we obtain projectivity for the diagonal action.
\end{proof}

We shall use \eqref{lf:chains} to construct the cycle $(z_j)_j$ in \eqref{lf:total}.

\begin{proposition}\label{lf:lift}
For $r\geq2$ and a connective spectrum $\mathbb Y$ with $F$-action, let $C'_*$ be a nonnegative complex
of projective $\mathbb Z_{(p)}[F]$-modules representing $H\mathbb Z_{(p)}\wedge \mathbb Y.$
If the $\mathbb Z_{(p)}[F]$-linear maps $y_v \colon \Lambda^{v+1}V_0\to C'_v\otimes\mathbb Q$ satisfy
\eqref{lf:chains} for $0\leq v<n,$ then there exists $c'\in\pi_0((\mathbb Y\wedge \mathbb W^\vee)_{hF})$ such that
\[
 (1\wedge p_i)_*\mathrm{tr}_F c'=[y_0(u_i)]\in H_0\mathbb Y=\pi_0\mathbb Y\qquad(1\leq i\leq n).
\]
\end{proposition}
\begin{proof}
For $1\leq j\leq n,$ let $z_j=p^{r(j-1)}y_{j-1}$ and $t_j=p^{\tau(j-1)}.$
By \eqref{lf:chains}, we have $z_j(\Lambda^j V_0)\subseteq t_jC'_{j-1}$ and
$$\partial z_j=p^{r(j-1)}y_{j-2}\partial_\Delta=p^rz_{j-1}\partial_\Delta$$
for $j>1,$ while $\partial z_1=0$ since $C'_{-1}=0.$ Thus we obtain
an $F$-invariant cycle $(z_j)_j$ over $\mathbb Z_{(p)}$ in degree zero of \eqref{lf:total}.
On $\mathbb Z_{(p)}[F],$ $N_F$ in \eqref{de:norm} sends $[1]$ to $\sum_{\sigma\in F}\sigma,$
hence carries coinvariants isomorphically to invariants on projectives.
Since \eqref{lf:total} is bounded below and degreewise projective, we compute $(-)_{hF}$ by coinvariants.
Naturality of $N_F$ makes $N_F^{-1}((z_j)_j)$ a cycle.
Lift $[N_F^{-1}((z_j)_j)]$ through \eqref{lf:truncate} by Lemma~\ref{lf:lift:3}.
Apply $\mathrm{tr}_F$ to this lift and then use the truncation underlying \eqref{lf:truncate}
before passage to $F$-homotopy orbits.
By naturality and \eqref{de:norm}, we recover $[(z_j)_j]$ in the ordinary $H_0$ of the full complex \eqref{lf:total}.
Taking homotopy limits over $I\ne\varnothing$ in \eqref{lf:cube}, we obtain the map
$\operatorname*{holim}_{I\ne\varnothing}\mathbb O'_{|I|-1}\to\mathbb W^\vee$ by \eqref{eq:Moore-cube}.
Smash this map with $\mathbb Y$ and take $F$-homotopy orbits to send the chosen lift to $c'.$
Apply $\mathrm{tr}_F$ to $c'$ before evaluating at $\{i\}$ since $p_{\sigma(i)}\circ\sigma\simeq p_i$ for $\sigma\in F.$
By Lemma~\ref{lf:lift:3} and \eqref{lf:cube}, we obtain the equality
\[
 (1\wedge p_i)_*\mathrm{tr}_F c'=[z_1(u_i)]=[y_0(u_i)].\qedhere
\]
\end{proof}

\subsubsection{The \texorpdfstring{$\Sigma_n$}{Σ\_n}-spectrum \texorpdfstring{$\mathbb Y_{\mathrm{conf}}$}{\unichar{120144}\_conf}
and the map \texorpdfstring{$\Sigma^e\mathbb Y_{\mathrm{conf}}\to \Sigma^n\mathbb B_{\mathrm{Lie}}\wedge\mathbbm{t}$}{Σ\string^e \unichar{120144}\_conf → Σ\string^n \unichar{120121}\_Lie ∧ \unichar{120165}}}
From here through the proof of Lemma~\ref{lf:transfer-map}, we use $SU(p)$, $SU$, $BU$,
the spheres $S^{2j-2}$ and $S^{2j-1}$ for $2\leq j\leq p$, and their loop spaces before localization.
To use the little disks operad on $X(p),$ we split the $E_1$-map $\mathrm{Th}(g)\to X(p)$ induced by $\Omega\varepsilon_p.$

\begin{lemma}\label{lf:thom}
The $E_1$-map $\mathrm{Th}(g)\to X(p)$ admits a left inverse
$X(p)\to\mathrm{Th}(g)$ in $\mathcal{SH}_{(p)}.$
\end{lemma}
\begin{proof}
For $2\leq j\leq p,$ choose generators $\varepsilon_j \colon S^{2j-1}\to SU(p)$
with $\varepsilon_p$ as in \eqref{eq:g}. The theorems of Bott and Serre \cite[Theorems~2.5 and 2.6]{KT} show that the ordered product
\begin{equation}\label{lf:SU}
 \varepsilon_{[2,p]}\colon\prod_{j=2}^p S^{2j-1}\to SU(p),\quad
 (\mathbf x_j)_{j=2}^p\mapsto
    \varepsilon_2(\mathbf x_2)\cdots\varepsilon_p(\mathbf x_p)
\end{equation}
is a $p$-local equivalence. For $2\leq j\leq p$ consider the composite
\begin{equation}\label{lf:BU}
 \Omega S^{2j-1}\xrightarrow{\Omega\varepsilon_j}
 \Omega SU(p)\to\Omega SU\simeq BU
 \to |BGL_1(\mathbb S)| .
\end{equation}
The map $BU\to |BGL_1(\mathbb S)|$ realizes $J$ via the natural equivalence
$$|\mathrm{Sing}(BU)|\to BU.$$
For $\gamma_j\in\Omega S^{2j-1},$ deform the pointwise product
$\prod_{j=2}^p(\varepsilon_j\circ\gamma_j)$ to concatenation in $\Omega SU(p)$ by shrinking
the domains of $\varepsilon_j\circ\gamma_j$ linearly to successive subintervals of $[0,1]$
and extending by $1\in SU(p).$
By multiplicativity, we see that $\Omega\varepsilon_{[2,p]}$ followed by
$\Omega SU(p)\to\Omega SU\simeq BU\to|BGL_1(\mathbb S)|$ is homotopic to the composite
\begin{equation}\label{lf:BU-product}
 \prod_{j=2}^p\Omega S^{2j-1}
 \to \prod_{j=2}^p |BGL_1(\mathbb S)|
 \xrightarrow{\;\wedge\;} |BGL_1(\mathbb S)| .
\end{equation}
Apply \eqref{lf:BU} to each $\Omega S^{2j-1}$ and smash in $\mathcal{SH}_{(p)}.$
For $2\leq j<p,$ the restriction of \eqref{lf:BU} to $S^{2j-2}$
vanishes in $\pi_{2j-3}\mathbb S$ by \eqref{eq:first-stem}.
As in the proof of Lemma~\ref{de:weights}\textup{(1)}, the restriction to $S^{2j-2}$
determines \eqref{lf:BU} up to $E_1$-homotopy. The $E_1$-nullhomotopy of \eqref{lf:BU} gives the equivalence
$\mathrm{Th}(\alpha)\simeq\Sigma^\infty_+\Omega S^{2j-1}.$ Here,  $\alpha$ is the map given in \eqref{lf:BU}.
For $j=p,$ \eqref{lf:BU} realizes $g$ of \eqref{eq:g}.
By the ordinary Thom isomorphism and connectivity, we obtain the equivalence
$\mathrm{Th}(\beta)\simeq X(p)$ induced by $\Omega\varepsilon_{[2,p]}$; here, $\beta$ is the map given in \eqref{lf:BU-product}. 
Multiplicativity \cite[Corollary~8.1]{ABG} yields the splitting
\begin{equation}\label{lf:split}
 X(p)\simeq
 \Big(\Sigma^\infty_+\prod_{j=2}^{p-1}\Omega S^{2j-1}\Big)
   \wedge\mathrm{Th}(g) .
\end{equation}
Choose the homotopy in \eqref{lf:BU-product} compatibly with the unit.
For $\gamma_j=*$ with $j<p,$ the homotopy only reparametrizes $\varepsilon_p\circ\gamma_p.$
Thus $\mathrm{Th}(g)\to X(p)$ inserts $$(*,\ldots,*)\in\prod_{j=2}^{p-1}\Omega S^{2j-1}$$ in \eqref{lf:split}.
Collapsing $\prod_{j=2}^{p-1}\Omega S^{2j-1}$ (a point for $p=2$) gives the retraction
$$X(p)\to\mathrm{Th}(g).\eqno\hbox{\qedhere}$$
\end{proof}

We use $\alpha_1$ in \eqref{eq:Th-attaching} to realize $1\otimes(\mathbf a_i-\mathbf a_j)$
and $1\otimes p\mathbf a_i$ in \eqref{de:ordinary}.

\begin{lemma}\leavevmode\label{lf:cell-map}\ignorespaces
Recall that $\mathbbm{t}=\mathrm{Th}(g)^{\wedge n}$ by \eqref{eq:transfer-spectra}.
In the basis $(1\otimes\mathbf a_i)_{1\leq i\leq n}$ of
$H_{2p-2}(\mathbbm{t};\mathbb Z_{(p)})$ from \eqref{de:ordinary}, define $J_0$ and
the $\Sigma_n$-spectrum $\mathbb X$ by the formulas
\begin{equation}\label{lf:J}
 \begin{aligned}
 J_0&=\langle 1\otimes(\mathbf a_i-\mathbf a_j),\,
   1\otimes p\mathbf a_i:1\leq i,j\leq n\rangle_{\mathbb Z_{(p)}}\\
 \text{and}\quad \mathbb X&=\operatorname{fib}\left(
    \bigvee_{i=1}^n\mathbb S\xrightarrow{\mathrm{fold}}\mathbb S
    \to \mathbb S/p\right).
 \end{aligned}
\end{equation}
In \eqref{lf:J}, $\Sigma_n$ permutes the $n$ copies of $\mathbb S$ and acts trivially on the targets $\mathbb S$ and $\mathbb S/p.$
\begin{itemize}
\item[\textup{(1)}] Nonequivariantly we have $\mathbb X\simeq\bigvee_{i=1}^n\mathbb S.$
The map
\[
 V_0\to H_{2p-2}(\mathbbm{t};\mathbb Z_{(p)}),\qquad u_i\mapsto1\otimes\mathbf a_i,
\]
induces a $\Sigma_n$-isomorphism $\pi_0\mathbb X\to J_0$ via the formula
\begin{equation}\label{lf:kernel}
  \pi_0\mathbb X\cong
 \ker\big(V_0\xrightarrow{\partial_\Delta}\mathbb Z_{(p)}
     \to\mathbb Z/p\big)
  =\langle u_i-u_n,\,p u_n:1\leq i<n\rangle_{\mathbb Z_{(p)}} .
\end{equation}

\item[\textup{(2)}] In the category of $\Sigma_n$-spectra, $\operatorname{sk}_{2p-2}(\mathbb A_2^{\wedge n})$
is the fiber of the composite
\begin{equation}\label{lf:fold}
    \bigvee_{i=1}^n
    \Sigma^{2p-2}\mathbb S\xrightarrow{\mathrm{fold}}\Sigma^{2p-2}\mathbb S
    \xrightarrow{\Sigma\alpha_1}\Sigma\mathbb S .
\end{equation}

\item[\textup{(3)}] There exists a $\Sigma_n$-equivariant composite
\begin{equation}\label{lf:cells}
    \Sigma^{2p-2}\mathbb X\to\mathbb A_2^{\wedge n}\to \mathbbm{t}
\end{equation}
inducing $J_0\hookrightarrow H_{2p-2}(\mathbbm{t};\mathbb Z_{(p)})$ via homology suspension and
$\pi_0\mathbb X\cong J_0$ in \textup{(1)}.
\end{itemize}
\end{lemma}
\begin{proof}
\leavevmode
\begin{itemize}
\item[\textup{(1)}] For the inclusions $\iota_i\colon\mathbb S\to\bigvee_{j=1}^n\mathbb S$ we have
$\mathrm{fold}\circ\iota_i=\operatorname{id}_{\mathbb S}.$ In the basis
$\iota_1-\iota_n,\ldots,\iota_{n-1}-\iota_n,\iota_n,$ $\mathrm{fold}$ projects onto the copy of $\mathbb S$ indexed by $\iota_n.$
Nonequivariantly we obtain the splitting $$\mathbb X\simeq(\bigvee_{i<n}\mathbb S)\vee\operatorname{fib}(\mathbb S\to\mathbb S/p)
\simeq\bigvee_{i=1}^n\mathbb S.$$
On $\pi_0,$ the composite in \eqref{lf:J} sends $u_i$ to $1\bmod p.$
By the surjection $\pi_1\mathbb S\twoheadrightarrow\pi_1(\mathbb S/p)$ from \eqref{eq:Moore-definition},
we obtain \eqref{lf:kernel}. The generators $u_i-u_n$ and $pu_n$ map to
$1\otimes(\mathbf a_i-\mathbf a_n)$ and $1\otimes p\mathbf a_n,$ respectively.

\item[\textup{(2)}] By \eqref{eq:Th-attaching}, we may collapse the bottom cell $\mathbb S$ of
$\operatorname{sk}_{2p-2}(\mathbb A_2^{\wedge n})$ to obtain the induced spectrum
$(\Sigma_n)_+\wedge_{\operatorname{Stab}_{\Sigma_n}(1)}\Sigma^{2p-2}\mathbb S,$
a wedge of $n$ spheres. On $\Sigma^{2p-2}\mathbb S$ indexed by $1,$
$\operatorname{Stab}_{\Sigma_n}(1)$ acts trivially, and the suspended attaching map
$\Sigma\alpha_1\wedge\operatorname{id}_{\mathbb S^{\wedge(n-1)}}$
agrees equivariantly with $\Sigma\alpha_1$ since $\mathbb S^{\wedge(n-1)}\simeq\mathbb S$
respects permutations. Induction--restriction adjunction gives \eqref{lf:fold}.

\item[\textup{(3)}] Since $p\alpha_1=0,$ we may extend $\Sigma\alpha_1$ across
$\Sigma^{2p-2}\mathbb S\to\Sigma^{2p-2}(\mathbb S/p)$ by \eqref{eq:Moore-definition}.
Apply the constant diagram functor $$\mathcal{SH}_{(p)}\to\operatorname{Fun}(N(B\Sigma_n),\mathcal{SH}_{(p)})$$
to $\Sigma^{2p-2}(\mathbb S/p)\to\Sigma\mathbb S$ and the extension homotopy on $\Sigma^{2p-2}\mathbb S.$
Composing this homotopy on the right with $\mathrm{fold}$ yields the following homotopy commutative diagram
\begin{equation}\label{lf:Moore-extension}
\begin{tikzcd}[row sep=1.1em,column sep=2em]
 \bigvee_{i=1}^n\Sigma^{2p-2}\mathbb S\arrow[r,"\mathrm{fold}"]
     \arrow[d,equal]&\Sigma^{2p-2}\mathbb S\arrow[r]\arrow[d,equal]&
     \Sigma^{2p-2}(\mathbb S/p)\arrow[d]\\
 \bigvee_{i=1}^n\Sigma^{2p-2}\mathbb S\arrow[r,"\mathrm{fold}"']&
     \Sigma^{2p-2}\mathbb S\arrow[r,"\Sigma\alpha_1"']&\Sigma\mathbb S .
\end{tikzcd}
\end{equation}
Taking fibers of the composites in \eqref{lf:Moore-extension} gives the map
$$\Sigma^{2p-2}\mathbb X\to\operatorname{sk}_{2p-2}(\mathbb A_2^{\wedge n})$$
by \textup{(2)}. Since \eqref{lf:Moore-extension} acts by the identity on
$\bigvee_{i=1}^n\Sigma^{2p-2}\mathbb S,$ we obtain the inclusion
$\pi_0\mathbb X\hookrightarrow V_0$ in \eqref{lf:kernel} on $H_{2p-2}.$
To obtain \eqref{lf:cells}, we compose $\Sigma^{2p-2}\mathbb X\to\operatorname{sk}_{2p-2}(\mathbb A_2^{\wedge n})$ with $u$ times the inclusion $\operatorname{sk}_{2p-2}(\mathbb A_2^{\wedge n})\hookrightarrow \mathbbm{t},$
where $u\in\mathbb Z_{(p)}^\times$ is as in the proof of Lemma~\ref{lem:coordinates}.
On $H_{2p-2}$ the scaled inclusion sends $u_i\in V_0$ to $1\otimes\mathbf a_i.$\qedhere
\end{itemize}
\end{proof}

We now realize the degree-$k$ monomials in $\mathbf b$ and $\mathbf z$ of \eqref{de:coordinates}.
For the remainder of this section we use the little disks space $\mathcal C_2(k)$
and the configuration space $\operatorname{Conf}_k(\mathbb C)$ before localization.

\begin{lemma}\label{lf:transfer-map}
For the number of disks, take $k$ from \eqref{eq:parameters}.
For the space $\mathcal C_2(k)$ of $k$ labeled little disks, define the $\Sigma_n$-spectrum
\begin{equation}\label{lf:Z}
 \mathbb Y_{\mathrm{conf}}=\mathbb B_{\mathrm{Lie}}\wedge\Sigma^{-(2p-2)k}
    \big(\mathcal C_2(k)_+\wedge(\Sigma^{2p-2}\mathbb X)^{\wedge
      k}\big)_{h\Sigma_k}.
\end{equation}
\begin{itemize}
\item[\textup{(1)}] The spectrum $\mathbb Y_{\mathrm{conf}}$ is connective, and we have $\Sigma_n$-isomorphisms
$$\pi_0 \mathbb Y_{\mathrm{conf}}\cong H_0 \mathbb Y_{\mathrm{conf}}\cong B_*\otimes\operatorname{Sym}^k J_0.$$

\item[\textup{(2)}] The map \eqref{lf:cells}, $E_2$-multiplication on $X(p),$ and
Lemma~\ref{lf:thom} give the $\Sigma_n$-map
\begin{equation}\label{lf:multiply}
\begin{aligned}
 &\big(\mathcal C_2(k)_+\wedge(\Sigma^{2p-2}\mathbb X)^{\wedge
   k}\big)_{h\Sigma_k}
 \to\big(\mathcal C_2(k)_+\wedge \mathbbm{t}^{\wedge k}\big)_{h\Sigma_k}\\
 &\quad\to\big(\mathcal C_2(k)_+\wedge
    (X(p)^{\wedge n})^{\wedge k}\big)_{h\Sigma_k}
 \to X(p)^{\wedge n}\to \mathbbm{t} .
\end{aligned}
\end{equation}
Smashing \eqref{lf:multiply} with $\Sigma^n \mathbb B_{\mathrm{Lie}}$ gives a $\Sigma_n$-map
\begin{equation}\label{lf:realize}
    \Sigma^e \mathbb Y_{\mathrm{conf}}\to \Sigma^n\mathbb B_{\mathrm{Lie}}\wedge\mathbbm{t} .
\end{equation}

\item[\textup{(3)}] Apply $\pi_e$ to \eqref{lf:realize} and project
$\pi_e(\Sigma^n\mathbb B_{\mathrm{Lie}}\wedge\mathbbm{t})$ onto its quotient $P$ by the torsion subgroup
as in \eqref{eq:transfer-quotient}. This gives the $\Sigma_n$-isomorphism
\begin{equation}\label{lf:H0}
 \pi_0 \mathbb Y_{\mathrm{conf}}=H_0 \mathbb Y_{\mathrm{conf}}=B_*\otimes\operatorname{Sym}^k J_0
    \xrightarrow{\cong} P .
\end{equation}
Write $w\in(H_0 \mathbb Y_{\mathrm{conf}})^{\Sigma_n}$ for the unique preimage of $\gamma\in P^{\Sigma_n}$ under \eqref{lf:H0}.
\end{itemize}
\end{lemma}
\begin{proof}
\leavevmode
\begin{itemize}
\item[\textup{(1)}] By Lemma~\ref{lf:cell-map}\textup{(1)} and the K\"unneth formula, we have
$H_i((\Sigma^{2p-2}\mathbb X)^{\wedge k})=0$ for $i<(2p-2)k$
and $$H_{(2p-2)k}((\Sigma^{2p-2}\mathbb X)^{\wedge k})\cong J_0^{\otimes k}.$$ For $\sigma\in\Sigma_k$ the suspension sign satisfies
$\mathrm{sgn}(\sigma)^{2p-2}=1.$
Smashing with $\mathcal C_2(k)_+$ preserves connectivity and $H_{(2p-2)k}$
since $\mathcal C_2(k)$ is connected. In total degree $(2p-2)k,$ the homology spectral sequence
for $(-)_{h\Sigma_k}$ has only one nonzero term
$$E^\infty_{0,(2p-2)k}=E^2_{0,(2p-2)k}=(J_0^{\otimes k})_{\Sigma_k}=\operatorname{Sym}^k J_0.$$
The natural Hurewicz isomorphism $B_*=\pi_0\mathbb B_{\mathrm{Lie}}\cong H_0\mathbb B_{\mathrm{Lie}}$
and the cross product in \eqref{lf:Z} give a $\Sigma_n$-equivariant map
$B_*\otimes\operatorname{Sym}^k J_0\to H_0\mathbb Y_{\mathrm{conf}}.$
By the nonequivariant splitting \eqref{eq:B-wedge}, we see that this map is an isomorphism
and $\mathbb Y_{\mathrm{conf}}$ is connective. Hence we also have the natural $\Sigma_n$-isomorphism
$\pi_0\mathbb Y_{\mathrm{conf}}\cong H_0\mathbb Y_{\mathrm{conf}}.$

\item[\textup{(2)}] In \eqref{lf:multiply} take the $k$th smash powers of
\eqref{lf:cells} and $(\mathrm{Th}(g)\to X(p))^{\wedge n}.$
Use the $\Sigma_k$-equivariant, $\Sigma_n$-invariant diagonal
$\mathcal C_2(k)\to\mathcal C_2(k)^{\times n}$ and $E_2$-multiplication on each copy of $X(p).$
Finish with $(X(p)\to\mathrm{Th}(g))^{\wedge n}$ from Lemma~\ref{lf:thom},
which need not preserve multiplication. Thus \eqref{lf:multiply} commutes with the $\Sigma_n$-action.
By \eqref{eq:parameters}, \eqref{eq:transfer-spectra}, and \eqref{lf:Z}, we obtain \eqref{lf:realize}
since $e=n+(2p-2)k.$

\item[\textup{(3)}] Since $\mathcal C_2(k)$ is connected, we may compute $H_0 \mathbb Y_{\mathrm{conf}}\to H_e(\Sigma^n\mathbb B_{\mathrm{Lie}}\wedge\mathbbm{t})$
using disks along a horizontal diameter. For the corresponding $E_1$-multiplication on $X(p),$
the loop map $\Omega\varepsilon_p\colon\Omega S^{2p-1}\to\Omega SU(p)$
induces a unital $E_1$-map $\mathrm{Th}(g)\to X(p)$ with left inverse
$X(p)\to\mathrm{Th}(g)$ in $\mathcal{SH}_{(p)}$ by Lemma~\ref{lf:thom}. Thus the composite
$$\mathbbm{t}^{\wedge k}\to(X(p)^{\wedge n})^{\wedge k}\to X(p)^{\wedge n}\to \mathbbm{t}$$
is homotopic to multiplication on $\mathbbm{t}.$ By Lemma~\ref{lem:coordinates} and \eqref{lf:kernel},
we obtain a basis of $J_0$ via $\mathbf b_i\mapsto1\otimes(\mathbf a_i-\mathbf a_n)$
for $i<n$ and $\mathbf z\mapsto1\otimes p\mathbf a_n.$
Since the basis of $J_0$ has determinant $p\ne0$ relative to $(1\otimes\mathbf a_i)_{i=1}^n,$
we obtain an injection $\operatorname{Sym}^k J_0\hookrightarrow\operatorname{Sym}^k H_{2p-2}(\mathbbm{t};\mathbb Z_{(p)}).$
Thus $P$ and $H_0 \mathbb Y_{\mathrm{conf}}$ inject into $H_e(\Sigma^n\mathbb B_{\mathrm{Lie}}\wedge\mathbbm{t})$ with common image $B_*\otimes\operatorname{Sym}^k J_0.$
Naturality of the Hurewicz map gives \eqref{lf:H0} and the unique invariant preimage $w$ of $\gamma.$\qedhere
\end{itemize}
\end{proof}

\subsubsection{Chains on \texorpdfstring{$\operatorname{Conf}_k(\mathbb C)$}{Conf\_k(ℂ)}
and a resolution of \texorpdfstring{$\operatorname{Sym}^k J_0$}{Sym\string^k J₀}}
The space $\operatorname{Conf}_k(\mathbb C)$ consists of
$(\mathbf x_1,\ldots,\mathbf x_k)\in\mathbb C^k$ with $\mathbf x_i\ne\mathbf x_j$ for $i\ne j.$
For $\mathbb Y_{\mathrm{conf}}$ in \eqref{lf:Z}, model $H\mathbb Z_{(p)}\wedge \mathbb Y_{\mathrm{conf}}$ by $B_*\otimes N_*$
with $N_*$ given by the formula
\begin{equation}\label{lf:N}
 N_*=C_*(\operatorname{Conf}_k(\mathbb C);\mathbb Z_{(p)})
   \otimes_{\mathbb Z_{(p)}[\Sigma_k]} J_0^{\otimes k}.
\end{equation}
In \eqref{lf:N}, $\sigma\in\Sigma_k$ moves entry $i$ to $\sigma(i)$ in $\operatorname{Conf}_k(\mathbb C)$ and $J_0^{\otimes k}.$
On chains use the right action $(-)\cdot\sigma=\sigma^{-1}\cdot(-).$
The disk $\{\mathbf x\in\mathbb C:|\mathbf x|<1\}$ is homeomorphic to $\mathbb C.$
At fixed centers the radii in $\mathcal C_2(k)$ form a convex set, and $\Sigma_k$ acts freely on $\operatorname{Conf}_k(\mathbb C).$
The spectrum $$H\mathbb Z_{(p)}\wedge \mathbb B_{\mathrm{Lie}}\wedge\Sigma^{-(2p-2)k}(\Sigma^{2p-2}\mathbb X)^{\wedge k}$$
has a single nonzero homotopy group $\pi_0=B_*\otimes J_0^{\otimes k}.$
Thus $\pi_0$ determines the $\Sigma_n\times\Sigma_k$-action, with suspension sign
$\mathrm{sgn}^{2p-2}=1.$

To obtain $\mathsf D_t\to p^{-t}N_t\subseteq N_t\otimes\mathbb Q$ in Lemma~\ref{lf:config}\textup{(2)}, we shall resolve $\operatorname{Sym}^k J_0.$

For $0\leq t<k,$ let $u=k-t$ and define
\begin{equation}\label{lf:blocks}
 \mathsf D_t=\bigoplus_{\substack{m_1+\cdots+m_u=k\\m_i>0}}
    \Lambda^{m_1}J_0\otimes\cdots\otimes\Lambda^{m_u}J_0 .
\end{equation}
For $t<0$ or $t\geq k,$ take $\mathsf D_t=0.$

\begin{lemma}\label{lf:config:1}
The free $\mathbb Z_{(p)}$-modules $\mathsf D_t$ in \eqref{lf:blocks} admit $\Sigma_n$-equivariant differentials $\partial\colon\mathsf D_t\to\mathsf D_{t-1}$ such that the augmented chain complex
$\cdots\xrightarrow{\partial}\mathsf D_1\xrightarrow{\partial}\mathsf D_0=
J_0^{\otimes k}\twoheadrightarrow\operatorname{Sym}^k J_0$
is exact.
\end{lemma}
\begin{proof}
Since $J_0$ is free over $\mathbb Z_{(p)},$ we obtain freeness of each $\Lambda^{m_i}J_0$ and hence of $\mathsf D_t.$
For $1\leq\ell\leq u,$ $\sigma\in\Sigma_{m_\ell},$ and $1\leq a\leq b\leq m_\ell,$
define $X_\sigma(a,b)=\bigwedge_{i=a}^b\mathbf x_{\sigma(i)}.$
Apply the reduced coproduct of the exterior coalgebra to $\Lambda^{m_\ell}J_0$ in \eqref{lf:blocks} with sign $(-1)^{\ell-1}$
\begin{equation}\label{lf:unshuffle}
  \mathbf x_1\wedge\cdots\wedge\mathbf x_{m_\ell}
  \mapsto
 \sum_{b=1}^{m_\ell-1}\sum_\sigma (-1)^{\ell-1}\operatorname{sgn}(\sigma)
 \,X_\sigma(1,b)\otimes X_\sigma(b+1,m_\ell).
\end{equation}
Sum in \eqref{lf:unshuffle} over $\sigma$ with $\sigma(1)<\cdots<\sigma(b)$
and $\sigma(b+1)<\cdots<\sigma(m_\ell).$ Sum over $\ell$ and act by
$\operatorname{id}_{\Lambda^{m_j}J_0}$ for $j\ne\ell$ to define $\partial.$
In $\partial^2$ both orders of cutting give the same permutation with opposite signs.
For blocks $\ell<j,$ the sign exponents differ by $(\ell-1)+j-((j-1)+(\ell-1))=1,$
and within block $\ell$ by $(\ell-1)+\ell-2(\ell-1)=1.$

Give the generators of $\Lambda_{\mathbb Z/p}\operatorname{Hom}_{\mathbb Z/p}(J_0/pJ_0,\mathbb Z/p)$
weight one and internal degree two. Dualizing the reduced bar complex in weight $k$
and length $u=k-t$ gives the group $\mathsf D_t/p\mathsf D_t.$
The differential \eqref{lf:unshuffle} transposes exterior multiplication up to a sign in each degree.
Strictly decreasing monomials form a Poincar\'e--Birkhoff--Witt basis.
By \cite[Section~5.1 and Theorem~5.3]{Priddy}, we obtain $H_t(\mathsf D_*/p\mathsf D_*)=0$ for $u\ne k.$
By freeness, we have the injection $$H_t(\mathsf D_*)/pH_t(\mathsf D_*)\hookrightarrow H_t(\mathsf D_*/p\mathsf D_*).$$
Finite generation and Nakayama's lemma give the vanishing $H_t(\mathsf D_*)=0$ for $t>0.$
The relations from $\partial\mathsf D_1$ interchange $\mathbf x_i\otimes\mathbf x_{i+1}$
and $\mathbf x_{i+1}\otimes\mathbf x_i$ in $J_0^{\otimes k},$ giving the equality $H_0\mathsf D_*=\operatorname{Sym}^k J_0.$
\end{proof}

\pagebreak[3]
To verify \eqref{lf:chains} for $F=\Sigma_n$, we use normalized antisymmetrization to construct a chain map $\mathsf D_*\to N_*\otimes\mathbb Q$.\par\nobreak

\begin{lemma}\label{lf:config}
We bound the denominators in the construction of $\mathsf D_*\to N_*\otimes\mathbb Q.$
\begin{itemize}
\item[\textup{(1)}] Replace $\Lambda^{m_i}J_0$ by $J_0^{\otimes m_i}\otimes\mathbb Q$
in \eqref{lf:blocks}. Retain the signed sum over all permutations satisfying both order conditions
in \eqref{lf:unshuffle}, replacing each exterior product by the tensor product in the displayed order.
For $a=m_i,$ the normalized antisymmetrization maps $\Lambda^aJ_0\to J_0^{\otimes a}\otimes\mathbb Q$
define a $\Sigma_n$-equivariant chain map out of $\mathsf D_*$ by the formula
\[
 \mathbf x_1\wedge\cdots\wedge\mathbf x_a
 \mapsto \frac{1}{a!}\sum_{\sigma\in\Sigma_a}\operatorname{sgn}(\sigma)
 \,\mathbf x_{\sigma(1)}\otimes\cdots\otimes\mathbf x_{\sigma(a)}.
\]
In degree $t,$ multiplication by $p^t$ clears the denominators $\prod_i m_i!$ over $\mathbb Z_{(p)}.$
\item[\textup{(2)}] For the exact augmented complex $\mathsf D_*\to\operatorname{Sym}^k J_0$
of Lemma~\ref{lf:config:1}, there is a $\Sigma_n$-equivariant chain map
$\mathsf D_*\to N_*\otimes\mathbb Q$ inducing
$\operatorname{Sym}^k J_0\hookrightarrow \operatorname{Sym}^k J_0\otimes\mathbb Q$
on $H_0.$ In degree $t$ we have
$\operatorname{im}(\mathsf D_t\to N_t\otimes\mathbb Q) \subseteq p^{-t}N_t.$
\end{itemize}
\end{lemma}
\begin{proof}\leavevmode
\begin{itemize}
\item[\textup{(1)}] On $J_0^{\otimes k}\otimes\mathbb Q$ the two orders of cutting cancel in $\partial^2$ as in Lemma~\ref{lf:config:1}.
Fix ordered blocks of lengths $b$ and $a-b.$ For each interleaving in \eqref{lf:unshuffle},
the combined sign equals $(-1)^{\ell-1}\mathrm{sgn}(\sigma)$ for the resulting permutation
$\sigma\in\Sigma_a$ in block $\ell.$ Since $\binom ab/a!=1/(b!(a-b)!),$ we obtain
commutation with $\partial$ in \eqref{lf:unshuffle}.
By Legendre's formula we have $$\mathrm{val}_p(m_i!)=\sum_{j\geq1}\lfloor m_i/p^j\rfloor\leq(m_i-1)/(p-1),$$
so we have $$\mathrm{val}_p(\prod_i m_i!)\leq\sum_i(m_i-1)=k-u=t.$$
On $J_0^{\otimes k},$ $\Sigma_k$ commutes with the diagonal $\Sigma_n$-action.
For $t=0,$ we have $m_i=1$ for all $i,$ giving the inclusion $J_0^{\otimes k}\hookrightarrow J_0^{\otimes k}\otimes\mathbb Q.$

\item[\textup{(2)}] For an ordered partition of $\{1,\ldots,k\}$ into ordered blocks,
assign
$$\mathbf x_i=\ell+\sqrt{-1}\,b$$
to label $i$ in position $b$ of block $\ell.$
For singleton blocks we have $\mathbf x_{i_\ell}=\ell+\sqrt{-1}.$
For example, $(2|1)$ corresponds to $(2+\sqrt{-1},1+\sqrt{-1}).$
For $t>0,$ apply the construction in degree $t-1$ to the signed sum of one-step refinements in \eqref{lf:unshuffle}.
Cone the resulting $(t-1)$-chain linearly to $(\mathbf x_i)_i,$ placing this vertex first.
Along the chain of refinements defining a single simplex, two labels retain their order once separated.
Thus $\operatorname{Re}(\mathbf x_i-\mathbf x_j)$ cannot take both signs among its vertices.
If $\operatorname{Re}(\mathbf x_i-\mathbf x_j)=0$ in a convex combination with $i\ne j,$
then we see that $i$ and $j$ share a block at each contributing vertex. Refinement preserves the order of $i$ and $j,$
so $\operatorname{Im}(\mathbf x_i-\mathbf x_j)$ has constant nonzero sign.
Thus each simplex lies in $\operatorname{Conf}_k(\mathbb C).$

The signed refinements in \eqref{lf:unshuffle} form cycles by $\partial^2=0$ and have
augmentation zero at $t=1$ by cancellation. Thus \eqref{lf:unshuffle} gives the boundary
of the cone with vertex $(\mathbf x_i)_i.$
Relabeling by $\sigma^{-1}$ commutes with coning, giving a chain map of
right $\mathbb Z_{(p)}[\Sigma_k]$-modules to $C_*(\operatorname{Conf}_k(\mathbb C);\mathbb Z_{(p)}).$
Tensor over $\mathbb Z_{(p)}[\Sigma_k]$ with $J_0^{\otimes k}$ and extend scalars to $\mathbb Q.$
Composing the resulting chain map on the right with the maps $\Lambda^aJ_0\to J_0^{\otimes a}\otimes\mathbb Q$ of \textup{(1)}
gives a $\Sigma_n$-equivariant chain map $\mathsf D_*\to N_*\otimes\mathbb Q$ with image in $p^{-t}N_t$ in degree $t.$
By path connectedness of $\operatorname{Conf}_k(\mathbb C)$ and $m_i=1$ for $t=0,$ we obtain
$\operatorname{Sym}^k J_0\hookrightarrow\operatorname{Sym}^k J_0\otimes\mathbb Q$ on $H_0.$\qedhere
\end{itemize}
\end{proof}

\subsection{Lifts through the Moore cube and the exponent bound}
\label{sec:lifting}

Throughout this subsection, take $p$ and $r$ as in Theorem~\ref{thm:main}.
We shall first use \eqref{lf:chains} to construct $x$ and $c(1)$ in \eqref{lf:classes}
and then obtain $z$ and $\widetilde z$ in \eqref{eq:lifts} from the exact sequences \eqref{eq:two-sequences} in Lemma~\ref{lem:orbit-exact}\textup{(2)}.

\subsubsection{Constructing the classes \texorpdfstring{$x$ and $c(1)$}{x and c(1)}
from equivariant chains}
For $\Sigma_n$ we average the sections $s_{i_0},\ldots,s_{i_v}$ over the $v+1$ vertices of each face in \eqref{lf:aveG}.
For $\mathcal G$ we average $\sigma L_v\sigma^{-1}$ over all $p^s$ elements $\sigma\in\mathcal G$ in \eqref{lf:aveE}.
Fix $\gamma\in P^{\Sigma_n}$ and take $w\in(H_0 \mathbb Y_{\mathrm{conf}})^{\Sigma_n}$ as in
Lemma~\ref{lf:transfer-map}\textup{(3)}. For $c(1)\in\pi_0((Q_+\wedge \mathbb W^\vee)_{h\mathcal G}),$
let $\bar c\in\pi_0 \mathbb W^\vee$ be the image of $c(1)$ under the composite
\[
 \pi_0((Q_+\wedge \mathbb W^\vee)_{h\mathcal G})
 \xrightarrow{\mathrm{tr}_{\mathcal G}}\pi_0(Q_+\wedge \mathbb W^\vee)
 \longrightarrow\pi_0 \mathbb W^\vee,
\]
where the second map is induced by $Q\to *.$
We seek $x\in\pi_e\bigl((\Sigma^n\mathbb B_{\mathrm{Lie}}\wedge\mathbbm{t}\wedge \mathbb W^\vee)_{h\Sigma_n}\bigr)$ and
$c(1)\in\pi_0((Q_+\wedge \mathbb W^\vee)_{h\mathcal G})$ such that, for every $1\leq i\leq n,$
\begin{equation}\label{lf:classes}
 \begin{aligned}
 (1\wedge p_i)_*\mathrm{tr}_{\Sigma_n}x&=\gamma &&\text{in }P\\
 \text{and}\quad (p_i)_*\bar c&=1 &&\text{in }\pi_0\mathbb S=\mathbb Z_{(p)}.
 \end{aligned}
\end{equation}
For $F=\Sigma_n$ in \eqref{lf:chains}, take $$C'_*=C_*(E(\Sigma_n);\mathbb Z_{(p)})\otimes B_*\otimes N_*.$$
Since $C_*(E(\Sigma_n);\mathbb Z_{(p)})$ is free over $\mathbb Z_{(p)}[\Sigma_n]$
and $B_*\otimes N_*$ is free over $\mathbb Z_{(p)},$ we see that $C'_*$ is degreewise projective over $\mathbb Z_{(p)}[\Sigma_n].$
Augment $C'_*$ to $H_0\mathbb Y_{\mathrm{conf}}$ by the chain augmentation for $E(\Sigma_n)$
and the map $N_*\to\operatorname{Sym}^k J_0$ induced by $\operatorname{Conf}_k(\mathbb C)\to *$ in \eqref{lf:N}.
In \eqref{lf:aug} use the quotient $\mathsf D_0=J_0^{\otimes k}\to\operatorname{Sym}^k J_0$ on the last factor.
Both augmentations use the target isomorphism of Lemma~\ref{lf:transfer-map}\textup{(1)}.

\pagebreak[3]
For $F=\Sigma_n$, we extend representatives of $w$ at the vertices to equivariant chains on the higher-dimensional faces.\par\nobreak

\begin{lemma}
For $\Sigma_n$ we construct $s_i$ and $y_v$ as follows.\label{lem:classes:1}
\begin{itemize}
\item[\textup{(1)}] We have the exact augmented complex
\begin{equation}\label{lf:aug}
    C_*(E(\Sigma_n);\mathbb Z_{(p)})\otimes B_*\otimes \mathsf D_*\to H_0 \mathbb Y_{\mathrm{conf}} .
\end{equation}
Let $\partial$ denote the differential in \eqref{lf:aug}, with $H_0\mathbb Y_{\mathrm{conf}}$ in degree $-1.$
For $1\leq i\leq n$ and $v\geq-1,$ there are $\mathbb Z_{(p)}[\operatorname{Stab}_{\Sigma_n}(i)]$-linear sections
$$s_i \colon (\ker\partial)_v\to(C_*(E(\Sigma_n);\mathbb Z_{(p)})\otimes B_*\otimes\mathsf D_*)_{v+1}$$
with $\partial s_i=\operatorname{id}_{(\ker\partial)_v}$ and
$s_{\sigma(i)}=\sigma s_i\sigma^{-1}$ for $\sigma\in\Sigma_n.$
\item[\textup{(2)}] For $0\leq v<n,$ there exist $\mathbb Z_{(p)}[\Sigma_n]$-linear maps
$y_v \colon \Lambda^{v+1}V_0\to C'_v\otimes\mathbb Q$ with
$p^{2v}\operatorname{im}(y_v)\subseteq C'_v,$ $[y_0(u_i)]=w,$
and $\partial y_v=y_{v-1}\partial_\Delta$ for $v>0.$
\end{itemize}
\end{lemma}
\begin{proof}\leavevmode
\begin{itemize}
\item[\textup{(1)}] Since $E(\Sigma_n)$ is contractible and $B_*$ is free over $\mathbb Z_{(p)},$
we deduce from the K\"unneth formula and Lemma~\ref{lf:config:1} that
$$C_*(E(\Sigma_n);\mathbb Z_{(p)})\otimes B_*\otimes\mathsf D_*$$ has homology only in degree zero.
By Lemma~\ref{lf:transfer-map}\textup{(1)}, we obtain the augmentation isomorphism
$B_*\otimes\operatorname{Sym}^k J_0\cong H_0\mathbb Y_{\mathrm{conf}},$ proving exactness of \eqref{lf:aug}.
The group $\mathcal S=\operatorname{Stab}_{\Sigma_n}(i)$ acts simply transitively
on the left-normed brackets $$[\cdots[[i,\sigma(2)],\sigma(3)],\ldots,\sigma(n)]$$
for $\sigma(1)=i.$ Thus $B_*\cong\mathfrak l(n)\otimes\mathrm{sgn}$ is free over $\mathbb Z_{(p)}[\mathcal S],$
even after tensoring diagonally with a $\mathbb Z_{(p)}$-free module.
Hence every term of \eqref{lf:aug}, including $H_0\mathbb Y_{\mathrm{conf}},$ is projective over $\mathbb Z_{(p)}[\mathcal S].$
Split successively from $H_0\mathbb Y_{\mathrm{conf}}$ since each $(\ker\partial)_v$ is a projective summand.
By $\mathcal S$-linearity of $s_i,$ we see that $\sigma s_i\sigma^{-1}$ depends only on
$\sigma\mathcal S,$ hence on $\sigma(i).$
\item[\textup{(2)}] Throughout the recursion \eqref{lf:aveG}, the maps $y_v$ take values
in the rationalization of \eqref{lf:aug} with its augmented differential $\partial.$
Start with $y_{-1}(1)=w$ and use the sections of \textup{(1)} to define the average
\begin{equation}\label{lf:aveG}
  y_v(u_{i_0}\wedge\cdots\wedge u_{i_v})
  =\frac{1}{v+1}\sum_{j=0}^v s_{i_j} y_{v-1}
   \big(\partial_\Delta(u_{i_0}\wedge\cdots\wedge u_{i_v})\big).
\end{equation}
We have $y_0(u_i)=s_iw.$ For $v>0,$ we obtain by induction
$$\partial y_{v-1}\partial_\Delta=y_{v-2}\partial_\Delta^2=0.$$
Since $\partial s_{i_j}=\operatorname{id}_{\ker\partial}$ in \eqref{lf:aug},
we obtain $\partial y_v=y_{v-1}\partial_\Delta.$
In \eqref{lf:aveG}, $\partial_\Delta$ omits $u_{i_a}$ with sign $(-1)^a$ for $0\leq a\leq v.$
The identities $s_{\sigma(i)}=\sigma s_i\sigma^{-1}$ and $\sigma w=w$ give $\Sigma_n$-equivariance of $y_v.$
After completing \eqref{lf:aveG}, apply $\mathsf D_*\to N_*\otimes\mathbb Q$ of Lemma~\ref{lf:config}\textup{(2)}
to the last factor. For the rest of this proof, $y_v$ denotes the composite into
$C'_v\otimes\mathbb Q$ for $0\leq v<n$, and $\partial$ denotes the differential on $C'_*\otimes\mathbb Q$.
Since $\mathsf D_t$ maps into $p^{-t}N_t$ for $t\leq v,$ we have $(v+1)!\,p^v\operatorname{im}(y_v)\subseteq C'_v.$
By Legendre's formula, we have $$\mathrm{val}_p((v+1)!)+v\leq v/(p-1)+v\leq2v.$$
The inclusion on $H_0$ in Lemma~\ref{lf:config}\textup{(2)} gives the equality $[y_0(u_i)]=w.$\qedhere
\end{itemize}
\end{proof}

For $\mathcal G$ take $\mathbb Y=\Sigma^\infty Q_+$ and $C'_*=C_*(Q;\mathbb Z_{(p)}),$ the normalized homogeneous
bar complex of $\mathcal G$ with all chain groups in degrees $>D$ set to zero.
The group $\mathcal G$ acts freely by translation on nondegenerate simplices
$(i_0,\ldots,i_v)\in\mathcal G^{v+1}.$ Index $u_i$ by $i\in\mathcal G$
as in Notation~\ref{not:Q}. Order $\mathcal G$ lexicographically
using $0<1<\cdots<p-1$ in each coordinate. For $0\leq v<D,$ define $L_v \colon \Lambda^{v+1}V_0\to C'_v$
by $$L_v(u_{i_{\sigma(0)}}\wedge\cdots\wedge u_{i_{\sigma(v)}})=\mathrm{sgn}(\sigma)(i_0,\ldots,i_v)$$
for $i_0<\cdots<i_v$ and permutations $\sigma$ of $\{0,\ldots,v\}.$

For $0\leq v<D,$ the extra degeneracy
\[
 s_{-1}\colon C'_v\longrightarrow C'_{v+1},\qquad
 (i_0,\ldots,i_v)\longmapsto(1,i_0,\ldots,i_v)
\]
inserts the identity $1\in\mathcal G.$ In the normalized complex $C'_*,$ we have
\[
 s_{-1}(1,i_1,\ldots,i_v)=(1,1,i_1,\ldots,i_v)=0
\]
because the first two entries coincide. Take $$L_D=s_{-1}L_{D-1}\partial_\Delta$$
and $L_v=0$ for $v>D.$

In the case of $\mathcal G$, we shall estimate the denominator of $y_D$ separately.
\begin{lemma}
For $0\leq v<n,$ define the averages over $\mathcal G$ by the formula\label{lem:classes:3}
\begin{equation}\label{lf:aveE}
    y_v=p^{-s}\sum_{\sigma\in \mathcal G}\sigma L_v\sigma^{-1}.
\end{equation}
\begin{itemize}
\item[\textup{(1)}] The maps $y_v\colon\Lambda^{v+1}V_0\to C'_v\otimes\mathbb Q$
are $\mathbb Z_{(p)}[\mathcal G]$-linear and satisfy
$\partial y_v=y_{v-1}\partial_\Delta$ for $0<v<n$ and $[y_0(u_i)]=1.$
Moreover, we have $p^v\operatorname{im}(y_v) \subseteq C'_v$ for $0\leq v<D$
and $p^s\operatorname{im}(y_D) \subseteq C'_D.$
\item[\textup{(2)}] For $r$ as in Theorem~\ref{thm:main}, we have
$p^{rD}\operatorname{im}(y_D)\subseteq p^{\tau(D)}C'_D$ by the estimate
\begin{equation}\label{lf:denominator}
    s+\tau(D)\leq rD .
\end{equation}
\end{itemize}
\end{lemma}
\begin{proof}\leavevmode
\begin{itemize}
\item[\textup{(1)}] Deleting $i_j$ preserves order, so we have $\partial L_v=L_{v-1}\partial_\Delta$
for $0<v<D.$ Since $\partial L_{D-1}\partial_\Delta=0$ and $D-1>0,$
we deduce from $\partial s_{-1}+s_{-1}\partial=\operatorname{id}$ that
$\partial L_D=L_{D-1}\partial_\Delta.$ Since $\partial_\Delta^2=0,$ we also have $L_D\partial_\Delta=0.$
Averaging in \eqref{lf:aveE} yields the chain identity $\partial y_v=y_{v-1}\partial_\Delta$ for $v>0,$
$\mathcal G$-equivariance of $y_v,$ and $p^s\operatorname{im}(y_v)\subseteq C'_v.$
For $v=0,$ we have $\sigma L_0\sigma^{-1}(u_i)=(i)$ of augmentation one.
For $v<\min(D,s)$ the order of $$\sigma^{-1}i_0,\ldots,\sigma^{-1}i_v$$ depends only on coordinates
where two vertices first differ. The number of distinct prefixes starts at one,
increases at each such coordinate, and never exceeds $v+1.$
Thus $\sigma L_v\sigma^{-1}(u_{i_0}\wedge\cdots\wedge u_{i_v})$ depends on at most $v$ coordinates of $\sigma,$
giving multiplicities divisible by $p^{s-v}$ in \eqref{lf:aveE}.
For $s\leq v<D,$ we have $p^s\mid p^v.$
\item[\textup{(2)}] Recall from the convention preceding \eqref{eq:costs} that
$$M=p^{4z_0}-1\quad\text{and}\quad D=(2p-2)M.$$
By \eqref{lf:tau}, we have $\tau(D)=D+M+1=(2p-1)M+1$ since
$$\lfloor D/(2p-2)\rfloor=M.$$
From \eqref{eq:parameters} we obtain $s=b+c=3(a-\rho-z_0)+2\rho+7z_0+4.$
We bound $\rho+4z_0$ and $a-\rho-z_0$ separately by \eqref{eq:losses}.
For $p=2,$ we use $D=2M$ and \eqref{eq:losses} to obtain the bound
\[
 \begin{aligned}
  s+\tau(D)&\leq3(4D+3)+2(5M/2-4z_0)+7z_0+4+3M+1\\
           &=16D+14-z_0
           \leq16D.
 \end{aligned}
\]
For $p\geq3,$ we deduce from \eqref{eq:losses} and $M=D/(2p-2)$ the bound
\[
 s+\tau(D)\leq
 D\left(7+\frac3{p-2}+\frac3{2(p-1)}
    +\frac1{(p-1)^2}\right)+11-z_0 .
\]
The coefficient of $D$ decreases for $p\geq3$ and takes
the values $11,$ $135/16,$ and $709/90$ at $p=3,$ $p=5,$ and $p=7,$ respectively.
Since $z_0\geq14,$ we obtain \eqref{lf:denominator} by rounding up to $11,$ $9,$ and $8.$\qedhere
\end{itemize}
\end{proof}

To apply Proposition~\ref{lf:lift}, we verify \eqref{lf:chains} for $F=\Sigma_n$ and $F=\mathcal G.$

\begin{proposition}\label{lem:classes}
For each $\gamma\in P^{\Sigma_n},$ there exist $x$ and $c(1)$ satisfying
\eqref{lf:classes} for all $1\leq i\leq n.$
\end{proposition}
\begin{proof}
For $\Sigma_n,$ Lemma~\ref{lem:classes:1}\textup{(2)} gives \eqref{lf:chains} since
$r\geq4$ and $$rv-2v\geq2v\geq\tau(v)$$ for $0\leq v<n.$
For $\mathcal G,$ apply Lemma~\ref{lem:classes:3}\textup{(1)} with
$rv-v\geq3v\geq\tau(v)$ for $0\leq v<D$ and Lemma~\ref{lem:classes:3}\textup{(2)}
with $rD-s\geq\tau(D).$ For $\mathcal G$ we have $y_v=0$ for $v>D.$
The complexes $$C_*(E(\Sigma_n);\mathbb Z_{(p)})\otimes B_*\otimes N_*$$ and $C_*(Q;\mathbb Z_{(p)})$ are
nonnegative and degreewise projective over $\mathbb Z_{(p)}[\Sigma_n]$ and $\mathbb Z_{(p)}[\mathcal G],$ respectively.
By \eqref{lf:aveG} and \eqref{lf:aveE}, we have $[y_0(u_i)]=w$ for $\Sigma_n$
and $[y_0(u_i)]=1$ for $\mathcal G.$

Apply Proposition~\ref{lf:lift} with $(F,\mathbb Y)=(\Sigma_n,\mathbb Y_{\mathrm{conf}})$ and
$(F,\mathbb Y)=(\mathcal G,\Sigma^\infty Q_+)$ to obtain the respective classes
\[
 c(0)\in\pi_0((\mathbb Y_{\mathrm{conf}}\wedge \mathbb W^\vee)_{h\Sigma_n})\quad\text{and}\quad
 c(1)\in\pi_0((Q_+\wedge \mathbb W^\vee)_{h\mathcal G}).
\]
Smashing \eqref{lf:realize} with $\mathbb W^\vee$ induces the map
$$(\Sigma^e \mathbb Y_{\mathrm{conf}}\wedge \mathbb W^\vee)_{h\Sigma_n}\to(\Sigma^n\mathbb B_{\mathrm{Lie}}\wedge\mathbbm{t}\wedge \mathbb W^\vee)_{h\Sigma_n}.$$
Let $x$ be the image of $\Sigma^e c(0)$ on $\pi_e.$
By Lemma~\ref{lf:transfer-map}\textup{(3)}, we have $w\mapsto\gamma$ in \eqref{lf:H0}.
Naturality of $\mathrm{tr}_{\Sigma_n}$ for \eqref{lf:realize} and of $\mathrm{tr}_{\mathcal G}$ for $Q\to *$
gives \eqref{lf:classes}.
\end{proof}

\subsubsection{The image of the transfer and the bound on
\texorpdfstring{$\exp G_0\cdot\exp G_1$}{exp G₀ · exp G₁}}

We use the exact sequences in \eqref{eq:two-sequences} to construct $z$ and $\widetilde z$ in \eqref{eq:lifts}.

\begin{proposition}\label{prop:transfer}
For $G_0$ and $G_1$ in \eqref{eq:groups}, we have the inclusion
\[
    (\exp G_0\cdot\exp G_1)P^{\Sigma_n} \subseteq p^{2r}\Lambda .
\]
\end{proposition}
\begin{proof}
Fix $\gamma\in P^{\Sigma_n}$ and take $x$ and $c(1)$ from Proposition~\ref{lem:classes}.
Recall from \eqref{eq:Moore-fiber} that the fiber inclusion $\xi\colon\mathbb W\to\mathbb S$
for $i^{\wedge n}$ has dual $\xi^\vee\colon\mathbb S\to\mathbb W^\vee.$
By exactness in \eqref{eq:two-sequences} and $(\exp G_i)G_i=0$ for
$i=0,1,$ we may successively choose
$$z\in\pi_e((\Sigma^n\mathbb B_{\mathrm{Lie}}\wedge\mathbbm{t})_{h\Sigma_n})\quad\text{and}\quad \widetilde z\in\pi_e((\Sigma^n\mathbb B_{\mathrm{Lie}}\wedge\mathbbm{t}\wedge \mathbb W)_{h\Sigma_n})$$
satisfying the equations
\begin{equation}\label{eq:lifts}
 \xi^\vee_*z=(\exp G_0)x\quad\text{and}\quad \xi_*\widetilde z=(\exp G_1)z .
\end{equation}
Apply $\mathrm{tr}_{\Sigma_n}$ to $\xi^\vee_*z=(\exp G_0)x$ and project by $1\wedge p_i.$
By \eqref{eq:Moore-cube}, we infer that $p^r\mathrm{tr}_{\Sigma_n} z=(\exp G_0)\gamma$ in $P.$

Recall from the convention before \eqref{eq:transfer-image} that $\mathrm{tr}_{\Sigma_n}$
is the norm to homotopy fixed points followed by evaluation.
Restrict $\mathrm{norm}_*(\widetilde z)$ along the homomorphism
\[
  \pi_e((\Sigma^n\mathbb B_{\mathrm{Lie}}\wedge\mathbbm{t}\wedge\mathbb W)^{h\Sigma_n})
  \longrightarrow\pi_e((\Sigma^n\mathbb B_{\mathrm{Lie}}\wedge\mathbbm{t}\wedge\mathbb W)^{h\mathcal G}).
\]
Evaluating this restriction gives the class $\mathrm{tr}_{\Sigma_n}\widetilde z.$
Since $\mathbb W$ is finite, we use the equivalence
\[
  (\Sigma^n\mathbb B_{\mathrm{Lie}}\wedge\mathbbm{t}\wedge\mathbb W)^{h\mathcal G}
  \simeq\operatorname{Map}(\mathbb W^\vee,\Sigma^n\mathbb B_{\mathrm{Lie}}\wedge\mathbbm{t})^{h\mathcal G}
\]
to obtain a $\mathcal G$-map $\Sigma^e \mathbb W^\vee\to \Sigma^n\mathbb B_{\mathrm{Lie}}\wedge\mathbbm{t}$ whose underlying map is adjoint to
$\mathrm{tr}_{\Sigma_n}\widetilde z.$ Smash this $\mathcal G$-map with $Q_+$ and take $\mathcal G$-homotopy orbits.
Apply the induced map to $\Sigma^e c(1)$ and then apply the composite \eqref{eq:transfer-image}.
We use $\operatorname{ev}$ for the Spanier--Whitehead pairing followed by projection to $P$ in \eqref{eq:transfer-quotient}.
By naturality of $\mathrm{tr}_{\mathcal G},$ we obtain the class
$$y=\operatorname{ev}(\mathrm{tr}_{\Sigma_n}\widetilde z,\bar c)\in\Lambda.$$
\enlargethispage{15pt}
Since $(\mathbb S/p^r)\wedge H\mathbb Q\simeq0,$ we see that
$\xi^\vee\colon\mathbb S\to \mathbb W^\vee$ is a rational equivalence.
By \eqref{eq:Moore-cube}, we have $p_i\xi^\vee=p^r\operatorname{id}_{\mathbb S},$
so $(p_i)_*$ is injective over $\mathbb Q.$ By \eqref{lf:classes}, we have
$(p_i)_*(p^r\bar c)=(p_i)_*(\xi^\vee)_*(1)=p^r,$ so we obtain $p^r\bar c=(\xi^\vee)_*(1)$ in $\pi_0\mathbb W^\vee\otimes\mathbb Q.$
\mbox{Evaluation at $(\xi^\vee)_*(1)$ uses}
\[
 1\wedge\xi\colon \Sigma^n\mathbb B_{\mathrm{Lie}}\wedge\mathbbm{t}\wedge\mathbb W
 \to\Sigma^n\mathbb B_{\mathrm{Lie}}\wedge\mathbbm{t}.
\]
By naturality of $\mathrm{tr}_{\Sigma_n}$ and \eqref{eq:lifts}, we obtain the identity in $P\otimes\mathbb Q$
\[
  p^{2r}y
  =p^r\operatorname{ev}(\mathrm{tr}_{\Sigma_n}\widetilde z,(\xi^\vee)_*(1))
  =p^r(\exp G_1)\mathrm{tr}_{\Sigma_n} z
   =(\exp G_0\cdot\exp G_1)\gamma .
\]
Since $P$ is torsion-free, we have
$(\exp G_0\cdot\exp G_1)\gamma=p^{2r}y\in p^{2r}\Lambda.$
\end{proof}

To bound $\exp G_0\cdot\exp G_1$ from below, we apply $\lambda_0.$

\begin{proposition}\label{prop:bound}
For $p$ and $r$ as in Theorem~\ref{thm:main}, the product $\exp G_0\cdot\exp G_1$
in \eqref{eq:groups} is unbounded over powers $n>1$ of $p$ and integers $e\geq n.$
\end{proposition}
\begin{proof}
For each $z_0\geq14,$ choose $n$ and $e$ by \eqref{eq:parameters}.
Apply $\lambda_0$ to the inclusion $$(\exp G_0\cdot\exp G_1)P^{\Sigma_n}\subseteq p^{2r}\Lambda$$ in Proposition~\ref{prop:transfer}.
By Proposition~\ref{prop:functional}, we obtain the inclusions
\[
 (\exp G_0\cdot\exp G_1)\mathbb Z_{(p)} \subseteq p^{2r}\lambda_0(\Lambda)    \subseteq
   p^{2r+z_0}\mathbb Z_{(p)} .
\]
We conclude that $\exp G_0\cdot\exp G_1\geq p^{2r+z_0}$
for arbitrarily large $z_0.$
\end{proof}

\section{From Goodwillie layers to \texorpdfstring{$\pi_*(K)$}%
 {π\_*(K)}}
\label{sec:homotopy-groups}
Throughout this section we work $p$-locally unless we explicitly state otherwise.

For $p$ and $r$ as in Theorem~\ref{thm:main}, we use the Goodwillie tower
and Proposition~\ref{prop:retract} to embed each of the groups $G_0$ and $G_1$ in $\pi_j(K)$ for
infinitely many $j$. Together with Proposition~\ref{prop:bound}, these
embeddings yield Theorem~\ref{thm:main} and hence Corollary~\ref{cor:attachment}.

More precisely, we seek embeddings
\[
 G_i\hookrightarrow\pi_{nb+e+i}(Y_{b+i+1})\otimes\mathbb Z_{(p)}
\]
for arbitrarily large $b$.
\enlargethispage{24pt}
We choose $b$ using the internal degrees of
$\operatorname{Tor}^{\mathcal A}_s(\mathbb Z/p,H^*\mathbb F)$ for the subquotients
$\mathbb F$ of the lower layers in Lemma~\ref{tw:filtrations}\textup{(2)}.
In the proof of Proposition~\ref{prop:injection}, this choice places the image of
\eqref{tw:boundary} in a zero stage of the Adams filtration on
$\pi_{nb+c}\mathcal L_n(\Sigma^b\mathbb E).$

The table below gives the reader a summary of the main notation used
in this section. It omits notation already listed in
Sections~\ref{sec:prelim}, \ref{sec:transfer-filtration}, and~\ref{sec:exponent-bound}.
In general, we also omit symbols previously highlighted under the heading
\textbf{Notation}.
\par
\begingroup
\small
\microtypesetup{protrusion=false}
\setlength{\tabcolsep}{0pt}
\renewcommand{\arraystretch}{1.00}
\setlength{\LTleft}{0pt}
\setlength{\LTright}{0pt}
\setlength{\LTpre}{9pt}
\setlength{\LTpost}{0pt}
\ifdefined\LTcaptype
  \renewcommand{\LTcaptype}{}
  \stepcounter{LT@tables}
\else
  \addtocounter{table}{-1}
\fi
\begin{longtable}{@{}>{\raggedright\arraybackslash}p{47pt}%
 @{\hspace{6pt}}>{\raggedright\arraybackslash}p{218pt}%
 @{\hspace{7pt}}>{\raggedright\arraybackslash}p{82pt}@{}}
\multicolumn{3}{@{}c@{}}{%
  \textbf{Notation for Section~\ref*{sec:homotopy-groups}}}\\[5pt]
\toprule
\textbf{Symbol} & \textbf{Meaning} & \textbf{Source}\\
\midrule
\endfirsthead
\multicolumn{3}{@{}c@{}}{%
  \textbf{Notation for Section~\ref*{sec:homotopy-groups}}
  \textit{(continued)}}\\[5pt]
\toprule
\textbf{Symbol} & \textbf{Meaning} & \textbf{Source}\\
\midrule
\endhead
\bottomrule
\endfoot

\addlinespace[3.40pt]
$\mathcal Z$ &
  $(\mathbb Z/p)[\mathbf x_1,\ldots,\mathbf x_v]$, graded by $|\mathbf x_i|=1$
  through Proposition~\ref{dg:polynomial}. &
  Before~\eqref{dg:forms}\\
\addlinespace[3.40pt]
$\mathfrak{z}$ &
  $nb+c+1$ with $b$ and $c$ chosen independently of those in
  \eqref{eq:parameters}. &
  After~\eqref{dg:weight}\\
\addlinespace[3.40pt]
$\mathcal L_j$ &
  $\mathcal L_j\mathbb E=(\partial_j\mathrm{id}
  \wedge\mathbb E^{\wedge j})_{h\Sigma_j}$. &
  Subsection~\ref{sec:layers}\\
\addlinespace[3.40pt]
$F_i$ &
  $\operatorname{fib}(Y_i\to Z_i)$ for the maps in \eqref{tw:square}, with
  $F_0=F$. &
  Lemma~\ref{tw:lift-fibers}\textup{(2)}\\
\addlinespace[3.40pt]
$\mathscr L$ &
  $\prod_{\lambda\in I}\ell_\lambda^{p^{b_\lambda}}$ for a finite list of nonzero
  linear forms $\ell_\lambda\in\mathcal Z$, possibly repeated, and integers
  $b_\lambda\geq0$. &
  \eqref{dg:forms}\\
\addlinespace[3.40pt]
$Z_i$ &
  $\Omega^\infty\Sigma\big(\mathbb U^{\wedge i}
  \wedge\mathcal L_j(\Sigma^b\mathbb E)\big)$ for $0\leq i\leq m+d^\prime$. &
  After~\eqref{tw:input}\\
\addlinespace[3.40pt]
$R(X)$ &
  $H(\mathbb Z/p)\wedge\Sigma^\infty_+X$ for a space $X$. &
  Before Lemma~\ref{tw:lift:3}\\
\addlinespace[3.40pt]
$\mathbf y$ &
  $(\mathbf y_1,\ldots,\mathbf y_v)=(\mathbf x_1^p,\ldots,\mathbf x_v^p)$. &
  Before Lemma~\ref{dg:polynomial:3}\\
\addlinespace[3.40pt]
$\mathbb F$ &
  A subquotient $\Sigma^\tau\mathcal L_i(\Sigma^m\mathbb S)$ in the refined
  filtration, with $m$ odd and $\tau\in\{0,1\}$. &
  Lemma~\ref{tw:filtrations}\textup{(2)}\\
\addlinespace[3.40pt]
$\mathcal P$ &
  $\mathcal A$ for $p=2$ and the subalgebra of $\mathcal A$ generated by the
  reduced powers $P^i$ for $p>2$. &
  Remark~\ref{rem:steenrod}\\
\addlinespace[3.40pt]
$\mathcal A$ &
  The mod $p$ Steenrod algebra. &
  Lemma~\ref{lf:filtration}\textup{(1)}\\
\addlinespace[3.40pt]
$m$ &
  $(n+1)\ell$ in the sequence $Y_{m+d^\prime}\to\cdots\to Y_0$, with $\ell\geq1$,
  $m+d^\prime\leq r_0$, and $\mathfrak{z}+\ell<p^n(b+d_0)$. &
  Before~\eqref{tw:input}\\
\addlinespace[3.40pt]
$\mathbf d_i$ &
  The primitive element of $\mathcal P$ dual to the polynomial generator
  $\xi_{i+1}$ of $\mathcal P_*$ for $i\geq0$. &
  Before Lemma~\ref{dg:polynomial:2}\\
\addlinespace[3.40pt]
$\mathrm{wt}(t)$ &
  The least number of terms $\pm p^i$ with $i\geq0$ needed to express $t$ as a
  sum. &
  Subsection~\ref{sec:digits}\\
\addlinespace[3.40pt]
$\mathcal E$ &
  The Hopf subalgebra of $\mathcal P$ generated by $\mathbf d_i$ for $i\geq0$.
  &
  Before Lemma~\ref{dg:polynomial:2}\\
\addlinespace[3.40pt]
$\mathscr L_0$ &
  $\prod_{0\neq\ell\in\mathcal Z_1}\ell^{n_\ell\bmod p}$, where $n_\ell$
  counts the factors in \eqref{dg:forms} with $\ell_\lambda=\ell$ and
  $b_\lambda=0$. &
  Before Lemma~\ref{dg:polynomial:2}\\
\addlinespace[3.40pt]
$\mathbf w_{v+j}$ &
  $\mathbf d_{v+j}+\sum_{i=0}^{v-1}\theta_i^{p^j}\mathbf d_{j+i}$ for
  $j\geq0$. &
  \eqref{dg:linear} and~\eqref{dg:relations}\\
\addlinespace[3.40pt]
$M$ &
  The ideal $(\mathscr L/\mathscr L_0)\mathcal Z$ viewed as a left
  $\mathcal P$-module. &
  Lemma~\ref{dg:polynomial:3}\\
\addlinespace[3.40pt]
$a_j$ &
  The total exponent of $\mathbf w_{v+j}$ in the $\ell$ bar slots. &
  Lemma~\ref{dg:polynomial:5}\textup{(2)}\\
\addlinespace[3.40pt]
$m$ &
  The odd suspension degree $ub^\prime+w$ in $\mathbb F$, with $iu=j$ in the
  refined filtration. &
  Lemma~\ref{tw:filtrations}\textup{(2)}\\
\addlinespace[3.40pt]
$\mathbb J_i$ &
  For $0\leq i\leq m-n$, the unital algebra $H(\mathbb Z/p)\oplus\mathbb I_i$
  obtained by adjoining a unit to $\mathbb I_i$. &
  Lemma~\ref{tw:kuhn-bar}\\
\addlinespace[3.40pt]
$\partial_i$ &
  The partial derivative $\partial/\partial\mathbf x_i$ for $1\leq i\leq v$. &
  Lemma~\ref{dg:polynomial:4}\\
\addlinespace[3.40pt]
$w$ &
  $1+\sum_{\alpha=1}^u(d_\alpha-1)$ for a Lyndon word on cells of dimensions
  $d_1,\ldots,d_u$ before refinement. &
  Lemma~\ref{tw:filtrations}\textup{(1)}\\
\addlinespace[3.40pt]
$\mathbb I_i$ &
  $H(\mathbb Z/p)\wedge I^{p^n}\big(\mathbb U^{\wedge i}
  \wedge\mathcal L_j(\Sigma^b\mathbb E)\big)$ for $0\leq i\leq m-n$. &
  Lemma~\ref{tw:kuhn-bar}\\
\addlinespace[3.40pt]
$E^2_{u,\ell}$ &
  $\operatorname{Tor}^{\overline{\mathcal P}}_u(\mathbb Z/p,
  \operatorname{Tor}^{\mathcal E}_\ell(\mathbb Z/p,M))$ for a bounded-below
  left $\mathcal P$-module $M$. &
  \eqref{dg:ss}\\
\addlinespace[3.40pt]
$\mathcal N_\ell$ &
  $\operatorname{Tor}^{\mathcal H}_\ell(\mathbb Z/p,\Sigma^q\mathscr L\mathcal Z)$
  for $p>2$, $0\leq q\leq v$, and $\ell\geq0$. The notation suppresses $q$. &
  Lemma~\ref{dg:exterior}\\
\addlinespace[3.40pt]
$h_\alpha$ &
  Integers satisfying $1\leq n-j\leq h_\alpha\leq n$ and
  $\mathrm{wt}(\sum_\alpha h_\alpha p^{v_\alpha})\leq N$. &
  \eqref{tw:weight}\\
\end{longtable}
\endgroup

\addtocontents{toc}{\protect\begingroup\protect\samepage}

\subsection{Internal degrees in
\texorpdfstring{$\operatorname{Tor}$}{Tor} over the Steenrod algebra}
\label{sec:digits}
\addtocontents{toc}{\protect\endgroup}

Use mod $p$ homology and cohomology in Subsections~\ref{sec:digits}--\ref{sec:unstable}.
For $t\in\mathbb Z,$ let $\mathrm{wt}(t)$ be the least number of terms
$\pm p^i$ with $i\geq0$ summing to $t.$ Then we have $\mathrm{wt}(0)=0,$
$\mathrm{wt}(-t)=\mathrm{wt}(t),$ $\mathrm{wt}(p^it)\leq\mathrm{wt}(t),$ and,
by concatenation, $\mathrm{wt}(s+t)\leq\mathrm{wt}(s)+\mathrm{wt}(t).$

\begin{rem}\label{rem:steenrod}
For $p=2,$ we take $\mathcal P=\mathcal A$ and write
$P^i=\mathit{Sq}^i$ for $i\geq0$ in Subsection~\ref{sec:digits}.

For $p>2,$ let $\mathcal P\subseteq\mathcal A$ be the subalgebra
generated by the reduced powers $P^i$ $(i\geq0).$
The operations $P^i$ and the Bockstein $\beta$ generate $\mathcal A$
\cite[Section~2, p.~153]{Milnor}. Since $|P^i|=2i(p-1)$ and $|\beta|=1,$
we have $\beta\notin\mathcal P$ and $\mathcal P\subsetneq\mathcal A.$
By \cite[Theorems~4a and~4b]{Milnor}, we obtain a graded algebra
retraction of $\mathcal P\hookrightarrow\mathcal A$ with kernel $\mathcal A\beta\mathcal A$
\[
 \mathcal A\to\mathcal P,\quad
 P^i\mapsto P^i\quad\text{for }i\geq0\quad\text{and}\quad \beta\mapsto0.
\]

As in Corollary~\ref{cor:attachment}, we use the degree-$(2p-2)$ operation
\[
 \begin{aligned}[b]
  \mathcal Q^1&=\mathit{Sq}^2,&&\text{if }p=2\\
  \text{and}\quad\mathcal Q^1&=P^1,&&\text{if }p>2.
 \end{aligned}
 \qedhere
\]
\end{rem}

At odd primes we halve internal degrees through Proposition~\ref{dg:polynomial},
but we compute Koszul signs using the original topological degrees. Thus we have
$$|P^i|=i(p-1).$$
Let $\mathcal Z=(\mathbb Z/p)[\mathbf x_1,\ldots,\mathbf x_v]$, graded by
$|\mathbf x_i|=1$ for $1\leq i\leq v$. Define the total operation $R_{\mathbf z}$ by
\[
 R_{\mathbf z}:=\sum_{j\geq0}P^j\mathbf z^j\in\mathcal P[[\mathbf z]].
\]
On $\mathcal Z$, the action of $R_{\mathbf z}$ is given by
\[
 R_{\mathbf z}\colon\mathcal Z\rightarrow\mathcal Z[[\mathbf z]],
 \qquad f\mapsto\sum_{j\geq0}P^j(f)\mathbf z^j.
\]
By the Cartan formula, we see that $R_{\mathbf z}$ is a ring homomorphism.
The instability conditions give the formula
\[
 R_{\mathbf z}(\mathbf x_i)=\mathbf x_i+\mathbf z\mathbf x_i^p
 \qquad(1\leq i\leq v).
\]
At $p=2,$ we have $P^1\mathbf x_i=\mathit{Sq}^1\mathbf x_i=\mathbf x_i^2$
and $\mathit{Sq}^2\mathbf x_i=0.$ For a finite list of nonzero linear forms
$\ell_\lambda\in\mathcal Z,$ possibly repeated, form the product
\begin{equation}\label{dg:forms}
     \mathscr{L} =\prod_{\lambda\in I}(\ell_\lambda)^{p^{b_\lambda}},
    \quad\text{where }b_\lambda\geq0\text{ for each }\lambda\in I.
\end{equation}

As $|I|$ may grow with $b$ in Proposition~\ref{prop:injection},
we seek the uniform bound
\begin{equation}\label{dg:weight}
 \operatorname{Tor}^{\mathcal P}_a(\mathbb Z/p, \mathscr{L}  \mathcal Z)_t\ne0
 \quad\Longrightarrow\quad
 t=\sum_{\lambda\in I'}p^{b_\lambda}+\varepsilon
\end{equation}
for some $I'\subseteq I$ with $\mathrm{wt}(\varepsilon)\leq C(v,a,p).$
In Subsections~\ref{sec:tower} and~\ref{sec:unstable},
we will choose $b$ and $c$ independently of \eqref{eq:parameters}. Let $\mathfrak{z}=nb+c+1$.
As in the paragraph preceding \eqref{tw:ext}, write $b=b_*+b'$.
Suppose that $b'$ is even and that $b'=\sum_\alpha p^{v_\alpha}$ with finitely many
distinct nonnegative exponents $v_\alpha$. In Lemma~\ref{tw:bound} we shall prove
that, for $1\leq j<n$, the condition
\[
 \operatorname{Ext}^{s,\mathfrak{z}+s}_{\mathcal A}(H^*\mathbb F,\mathbb Z/p)\ne0
\]
for some $\mathbb F$ as in Lemma~\ref{tw:filtrations}\textup{(2)}
and some $0\leq s\leq r_0$ implies \eqref{tw:weight}.
We shall choose the number and spacing of the $v_\alpha$ so that the weight bound
in \eqref{tw:weight} fails for all coefficients satisfying $n-j\leq h_\alpha\leq n.$

\subsubsection{Reduction to fewer variables}\label{dg:rank}

We prove \eqref{dg:weight} for $ \mathscr{L} \mathcal Z\otimes_{\mathcal Z}(I_1/I_2)$
with $I_2\subseteq I_1\subseteq\mathcal Z$ fixed homogeneous $\mathcal P$-stable ideals.
The bound may depend on $I_1/I_2$ but not on $(\ell_\lambda,b_\lambda)_{\lambda\in I}.$
We induct on $v$ for all $a\geq0$ simultaneously, then on $a$ for fixed $v.$
After the preliminary reductions in Lemmas~\ref{dg:polynomial:1} and~\ref{dg:polynomial:2},
we shall see that only the reduction \eqref{dg:repeat} from \eqref{dg:ss} preserves both
$v$ and $a,$ with $t'<t$ for $v>0.$
The ideal $ \mathscr{L} \mathcal Z$ is $\mathcal P$-stable by the formula
\[
 R_{\mathbf z} \mathscr{L} = \mathscr{L} \prod_{\lambda\in I}
 (1+\mathbf z\,(\ell_\lambda)^{p-1})^{p^{b_\lambda}}
\]
from \eqref{dg:forms}.
For a $\mathcal Z$-module $N$ with compatible $\mathcal P$-action,
use the Cartan formula on $ \mathscr{L} \mathcal Z\otimes_{\mathcal Z}N.$
Freeness of $ \mathscr{L} \mathcal Z$ over $\mathcal Z$ makes
$ \mathscr{L} \mathcal Z\otimes_{\mathcal Z}(-)$ exact even when $ \mathscr{L}  N=0.$
Let $\Delta_v=\prod_{\ell\in\mathcal Z_1\setminus\{0\}}\ell,$
so we obtain $|\Delta_v|=p^v-1$ and $\Delta_0=1.$
\pagebreak[3]

When $v>0$ and $I_2\ne0$, reduction modulo linear forms allows us to argue by induction on $v$.\par\nobreak

\begin{lemma}
Assume \eqref{dg:weight} for fewer than $v$ variables, all $a\geq0,$
and all fixed quotients $I_1/I_2$ as above. Then we have two reductions.\label{dg:polynomial:1}
\begin{itemize}
\item[\textup{(1)}] If $v>0$ and $I_2\ne0,$ we obtain
a finite $\mathcal P$-stable filtration of $I_1/I_2$ independent of $ \mathscr{L} .$
Each factor is a fixed shift $\Sigma^c$ of a quotient of stable ideals
in $\mathcal Z/\ell\mathcal Z$ with $c\geq0$ and $0\ne\ell\in\mathcal Z_1.$

\item[\textup{(2)}] For $I_2\ne0,$ we have \eqref{dg:weight} for
$ \mathscr{L} \mathcal Z\otimes_{\mathcal Z}(I_1/I_2)$ in every degree $a.$
For $I_2=0,$ it suffices to prove \eqref{dg:weight} for $ \mathscr{L} \mathcal Z$ in degree $a.$
\end{itemize}
\end{lemma}
\begin{proof}
For $0\ne\ell\in\mathcal Z_1,$ bars denote reduction modulo $\ell\mathcal Z.$
\begin{itemize}
\item[\textup{(1)}]
By Serre's theorem \cite[Propositions~2.1 and 3.2]{Bendel}, we have
$(\Delta_v)^m\in I_2$ for some $m\geq1,$ since $I_2$ contains a product
of nonzero linear forms or their squares. For odd $p,$ we use $\beta\mathcal Z=0.$
For $p=2,$ apply Serre's theorem to $I_2\cap(\mathbb Z/2)[\mathbf x_1^2,\ldots,\mathbf x_v^2],$
which contains the squares of all elements of $I_2.$
Order the factors of $(\Delta_v)^m$ as $\ell_1,\ldots,\ell_{m(p^v-1)}$ and filter $\mathcal Z/((\Delta_v)^m)$
by the images of $A\mathcal Z$ with
$A=\prod_{i<j}\ell_i.$ For $\ell=\ell_j,$ write $A=\ell^c A_0$ with
$\ell\nmid A_0.$
From the congruence $$R_{\mathbf z}\ell/\ell=1+\mathbf z\ell^{p-1}\equiv1\pmod{\ell\mathcal Z[[\mathbf z]]},$$
we obtain the $\mathcal P$-isomorphism
\begin{equation}\label{dg:restriction}
 A\mathcal Z/A\ell\mathcal Z\cong\Sigma^c\bar A_0\overline{\mathcal Z},
 \quad Au\mapsto\bar A_0\bar u .
\end{equation}
Intersect the filtration by $A\mathcal Z/((\Delta_v)^m)$ with
$I_1/((\Delta_v)^m)$ and project to $I_1/I_2.$
Under \eqref{dg:restriction}, the images of $I_2\cap A\mathcal Z\subseteq I_1\cap A\mathcal Z$
modulo $A\ell\mathcal Z$ correspond to nested stable ideals
in $\overline{\mathcal Z}=\mathcal Z/\ell\mathcal Z$ on $v-1$ variables, shifted by $c.$

\item[\textup{(2)}]
For $I_1=0,$ we have $ \mathscr{L} \mathcal Z\otimes_{\mathcal Z}(I_1/I_2)=0.$
For $v=0,$ we have $ \mathscr{L} =1$ and $I_1/I_2\in\{0,\mathbb Z/p\}.$
Assume $v>0$ and $I_1\ne0.$ For $I_2\ne0,$ reduce modulo the linear form $\ell$
of each filtration factor in \textup{(1)}. As in \eqref{dg:restriction}, we obtain
the $\mathcal P$-isomorphism
\[
  \mathscr{L} \mathcal Z\otimes_{\mathcal Z}\overline{\mathcal Z}
 \cong\Sigma^x\mu\overline{\mathcal Z},\quad\text{where}\enspace
 x=\sum_{\bar\ell_\lambda=0}p^{b_\lambda}\enspace\text{and}\enspace
 \mu=\prod_{\bar\ell_\lambda\ne0}(\bar\ell_\lambda)^{p^{b_\lambda}}.
\]
Include all $\lambda$ with $\bar\ell_\lambda=0$ in $I'$ and apply \eqref{dg:weight}
in $v-1$ variables to $\mu\overline{\mathcal Z}$ tensored over $\overline{\mathcal Z}$
with the corresponding unshifted quotient of ideals. Each shift $\Sigma^c$ increases
$\mathrm{wt}(\varepsilon)$ by at most $\mathrm{wt}(c).$ Now use exactness of
$ \mathscr{L} \mathcal Z\otimes_{\mathcal Z}(-)$ and the long exact sequences in
$\operatorname{Tor}^{\mathcal P}(\mathbb Z/p,-).$
For $I_2=0,$ we tensor the short exact sequence of graded $\mathcal Z$-modules
$$0\to I_1\to\mathcal Z\to\mathcal Z/I_1\to0$$
with the free module $ \mathscr{L} \mathcal Z$ of rank one over $\mathcal Z.$
The bound for $ \mathscr{L} \mathcal Z\otimes_{\mathcal Z}(\mathcal Z/I_1)$
in degree $a+1$ reduces \eqref{dg:weight} to $ \mathscr{L} \mathcal Z$ in degree $a.$\qedhere
\end{itemize}
\end{proof}

\subsubsection{Change of rings and the recurrence
\texorpdfstring{\eqref{dg:repeat}}{for the internal degree}}\label{dg:change}

For the polynomial generators $\xi_j$ of $\mathcal P_*$, let $P(A)$ be
the Milnor basis element dual to $\xi^A$. For $i\geq0$, let $\mathbf d_i\in\mathcal P$
be the primitive element dual to $\xi_{i+1}$. Then we have $|\mathbf d_i|=p^{i+1}-1$.

Let $\mathcal E\subseteq\mathcal P$ be the Hopf subalgebra generated by the elements
$\mathbf d_i$ for $i\geq0$. Define
\[
 \overline{\mathcal P}:=\mathcal P//\mathcal E.
\]For each $0\ne\ell\in\mathcal Z_1,$ let
$$
 n_\ell=\#\{\lambda\in I:b_\lambda=0,\ 
 \ell_\lambda=\ell\}.
$$
Thus $n_\ell$ counts the occurrences of $\ell$ among the factors
in \eqref{dg:forms} with $b_\lambda=0.$ By Euclidean division,
$$
 \ell^{n_\ell}
 =\bigl(\ell^{\lfloor n_\ell/p\rfloor}\bigr)^p
  \ell^{n_\ell\bmod p},
$$
where $n_\ell\bmod p$ denotes the least nonnegative remainder
upon division of $n_\ell$ by $p.$ Since every factor in
\eqref{dg:forms} with $b_\lambda>0$ is already a $p$th power,
we define
$$
 \mathscr L_0:=
 \prod_{0\ne\ell\in\mathcal Z_1}
 \ell^{n_\ell\bmod p}
$$
so that $\mathscr L/\mathscr L_0$ is a $p$th power in
$\mathcal Z.$\footnote{For example, take $p=3$ and $v=2.$
Suppose that the factors in \eqref{dg:forms} consist of eight
copies of $\mathbf x_1,$ five copies of $\mathbf x_2,$ and
one copy of $(\mathbf x_1+\mathbf x_2)^9.$ Since
$8=2\cdot3+2$ and $5=3+2,$ we obtain
$
 \mathscr L_0=\mathbf x_1^2\mathbf x_2^2
$ and $
 \mathscr L/\mathscr L_0
 =\bigl(\mathbf x_1^2\mathbf x_2
 (\mathbf x_1+\mathbf x_2)^3\bigr)^3.
$
The factor $(\mathbf x_1+\mathbf x_2)^9$ contributes nothing
to $\mathscr L_0$ since $9=3^2.$}

\pagebreak[3]
Dividing $\mathscr L$ by $\mathscr L_0$ reduces the problem to a principal ideal generated by a $p$th power.\par\nobreak

\begin{lemma}\label{dg:polynomial:2}
Under the hypothesis of Lemma~\ref{dg:polynomial:1}, we can deduce \eqref{dg:weight}
for $\mathscr L\mathcal Z$ from \eqref{dg:weight} for $(\mathscr L/\mathscr L_0)\mathcal Z$
in degree $a,$ possibly increasing $C(v,a,p).$
In $\mathscr L/\mathscr L_0,$ retain the factors with $b_\lambda>0$ and count each
group of $p$ copies of $\ell$ with $b_\lambda=0$ as one factor $\ell^p.$
For any bounded-below left $\mathcal P$-module $M,$ the quotient
$\mathcal P\to\overline{\mathcal P}$ gives the spectral sequence
\begin{equation}\label{dg:ss}
 E^2_{u,\ell}=\operatorname{Tor}^{\overline{\mathcal P}}_u
  (\mathbb Z/p,\operatorname{Tor}^{\mathcal E}_\ell(\mathbb Z/p,M))
 \Longrightarrow \operatorname{Tor}^{\mathcal P}_{u+\ell}(\mathbb Z/p,M).
\end{equation}
For $r\geq2,$ the differential $d_r$ has bidegree $(-r,r-1)$ and preserves internal degree.
\end{lemma}
\begin{proof}
For $\alpha=\prod_{0\ne\ell\in\mathcal Z_1}\ell^{\lfloor n_\ell/p\rfloor},$
we have $( \mathscr{L} / \mathscr{L} _0)^{1/p}=\alpha\prod_{b_\lambda>0}(\ell_\lambda)^{p^{b_\lambda-1}}.$
We use the exact sequence
\begin{equation}\label{dg:group}
 0\to  \mathscr{L}  \mathcal Z\to ( \mathscr{L} / \mathscr{L} _0)\mathcal Z\to
   ( \mathscr{L} / \mathscr{L} _0)\mathcal Z\otimes_{\mathcal Z}(\mathcal Z/ \mathscr{L} _0 \mathcal Z)\to0.
\end{equation}
For $ \mathscr{L} _0=1,$ we have $\mathcal Z/ \mathscr{L} _0\mathcal Z=0.$ Otherwise
Lemma~\ref{dg:polynomial:1}\textup{(2)} bounds $\mathrm{wt}(\varepsilon)$
in degree $a+1$ uniformly over the finitely many $ \mathscr{L} _0.$
By the long exact sequence in $\operatorname{Tor}^{\mathcal P}(\mathbb Z/p,-)$
for \eqref{dg:group}, we need only treat $( \mathscr{L} / \mathscr{L} _0)\mathcal Z$
in degree $a.$ Multiply the degree of each selected factor of $( \mathscr{L} / \mathscr{L} _0)^{1/p}$ by $p.$
The resulting degrees correspond to disjoint subsets of $I,$ with $p$ indices for each selected copy of $\ell$ in $\alpha$
and one for each selected $(\ell_\lambda)^{p^{b_\lambda-1}}$ with $b_\lambda>0.$
For $A=(a_1,a_2,\ldots)$ and the unit vector $e_{i+1},$
we deduce $$\mathbf d_iP(A)=(a_{i+1}+1)P(A+e_{i+1})$$ from Milnor's coproduct
\cite[Theorem~3, Corollary~4 and Appendix~1]{Milnor}.
Thus $\mathcal P$ is free with basis $P(pA)$ as a left module over
$$\mathcal E=\bigotimes_{i\geq0}(\mathbb Z/p)[\mathbf d_i]/((\mathbf d_i)^p).$$
The antipode preserves $\mathcal E,$ so $\mathcal P$ is also free as a right $\mathcal E$-module.
For the augmentation ideal $\mathcal E^+,$ the annihilator of
$\mathcal E^+\mathcal P$ in $\mathcal P_*$ is the Hopf subalgebra
$$(\overline{\mathcal P})_*=(\mathbb Z/p)[\xi_j^p:j\geq1].$$
For the group-like series $R_{\mathbf z},$ the inclusion $R_{\mathbf z}\mathcal E R_{\mathbf z}^{-1}\subseteq\mathcal E[[\mathbf z]]$ follows from the identity
\begin{equation}\label{dg:adj}
 R_{\mathbf z}\mathbf d_iR_{\mathbf z}^{-1}
  =\mathbf d_i+\mathbf z^{p^{i+1}}\mathbf d_{i+1}.
\end{equation}
The coefficients of $R_{\mathbf z}\mathbf d_iR_{\mathbf z}^{-1}$ are primitive,
hence determined on one generator $\mathbf x.$ Since $R_{\mathbf z}^{-1}\mathbf x-\mathbf x$ is a series in
$\mathbf x^p,$ we have $\mathbf d_i R_{\mathbf z}^{-1}\mathbf x=\mathbf d_i\mathbf x=\mathbf x^{p^{i+1}},$
proving \eqref{dg:adj}. Since $\mathcal P$ is free over $\mathcal E,$
we obtain \eqref{dg:ss} by change of rings \cite[Theorem~5.6.6]{Weibel}.
\end{proof}

\pagebreak[3]
To compute $\operatorname{Tor}^{\mathcal E}_\ell(\mathbb Z/p,M)$ in \eqref{dg:ss},
let $\mathbf y=(\mathbf y_1,\ldots,\mathbf y_v)$ with $\mathbf y_i=\mathbf x_i^p.$

\begin{lemma}\label{dg:polynomial:3}
For $M=( \mathscr{L} / \mathscr{L} _0)\mathcal Z,$ the following assertions hold.
\begin{itemize}
\item[\textup{(1)}] On $B(\mathbb Z/p,\mathcal E,M),$ let $\mathcal P$ act diagonally
by the adjoint action on each copy of $\mathcal E$ and the given left action on $M.$
On $\operatorname{Tor}^{\mathcal E}_\ell(\mathbb Z/p,M),$ this action factors through
$\overline{\mathcal P}$ and agrees with the action in \eqref{dg:ss}.
The differential on $B(\mathbb Z/p,\mathcal E,M)$ is linear over $(\mathbb Z/p)[\mathbf y].$

\item[\textup{(2)}] With diagonal action on the tensor product, we have
the $\overline{\mathcal P}$-isomorphism
\begin{equation}\label{dg:inner}
\begin{aligned}
 &\operatorname{Tor}^{\mathcal E}_\ell(\mathbb Z/p,M)\cong
 ( \mathscr{L} / \mathscr{L} _0)(\mathbb Z/p)[\mathbf y]\otimes_{(\mathbb Z/p)[\mathbf y]}
 \operatorname{Tor}^{\mathcal E}_\ell(\mathbb Z/p,\mathcal Z).
\end{aligned}
\end{equation}
Dividing degrees by $p$ via $\mathbf y_i\mapsto\mathbf x_i$ gives the isomorphism
$$( \mathscr{L} / \mathscr{L} _0)(\mathbb Z/p)[\mathbf y]\cong( \mathscr{L} / \mathscr{L} _0)^{1/p}\mathcal Z.$$
\end{itemize}
\end{lemma}
\begin{proof}
\leavevmode
\begin{itemize}
\item[\textup{(1)}]
Take a free $\mathcal P$-resolution $\mathscr P_\bullet\to M.$
In $B(\mathbb Z/p,\mathcal E,\mathscr P_\bullet),$ use the adjoint action
on $\mathcal E$ and the module action on $\mathscr P_\bullet.$
The Hopf identities give $\mathcal P$-linear augmentations to
$B(\mathbb Z/p,\mathcal E,M)$ and
$$\mathbb Z/p\otimes_{\mathcal E}\mathscr P_\bullet\cong\overline{\mathcal P}\otimes_{\mathcal P}\mathscr P_\bullet.$$
Exactness over $\mathbb Z/p$ gives a quasi-isomorphism to
$B(\mathbb Z/p,\mathcal E,M)$ in each bar degree, hence on total complexes by first-quadrant convergence.
Freeness of $\mathscr P_j$ over $\mathcal E$ gives a quasi-isomorphism to
$\mathbb Z/p\otimes_{\mathcal E}\mathscr P_\bullet.$
Since $\overline{\mathcal P}\otimes_{\mathcal P}\mathscr P_j$ is free over
$\overline{\mathcal P},$ we recover the $\overline{\mathcal P}$-action in \eqref{dg:ss}.
Since $\mathbf d_i\mathbf x_j^p=0,$ we obtain $(\mathbb Z/p)[\mathbf y]$-linearity
of all faces, including $\mathcal E\otimes M\to M.$

\item[\textup{(2)}]
In the bar construction for $(\mathbb Z/p)[\mathbf y]\otimes\mathcal E$
over $(\mathbb Z/p)[\mathbf y],$ move scalars to $M.$
By \textup{(1)}, we know that $\mathbf d_i$ commutes with multiplication by $ \mathscr{L} / \mathscr{L} _0.$
Tensor $B(\mathbb Z/p,\mathcal E,\mathcal Z)$ over $(\mathbb Z/p)[\mathbf y]$
with the free ideal $$(\mathscr L/\mathscr L_0)(\mathbb Z/p)[\mathbf y].$$
Multiplication on coefficients gives the complex $B(\mathbb Z/p,\mathcal E,M).$
By exactness, we obtain \eqref{dg:inner}.
Conjugation on $\mathcal E$ makes $\mathcal E\otimes M\to M$ equivariant by \eqref{dg:adj},
giving the diagonal action in \eqref{dg:inner}.
From $R_{\mathbf z}\mathbf y_i=\mathbf y_i+\mathbf z^p\mathbf y_i^p,$
we obtain $P^p\mathbf y_i=\mathbf y_i^p$ and $P^j\mathbf y_i=0$ for $0<j\ne p.$
The dual of Frobenius sends the class of $P^{pj}$ in $\overline{\mathcal P}$ to $P^j\in\mathcal P.$\qedhere
\end{itemize}
\end{proof}

For $\ell=0$ we isolate the contribution of $\prod_i\mathbf x_i^{p-1}.$

\begin{lemma}\label{dg:polynomial:4}
Take $M=( \mathscr{L} / \mathscr{L} _0)\mathcal Z$ and $\ell=0$ in \eqref{dg:ss}.
Use the $(\mathbb Z/p)[\mathbf y]$-basis $\mathbf x^\alpha=\prod_{i=1}^{v}\mathbf x_i^{\alpha_i}$
of $\mathcal Z$ with $0\leq\alpha_i<p,$ and take $\partial_i=\partial/\partial\mathbf x_i$ for $1\leq i\leq v.$
\begin{itemize}
\item[\textup{(1)}] Projection to the coefficient of
$\prod_i\mathbf x_i^{p-1}$ induces the surjection
\begin{equation}\label{dg:top}
 \operatorname{Tor}^{\mathcal E}_0(\mathbb Z/p,\mathcal Z)
    \twoheadrightarrow \Sigma^{(p-1)v}(\mathbb Z/p)[\mathbf y].
\end{equation}
After inverting $\Delta_v(\mathbf y),$ the derivations $\mathbf d_0,\ldots,\mathbf d_{v-1}$ form a basis over
$$(\mathbb Z/p)[\mathbf y][\Delta_v(\mathbf y)^{-1}]$$ of the module spanned by the partial derivatives $\partial_i$ for $1\leq i\leq v.$

\item[\textup{(2)}] The kernel of \eqref{dg:top} is finitely generated over
$(\mathbb Z/p)[\mathbf y]$ and killed by a power of $\Delta_v(\mathbf y).$
Tensor the kernel of \eqref{dg:top} over $(\mathbb Z/p)[\mathbf y]$ with
$(\mathscr L/\mathscr L_0)(\mathbb Z/p)[\mathbf y]$ as in \eqref{dg:inner}.
We reduce its contribution to \eqref{dg:ss} to the bound \eqref{dg:weight}
for quotients of stable ideals in fewer variables. If
$$\operatorname{Tor}^{\overline{\mathcal P}}_a
(\mathbb Z/p,\Sigma^{(p-1)v}( \mathscr{L} / \mathscr{L} _0)(\mathbb Z/p)[\mathbf y])_t\ne0,$$
we obtain the following relations for some $t'\in\mathbb Z$
\begin{equation}\label{dg:repeat}
 t=(p-1)v+pt'\quad\text{and}\quad
 \operatorname{Tor}^{\mathcal P}_a(\mathbb Z/p,( \mathscr{L} / \mathscr{L} _0)^{1/p}\mathcal Z)_{t'}\ne0 .
\end{equation}
\end{itemize}
\end{lemma}
\begin{proof}
Write $\mathcal Y=(\mathbb Z/p)[\mathbf y].$
\begin{itemize}
\item[\textup{(1)}]
For $v=0,$ we have
$\operatorname{id}_{\mathbb Z/p}$ in \eqref{dg:top}. Assume $v>0.$
Since $\partial_j\mathcal Y=0$ and $\partial_j$ lowers $\alpha_j$ on
$\mathbf x^\alpha$ when $\alpha_j>0,$ we see that the $\mathcal Y$-linear projection
$\mathrm{coet}(\prod_i\mathbf x_i^{p-1})$ in Notation~\ref{not:coet}
kills $\mathbf d_i\mathcal Z$ for $\mathbf d_i=\sum_j\mathbf y_j^{p^i}\partial_j.$
In the expansion of $$R_{\mathbf z}\mathbf x^\alpha=\prod_j(\mathbf x_j+\mathbf z\mathbf y_j)^{\alpha_j}$$
over $(\mathbb Z/p)[\mathbf y,\mathbf z],$ $\mathbf x^\alpha$ is the only basis monomial of total $\mathbf x$-degree $|\alpha|.$
Thus $\mathrm{coet}(\prod_i\mathbf x_i^{p-1})$ commutes with $R_{\mathbf z}$
and induces \eqref{dg:top} by sending $\prod_i\mathbf x_i^{p-1}$ to $1.$
The determinant of the Moore matrix $(\mathbf y_i^{p^{j-1}})_{1\leq i,j\leq v}$
has pairwise distinct monomials. For each $0\ne\ell\in\mathcal Z_1,$ the rows are linearly dependent
over $\mathcal Y/(\ell(\mathbf y)),$ so we infer that $\ell(\mathbf y)\mid\det(\mathbf y_i^{p^{j-1}})_{i,j}.$ One factor $\ell(\mathbf y)$
per line $(\mathbb Z/p)\ell\subseteq\mathcal Z_1$ accounts for the determinant's total polynomial degree
$$\sum_{j=0}^{v-1}p^j=(p^v-1)/(p-1)$$ in the variables $\mathbf y_1,\ldots,\mathbf y_v,$ so inverting $\Delta_v(\mathbf y)$
makes $(\mathbf y_i^{p^{j-1}})_{i,j}$ invertible.

\item[\textup{(2)}]
For $\alpha_i<p-1,$ we have
$\mathbf x^\alpha=(\alpha_i+1)^{-1}\partial_i(\mathbf x_i\mathbf x^\alpha).$
Thus we have $$\ker\mathrm{coet}(\prod_i\mathbf x_i^{p-1})=\sum_i\partial_i\mathcal Z.$$
By \textup{(1)}, we see that inverting $\Delta_v(\mathbf y)$ kills the kernel of
\eqref{dg:top}. As a subquotient of the finite free module $\mathcal Z$ over
the Noetherian ring $\mathcal Y,$ the kernel of \eqref{dg:top} is finitely generated
over $\mathcal Y,$ hence killed by $\Delta_v(\mathbf y)^m$ for some $m\geq1.$
Filter $\mathcal Z$ over $\mathcal Y$ by adjoining $\mathbf x^\alpha$ in order
of increasing $|\alpha|=\sum_i\alpha_i.$ On the kernel of \eqref{dg:top},
apply $\Sigma^{-|\alpha|}$ to each subquotient of $\Sigma^{|\alpha|}\mathcal Y$ and regrade by $\mathbf y_i\mapsto\mathbf x_i.$
We obtain quotients $I_1/I_2$ of $\mathcal P$-stable ideals $I_2\subseteq I_1\subseteq\mathcal Z$ with $(\Delta_v)^m I_1\subseteq I_2.$
Since $\mathcal Z$ is a domain, we have $I_2\ne0$ if $I_1/I_2\ne0,$
so Lemma~\ref{dg:polynomial:1}\textup{(2)} applies.
Tensor $\Sigma^{(p-1)v}\mathcal Y$ in \eqref{dg:top} with
$( \mathscr{L} / \mathscr{L} _0)\mathcal Y$ over $\mathcal Y$ as in \eqref{dg:inner}.
By Lemma~\ref{dg:polynomial:3}\textup{(2)}, we obtain \eqref{dg:repeat}
via $\mathbf y_i\mapsto\mathbf x_i$
and $t'=(t-(p-1)v)/p.$\qedhere
\end{itemize}
\end{proof}

\subsubsection{The groups
\texorpdfstring{$\operatorname{Tor}^{\mathcal E}_\ell(\mathbb Z/p,M)$}{Tor\_\unichar{8467}\string^\unichar{8496}(ℤ/p,M)}
for \texorpdfstring{$\ell>0$}{\unichar{8467} > 0}}
For $\ell>0$ in \eqref{dg:ss}, use the coefficients
$\theta_i\in(\mathbb Z/p)[\mathbf y]$ of the additive polynomial
\begin{equation}\label{dg:linear}
 \prod_{\lambda\in(\mathbb Z/p)^v}(\mathbf x+\lambda\cdot\mathbf y)
 =\sum_{i=0}^v \theta_i\mathbf x^{p^i}.
\end{equation}
Retain $\mathbf d_0,\ldots,\mathbf d_{v-1}$ and replace
$\mathbf d_{v+j}$ for $j\geq0$ by the generator
\begin{equation}\label{dg:relations}
 \mathbf w_{v+j}
 =\mathbf d_{v+j}+
   \sum_{i=0}^{v-1}(\theta_i)^{p^j}\mathbf d_{j+i}.
\end{equation}
For $v=0,$ we have $\mathbf w_j=\mathbf d_j$ and $\theta_0=1.$
For $v=1$ and $j=0,$ we have $\theta_0=-\mathbf y_1^{p-1}$ and
$\mathbf w_1=\mathbf d_1-\mathbf y_1^{p-1}\mathbf d_0,$ so we have
$\mathbf w_1\mathbf x_1=\mathbf y_1^p-\mathbf y_1^{p-1}\mathbf y_1=0.$
\pagebreak[3]

The relations among the $\mathbf d_i$ yield a filtration of the bar complex preserved by $R_{\mathbf z}$.\par\nobreak

\begin{lemma}\label{dg:polynomial:5}
For $\mathbf w_{v+j}$ in \eqref{dg:relations}, we have the following.
\begin{itemize}
\item[\textup{(1)}] The $\mathbf w_{v+j}$ form a $(\mathbb Z/p)[\mathbf y]$-basis
of the linear relations among the $\mathbf d_i$ on $\mathcal Z.$

\item[\textup{(2)}]
With total powers on $(\mathbb Z/p)[\mathbf y]$ and \eqref{dg:adj} on
$\mathbf d_i,$ we have the semilinear action
\begin{equation}\label{dg:tri}
 R_{\mathbf z}\mathbf w_{v+j}
 =\big(R_{\mathbf z}\theta_0/\theta_0\big)^{p^j}\mathbf w_{v+j}
   +\mathbf z^{p^{v+j+1}}\mathbf w_{v+j+1}.
\end{equation}
Expand the $\ell$ bar slots in monomials in $\mathbf d_0,\ldots,\mathbf d_{v-1}$
and the generators \eqref{dg:relations}. For each bar monomial, let $a_j$ denote
the total exponent of $\mathbf w_{v+j}$ across all slots.
The normalized bar differential for $\operatorname{Tor}^{\mathcal E}_\ell(\mathbb Z/p,\mathcal Z)$
preserves each $a_j.$
The action of $R_{\mathbf z}$ preserves the decreasing filtration by
$\sum_j(j+1)a_j$ and each $a_j$ on the associated graded.
\end{itemize}
\end{lemma}
\begin{proof}
\leavevmode
\begin{itemize}
\item[\textup{(1)}]
Starting with $\mathbf x$ for $v=0,$ substitute $\mathbf x+j\mathbf y_v$
in \eqref{dg:linear} for $v-1$ and multiply over $j\in\mathbb Z/p.$
By linearity and $\prod_j(\mathbf x+j\mathbf y_v)=\mathbf x^p-\mathbf y_v^{p-1}\mathbf x,$
we find that only powers $\mathbf x^{p^i}$ occur in \eqref{dg:linear}, with $\theta_v=1$
and $$\theta_0=\prod_{\lambda\ne0}(\lambda\cdot\mathbf y)=\Delta_v(\mathbf y).$$
Since $\mathbf w_{v+j}^p=0,$ we obtain from the triangular substitution \eqref{dg:relations} an automorphism of $(\mathbb Z/p)[\mathbf y]\otimes\mathcal E.$
Since $\mathbf d_{j+i}\mathbf x_\ell=\mathbf y_\ell^{p^{j+i}},$
we have $$\mathbf w_{v+j}\mathbf x_\ell=(\sum_i\theta_i\mathbf y_\ell^{p^i})^{p^j}=0$$
by the factor $\mathbf x-\mathbf y_\ell$ in \eqref{dg:linear}.
By Lemma~\ref{dg:polynomial:4}\textup{(1)}, we know that
$\mathbf d_0,\ldots,\mathbf d_{v-1}$ are independent, proving \textup{(1)}.

\item[\textup{(2)}]
\looseness=-1
By \eqref{dg:adj}, we can write $R_{\mathbf z}\mathbf w_{v+j}$ as a relation
among $\mathbf d_j,\ldots,\mathbf d_{v+j+1}.$ Since $\theta_0\ne0,$
we see that the extreme indices $\ell_0$ and $\ell_1$ in a combination of $\mathbf w_{v+\ell}$
give nonzero terms in $\mathbf d_{\ell_0}$ and $\mathbf d_{v+\ell_1}.$
Thus only $\mathbf w_{v+j}$ and $\mathbf w_{v+j+1}$ occur.
Comparing the coefficients $(R_{\mathbf z}\theta_0)^{p^j}$ of $\mathbf d_j$
and $\mathbf z^{p^{v+j+1}}$ of $\mathbf d_{v+j+1}$ gives \eqref{dg:tri}.
Nonzero bar faces preserve each $a_j$ by additivity in products and $\mathbf w_{v+j}\mathcal Z=0.$
For $v>0,$ substitute $\mathbf d_v=\mathbf w_v-\sum_{i<v}\theta_i\mathbf d_i$
in \eqref{dg:adj} for $i=v-1.$ The terms $\mathbf z^{p^v}\mathbf w_v$ in \eqref{dg:adj} and
$\mathbf z^{p^{v+j+1}}\mathbf w_{v+j+1}$ in \eqref{dg:tri} raise
$\sum_j(j+1)a_j$ by one. The terms in $\mathbf d_i$ and the diagonal term of \eqref{dg:tri} preserve each $a_j.$\qedhere
\end{itemize}
\end{proof}

The factors $\mathbf w_{v+j}$ account for $\delta$ in Lemma~\ref{dg:polynomial:7}.
To bound $|\kappa|$ for the bar complex of $\mathcal Q$ with coefficients in $\mathcal Z,$
we use the quotient algebra
\begin{equation*}
 \mathcal Q=
 \frac{(\mathbb Z/p)[\mathbf y]\otimes\mathcal E}
      {(\mathbf w_{v+j}:j\geq0)} .
 \tag{\theequation a}\label{dg:bar-algebra}
\end{equation*}

\begin{proposition}\leavevmode\label{dg:polynomial:6}\ignorespaces
For $0\leq b\leq a$ and $\alpha,\gamma_1,\ldots,\gamma_b\in\{0,\ldots,p-1\}^v$
with each $\gamma_r\ne0,$ define $\kappa=|\alpha|-\sum_{r=1}^b|\gamma_r|,$
where $|\alpha|=\sum_i\alpha_i$ and $|\gamma_r|=\sum_i\gamma_{r,i}.$
\begin{itemize}
\item[\textup{(1)}]
With $|\partial_i|=-1,$ we have a graded embedding of
$(\mathbb Z/p)[\mathbf y]$-algebras
\begin{equation}\label{dg:embedding}
\begin{gathered}
  \mathcal Q
 \hookrightarrow
   (\mathbb Z/p)[\mathbf y][\partial_1,\ldots,\partial_v]/(\partial_i^p),\\
  \mathbf d_j\mapsto\sum_{i=1}^v \mathbf y_i^{p^j}\partial_i
    \quad\text{for }0\leq j<v.
\end{gathered}
\end{equation}
Applying \eqref{dg:embedding} in $b$ slots embeds the normalized relative
bar chains for $\mathcal Q$ in a free $(\mathbb Z/p)[\mathbf y]$-module
admitting a finite $R_{\mathbf z}$-stable filtration with factors $\Sigma^\kappa(\mathbb Z/p)[\mathbf y].$

\item[\textup{(2)}]
The relative bar homology $\operatorname{Tor}^{\mathcal Q}_b((\mathbb Z/p)[\mathbf y],\mathcal Z)$
has a finite filtration with factors $\Sigma^\kappa(I_1/I_2)$ and $|\kappa|\leq(a+1)v(p-1).$
After regrading, the $I_1/I_2$ are quotients of $\mathcal P$-stable ideals
independent of $ \mathscr{L} .$ In degree $t,$ only finitely many $(a_j)$ of
Lemma~\ref{dg:polynomial:5}\textup{(2)} contribute to \eqref{dg:ss}
for $M=( \mathscr{L} / \mathscr{L} _0)\mathcal Z.$
\end{itemize}
\end{proposition}
\begin{proof}
\leavevmode
\begin{itemize}
\item[\textup{(1)}]
In the associated graded of Lemma~\ref{dg:polynomial:5}\textup{(2)}, take all $a_j=0.$
By \eqref{dg:relations}, we have the isomorphism
$$\mathcal Q\cong(\mathbb Z/p)[\mathbf y][\mathbf d_0,\ldots,\mathbf d_{v-1}]/((\mathbf d_i)^p:i<v).$$
By Lemma~\ref{dg:polynomial:4}\textup{(1)}, we can invert
$(\mathbf y_i^{p^{j-1}})_{i,j}$ after inverting $\Delta_v(\mathbf y).$
Thus \eqref{dg:embedding} becomes an isomorphism. Freeness over $(\mathbb Z/p)[\mathbf y]$
ensures that every finite tensor power of \eqref{dg:embedding} is injective before inverting $\Delta_v(\mathbf y)$.
By \eqref{dg:tri}, we find that each coefficient of $R_{\mathbf z}$ preserves the ideal
$(\mathbf w_{v+j}:j\geq0),$ so $R_{\mathbf z}$ acts on the quotient algebra
$\mathcal Q$ in \eqref{dg:bar-algebra}.
In $\mathcal Q$ we have $\mathbf w_{v+j}=0$ for every $j\geq0.$
From \eqref{dg:linear} and \eqref{dg:relations}, we deduce that the formula
$\mathbf d_j\mapsto\sum_{i=1}^v\mathbf y_i^{p^j}\partial_i$
in \eqref{dg:embedding} holds for all $j\geq0.$
Since $R_{\mathbf z}\mathbf y_i=\mathbf y_i+\mathbf z^p\mathbf y_i^p,$
we infer from \eqref{dg:adj} that setting $R_{\mathbf z}\partial_i=\partial_i$
makes \eqref{dg:embedding} $R_{\mathbf z}$-equivariant.

Let $\partial^{\gamma_r}=\prod_{i=1}^v\partial_i^{\gamma_{r,i}}.$
We describe the target for the normalized bar chains of $\mathcal Q$ under \eqref{dg:embedding}.
Applying \eqref{dg:embedding} to all $b$ factors of the bar complex
with coefficients in $\mathcal Z,$ we obtain a free $(\mathbb Z/p)[\mathbf y]$-module
with basis
\begin{equation}\label{dg:slots}
\partial^{\gamma_1}|\cdots|\partial^{\gamma_b}\otimes\mathbf x^\alpha,
\end{equation}
\text{where} $
 1\leq|\gamma_r|\leq v(p-1)$ and $ 0\leq\alpha_i<p.$
The bar chains for $\mathcal Q$ may span only a proper submodule.
For fixed $(\gamma_r),$ adjoin the tensors \eqref{dg:slots} in order of increasing $|\alpha|.$
Each tensor \eqref{dg:slots} spans a quotient $\Sigma^\kappa(\mathbb Z/p)[\mathbf y]$
since $R_{\mathbf z}\partial_i=\partial_i$ and every basis monomial in the expansion of $R_{\mathbf z}\mathbf x^\alpha-\mathbf x^\alpha$
over $(\mathbb Z/p)[\mathbf y,\mathbf z]$ has total $\mathbf x$-degree less than $|\alpha|.$

\item[\textup{(2)}]
Intersect the bar chains for $\mathcal Q$ with the filtration by \eqref{dg:slots}.
In each quotient $\Sigma^\kappa(\mathbb Z/p)[\mathbf y],$
the filtered boundaries and cycles map onto $\Sigma^\kappa I_2\subseteq\Sigma^\kappa I_1,$
respectively, giving the homology quotient $\Sigma^\kappa(I_1/I_2).$
Apply $\Sigma^{-\kappa}$ to $\Sigma^\kappa(I_1/I_2)$ and regrade by $\mathbf y_i\mapsto\mathbf x_i$
as in Lemma~\ref{dg:polynomial:3}\textup{(2)}. The ideals $I_1$ and $I_2$ are independent
of $ \mathscr{L} $ since neither \eqref{dg:slots} nor the bar differential for $\mathcal Q$ involves $ \mathscr{L} .$
From $|\alpha|\leq v(p-1)$ and $|\gamma_r|\leq v(p-1)$ we get $|\kappa|\leq(a+1)v(p-1).$
Nonnegative degrees in the $\overline{\mathcal P}$-bar complex in \eqref{dg:ss} give the bound
$$\sum_j a_j(p^{v+j+1}-1)=\sum_j a_j|\mathbf w_{v+j}|\leq t,$$
leaving only finitely many vectors $(a_j).$\qedhere
\end{itemize}
\end{proof}

For $j\geq0,$ let $$\mathcal W_j=(\mathbb Z/p)[\mathbf w_{v+j}]/((\mathbf w_{v+j})^p).$$
Lift $\mathcal Q$ in \eqref{dg:bar-algebra} to $(\mathbb Z/p)[\mathbf y]\otimes\mathcal E$
via $\mathbf d_0,\ldots,\mathbf d_{v-1}.$ Use the signed shuffle to map the
tensor product of the relative bar resolutions of $\mathcal Q$ and
$(\mathbb Z/p)[\mathbf y]\otimes_{\mathbb Z/p}\mathcal W_j$ for $0\leq j\leq k$
into the relative bar resolution of $(\mathbb Z/p)[\mathbf y]\otimes\mathcal E.$
We use $R_{\mathbf z}$-equivariance only on the associated graded of the filtration
in Lemma~\ref{dg:polynomial:5}\textup{(2)}. Take the colimit over $k$ via
$u\mapsto u\otimes1$ from $\bigotimes_{j=0}^k\mathcal W_j$ to
$\bigotimes_{j=0}^{k+1}\mathcal W_j$ after extension to $(\mathbb Z/p)[\mathbf y].$
In $\Sigma^\kappa(I_1/I_2)$ of Proposition~\ref{dg:polynomial:6}\textup{(2)},
we use the original grading over $(\mathbb Z/p)[\mathbf y].$ In \eqref{dg:outer-coefficients},
we use $I_1/I_2$ regraded by $\mathbf y_i\mapsto\mathbf x_i.$
For a finitely supported sequence $(a_j)_{j\geq0}$ of nonnegative integers,
let $\delta=\sum_j a_j(p^{j+1}-1)$ and $\Phi=\sum_j a_jp^j.$ Use the graded $\mathcal Z$-module
\begin{equation*}
 \mathcal M=
 \big(( \mathscr{L} / \mathscr{L} _0)^{1/p}\,(\Delta_v)^{\sum_j a_jp^j}\big)\mathcal Z\otimes_{\mathcal Z}(I_1/I_2).
 \tag{\theequation a}\label{dg:outer-coefficients}
\end{equation*}

We relate \eqref{dg:ss} to $\mathcal M$ in \eqref{dg:outer-coefficients}.

\begin{lemma}\label{dg:polynomial:7}
For $1\leq\ell\leq a$ and $M=( \mathscr{L} / \mathscr{L} _0)\mathcal Z,$
the following hold.
\begin{itemize}
\item[\textup{(1)}] In the associated graded of
$\operatorname{Tor}^{\mathcal E}_\ell(\mathbb Z/p,M)$ in Lemma~\ref{dg:polynomial:5}\textup{(2)},
the bar degrees $b$ for $\mathcal Q$ and $\ell_j$ for $\mathcal W_j$
satisfy $b+\sum_j\ell_j=\ell$ and $\sum_j a_j\leq(p-1)\ell$ on nonzero summands.
The component for $b,$ $(\ell_j),$ and $(a_j)$ is a direct
sum of copies of the following module with diagonal $\overline{\mathcal P}$-action
\[
 \Sigma^\delta\Big(
 ( \mathscr{L} / \mathscr{L} _0)\,(\theta_0)^\Phi\,(\mathbb Z/p)[\mathbf y]
 \otimes_{(\mathbb Z/p)[\mathbf y]}
 \operatorname{Tor}^{\mathcal Q}_b((\mathbb Z/p)[\mathbf y],\mathcal Z)
 \Big).
\]

\item[\textup{(2)}] If $(E^2_{a-\ell,\ell})_t\ne0$ in \eqref{dg:ss}, we can choose
$b$ and $(a_j)$ in \textup{(1)}, $I_1/I_2$ in
Proposition~\ref{dg:polynomial:6}\textup{(2)}, $\alpha$ and $\gamma_r$ in \eqref{dg:slots},
and $t'\in\mathbb Z$ satisfying the conditions
\begin{equation}\label{dg:outer}
 \begin{gathered}
  t=|\alpha|-\sum_{r=1}^b|\gamma_r|+\delta+pt'\quad\text{and}\quad
  \operatorname{Tor}_{a-\ell}^{\mathcal P}(\mathbb Z/p,\mathcal M)_{t'}\ne0 .
 \end{gathered}
\end{equation}
\end{itemize}
\end{lemma}
\begin{proof}
\leavevmode
\begin{itemize}
\item[\textup{(1)}]
By Lemma~\ref{dg:polynomial:5}\textup{(2)}, we can split the normalized bar complex
$B(\mathbb Z/p,\mathcal E,\mathcal Z)$ by $(a_j)$ as a complex of $(\mathbb Z/p)[\mathbf y]$-modules.
The action of $R_{\mathbf z}$ preserves filtration $u,$ the sum over $\sum_j(j+1)a_j\geq u,$
and each multidegree $(a_j)$ on the associated graded.
The splitting makes passage to the associated graded commute with homology.
On the associated graded, the signed shuffle
\cite[Proposition~8.6.13]{Weibel} preserves $(a_j)$ and commutes with $R_{\mathbf z}.$
Since $\mathbf w_{v+j}\mathcal Z=0,$ we use trivial $\mathcal W_j$-coefficients.
Extending $\operatorname{Tor}^{\mathcal W_j}_{\ell_j}(\mathbb Z/p,\mathbb Z/p)$
to $(\mathbb Z/p)[\mathbf y]$ gives a free module, so the K\"unneth formula requires
no flatness of $\operatorname{Tor}^{\mathcal Q}_b((\mathbb Z/p)[\mathbf y],\mathcal Z).$
Counting slots gives the relations $b+\sum_j\ell_j=\ell$ and $a_j\leq(p-1)\ell_j.$
On the associated graded summand for $(a_j),$ we multiply the diagonal terms
of \eqref{dg:tri} to obtain the multiplier $(R_{\mathbf z}\theta_0/\theta_0)^\Phi.$
In \eqref{dg:inner} we realize this multiplier by the action
on the generator $(\theta_0)^\Phi$ of the free ideal $(\theta_0)^\Phi(\mathbb Z/p)[\mathbf y].$
From $|\theta_0|=p(p^v-1),$ we obtain the shift in internal degree
\[
 \sum_j a_j\bigl(|\mathbf w_{v+j}|-p^j|\theta_0|\bigr)
 =\sum_j a_j(p^{j+1}-1)=\delta .
\]

\item[\textup{(2)}]
Since $b\leq\ell\leq a,$ we apply Proposition~\ref{dg:polynomial:6}\textup{(2)}
to $\operatorname{Tor}^{\mathcal Q}_b((\mathbb Z/p)[\mathbf y],\mathcal Z).$
Tensoring with the free ideal $( \mathscr{L} / \mathscr{L} _0)(\theta_0)^\Phi(\mathbb Z/p)[\mathbf y]$
commutes with passage to $\Sigma^\kappa(I_1/I_2).$
Truncate $\operatorname{Tor}^{\mathcal E}_\ell(\mathbb Z/p,M)$ above degree $t.$
Since $\overline{\mathcal P}$ is nonnegatively graded, we retain the degree-$t$
bar chains and obtain a finite filtration by Proposition~\ref{dg:polynomial:6}\textup{(2)}.
By the long exact sequences in $\operatorname{Tor}^{\overline{\mathcal P}},$
we find a filtration quotient on which
$\operatorname{Tor}^{\overline{\mathcal P}}_{a-\ell}(\mathbb Z/p,-)_t$ is nonzero.
Since $\theta_0=\Delta_v(\mathbf y),$ we see that $\mathbf y_i\mapsto\mathbf x_i$ sends
$$( \mathscr{L} / \mathscr{L} _0)(\theta_0)^\Phi(\mathbb Z/p)[\mathbf y]$$ to
$( \mathscr{L} / \mathscr{L} _0)^{1/p}(\Delta_v)^\Phi\mathcal Z.$
Tensoring with $I_1/I_2$ gives the module $\mathcal M$ in \eqref{dg:outer-coefficients},
so Lemma~\ref{dg:polynomial:3}\textup{(2)} yields \eqref{dg:outer}
with $t'=(t-\kappa-\delta)/p.$\qedhere
\end{itemize}
\end{proof}

\subsubsection{Iterating \texorpdfstring{\eqref{dg:repeat}}{the recurrence} to bound
\texorpdfstring{$\mathrm{wt}(\varepsilon)$}{wt(ε)}}

We treat $v=0$ and $E^2_{a-\ell,\ell}$ with $\ell>0$ in \eqref{dg:ss}.
\begin{lemma}\label{dg:polynomial:8}
For $a\geq0$ and $M=( \mathscr{L} / \mathscr{L} _0)\mathcal Z,$ we have two bounds.
\begin{itemize}
\item[\textup{(1)}] For $v=0,$ we have
$\mathrm{wt}(t)\leq2(p-1)a$ whenever
$\operatorname{Tor}^{\mathcal P}_a(\mathbb Z/p,\mathbb Z/p)_t\ne0.$
\item[\textup{(2)}] For $v>0,$ assume \eqref{dg:weight} uniformly
below homological degree $a$ for
$$\mathscr{L} \mathcal Z\otimes_{\mathcal Z}(I_1/I_2)$$
for each fixed quotient of stable ideals. If $1\leq\ell\leq a$
and $(E^2_{a-\ell,\ell})_t\ne0,$ we have
$t=\sum_{\lambda\in I'}p^{b_\lambda}+\varepsilon$ for some $I'\subseteq I$
with $\mathrm{wt}(\varepsilon)$ bounded in terms of $v$, $a$, and $p$ alone.
\end{itemize}
\end{lemma}
\begin{proof}
\leavevmode
\begin{itemize}
\item[\textup{(1)}]
Here we have $\mathcal Z=M=\mathbb Z/p,$ $ \mathscr{L} = \mathscr{L} _0=\Delta_0=1,$
and $\mathbf w_j=\mathbf d_j.$ Induct on $a,$ then on $t.$ For $a=0$
only $t=0$ occurs, and $\mathrm{wt}(0)=0.$ For $a,t>0,$
we obtain from \eqref{dg:ss} an index $0\leq\ell\leq a$ with
$(E^\infty_{a-\ell,\ell})_t\ne0,$ so we have $(E^2_{a-\ell,\ell})_t\ne0.$
For $\ell=0,$ we have $\operatorname{id}_{\mathbb Z/p}$ in \eqref{dg:top}.
By \eqref{dg:repeat} and induction, we obtain $$\mathrm{wt}(t)\leq\mathrm{wt}(t/p)\leq2(p-1)a.$$
For $\ell>0,$ we have $\mathcal Q=\mathbb Z/p$ by \eqref{dg:bar-algebra},
so we find $b=0$ and $I_1/I_2=\mathcal M=\mathbb Z/p$ by
Proposition~\ref{dg:polynomial:6}\textup{(2)} and \eqref{dg:outer-coefficients}.
By \eqref{dg:outer}, we have $t=\delta+pt'$ with
$\mathrm{wt}(t')\leq2(p-1)(a-\ell)$ by induction in degree $a-\ell.$
From $$\mathrm{wt}(\delta)\leq2\sum_j a_j\leq2(p-1)\ell,$$
we obtain $\mathrm{wt}(t)\leq2(p-1)a.$

\item[\textup{(2)}] Choose $t',$ $\alpha,$ $\gamma_r,$ and $(a_j)$ by
Lemma~\ref{dg:polynomial:7}\textup{(2)}. Let $x=\sum_j a_jp^j.$
Factor $(\Delta_v)^x$ by taking, for each $j,$ $a_j$ copies of the $p^j$th
power of every nonzero linear form in $\mathcal Z_1.$ Keep these copies
separate from the factors of $(\mathscr L/\mathscr L_0)^{1/p}.$
Applying \eqref{dg:weight} to $\mathcal M$ in \eqref{dg:outer-coefficients}
in degree $a-\ell<a,$ we express $t'-\varepsilon'$ as the sum of the degrees
of selected factors from these two lists.
The bound on $\mathrm{wt}(\varepsilon')$ is uniform since only finitely many
$I_1/I_2$ occur by Proposition~\ref{dg:polynomial:6}\textup{(2)}.
Multiplying the sum of the degrees of the selected factors of $( \mathscr{L} / \mathscr{L} _0)^{1/p}$ by $p$
gives the sum $\sum_{\lambda\in I'}p^{b_\lambda}$ for some $I'\subseteq I$
by Lemma~\ref{dg:polynomial:2}. In $(\Delta_v)^x,$ we select at most $(p^v-1)a_j$
factors of degree $p^j.$ Thus the degrees of the selected factors of $(\Delta_v)^x$
sum to an integer of weight at most $$(p^v-1)\sum_j a_j\leq(p^v-1)(p-1)\ell$$
by Lemma~\ref{dg:polynomial:7}\textup{(1)}.
Using $$|\kappa|\leq(a+1)v(p-1),\enspace \mathrm{wt}(\delta)\leq2(p-1)\ell,
\enspace\text{and}\enspace \mathrm{wt}(pt)\leq\mathrm{wt}(t)\leq|t|$$ in \eqref{dg:outer},
we deduce the bound $$\mathrm{wt}(\varepsilon)\leq(a+1)v(p-1)+(p^v+1)(p-1)\ell+\mathrm{wt}(\varepsilon').\eqno\hbox{\qedhere}$$
\end{itemize}
\end{proof}

We now bound $\mathrm{wt}(\varepsilon)$ under iteration of \eqref{dg:repeat}.

\begin{proposition}\leavevmode\label{dg:polynomial}\ignorespaces
For every $a\geq0,$ the bound \eqref{dg:weight} holds with
$C(v,a,p)$ independent of $(\ell_\lambda,b_\lambda)_{\lambda\in I}$ in \eqref{dg:forms}.
\end{proposition}
\begin{proof}
As described before Lemma~\ref{dg:polynomial:1}, we prove \eqref{dg:weight} for
$\mathscr L\mathcal Z\otimes_{\mathcal Z}(I_1/I_2)$ by induction on $v$ and then on $a,$
allowing the bound to depend on the fixed quotient $I_1/I_2.$
Taking $I_1=\mathcal Z$ and $I_2=0$ gives the stated bound.
By Lemma~\ref{dg:polynomial:8}\textup{(1)}, we may take $C(0,a,p)=2(p-1)a.$
For $v>0,$ Lemmas~\ref{dg:polynomial:1}\textup{(2)} and~\ref{dg:polynomial:2}
reduce \eqref{dg:weight} to $M=( \mathscr{L} / \mathscr{L} _0)\mathcal Z.$
If $\operatorname{Tor}^{\mathcal P}_a(\mathbb Z/p,M)_t\ne0,$ we obtain
$(E^2_{a-\ell,\ell})_t\ne0$ for some $0\leq\ell\leq a$ by \eqref{dg:ss}.
For $\ell>0,$ apply Lemma~\ref{dg:polynomial:8}\textup{(2)}.
For $\ell=0,$ tensor \eqref{dg:top} over $(\mathbb Z/p)[\mathbf y]$ with
$( \mathscr{L} / \mathscr{L} _0)(\mathbb Z/p)[\mathbf y]$ as in \eqref{dg:inner}.
The projection $\mathrm{coet}(\prod_i\mathbf x_i^{p-1})$ in Notation~\ref{not:coet}
induces \eqref{dg:top}. Lemma~\ref{dg:polynomial:4}\textup{(2)} reduces the contribution
of the kernel of \eqref{dg:top} to fewer variables with fixed shifts.
If $$\operatorname{Tor}^{\overline{\mathcal P}}_a(\mathbb Z/p,\Sigma^{(p-1)v}( \mathscr{L} / \mathscr{L} _0)(\mathbb Z/p)[\mathbf y])_t\ne0,$$ we obtain
$0\leq t'=(t-(p-1)v)/p<t$ by \eqref{dg:repeat}.
Apply Lemma~\ref{dg:polynomial:2} to $( \mathscr{L} / \mathscr{L} _0)^{1/p}$ and
iterate until degree zero or a decrease in $v$ or $a.$ After $s$ steps, we have the formulas
\begin{equation}\label{dg:iterate}
 t=(p-1)v\sum_{j=0}^{s-1}p^j+p^st_s
  =v(p^s-1)+p^st_s\enspace\text{and}\enspace
 \mathrm{wt}\big(v(p^s-1)\big)\leq2\mathrm{wt}(v).
\end{equation}
In degree $t_s$ induction bounds $\mathrm{wt}(\varepsilon')$ uniformly,
with $\varepsilon'=0$ if $t_s=0.$ By disjointness in Lemma~\ref{dg:polynomial:2},
we have $p^s(t_s-\varepsilon')=\sum_{\lambda\in I'}p^{b_\lambda}$
for some $I'\subseteq I.$ By \eqref{dg:iterate}, we obtain
$$\varepsilon=v(p^s-1)+p^s\varepsilon'$$ in \eqref{dg:weight}.
Subadditivity gives the uniform bound
$$\mathrm{wt}(\varepsilon)\leq2\mathrm{wt}(v)+\mathrm{wt}(p^s\varepsilon')
\leq2\mathrm{wt}(v)+\mathrm{wt}(\varepsilon')$$ for all $s.$
\end{proof}

\subsubsection{From \texorpdfstring{$\mathcal P$}{\unichar{119979}} to
\texorpdfstring{$\mathcal A$}{\unichar{119964}} at odd primes}

Return to topological degrees and write
$H_v=H^*(|N(B((\mathbb Z/p)^v))|;\mathbb Z/p)$ for unreduced cohomology.
For $p>2,$ we filter $ \mathscr{L}  H_v= \mathscr{L} \mathcal Z\otimes\Lambda(e_1,\ldots,e_v)$ by exterior degree $0\leq q\leq v,$ with $|e_i|=1$ and $|\mathbf x_i|=2.$

\pagebreak[3]
To extend Proposition~\ref{dg:polynomial} to $\mathcal A$, we track the degree shifts contributed by the Milnor primitives.\par\nobreak

\begin{lemma}\label{dg:exterior}
For $p>2,$ let $\mathcal H=\Lambda(Q'_i:i\geq0)\subseteq\mathcal A$
be the normal exterior subalgebra on the Milnor primitives \cite[Theorem~4a]{Milnor}.
For $0\leq q\leq v$ and $\ell\geq0,$ let
$\mathcal N_\ell=\operatorname{Tor}^{\mathcal H}_\ell(\mathbb Z/p,\Sigma^q \mathscr{L} \mathcal Z),$
suppressing $q.$ We use the $\mathcal P$-action via $\mathcal A//\mathcal H\cong\mathcal P.$
\begin{itemize}
\item[\textup{(1)}] If
$\operatorname{Tor}^{\mathcal A}_a(\mathbb Z/p, \mathscr{L}  H_v)_t\ne0,$
we have $\operatorname{Tor}^{\mathcal P}_{a-\ell}(\mathbb Z/p,\mathcal N_\ell)_t\ne0$
for some $0\leq q\leq v$ and $0\leq\ell\leq a.$
\item[\textup{(2)}] The $\mathcal P$-module $\mathcal N_\ell$ admits a decreasing
filtration, finite in each internal degree, with associated graded module
\[
 \operatorname{gr}\mathcal N_\ell\cong
 \bigoplus_{\sum_{i\geq0}a_i=\ell}
 \Sigma^{q+x} \mathscr{L} \mathcal Z
 \quad(a_i\in\mathbb Z_{\geq0}).
\] Here, $x$ stands for $\sum_{i\geq0}a_i(2p^i-1).$ 
The summand $\Sigma^{q+x} \mathscr{L} \mathcal Z$ for $(a_i)$ lies in filtration degree $\sum_i i a_i.$
\end{itemize}
\end{lemma}
\begin{proof}
\leavevmode
\begin{itemize}
\item[\textup{(1)}]
In $H_v=\mathcal Z\otimes\Lambda(e_1,\ldots,e_v),$ we have
$|e_j|=1$ and $\beta e_j=\mathbf x_j.$ By instability, we have $P^me_j=0$
for $m>0,$ so $P^m$ preserves exterior degree by the Cartan formula.
Each $Q'_i$ of degree $2p^i-1$ (including $Q'_0=\beta$) lowers exterior
degree since $Q'_i\mathcal Z=0$ and $Q'_i e_j\in\mathcal Z.$
In $ \mathscr{L}  H_v,$ the quotient in exterior degree $q$ consists of
$\binom vq$ copies of $\Sigma^q \mathscr{L} \mathcal Z$ with trivial $\mathcal H$-action.
By the long exact sequences in $\operatorname{Tor}^{\mathcal A},$ we have
$\operatorname{Tor}^{\mathcal A}_a(\mathbb Z/p,\Sigma^q \mathscr{L} \mathcal Z)_t\ne0$
for some $q.$ By the Milnor basis and antipode, we know that $\mathcal A$
is free as a left and as a right $\mathcal H$-module. Thus we obtain the
spectral sequence \cite[Theorem~5.6.6]{Weibel}
\[
 E^2_{u,\ell}=\operatorname{Tor}^{\mathcal P}_u(\mathbb Z/p,\mathcal N_\ell)
 \Longrightarrow
 \operatorname{Tor}^{\mathcal A}_{u+\ell}(\mathbb Z/p,\Sigma^q \mathscr{L} \mathcal Z).
\]
By convergence, we have $(E^\infty_{a-\ell,\ell})_t\ne0,$ and therefore we have $(E^2_{a-\ell,\ell})_t\ne0$ for some $\ell.$

\item[\textup{(2)}]
Since $\mathcal H$ acts trivially on $\Sigma^q \mathscr{L} \mathcal Z,$ we see that
$B(\mathbb Z/p,\mathcal H,\Sigma^q \mathscr{L} \mathcal Z)$ splits as a complex
by the multiplicities $a_i$ of $Q'_i.$ Thus filtration $u$ on $\mathcal N_\ell$
is the sum of the homology groups with $\sum_i i a_i\geq u.$
By \cite[Theorem~4a]{Milnor}, we have $$P^mQ'_i=Q'_iP^m+Q'_{i+1}P^{m-p^i}$$
with $P^j=0$ for $j<0.$ Apply the comparison in the proof of
Lemma~\ref{dg:polynomial:3}\textup{(1)} to $\mathcal H\subseteq\mathcal A$
with coefficients in $\Sigma^q\mathscr L\mathcal Z.$ The coefficient action
and conjugation in each $\mathcal H$ slot induce the action of
$\mathcal A//\mathcal H\cong\mathcal P$ on $\mathcal N_\ell.$ We have the conjugation formula
$$R_{\mathbf z}Q'_iR_{\mathbf z}^{-1}=Q'_i+\mathbf z^{p^i}Q'_{i+1}.$$
Since $\mathbf z^{p^i}Q'_{i+1}$ raises $\sum_i i a_i$ by one,
we see that only the action on $\Sigma^q\mathscr L\mathcal Z$ remains on $\operatorname{gr}\mathcal N_\ell.$
Since $\ker(Q'_i\cdot)=Q'_i\Lambda(Q'_i),$ we have the free resolution
\[
 \cdots\xrightarrow{Q'_i}\Sigma^{2p^i-1}\Lambda(Q'_i)
 \xrightarrow{Q'_i}\Lambda(Q'_i)
 \to\mathbb Z/p\to0 .
\]
Give the free $\Lambda(Q'_i)$-generator in homological degree $a_i$
multiplicity $a_i.$ Tensor the $\Lambda(Q'_i)$-resolutions over $\mathbb Z/p,$ then tensor
over $\mathcal H$ with $\Sigma^q \mathscr{L} \mathcal Z.$
Since $Q'_i(\Sigma^q \mathscr{L} \mathcal Z)=0,$ we obtain one copy of
$\Sigma^{q+x} \mathscr{L} \mathcal Z$ per $(a_i)$ with $\sum_i a_i=\ell.$
Only finitely many $(a_i)$ satisfy $x\leq t.$\qedhere
\end{itemize}
\end{proof}

In $H_v,$ write $|\mathbf x_i|=\eta,$ with $\eta=1$ at $p=2$
and $\eta=2$ at odd primes.

\begin{corollary}\label{dg:full}
If $\operatorname{Tor}^{\mathcal A}_a(\mathbb Z/p, \mathscr{L}  H_v)_t\ne0,$
then we have $t=\eta\sum_{\lambda\in I'}p^{b_\lambda}+\varepsilon$
with $I'\subseteq I$ and $\mathrm{wt}(\varepsilon)\leq C(v,a,p)$
independently of $(\ell_\lambda,b_\lambda)_{\lambda\in I}$ in \eqref{dg:forms}.
\end{corollary}
\begin{proof}
For $p=2,$ apply Proposition~\ref{dg:polynomial} since $\mathcal A=\mathcal P$
and $H_v=\mathcal Z.$ For $p>2,$ choose $q$ and $\ell$ by Lemma~\ref{dg:exterior}\textup{(1)}.
Since $\mathcal P$ is nonnegatively graded, we can truncate $\mathcal N_\ell$
above $t$ without changing the degree-$t$ bar complex. After truncation, the filtration in Lemma~\ref{dg:exterior}\textup{(2)} is finite.
By the long exact sequences in $\operatorname{Tor}^{\mathcal P},$ we have
$\operatorname{Tor}^{\mathcal P}_{a-\ell}(\mathbb Z/p,\Sigma^{q+x} \mathscr{L} \mathcal Z)_t\ne0$
for some $(a_i).$ Apply $\Sigma^{-q-x}$ to $\Sigma^{q+x} \mathscr{L} \mathcal Z$ and halve degrees to obtain the relations
\[
 t=q+\sum\nolimits_i a_i(2p^i-1)+2t'\quad\text{and}\quad
 \operatorname{Tor}^{\mathcal P}_{a-\ell}(\mathbb Z/p, \mathscr{L} \mathcal Z)_{t'}\ne0.
\]
By Proposition~\ref{dg:polynomial}, we have
$t'=\sum_{\lambda\in I'}p^{b_\lambda}+\varepsilon'$ with $I'\subseteq I$
and $$\mathrm{wt}(\varepsilon')\leq C(v,a-\ell,p).$$
Using $\mathrm{wt}(2p^i-1)\leq3,$ we bound the weight of
$\varepsilon=q+\sum_i a_i(2p^i-1)+2\varepsilon'$ by
$q+3\ell+2C(v,a-\ell,p).$ Maximize over $q\leq v$ and $\ell\leq a.$
\end{proof}

\subsection{Adams filtration and the choice of suspension degrees}
\label{sec:tower}

In Subsections~\ref{sec:tower}--\ref{sec:unstable}, choose $b$ and $c$ independently
of \eqref{eq:parameters}. Fix $n>1,$ a rationally trivial finite $p$-local spectrum
$\mathbb E$ with bottom cell in dimension $d_0,$ and integers $c\geq nd_0+1-n$
and $b>0$ with $b+d_0\geq2.$ Let $Y$ be a
$(b+d_0-1)$-connected finite pointed CW complex before localization.
We require $\Sigma^\infty Y\simeq\Sigma^b\mathbb E$ only in $\mathcal{SH}_{(p)}.$
We work integrally from here through the paragraph following \eqref{tw:integral}.
We form the Goodwillie tower $(P_j\mathrm{id})(Y)$ in Table~\ref{tab:goodwillie-dictionary}.
As in \cite{AC,HTT}, \emph{category} means an $(\infty,1)$-category.
Recall that for $j\geq1,$ we have the equivalence $$(\partial_j\mathrm{id})(*)\simeq\bigvee_{(j-1)!}\Sigma^{1-j}\Sigma^\infty S^0$$
nonequivariantly \cite[Example~1.2.5]{AC}. Homotopy orbits preserve connectivity,
so $(\partial_j\mathrm{id}\wedge(\Sigma^\infty Y)^{\wedge j})_{h\Sigma_j}$
and $(D_j\mathrm{id})(Y)$ are $j(b+d_0-1)$-connected.
By induction from $(P_0\mathrm{id})(Y)\simeq *,$ we find that each $(P_j\mathrm{id})(Y)$ is simply connected.

Since $\mathcal{S}\mathrm{pc}_*\to\mathcal{S}\mathrm{pc}$ preserves pushouts
and detects cartesian cubes, we obtain $1$-analyticity of $\mathrm{id}$
by the higher Blakers--Massey theorem \cite[Example~1.1.18]{AC}. As $Y\to *$ is $2$-connected,
we know that the connectivity of $(p_j\mathrm{id})_Y$ tends to infinity
\cite[Theorem~1.13]{Goodwillie}. For $(n+1)(b+d_0-1)+1>\mathfrak{z},$
the connectivity of $(D_j\mathrm{id})(Y)$ for $j>n$ gives the isomorphism
$\pi_{\mathfrak{z}-1}Y\cong\pi_{\mathfrak{z}-1}((P_n\mathrm{id})(Y)).$
Since $\mathrm{id}(*)=*,$ we obtain the fiber sequence
\cite[Theorem~2.1 and Lemma~2.2]{Goodwillie}
\begin{equation}\label{tw:integral}
\begin{aligned}
 (P_j \mathrm{id})(Y)&\xrightarrow{(q_j \mathrm{id})_Y}(P_{j-1} \mathrm{id})(Y)\to\Omega^\infty\Sigma
    (\partial_j \mathrm{id}\wedge(\Sigma^\infty Y)^{\wedge j})_{h\Sigma_j}.
\end{aligned}
\end{equation}

For $j$-homogeneous functors on finite pointed CW complexes, composing with
$\Omega^\infty$ gives an equivalence from $\mathcal{SH}$-valued
to $\mathcal{S}\mathrm{pc}_*$-valued functors.
By $\Omega\Omega^\infty\Sigma\simeq\Omega^\infty$ and Table~\ref{tab:goodwillie-dictionary},
we see that $\Omega^\infty\Sigma(\partial_j\mathrm{id}\wedge(\Sigma^\infty Y)^{\wedge j})_{h\Sigma_j}$
is the value at $Y$ of the $j$-homogeneous delooping of $D_j\mathrm{id}.$

We now localize the tower at $p$. We use $\mathscr P_jY$ for the localization
of $(P_j\mathrm{id})(Y)$ and retain the notation $(q_j\mathrm{id})_Y$
for $\mathscr P_jY\to\mathscr P_{j-1}Y.$ By simple connectivity, we can localize
\eqref{tw:integral} \cite[Theorem~6.2.6(iii),(v)]{MP}.
Comparing $\pi_q$ for $q\geq1$ via $\Sigma^\infty Y\simeq\Sigma^b\mathbb E$
gives the principal fiber sequence
\begin{equation}\label{tw:principal}
 \mathscr{P}_jY\xrightarrow{(q_j \mathrm{id})_Y}\mathscr{P}_{j-1}Y
    \xrightarrow{\mathrm{q}_j}\Omega^\infty\Sigma\mathcal L_j(\Sigma^b\mathbb E).
\end{equation}
For $(n+1)(b+d_0-1)+1>\mathfrak{z}$, the map $Y\to\mathscr{P}_nY$ induces an isomorphism
\[
 \pi_{\mathfrak{z}-1}(Y)\otimes\mathbb Z_{(p)}
 \xrightarrow{\ \cong\ }\pi_{\mathfrak{z}-1}\mathscr{P}_nY .
\]
\enlargethispage{24pt}
We seek arbitrarily large $b$ for which the boundary map
\begin{equation}\label{tw:boundary}
 (\mathrm{q}_n)_*\colon\pi_{\mathfrak{z}}\mathscr{P}_{n-1}Y
    \to\pi_{\mathfrak{z}-1}\mathcal L_n(\Sigma^b\mathbb E)
\end{equation}
satisfies $(\mathrm q_n)_*=0.$ For $a$ as in Lemma~\ref{tw:fixed}, we shall construct a map $Y_a\to\mathscr{P}_{n-1}Y$ from an ordinary CW complex $Y_a$
inducing $\pi_{\mathfrak{z}}Y_a\twoheadrightarrow\pi_{\mathfrak{z}}\mathscr P_{n-1}Y$ and then lift the adjoint $\Sigma^\infty Y_a\to\Sigma\mathcal L_n(\Sigma^b\mathbb E)$
of $\mathrm q_n\circ(Y_a\to\mathscr{P}_{n-1}Y)$ to $\Sigma(\mathbb U^{\wedge a}\wedge\mathcal L_n(\Sigma^b\mathbb E)).$

\subsubsection{A uniform bound on the Adams filtration of
\texorpdfstring{$\pi_{\mathfrak{z}-1}\mathcal L_n(\Sigma^b\mathbb E)$}{π\_(\unichar{120103}−1) \unichar{8466}\_n(Σ\string^b \unichar{120124})}}

Let $\mathbb U$ be the fiber of the unit $\mathbb S\to H(\mathbb Z/p)$
and take $\mathbb U^{\wedge0}=\mathbb S.$
By \eqref{eq:derivative-wedge}, we see that $(\partial_n\mathrm{id})(*)\wedge\mathbb E^{\wedge n}$
is rationally trivial and finite with all cell dimensions $\geq nd_0+1-n.$
For $j\leq c,$ the finite skeleton $\operatorname{sk}_{c-nd_0+n}|N(B\Sigma_n)|$
suffices to compute $\pi_j\mathcal L_n\mathbb E,$ so $\pi_j\mathcal L_n\mathbb E$ is a finite $p$-group.

\begin{rem}\label{a1226}For $nd_0+1-n\leq j\leq c,$ we have the Postnikov fiber sequence
\[
 \Sigma^jH(\pi_j\mathcal L_n\mathbb E)
 \to\tau_{\leq j}\mathcal L_n\mathbb E
 \to\tau_{\leq j-1}\mathcal L_n\mathbb E.
\]
Since $\tau_{\leq nd_0-n}\mathcal L_n\mathbb E\simeq0,$ we obtain a finite filtration
of $\tau_{\leq c}\mathcal L_n\mathbb E$ with quotients $\Sigma^jH(\pi_j\mathcal L_n\mathbb E).$

In a composition series of $\pi_j\mathcal L_n\mathbb E,$ consecutive
subgroups $A\subsetneq B$ give the quotient $B/A\cong\mathbb Z/p$ and the fiber sequence
\[
 \Sigma^jH(A)\to\Sigma^jH(B)\to\Sigma^jH(\mathbb Z/p).
\]
Thus we can refine the filtration of $\tau_{\leq c}\mathcal L_n\mathbb E$
to one with finitely many quotients $\Sigma^jH(\mathbb Z/p).$\end{rem}

We use the refined filtration of $\tau_{\leq c}\mathcal L_n\mathbb E$
in Remark~\ref{a1226} to bound the Adams filtration on $\pi_c\mathcal L_n\mathbb E.$

\begin{lemma}\label{tw:fixed}
There exist integers $a\geq1$ and $\beta\geq0$ such that for every positive multiple $b$
of $2p^\beta,$ we have $\pi_{\mathfrak{z}-1}\mathcal L_n(\Sigma^b\mathbb E)\cong\pi_c\mathcal L_n\mathbb E.$
Moreover, $\mathbb U^{\wedge a}\to\mathbb S$ induces the zero homomorphism
$\pi_{\mathfrak{z}-1}(\mathbb U^{\wedge a}\wedge\mathcal L_n(\Sigma^b\mathbb E))\xrightarrow{0}\pi_{\mathfrak{z}-1}\mathcal L_n(\Sigma^b\mathbb E).$
\end{lemma}
\begin{proof}
Write $\mathbb H=H(\mathbb Z/p)$ in this proof.
Multiplication $\mathbb H\wedge\mathbb H\to\mathbb H$ splits
$\mathbb H\to\mathbb H\wedge\mathbb H,$ so $\mathbb H\wedge\mathbb U\to\mathbb H$
is null. Smashing $\mathbb H\wedge\mathbb U\to\mathbb H$ with $\mathbb U^{\wedge i}$ gives null maps
$$\mathbb H\wedge\mathbb U^{\wedge(i+1)}\to\mathbb H\wedge\mathbb U^{\wedge i}$$
for $i\geq0.$ Start with $\mathcal L_n\mathbb E\to\tau_{\leq c}\mathcal L_n\mathbb E$
in Remark~\ref{a1226}. By the free $\mathbb H$-module adjunction,
we see that each composite $\mathbb U^{\wedge(i+1)}\wedge\mathcal L_n\mathbb E
\to\mathbb U^{\wedge i}\wedge\mathcal L_n\mathbb E\to\Sigma^j\mathbb H$ is null.
Take the second map to be the current lift followed by the quotient map
to $\Sigma^j\mathbb H$ in the refined filtration of Remark~\ref{a1226}.
By exactness, we can then lift $\mathbb U^{\wedge(i+1)}\wedge\mathcal L_n\mathbb E
\to\tau_{\leq c}\mathcal L_n\mathbb E$ to the next deeper stage of that filtration.
For some $a\geq1$ we obtain a trivial map
$$\pi_c(\mathbb U^{\wedge a}\wedge\mathcal L_n\mathbb E)
\xrightarrow{0}\pi_c\mathcal L_n\mathbb E.$$ 

Permuting suspension coordinates in $\Sigma^{-nb}\mathcal L_n(\Sigma^b\mathbb E)$
introduces the stable spherical fibration of $b(\rho_n-n)$ over $|N(B\Sigma_n)|.$
Recall from the paragraph preceding \eqref{eq:transfer-spectra} that $\rho_n$ denotes
the permutation representation of $\Sigma_n$ on $\mathbb R^n.$ In $\rho_n-n,$ the
integer $n$ denotes the trivial real representation of dimension $n,$ so the
difference has virtual rank zero.
It suffices to trivialize the fibration of $b(\rho_n-n)$ over
$\mathcal X=\operatorname{sk}_{c-nd_0+n}|N(B\Sigma_n)|.$ For each cell of dimension $q>c-nd_0+n,$
the corresponding summand $\Sigma^q((\partial_n\mathrm{id})(*)\wedge\mathbb E^{\wedge n})$ of the filtration quotient has vanishing $\pi_j$ for $j<q+nd_0+1-n.$
Since $q+nd_0+1-n\geq c+2,$ we see that $\mathcal X$ suffices to compute $\pi_c$ even after smashing with the connective spectrum $\mathbb U^{\wedge a}.$
Choose the universal cover
\begin{equation*}
 \widetilde{B}\to |BGL_1(\mathbb S)|
 \tag{\theequation a}\label{tw:universal-cover}
\end{equation*}
with basepoint over $\mathbb S.$ For $j\geq2,$ the groups
$\pi_j\widetilde B\cong\pi_{j-1}GL_1(\mathbb S)\cong\pi_{j-1}\mathbb S$
are finite $p$-groups. Since $\mathcal X$ is finite and $\widetilde B$
is an infinite loop space, we obtain $p^\beta[\mathcal X,\widetilde B]=0$
for some $\beta\geq0$ by obstruction theory.
Since $\mathrm{sgn}^2=1,$ we can lift the classifying map of $2(\rho_n-n)$
along \eqref{tw:universal-cover}. For $2p^\beta\mid b,$ the $(b/2)$-fold sum
of the lift $\mathcal X\to\widetilde B$ is null.
Trivializing the fibration of $b(\rho_n-n)$ over $\mathcal X$ and using
$\mathfrak{z}-1=nb+c$ gives the vertical isomorphisms in the commutative square
\[
\begin{tikzcd}[column sep=1em]
 \pi_{\mathfrak{z}-1}(\mathbb U^{\wedge a}\wedge
   \mathcal L_n(\Sigma^b\mathbb E))\arrow[r]\arrow[d,"\cong"']
   &\pi_{\mathfrak{z}-1} \mathcal L_n(\Sigma^b\mathbb E)\arrow[d,"\cong"]\\
 \pi_c(\mathbb U^{\wedge a}\wedge\mathcal L_n\mathbb E)\arrow[r]
   &\pi_c\mathcal L_n\mathbb E .
\end{tikzcd}
\]
Since $\mathbb U^{\wedge a}\to\mathbb S$ induces the zero map
$\pi_c(\mathbb U^{\wedge a}\wedge\mathcal L_n\mathbb E)\xrightarrow{0}\pi_c\mathcal L_n\mathbb E,$ we obtain by commutativity the zero map
$\pi_{\mathfrak{z}-1}(\mathbb U^{\wedge a}\wedge\mathcal L_n(\Sigma^b\mathbb E))\xrightarrow{0}\pi_{\mathfrak{z}-1}\mathcal L_n(\Sigma^b\mathbb E).$
\end{proof}

\subsubsection{A common suspension degree \texorpdfstring{$b$}{b} for the layers
\texorpdfstring{$\mathcal L_j$}{\unichar{8466}\_j} with
\texorpdfstring{$1\leq j<n$}{1 ≤ j < n}}

Fix $b_*>0$ with $2p^\beta\mid b_*$ as in Lemma~\ref{tw:fixed} and $b_*+d_0\geq3.$
For $r_0\geq1,$ we shall show that one can choose $b=b_*+b'$ with $b'\geq0$ even so that
for every $1\leq j<n$ and every $\mathbb F$ in Lemma~\ref{tw:filtrations}\textup{(2)} we have the following vanishing result
\begin{equation}\label{tw:ext}
 \operatorname{Ext}^{s,\mathfrak{z}+s}_{\mathcal A}(H^*\mathbb F,\mathbb Z/p)=0
    \quad\text{for }0\leq s\leq r_0.
\end{equation}

We refine the Lyndon word filtration using the EHP sequence \eqref{tw:even}
to reduce \eqref{tw:ext} to subquotients $\mathbb F=\Sigma^\tau\mathcal L_i(\Sigma^m\mathbb S)$
with $m$ odd.
In Lemmas~\ref{tw:filtrations} and~\ref{tw:euler} and their proofs, we form the representation spheres
and their homotopy orbits before localization.

\begin{lemma}\label{tw:filtrations}
For $1\leq j<n,$ we have the following filtrations of $\mathcal L_j(\Sigma^b\mathbb E).$
\begin{itemize}
\item[\textup{(1)}] Each Lyndon word of length $u\mid j$ in the ordered cells of
$\Sigma^{b_*}\mathbb E$ contributes a subquotient
$\mathcal L_{j/u}(\Sigma^{ub'+w}\mathbb S)$ to a finite filtration of $\mathcal L_j(\Sigma^b\mathbb E).$
Here we have $$w=1+\sum_{\alpha=1}^u(d_\alpha-1)$$ and $d_\alpha$ denotes the dimension
of the cell in position $\alpha.$ The Lyndon words and multiplicities are independent of $b'.$

\item[\textup{(2)}] The filtration in \textup{(1)} admits a refinement of length at most
$d'$ for some $d'\geq1$ independent of $b'$ and $r_0.$ Each subquotient
$\mathbb F=\Sigma^\tau\mathcal L_i(\Sigma^m\mathbb S)$ has
$m=ub'+w$ odd, $iu=j,$ $w\geq1,$ and $\tau\in\{0,1\},$ with
$(\tau,i,u,w)$ in a fixed finite list. Here $i$, $u$, and $w$ refer to the refined subquotient.
For the nonzero right-hand term of \eqref{tw:even}, we take $u$ to be twice the word length in \textup{(1)}.
We have $H^*\mathbb F=0$
unless $i=p^v.$ For $i=p^v,$ the permutation representation $\rho_i\colon\Sigma_i\to O(i)$
restricts along translations $(\mathbb Z/p)^v\hookrightarrow\Sigma_i$
to the regular representation of $(\mathbb Z/p)^v.$ We have
$H^*\mathbb F\mid\Sigma^{\tau-v}\widetilde H^*((S^{m\rho_i})_{h((\mathbb Z/p)^v)})$
as graded $\mathcal A$-modules, where $\mid$ denotes a direct summand.
\end{itemize}
\end{lemma}
\begin{proof}
\leavevmode
\begin{itemize}
\item[\textup{(1)}] For the proof of \textup{(1)}, let $\mathbb K_q=\operatorname{sk}_q(\Sigma^b\mathbb E)$ for $q\in\mathbb Z$.
Filter $(\Sigma^b\mathbb E)^{\wedge j}$ by total cell dimension using
\begin{equation}\label{tw:smash-skeleton}
 \operatorname*{colim}_{q_1+\cdots+q_j\leq t}
   \bigwedge_{\alpha=1}^j
    \mathbb K_{q_\alpha}
  \longrightarrow (\Sigma^b\mathbb E)^{\wedge j}
  \qquad(t\in\mathbb Z).
\end{equation}
Use the coordinatewise order on $(q_1,\ldots,q_j).$
The filtration \eqref{tw:smash-skeleton} is $\Sigma_j$-invariant.
The cofiber of the inclusion of stage $t-1$ into stage $t$ is given by the wedge
\begin{equation}\label{tw:cells}
 \bigvee_{q_1+\cdots+q_j=t}\;
    \bigwedge_{\alpha=1}^j
     \frac{\mathbb K_{q_\alpha}}{\mathbb K_{q_\alpha-1}} .
\end{equation}
Each $q$-cell contributes $\Sigma^q\mathbb S$ to $\mathbb K_q/\mathbb K_{q-1}.$
Group \eqref{tw:cells} by $\Sigma_j$-orbits, one letter per cell.
The maps in \cite[Corollary~5.12 and Remark~5.14]{AB} preserve letter multiplicities.
A Lyndon word of length $u\mid j,$ repeated $j/u$ times, contributes at filtration stage
$t=(j/u)\sum_\alpha(b'+d_\alpha).$ The group $\Sigma_{j/u}$ permutes
the $j/u$ copies of $$\Sigma^{1-u}\bigwedge_{\alpha=1}^u\Sigma^{b'+d_\alpha}\mathbb S
\simeq\Sigma^{ub'+w}\mathbb S,$$ including their shifts.
Applying the exact functor $\mathbb X\mapsto(\partial_j\mathrm{id}\wedge\mathbb X)_{h\Sigma_j}$
on $\operatorname{Fun}(N(B\Sigma_j),\mathcal{SH}_{(p)})$ to \eqref{tw:cells}
gives a wedge of $\mathcal L_{j/u}(\Sigma^{ub'+w}\mathbb S)$ indexed by Lyndon words.
Pull back successive subwedges
along the quotient map at filtration stage $t$ to add one word at a time.
Replacing $\Sigma^{b_*}\mathbb E$ by $\Sigma^{b_*+b'}\mathbb E$ increases $t$ by $jb'.$

\item[\textup{(2)}] Take $i=j/u$ and $m=ub'+w.$ For even $m,$ apply $\Sigma$
to the EHP sequence of spectra for $\ell=m-1$ in \cite[proof of Theorem~4.22]{Heuts}.
Before periodic localization, we obtain the fiber sequence
\begin{equation}\label{tw:even}
\begin{aligned}
 \Sigma\mathcal L_i(\Sigma^{m-1}\mathbb S)
   &\to\mathcal L_i(\Sigma^m\mathbb S)\to
     \begin{cases}
    \mathcal L_{i/2}(\Sigma^{2m-1}\mathbb S)&2\mid i,\\
    0&2\nmid i.
     \end{cases}
\end{aligned}
\end{equation}
For odd $m,$ retain $(0,i,u,w).$
For even $m,$ \eqref{tw:even} gives the tuple $(1,i,u,w-1)$ and, if $2\mid i,$
also $(0,i/2,2u,2w-1).$ Since $d_\alpha\geq3$ and $b'$ is even,
we have $w\geq1+2u$ and $m\equiv w\pmod{2\mathbb Z}.$
For each $1\leq j<n,$ count all Lyndon words in the cells of $\Sigma^{b_*}\mathbb E$
whose lengths divide $j.$ Take $d'\geq1$ at least twice the maximum of these counts.
For odd $m,$ we deduce from \cite[Theorem~1.9 and Corollary~9.6]{AD} that
$H_*(\mathcal L_i(\Sigma^m\mathbb S))=0$ unless $i=p^v.$
Since $\mathcal L_i(\Sigma^m\mathbb S)$ is bounded below and of finite type,
we know that $p$-completion preserves $H^*(\mathcal L_i(\Sigma^m\mathbb S)).$
For $v>0,$ we obtain from the splitting after $p$-completion in \cite[Corollary~9.6]{AD} the graded $\mathcal A$-summand
\begin{equation}\label{tw:Steenrod-summand}
 H^*(\Sigma^v\mathcal L_i(\Sigma^m\mathbb S))
 \mid \widetilde H^*((S^{m\rho_i})_{h((\mathbb Z/p)^v)}).
\end{equation}
For $v=0,$ use $\mathcal L_1(\Sigma^m\mathbb S)\simeq\Sigma^m\mathbb S.$
Applying $\Sigma^{\tau-v}$ to \eqref{tw:Steenrod-summand} gives the summand $H^*\mathbb F.$\qedhere
\end{itemize}
\end{proof}

We now apply the Thom isomorphism to $m((\rho_i-1)|_{(\mathbb Z/p)^v}).$

\pagebreak[3]
The Euler class $\mathrm{eu}_v$ relates the degrees in \eqref{tw:ext} to the weight bound in Corollary~\ref{dg:full}.\par\nobreak

\begin{lemma}\label{tw:euler}
For $i=p^v$ in Lemma~\ref{tw:filtrations}\textup{(2)}, let $\mathrm{eu}_v\in H_v$
denote the mod $p$ Euler class of the reduced regular representation $(\rho_i-1)|_{(\mathbb Z/p)^v}.$ Then we have
$H^*\mathbb F\mid \Sigma^{\tau-v+m}((\mathrm{eu}_v)^mH_v)$ as graded $\mathcal A$-modules.
For any factorization of $(\mathrm{eu}_v)^m$ up to a unit as in \eqref{dg:forms},
nonvanishing of $\operatorname{Ext}^{s,\mathfrak{z}+s}_{\mathcal A}(H^*\mathbb F,\mathbb Z/p)$
implies the following equality and bound for some $I'\subseteq I$ and $\varepsilon$
\begin{equation*}
 \mathfrak{z}+s=\tau-v+m+\eta\sum_{\lambda\in I'}p^{b_\lambda}+\varepsilon
 \enspace\text{and}\enspace \mathrm{wt}(\varepsilon)\leq C(v,s,p).
 \tag{\theequation a}\label{tw:euler-degree}
\end{equation*}
\end{lemma}
\begin{proof}
Throughout the proof, let $\mathcal V=(\mathbb Z/p)^v$ and
$\mathsf T_{s,\mathfrak{z}+s}=\operatorname{Tor}^{\mathcal A}_s
(\mathbb Z/p,H^*\mathbb F)_{\mathfrak{z}+s}.$
For $0\ne\lambda\in\mathcal V,$ define $\ell_\lambda=\sum_j\lambda_j\mathbf x_j.$
The irreducible real summands of $(\rho_i-1)|_{\mathcal V}$ are lines indexed by $\lambda\ne0$
for $p=2$ and oriented planes indexed by pairs $\{\lambda,-\lambda\}$ for odd $p.$
Choosing one representative per pair at odd primes gives the formula
$\mathrm{eu}_v=\prod_\lambda\ell_\lambda$ up to a unit, with
$|\ell_\lambda|=\eta$ and $\eta\cdot\#\{\lambda\}=i-1.$
The Thom space $$E(\mathcal V)_+\wedge_{\mathcal V} S^{m(\rho_i-1)}
\simeq(S^{m(\rho_i-1)})_{h\mathcal V}$$ of $m((\rho_i-1)|_{\mathcal V})$ has zero section
\begin{equation*}
 |N(B\mathcal V)|_+\to (S^{m(\rho_i-1)})_{h\mathcal V}.
 \tag{\theequation b}\label{tw:zero-section}
\end{equation*}
Under the Thom isomorphism, \eqref{tw:zero-section} induces multiplication
by $(\mathrm{eu}_v)^m,$ which is injective since $H_v$ is free over $\mathcal Z.$
Using $m\rho_i=m\oplus m(\rho_i-1)$ and naturality of Steenrod operations, we obtain
$\widetilde H^*((S^{m\rho_i})_{h\mathcal V})\cong\Sigma^m((\mathrm{eu}_v)^mH_v),$
including $v=0$ with $\mathrm{eu}_0=1.$
Applying $\Sigma^{\tau-v}$ to \eqref{tw:Steenrod-summand} gives the summand
$H^*\mathbb F\mid\Sigma^{\tau-v+m}((\mathrm{eu}_v)^mH_v).$

By degreewise duality, we see that $\operatorname{Ext}^{s,\mathfrak{z}+s}_{\mathcal A}(H^*\mathbb F,\mathbb Z/p)$
is dual to $\mathsf T_{s,\mathfrak{z}+s}.$ Additivity makes $\mathsf T_{s,\mathfrak{z}+s}$ a summand
of $\operatorname{Tor}^{\mathcal A}_s(\mathbb Z/p,(\mathrm{eu}_v)^mH_v)_x$
for $x=\mathfrak{z}+s-\tau+v-m.$ Corollary~\ref{dg:full} at $t=x$ gives the degree formula \eqref{tw:euler-degree}.
\end{proof}

We use \eqref{tw:euler-degree} to restrict $b'$ when \eqref{tw:ext} fails.

\begin{lemma}\label{tw:bound}
Fix $r_0\geq1.$ There is an integer $N\geq0$ uniform in all even
$b'=\sum_\alpha p^{v_\alpha}$ with finitely many distinct nonnegative exponents.
Suppose that $$\operatorname{Ext}^{s,\mathfrak{z}+s}_{\mathcal A}(H^*\mathbb F,\mathbb Z/p)\ne0$$
for some $0\leq s\leq r_0$ and some $\mathbb F$ in Lemma~\ref{tw:filtrations}\textup{(2)}
with $1\leq j<n.$ Then we can choose integers $h_\alpha$ satisfying the bounds
\begin{equation}\label{tw:weight}
    \mathrm{wt}\Big(\sum_\alpha h_\alpha p^{v_\alpha}\Big)\leq N
    \quad\text{and}\quad 1\leq n-j\leq h_\alpha\leq n.
\end{equation}
\end{lemma}
\begin{proof}
If \eqref{tw:ext} fails for $\mathbb F,$ we have $i=p^v$ by Lemma~\ref{tw:filtrations}\textup{(2)}.
Apply Lemma~\ref{tw:euler} with
$(\mathrm{eu}_v)^m=(\mathrm{eu}_v)^w\prod_\alpha(\mathrm{eu}_v)^{up^{v_\alpha}}.$
In \eqref{dg:forms}, use $w$ copies of each $\ell_\lambda$ and $u$ copies
of each $(\ell_\lambda)^{p^{v_\alpha}}.$ For each $\alpha$, let $c_\alpha$ be the number of
factors selected by $I'$ from the block $(\mathrm{eu}_v)^{up^{v_\alpha}}$, counted with multiplicity.
Define
\[
 h_\alpha:=n-u-\eta c_\alpha.
\]
Since $0\leq\eta c_\alpha\leq u(i-1)$ and $j=ui$, we have the bounds
\[
 1\leq n-j=n-ui\leq h_\alpha\leq n-u\leq n.
\]
Let $q\in[0,w(i-1)]$ be the sum of the degrees of the factors of $(\mathrm{eu}_v)^w$ selected by $I',$ counted with multiplicity.
Substituting $\mathfrak{z}=n(b_*+b')+c+1$ and $m=ub'+w$ in \eqref{tw:euler-degree}
gives the identity $$\sum_\alpha h_\alpha p^{v_\alpha}=\tau-v+w-nb_*-c-1-s+q+\varepsilon.$$
By subadditivity, we may take $N$ to bound
$C(v,s,p)+\mathrm{wt}(\tau-v+w-nb_*-c-1-s+q)$ over all such $q$ and $s$
and all $(\tau,i,u,w)$ with $i=p^v$ in Lemma~\ref{tw:filtrations}\textup{(2)}.
\end{proof}

\pagebreak[3]
We separate the $v_\alpha$ to preclude \eqref{tw:weight}.

\begin{proposition}\label{tw:low}
For some integer $d'\geq1$ independent of $b$ and $r_0,$ each $r_0\geq1$
admits arbitrarily large positive multiples $b$ of $2p^\beta$ such that each
$\mathcal L_j(\Sigma^b\mathbb E),$ $1\leq j<n,$ has a filtration of length
at most $d'$ with subquotients $\mathbb F$ satisfying \eqref{tw:ext}.
\end{proposition}
\begin{proof}
Take $d'$ and $N$ from Lemmas~\ref{tw:filtrations}\textup{(2)} and~\ref{tw:bound}, respectively.
Let
$$T=N+n+1.$$
For each integer $M\geq\max(1,\beta),$ choose the exponents by the formula
\begin{equation}\label{tw:digits}
 v_\alpha=(M+2\alpha)T\quad\text{for }1\leq\alpha\leq2(N+1).
\end{equation}
Take $b'=\sum_\alpha p^{v_\alpha}.$ Since $v_\alpha>\beta,$
we have $2p^\beta\mid b_*+b'$ termwise for $p=2$
and by the even number of terms for odd $p.$
If \eqref{tw:ext} fails for some $\mathbb F$ in Lemma~\ref{tw:filtrations}\textup{(2)},
we obtain \eqref{tw:weight} by Lemma~\ref{tw:bound}.
Express $\sum_\alpha h_\alpha p^{v_\alpha}$ as a sum of at most $N$ terms
$\pm p^q.$ By disjointness in \eqref{tw:digits}, we find an interval
$[v_\alpha-T,v_\alpha+T)$ containing no such $q.$
Dividing by $p^{v_\alpha}$ and writing $\widehat h_{\alpha'}=h_{\alpha'}p^{v_{\alpha'}-v_\alpha},$
we obtain the congruence in $\mathbb Q$ and the bounds
\[
\begin{aligned}
 \sum_{\alpha'}\widehat h_{\alpha'}&\equiv
 h_\alpha+\sum_{\alpha'<\alpha}\widehat h_{\alpha'}
      \pmod{p^T\mathbb Z}\\
 \text{and}\quad 1\leq h_\alpha+\sum_{\alpha'<\alpha}\widehat h_{\alpha'}
 &\leq n+\sum_{q\geq1}n p^{-2qT}
   =n+\frac{n}{p^{2T}-1}.
\end{aligned}
\]
For $q\geq v_\alpha+T,$ we have $\pm p^{q-v_\alpha}\in p^T\mathbb Z.$
Subtracting all terms $\pm p^{q-v_\alpha}$ with $q<v_\alpha-T$
from $h_\alpha+\sum_{\alpha'<\alpha}\widehat h_{\alpha'}$ would place a multiple of $p^T$ in
$$[1-N/p^T,n+n/(p^{2T}-1)+N/p^T]\subseteq(0,p^T)$$ since $p^T>2T$
for $T\geq3.$ This contradiction proves \eqref{tw:ext} for all $1\leq j<n,$
with $b=b_*+b'\to\infty$ as $M\to\infty.$
\end{proof}

\subsection{From a homogeneous layer to unstable homotopy}
\label{sec:unstable}

We prove $(\mathrm q_n)_*=0$
in \eqref{tw:boundary} using \eqref{tw:principal}.

\subsubsection{Transition maps in the finite Adams towers}

For $i\geq0,$ define $\mathbb X_i=\operatorname{cofib}(\mathbb U^{\wedge i}\to\mathbb S).$
Take $b$ and $d'$ from Proposition~\ref{tw:low}. We claim that for $1\leq j<n$ and
$1\leq m\leq r_0-d',$ the map
\begin{equation}\label{tw:zero}
\begin{aligned}
 \pi_{\mathfrak{z}}\big(\mathbb X_{m+d'}\wedge \mathcal L_j(\Sigma^b\mathbb E)\big)
 &\to\pi_{\mathfrak{z}}\big(\mathbb X_m\wedge \mathcal L_j(\Sigma^b\mathbb E)\big)
\end{aligned}
\end{equation}
is zero. Use the filtration constructed in the proof of Proposition~\ref{tw:low}.
By the proof of Lemma~\ref{tw:filtrations}\textup{(2)}, we know that each of its
subquotients $\mathbb F$ is bounded below and of finite type.
For each such $\mathbb F$ and $1\leq m<r_0,$ filter $\mathbb X_{m+1}\wedge\mathbb F$ by
$\operatorname{cofib}(\mathbb U^{\wedge(m+1)}\to\mathbb U^{\wedge s})\wedge\mathbb F$
to obtain the Adams spectral sequence
\[
 E_1^{s,t}=\pi_{t-s}(H(\mathbb Z/p)\wedge \mathbb U^{\wedge s}\wedge\mathbb F)
 \Longrightarrow \pi_{t-s}(\mathbb X_{m+1}\wedge\mathbb F),
\]
where $0\leq s\leq m$ and $d_r$ has bidegree $(r,r-1).$
By \cite[Lemma~2.2.9 and Proposition~2.2.11]{Ravenel}, we know that
$(E_1,d_1)$ is the cobar complex on $H_*\mathbb F$ truncated after column $m,$
\enlargethispage{26pt}
retaining $d_1\colon E_1^{m-1,t}\to E_1^{m,t}.$ Since $\mathbb F$ is bounded
below and of finite type, we obtain by degreewise duality
$$E_2^{s,t}=\operatorname{Ext}^{s,t}_{\mathcal A}(H^*\mathbb F,\mathbb Z/p)
\quad\text{for }s<m.$$
By Proposition~\ref{tw:low} and \eqref{tw:ext}, we have $E_2^{s,\mathfrak{z}+s}=0$ for $s<m.$
Thus we obtain a surjection
$$\pi_{\mathfrak{z}}(H(\mathbb Z/p)\wedge\mathbb U^{\wedge m}\wedge\mathbb F)
\twoheadrightarrow\pi_{\mathfrak{z}}(\mathbb X_{m+1}\wedge\mathbb F)$$
and hence the zero map
$\pi_{\mathfrak{z}}(\mathbb X_{m+1}\wedge\mathbb F)\xrightarrow{0}\pi_{\mathfrak{z}}(\mathbb X_m\wedge\mathbb F).$

For $1\leq m\leq r_0-d',$ consider the final quotient map
$\mathcal L_j(\Sigma^b\mathbb E)\to\mathbb F$ in Proposition~\ref{tw:low}.
Replacing $m$ by $m+d'-1<r_0$ and using naturality, we obtain the zero map
$$\pi_{\mathfrak{z}}(\mathbb X_{m+d'}\wedge\mathcal L_j(\Sigma^b\mathbb E))\to
\pi_{\mathfrak{z}}(\mathbb X_{m+d'-1}\wedge\mathbb F).$$
Thus, for each class in the source
$\pi_{\mathfrak{z}}(\mathbb X_{m+d'}\wedge\mathcal L_j(\Sigma^b\mathbb E))$ of \eqref{tw:zero},
we can lift its image under the transition homomorphism induced by
$\mathbb X_{m+d'}\to\mathbb X_{m+d'-1}$ to the homotopy group
$$\pi_{\mathfrak{z}}(\mathbb X_{m+d'-1}\wedge\operatorname{fib}(\mathcal L_j(\Sigma^b\mathbb E)\to\mathbb F)).$$
The induced filtration of $\operatorname{fib}(\mathcal L_j(\Sigma^b\mathbb E)\to\mathbb F)$ has length at most $d'-1.$
Iteration proves \eqref{tw:zero}.

\subsubsection{Lifting through a principal fiber sequence}

We use \eqref{tw:zero} for $\pi_{\mathfrak{z}}$ and Kuhn's theorem for $\widetilde H_*(-;\mathbb Z/p).$
From here through the proof of Proposition~\ref{prop:injection}, we use the auxiliary spaces $Y_i$,
the fibers $F_i$, the pullbacks $\widehat Y_i$, and their CW skeleta without further localization.
Take $b$ from Proposition~\ref{tw:low} with $b+d_0\geq2.$ For $1\leq j<n,$
consider a fiber sequence $$F\to Y_0\to Z_0=\Omega^\infty\Sigma\mathcal L_j(\Sigma^b\mathbb E).$$
Take $\ell\geq1$ and $m=(n+1)\ell$ with $m+d'\leq r_0$ and $\mathfrak{z}+\ell<p^n(b+d_0).$
For $Y_{m+d'}\to\cdots\to Y_0$ between $(b+d_0-1)$-connected spaces,
assume the conditions
\begin{equation}\label{tw:input}
\begin{gathered}
 \widetilde H_*(Y_{i+1};\mathbb Z/p)
    \xrightarrow{0}\widetilde H_*(Y_i;\mathbb Z/p)
    \quad\text{for }0\leq i<m+d'\\
 \text{and}\quad \pi_{\mathfrak{z}}Y_{m+d'}\twoheadrightarrow\pi_{\mathfrak{z}}Y_0 .
\end{gathered}
\end{equation}
For $0\leq i\leq m+d'$, let
$Z_i=\Omega^\infty\Sigma\bigl(\mathbb U^{\wedge i}\wedge\mathcal L_j(\Sigma^b\mathbb E)\bigr)$.

\pagebreak[3]
We use \eqref{tw:zero} to lift classes in $\pi_{\mathfrak{z}}F$ through the sequence of fibers constructed below.\par\nobreak

\begin{lemma}\label{tw:lift-fibers}
Under \eqref{tw:input}, the following two assertions hold.
\begin{itemize}
\item[\textup{(1)}] We can extend $Y_0\to Z_0$ to maps $Y_i\to Z_i$
with homotopies making the squares commute for $0\leq i<m+d'.$
\begin{equation}\label{tw:square}
\begin{tikzcd}[row sep=1em,column sep=2em]
 Y_{i+1}\arrow[r]\arrow[d] & Y_i\arrow[d]\\
 Z_{i+1}\arrow[r] & Z_i .
\end{tikzcd}
\end{equation}

\item[\textup{(2)}] For the choices in \textup{(1)}, let
$F_i=\operatorname{fib}(Y_i\to Z_i),$ so that $F_0=F.$
Each $F_i$ is $(b+d_0-1)$-connected. The composite
$F_m\to\cdots\to F_0=F$ induces a surjection $\pi_{\mathfrak{z}} F_m\twoheadrightarrow\pi_{\mathfrak{z}} F.$
\end{itemize}
\end{lemma}
\begin{proof}
\leavevmode
\begin{itemize}
\item[\textup{(1)}] In this part, let
$\mathbb V_i=\Sigma\bigl(\mathbb U^{\wedge i}\wedge\mathcal L_j(\Sigma^b\mathbb E)\bigr)$
for $0\leq i\leq m+d'$. Thus we have $Z_i=\Omega^\infty\mathbb V_i$.
Write $\widetilde R(X)=H(\mathbb Z/p)\wedge\Sigma^\infty X.$
Given $Y_i\to Z_i$ for $i<m+d',$ choose a basis of size $\widetilde b_q$
for each $\widetilde H_q(Y_{i+1};\mathbb Z/p).$ We obtain the module equivalence
$$\widetilde R(Y_{i+1})\simeq\bigvee_{q\geq0}\bigvee_{\widetilde b_q}\Sigma^qH(\mathbb Z/p).$$
By \eqref{tw:input}, we see that $\widetilde R(Y_{i+1})\to\widetilde R(Y_i)$
restricts to $0$ on every summand $\Sigma^qH(\mathbb Z/p)$ and hence represents $0.$
Compose with $\widetilde R(Y_i)\to H(\mathbb Z/p)\wedge \mathbb V_i$ induced by
the adjoint $\Sigma^\infty Y_i\to \mathbb V_i$ of $Y_i\to Z_i.$
By adjunction, we find that the map $$\Sigma^\infty Y_{i+1}\to\Sigma^\infty Y_i\to \mathbb V_i\to H(\mathbb Z/p)\wedge \mathbb V_i$$
is null. A lift $\Sigma^\infty Y_{i+1}\to \mathbb V_{i+1}=\operatorname{fib}(\mathbb V_i\to H(\mathbb Z/p)\wedge \mathbb V_i)$
gives \eqref{tw:square} by adjunction.

\item[\textup{(2)}] By Subsection~\ref{sec:tower}, we know that $\mathcal L_j(\Sigma^b\mathbb E)$
is $j(b+d_0-1)$-connected. Since $\mathbb U$ is connective,
we find that $Z_i$ is $(b+d_0)$-connected and $F_i$ is $(b+d_0-1)$-connected.
The pullback $\widehat Y_i=Y_i\times^h_{Y_0}F$ computes the fiber of $Y_i\to Y_0\to Z_0.$
Composing the chosen homotopies in \eqref{tw:square} gives compatible equivalences
with the fibers of $Y_i\to Z_i\to Z_0.$ Thus we obtain compatible fiber sequences
\begin{equation}\label{tw:pullback}
 F_i\to\widehat Y_i\to
 \operatorname{fib}(Z_i\to Z_0)\simeq\Omega^\infty(\mathbb X_i\wedge
   \mathcal L_j(\Sigma^b\mathbb E)).
\end{equation}
Here we have $\operatorname{fib}(\Sigma\mathbb U^{\wedge i}\to\Sigma\mathbb S)\simeq\mathbb X_i$
by stability. By \eqref{tw:input}, we can lift the image of $\mathbf x\in\pi_{\mathfrak{z}}F$
in $\pi_{\mathfrak{z}}Y_0$ to $\pi_{\mathfrak{z}}Y_{m+d'}.$ A homotopy between
$S^{\mathfrak{z}}\xrightarrow{\mathbf x} F\to Y_0$ and $S^{\mathfrak{z}}\to Y_{m+d'}\to Y_0$
gives a class over $\mathbf x$ in $\pi_{\mathfrak{z}}\widehat Y_{m+d'}.$
In \eqref{tw:pullback}, the map $$\operatorname{fib}(Z_{m+d'}\to Z_0)\to
\operatorname{fib}(Z_m\to Z_0)$$ induces \eqref{tw:zero} on $\pi_{\mathfrak{z}}.$
Thus the image of this class in $\pi_{\mathfrak{z}}\widehat Y_m$ maps to zero in
$\pi_{\mathfrak{z}}\operatorname{fib}(Z_m\to Z_0)$ and lifts to $\pi_{\mathfrak{z}}F_m.$
Since $F_m\to\widehat Y_m\to F$ and $F_m\to\cdots\to F_0$ agree on $\pi_{\mathfrak{z}},$
we obtain a preimage of $\mathbf x$ in $\pi_{\mathfrak{z}}F_m.$\qedhere
\end{itemize}
\end{proof}

For a space $X$, define $$R(X)=H(\mathbb Z/p)\wedge\Sigma^\infty_+X.$$
For $0\leq i\leq m$, we take tensor products over $R(\Omega Z_i)$ and $H(\mathbb Z/p)$ in module spectra.
The right $R(\Omega Z_i)$-action on $R(F_i)$ comes from
$\mathbf x\cdot\omega=(\mathbf y,\gamma*\omega)$ for $\omega\in\Omega Z_i$
and $\mathbf x=(\mathbf y,\gamma)\in F_i,$ where $\gamma$ runs from the
image of $\mathbf y$ in $Z_i$ to $*.$ For $i<m,$ the homotopy in \eqref{tw:square}
precedes the path induced by $Z_{i+1}\to Z_i.$ Thus $F_{i+1}\to F_i$
is homotopy coherently equivariant via $\Omega Z_{i+1}\to\Omega Z_i,$
and $R(F_{i+1})\to R(F_i)$ is $R(\Omega Z_{i+1})$-linear via $R(\Omega Z_{i+1})\to R(\Omega Z_i).$

\pagebreak[3]
Extension of scalars along $R(\Omega Z_i)\to H(\mathbb Z/p)$ recovers $R(Y_i)$ from $R(F_i)$.\par\nobreak

\begin{lemma}\label{tw:lift:3}
For $0\leq i\leq m,$ there is a natural equivalence
\[
 R(F_i)\otimes_{R(\Omega Z_i)}H(\mathbb Z/p)\simeq H(\mathbb Z/p)\wedge\Sigma^\infty_+Y_i
\]
under which the unit $R(F_i)\to R(F_i)\otimes_{R(\Omega Z_i)}H(\mathbb Z/p)$ for extension
of scalars along $R(\Omega Z_i)\to H(\mathbb Z/p)$ agrees up to homotopy with
$1\wedge\Sigma^\infty_+(F_i\to Y_i).$
\end{lemma}
\begin{proof}
The principal $\Omega Z_i$-bundle $F_i\to Y_i$ gives the equivalence
\begin{equation}\label{tw:Cech}
 F_i\times(\Omega Z_i)^{\times q}
 \xrightarrow{\;\simeq\;}
 \underbrace{F_i\times^h_{Y_i}\cdots\times^h_{Y_i}F_i}_{q+1}
\end{equation}
in degree $q$ of the \v Cech nerve. For $q=0,$ use $\operatorname{id}_{F_i}.$
For $q\geq1,$ \eqref{tw:Cech} sends $(\mathbf x,\omega_1,\ldots,\omega_q)$
to $$(\mathbf x,\mathbf x\cdot\omega_1,\ldots,\mathbf x\cdot(\omega_1*\cdots*\omega_q)),$$
with interior faces given by $(\omega_j,\omega_{j+1})\mapsto\omega_j*\omega_{j+1}.$
Applying $R$ to \eqref{tw:Cech} in $\operatorname{Mod}_{H(\mathbb Z/p)}$
gives the two-sided bar construction in degree $q$
\begin{equation}\label{tw:bar-level}
 R(F_i)\otimes_{H(\mathbb Z/p)}R(\Omega Z_i)^{\otimes_{H(\mathbb Z/p)}q}
 \otimes_{H(\mathbb Z/p)}H(\mathbb Z/p)
 \simeq R\big(F_i\times(\Omega Z_i)^{\times q}\big).
\end{equation}
Here $\Omega Z_i\to *$ induces the augmentation $R(\Omega Z_i)\to R(*)\simeq H(\mathbb Z/p).$
By the surjection $\pi_0 F_i\twoheadrightarrow\pi_0 Y_i,$ we recover $Y_i$ by realizing
the \v Cech nerve of $F_i\to Y_i$ \cite[Corollary~7.2.1.15]{HTT}. Since $R$ preserves realizations,
we recover $R(F_i\to Y_i)$ as the unit $R(F_i)\to R(F_i)\otimes_{R(\Omega Z_i)}H(\mathbb Z/p)$
from degree $0$ to the realization of \eqref{tw:bar-level}.
\end{proof}

The natural equivalence of grouplike $E_1$-spaces
$\Omega Z_i\simeq\Omega^\infty(\mathbb U^{\wedge i}\wedge\mathcal L_j(\Sigma^b\mathbb E))$
makes $R(\Omega Z_i)$ an augmented commutative $H(\mathbb Z/p)$-algebra via addition,
with multiplication as in \eqref{tw:Cech}. For $i+n\leq m,$ the map $\Omega Z_{i+n}\to\Omega Z_i$
induces the algebra map $R(\Omega Z_{i+n})\to R(\Omega Z_i)$ in \eqref{tw:bar-level}, so $R(F_{i+n})\to R(F_i)$ is $R(\Omega Z_{i+n})$-linear.
Use Kuhn's filtration $I^\bullet$ of the augmentation ideal $I^1$ \cite[Section~1.1]{Kuhn}.

\pagebreak[3]
The following factorizations will give the vanishing result for reduced mod $p$ homology in Lemma~\ref{tw:shorten}\textup{(1)}.\par\nobreak

\begin{lemma}\leavevmode\label{tw:kuhn-bar}\ignorespaces
For $0\leq i\leq m-n,$ use the notation
\[
 \mathbb I_i:=H(\mathbb Z/p)\wedge I^{p^n}
 \big(\mathbb U^{\wedge i}\wedge\mathcal L_j(\Sigma^b\mathbb E)\big)
 \quad\text{and}\quad
 \mathbb J_i:=H(\mathbb Z/p)\oplus\mathbb I_i.
\]
We form $\mathbb J_i$ by adjoining a unit to the nonunital commutative
$H(\mathbb Z/p)$-algebra $\mathbb I_i,$ retaining its multiplication.
The augmentation projects onto $H(\mathbb Z/p).$
We have the following two factorizations.
\begin{itemize}
\item[\textup{(1)}] For $i+n\leq m,$ the map $R(\Omega Z_{i+n})\to R(\Omega Z_i)$ induced by
$\Omega Z_{i+n}\to\Omega Z_i$ factors in the homotopy category of
augmented commutative $H(\mathbb Z/p)$-algebras as follows
\begin{equation}\label{tw:factor}
 R(\Omega Z_{i+n})\longrightarrow \mathbb J_i\longrightarrow R(\Omega Z_i).
\end{equation}

\item[\textup{(2)}] For $i+n+1\leq m,$ the map $R(F_{i+n+1})\to R(F_i)$ induced by $F_{i+n+1}\to F_i$
factors as shown in the following homotopy commutative diagram.
\begin{equation}\label{tw:bar}
 \begin{tikzcd}[column sep=1em,row sep=1.6em]
 R(F_{i+n+1})\arrow[r]\arrow[d] & R(F_{i+n})\arrow[r]\arrow[dr]
    & R(F_{i+n})\otimes_{R(\Omega Z_{i+n})}\mathbb J_i\arrow[r]\arrow[d] & R(F_i) \\
 {H(\mathbb Z/p)\wedge\Sigma^\infty_+Y_{i+n+1}}\arrow[rr] &&
   {H(\mathbb Z/p)\wedge\Sigma^\infty_+Y_{i+n}} &
 \end{tikzcd}
\end{equation}
The vertical map from $R(F_{i+n})\otimes_{R(\Omega Z_{i+n})}\mathbb J_i$ induced by
the augmentation $\mathbb J_i\to H(\mathbb Z/p)$ has homotopy fiber
\begin{equation}\label{tw:bar-fib}
 R(F_{i+n})\otimes_{R(\Omega Z_{i+n})}\mathbb I_i .
\end{equation}
In \eqref{tw:bar-fib}, restrict the left $\mathbb J_i$-action on $\mathbb I_i$
along $R(\Omega Z_{i+n})\to\mathbb J_i$ in \eqref{tw:factor}.
\end{itemize}
\end{lemma}
\begin{proof}
Throughout this proof, let $\mathbb H=H(\mathbb Z/p).$
\begin{itemize}
\item[\textup{(1)}] The localization map from the integral sphere spectrum $\Sigma^\infty S^0$ to the
$p$-local sphere spectrum $\mathbb S$ \mbox{induces a map}
\[
 \operatorname{fib}(\Sigma^\infty S^0\to\mathbb H)
 \longrightarrow\operatorname{fib}(\mathbb S\to\mathbb H)=\mathbb U
\]
that becomes an equivalence after smashing with the connective $p$-local spectrum
$\mathbb U^{\wedge i}\wedge\mathcal L_j(\Sigma^b\mathbb E).$
\enlargethispage{24pt}
Thus $\mathbb U^{\wedge(i+n)}\wedge\mathcal L_j(\Sigma^b\mathbb E)$ represents
Adams stage $n$ of $\mathbb U^{\wedge i}\wedge\mathcal L_j(\Sigma^b\mathbb E).$
Since $(p-1)!\in\mathbb Z_{(p)}^\times$ and
$\pi_0\mathbb S\twoheadrightarrow\pi_0\mathbb H,$ we can apply \cite[Theorem~1.2 and Section~3.1]{Kuhn}.
Use the positive-arity operations of $R(\Omega Z_i)$ on $\operatorname{fib}(R(\Omega Z_i)\to\mathbb H).$
Derived extension from reduced little $\infty$-cubes to the nonunital commutative
operad \cite[Section~2.6]{Kuhn} gives the equivalence
\[
 \mathbb H\wedge I^1(\mathbb U^{\wedge i}\wedge\mathcal L_j(\Sigma^b\mathbb E))
 \simeq\operatorname{fib}(R(\Omega Z_i)\to\mathbb H)
\]
of nonunital commutative $\mathbb H$-algebras.
In the homotopy category of nonunital commutative ring spectra,
\cite[proof of Theorem~1.2]{Kuhn} gives a lift
$\Sigma^\infty\Omega Z_{i+n}\to\mathbb I_i.$
The source inherits its nonunital multiplication from the augmentation ideal
$I^1(\mathbb U^{\wedge(i+n)}\wedge\mathcal L_j(\Sigma^b\mathbb E))$ of $\Sigma^\infty_+\Omega Z_{i+n}.$
Through
$$\mathbb I_i\to\operatorname{fib}(R(\Omega Z_i)\to\mathbb H)$$
we lift the composite
$$\Sigma^\infty\Omega Z_{i+n}\to\Sigma^\infty\Omega Z_i\to\mathbb H\wedge\Sigma^\infty\Omega Z_i,$$
where the second arrow uses the unit of $\mathbb H.$ Form the composite
$$\mathbb H\wedge\Sigma^\infty\Omega Z_{i+n}\to\mathbb H\wedge\mathbb I_i\to\mathbb I_i$$
using the $\mathbb H$-action. By adjunction and the unit law, we recover
$$\operatorname{fib}(R(\Omega Z_{i+n})\to\mathbb H)\to\operatorname{fib}(R(\Omega Z_i)\to\mathbb H)$$
after composing with $\mathbb I_i\to\operatorname{fib}(R(\Omega Z_i)\to\mathbb H).$
Adjoining units gives \eqref{tw:factor}.

\item[\textup{(2)}] By \textup{(1)}, we can choose a path in the derived mapping space
of augmented commutative $\mathbb H$-algebras from $R(\Omega Z_{i+n})\to R(\Omega Z_i)$ to
$$R(\Omega Z_{i+n})\to \mathbb J_i\to R(\Omega Z_i)$$ in \eqref{tw:factor}. Transport the $R(\Omega Z_{i+n})$-action
on $R(F_i)$ and the linear map $R(F_{i+n})\to R(F_i)$ along the path.
Since the $R(\Omega Z_{i+n})$-action on $R(F_i)$ now factors through $\mathbb J_i,$ we recover
$R(F_{i+n})\to R(F_i)$ by composing the unit $R(F_{i+n})\to R(F_{i+n})\otimes_{R(\Omega Z_{i+n})}\mathbb J_i$
with the adjoint $$R(F_{i+n})\otimes_{R(\Omega Z_{i+n})}\mathbb J_i\to R(F_i).$$
Thus the top row of \eqref{tw:bar} comes from $F_{i+n+1}\to F_i.$
Naturality in Lemma~\ref{tw:lift:3} and compatibility of augmentations
give homotopy commutativity of \eqref{tw:bar}. Restrict the fiber sequence
$$\mathbb I_i\to \mathbb J_i\xrightarrow{\operatorname{pr}}\mathbb H$$ along $R(\Omega Z_{i+n})\to \mathbb J_i.$
Exactness of $R(F_{i+n})\otimes_{R(\Omega Z_{i+n})}(-)$ gives the fiber \eqref{tw:bar-fib}.\qedhere
\end{itemize}
\end{proof}

\pagebreak[3]
We use the connectivity of \eqref{tw:bar-fib} to shorten $F_m\to\cdots\to F_0.$
Recall from the hypotheses preceding \eqref{tw:input} that $m=(n+1)\ell$
and $\mathfrak{z}+\ell<p^n(b+d_0).$

\begin{lemma}\leavevmode\label{tw:shorten}\ignorespaces
For $F_i$ in Lemma~\ref{tw:lift-fibers}\textup{(2)}, we have the following.
\begin{itemize}
\item[\textup{(1)}] For $0\leq i\leq m-n-1$ and $q\leq \mathfrak{z}+\ell,$ the composite $F_{i+n+1}\to F_i$
induces the zero map $\widetilde H_q(F_{i+n+1};\mathbb Z/p)\xrightarrow{0}\widetilde H_q(F_i;\mathbb Z/p).$

\item[\textup{(2)}] There is a sequence of $\ell$ maps of $(b+d_0-1)$-connected
spaces with $\operatorname{sk}_{\mathfrak{z}+\ell-i}F_{(n+1)i}$ in position $i$
for $1\leq i\leq\ell$ and $F$ in position $0.$ The functor $\widetilde H_*(-;\mathbb Z/p)$ sends each
of the $\ell$ arrows to $0,$ and the composite $\operatorname{sk}_{\mathfrak{z}}F_m\to F$
induces the surjection $\pi_{\mathfrak{z}}(\operatorname{sk}_{\mathfrak{z}}F_m)\twoheadrightarrow\pi_{\mathfrak{z}} F.$
\end{itemize}
\end{lemma}
\begin{proof}
\leavevmode
\begin{itemize}
\item[\textup{(1)}] The spectrum $\mathbb U^{\wedge i}\wedge\mathcal L_j(\Sigma^b\mathbb E)$ and
its infinite loop space $\Omega Z_i$ are $(b+d_0-1)$-connected. Since
$$I^1(\mathbb U^{\wedge i}\wedge\mathcal L_j(\Sigma^b\mathbb E))\simeq\Sigma^\infty\Omega Z_i,$$
we see that the spectrum $I^1(\mathbb U^{\wedge i}\wedge\mathcal L_j(\Sigma^b\mathbb E))$ is also $(b+d_0-1)$-connected. By \cite[Proposition~2.12]{Kuhn} and
connectivity of $H(\mathbb Z/p),$ we have $\pi_q\mathbb I_i=0$ for $q<p^n(b+d_0)$.
To compute \eqref{tw:bar-fib}, use the
two-sided bar construction on the left of \eqref{tw:bar-level} with $i$ replaced by
$i+n$ and the last factor by the left $R(\Omega Z_{i+n})$-module $\mathbb I_i,$
still tensoring over $H(\mathbb Z/p)$ in each simplicial degree.
Since $R(F_{i+n})$ and $R(\Omega Z_{i+n})$ are connective, we obtain
$$\pi_q(R(F_{i+n})\otimes_{R(\Omega Z_{i+n})}\mathbb I_i)=0$$
for $q<p^n(b+d_0)$
after realization. For $0<q\leq \mathfrak{z}+\ell<p^n(b+d_0),$ we conclude that
the augmentation $\mathbb J_i\to H(\mathbb Z/p)$ induces an isomorphism
$$\pi_q(R(F_{i+n})\otimes_{R(\Omega Z_{i+n})}\mathbb J_i)\cong H_q(Y_{i+n};\mathbb Z/p).$$
By \eqref{tw:input}, we have $H_q(Y_{i+n+1};\mathbb Z/p)\xrightarrow{0}H_q(Y_{i+n};\mathbb Z/p),$
and by \eqref{tw:bar} we obtain the zero map $\pi_q R(F_{i+n+1})\xrightarrow{0}\pi_q R(F_i).$
We have the isomorphism $$\pi_q R(F_i)\cong\widetilde H_q(F_i;\mathbb Z/p)$$ for $q>0$ and
$\widetilde H_0(F_i;\mathbb Z/p)=0$ by Lemma~\ref{tw:lift-fibers}\textup{(2)}.

\item[\textup{(2)}] Choose ordinary CW models for $F_i$ in
Lemma~\ref{tw:lift-fibers}\textup{(2)} with one vertex and no cells in
dimensions $1,\ldots,b+d_0-1.$ The skeleta of $F_i$ need not be $p$-local.
For $1\leq i\leq\ell,$ cellular approximation of
$F_{(n+1)i}\to F_{(n+1)(i-1)}$ yields the maps
\begin{equation}\label{tw:skeleta}
 \operatorname{sk}_{\mathfrak{z}+\ell-i}F_{(n+1)i}
 \to\operatorname{sk}_{\mathfrak{z}+\ell-i+1}F_{(n+1)(i-1)}.
\end{equation}
For $i=1,$ we compose the map in \eqref{tw:skeleta} with $\operatorname{sk}_{\mathfrak{z}+\ell}F_0\to F.$
For $q\leq \mskip0mu minus 5mu\mathfrak{z}+\ell-i,$ the inclusion $\operatorname{sk}_{\mathfrak{z}+\ell-i+1}F_{(n+1)(i-1)}
\to F_{(n+1)(i-1)}$ induces an isomorphism on $H_q(-;\mathbb Z/p).$
By \textup{(1)}, we see that \eqref{tw:skeleta} induces the zero map \[ \widetilde H_q(\operatorname{sk}_{\mathfrak{z}+\ell-i}F_{(n+1)i};\mathbb Z/p)\xrightarrow{0}\widetilde H_q(\operatorname{sk}_{\mathfrak{z}+\ell-i+1}F_{(n+1)(i-1)};\mathbb Z/p). \]
For $q>\mathfrak{z}+\ell-i,$ we have $H_q(\operatorname{sk}_{\mathfrak{z}+\ell-i}F_{(n+1)i};\mathbb Z/p)=0.$
On $\pi_{\mathfrak{z}},$ the composite $\operatorname{sk}_{\mathfrak{z}}F_m\to F$ from \eqref{tw:skeleta}
factors as the two surjections
$$\pi_{\mathfrak{z}}(\operatorname{sk}_{\mathfrak{z}}F_m)\twoheadrightarrow\pi_{\mathfrak{z}}F_m\twoheadrightarrow\pi_{\mathfrak{z}}F$$
by cellular approximation and Lemma~\ref{tw:lift-fibers}\textup{(2)}, respectively.\qedhere
\end{itemize}
\end{proof}

\subsubsection{The injection
\texorpdfstring{$\pi_c\mathcal L_n\mathbb E\hookrightarrow\pi_{nb+c}(Y)\otimes\mathbb Z_{(p)}$}{π\_c \unichar{8466}\_n \unichar{120124} ↪ π\_(nb+c)(Y) ⊗ \unichar{8484}\_(p)}}
We return to the principal fiber sequence \eqref{tw:principal}.

\pagebreak[3]
For suitable $b$, we shall apply Lemma~\ref{tw:shorten} successively to show that \eqref{tw:boundary} vanishes.\par\nobreak

\begin{proposition}\label{prop:injection}
Fix $n>1,$ a rationally trivial finite $p$-local spectrum $\mathbb E$
with bottom cell in dimension $d_0,$ and an integer $c\geq nd_0+1-n.$
For arbitrarily large integers $b,$ we obtain an injection
$\pi_c\mathcal L_n\mathbb E\hookrightarrow\pi_{nb+c}(Y)\otimes\mathbb Z_{(p)}$ for every
ordinary finite pointed CW complex $Y$ of connectivity at least $b+d_0-1$
with $\Sigma^\infty Y\simeq\Sigma^b\mathbb E$ in $\mathcal{SH}_{(p)}.$
\end{proposition}
\begin{proof}
Take $a$ and $\beta$ from Lemma~\ref{tw:fixed} and $d'$ from Proposition~\ref{tw:low}.
Starting at $\ell_{n-1}=a,$ define $\ell_{j-1}=(n+1)\ell_j+d'$ for
$j=n-1,\ldots,1.$ Proposition~\ref{tw:low} with $r_0=\ell_0$ supplies
arbitrarily large multiples $b$ of $2p^\beta$ satisfying \eqref{tw:ext}.
Since $p^n>n$ and $\mathfrak{z}=nb+c+1,$ we can take $b$ large enough that
$b+d_0\geq2,$ $\mathfrak{z}+\ell_0<p^n(b+d_0),$ and $\mathfrak{z}<(n+1)(b+d_0-1)+1.$

Start with $\ell_0$ copies of $\operatorname{id}_{\mathscr P_0Y}$ on $\mathscr P_0Y=*.$
At step $j=1,\ldots,n-1,$ use the sequence of $\ell_{j-1}=(n+1)\ell_j+d'$ maps
ending at $Y_0=\mathscr P_{j-1}Y$ as input to Lemma~\ref{tw:shorten}\textup{(2)}.
Apply it to \eqref{tw:principal} with $\ell=\ell_j$ and $F=\mathscr P_jY.$
Relabel the resulting sequence of skeleta ending at $F$ as
$Y_{\ell_j}\to\cdots\to Y_0=\mathscr P_jY$ for the next step.
For the final sequence $Y_a\to\cdots\to Y_0=\mathscr P_{n-1}Y,$
we obtain $\widetilde H_*(Y_{i+1};\mathbb Z/p)\xrightarrow{0}\widetilde H_*(Y_i;\mathbb Z/p)$
for $0\leq i<a$ and $\pi_{\mathfrak{z}}Y_a\twoheadrightarrow\pi_{\mathfrak{z}}\mathscr P_{n-1}Y.$
At $j=n,$ repeat the proof of Lemma~\ref{tw:lift-fibers}\textup{(1)} for $a$ steps.
Each square \eqref{tw:square} requires only that $Y_{i+1}\to Y_i$ induce zero
on reduced mod $p$ homology. We thus lift the composite
$$Y_a\to\mathscr P_{n-1}Y\xrightarrow{\mathrm q_n}\Omega^\infty\Sigma\mathcal L_n(\Sigma^b\mathbb E)$$
through $\Omega^\infty\Sigma(\mathbb U^{\wedge a}\wedge\mathcal L_n(\Sigma^b\mathbb E)).$
By the vanishing assertion of Lemma~\ref{tw:fixed}, we know that the map
$\Omega^\infty\Sigma(\mathbb U^{\wedge a}\wedge\mathcal L_n(\Sigma^b\mathbb E))\to
\Omega^\infty\Sigma\mathcal L_n(\Sigma^b\mathbb E)$ induces zero on $\pi_{\mathfrak{z}}.$
Since $\pi_{\mathfrak{z}}Y_a\to\pi_{\mathfrak{z}}\mathscr P_{n-1}Y$ is surjective,
we obtain $(\mathrm q_n)_*=0$ in \eqref{tw:boundary}.
As $2p^\beta\mid b,$ we deduce the first isomorphism below from Lemma~\ref{tw:fixed}.
Exactness of \eqref{tw:principal} gives the injection
\[
 \pi_c\mathcal L_n\mathbb E
 \cong\pi_{\mathfrak{z}-1}\mathcal L_n(\Sigma^b\mathbb E)
 \hookrightarrow\pi_{\mathfrak{z}-1}\mathscr{P}_nY\cong\pi_{\mathfrak{z}-1}(Y)\otimes\mathbb Z_{(p)}.\qedhere
\]
\end{proof}

\newpage
\subsection{Homotopy exponents of the four-cell complexes}
\label{sec:conclusion}

We combine Propositions~\ref{prop:bound}, \ref{prop:injection}, and~\ref{prop:retract}
to embed $\mathbb Z/p^a$ in $\pi_j(K)$ for infinitely many $j.$

\begin{theorem}[Theorem~\ref{thm:main}]\label{thm:main-proof}
Let $p$ be a prime and $r$ an integer subject to~the~bounds
\[
\begin{array}{c|cccc}
 p&2&3&5&\geq7\\ \hline
 \rule{0pt}{11pt}r&\geq16&\geq11&\geq9&\geq8
\end{array}\,.
\]
The four-cell complex $K=P^4(p^r)\wedge W_p$ is rationally
contractible and satisfies $\exp_p(K)=\infty.$
More precisely, for every integer $a\geq1,$ the group $\pi_j(K)$
contains an element of order $p^a$ for infinitely many $j.$
\end{theorem}
\begin{proof}
By \eqref{eq:Khomology} and simple connectivity, we know that $K$ is
rationally contractible and each $\pi_j(K)$ is a finite $p$-group.
Fix $a\geq1$ for the order $p^a$ independently of the parameter $a$ in
\eqref{eq:costs} and the Adams stage $a$ in Lemma~\ref{tw:fixed}.
Choose $z_0\in\mathbb Z$ with $z_0\geq\max\{14,2a\}$ and take $n$ and $e$ from \eqref{eq:parameters}.
Recall from \eqref{eq:groups} that $$G_i=\pi_{e+i}\mathcal L_n(\Sigma^{i+1}((\mathbb S/p^r)\wedge\mathbb A_{n^2})).$$
The desuspension in \eqref{eq:orbit-layers} accounts for the index $e+i-1$ in \eqref{eq:orbit-groups}.
The proof of Proposition~\ref{prop:bound} gives the lower bound
\[
 \exp G_0\cdot\exp G_1\geq p^{2r+z_0}\geq p^{2(a+r)}.
\]
Thus for some $i\in\{0,1\}$ the finite abelian $p$-group $G_i$ contains a cyclic subgroup
of order $p^{a'}$ with $a'\geq a+r.$ Multiplication by $p^{a'-a}$ embeds
$\mathbb Z/p^a$ in this subgroup with image in $p^rG_i.$

Keeping $n$ and $e$ fixed, we now use $b$ and $c$ as in Proposition~\ref{prop:injection},
independently of their values in \eqref{eq:parameters}. We apply the proposition with
\[
 \mathbb E=\Sigma^{i+1}((\mathbb S/p^r)\wedge\mathbb A_{n^2}),
 \quad d_0=i+1,\quad\text{and}\quad c=e+i.
\]
The finite spectrum $\mathbb E$ is rationally trivial with bottom cell in dimension
$i+1.$ Since $e\geq n$ and $i\in\{0,1\},$ we have $c=e+i\geq ni+1=nd_0+1-n.$
By Proposition~\ref{prop:injection}, we may take $b$ arbitrarily large.
For $N=b+i+1$ sufficiently large, choose $Y_N$ by Proposition~\ref{prop:retract}.
As in Subsection~\ref{sec:splittings}, clear denominators prime to $p$ in
the attaching maps of $Y_N$ to obtain an ordinary finite CW model.
Thus $Y_N$ is $(b+i)$-connected with
$\Sigma^\infty Y_N\simeq\Sigma^b\mathbb E$ in $\mathcal{SH}_{(p)}.$
For $j=nb+e+i,$ applying $\pi_{j-1}$ to $\Omega Y_N\mid\Omega K$
as in \eqref{eq:retract} gives a split injection
$\pi_j(Y_N)\otimes\mathbb Z_{(p)}\hookrightarrow\pi_j(K).$
By \eqref{eq:groups} and Proposition~\ref{prop:injection}, we obtain the following injections
\[
 \mathbb Z/p^a\hookrightarrow G_i=\pi_c\mathcal L_n\mathbb E
 \hookrightarrow\pi_j(Y_N)\otimes\mathbb Z_{(p)}\hookrightarrow\pi_j(K).
\]
As $b\to\infty$ with $n$, $e$, and $i$ fixed, we obtain infinitely many distinct $j=nb+e+i.$
Since $a$ is arbitrary, we conclude that $\exp_p(K)=\infty.$
\end{proof}

We  use the homotopy equivalence
\begin{equation}\label{eq:double-cofiber}
 P^4(p^r)\wedge C_f\simeq P^2(p^r)\wedge C_{\Sigma^2 f}.
\end{equation} 
In \eqref{eq:double-cofiber} and throughout the rest of this subsection,
we form $C_f$ and $C_{\Sigma^2 f}$ before localization, starting with the original map
$f\colon S^{4p-5}\to S^{2p-2}$. The stable class $\Sigma^\infty f$ and both groups in
\eqref{eq:double-stable} are taken after localization at $p$.

\pagebreak[3]
The stable class $\Sigma^\infty f$ determines the $p$-local homotopy type of $\Sigma^2 C_f$.\par\nobreak

\begin{lemma}\label{lem:attachment}
Let $p$ and $r$ be as in Theorem~\ref{thm:main-proof} and let
$f \colon S^{4p-5}\to S^{2p-2}$ be a map.
Then both of the following statements hold.
\begin{itemize}
\item[\textup{(1)}] 
For $\Sigma^\infty f\in\pi_{2p-3}\mathbb S,$ we have the $p$-local
homotopy equivalences
\[
 \Sigma^2 C_f\simeq C_{\Sigma^2 f}\simeq
 \begin{cases}
  \Sigma^2 W_p & \text{if }\Sigma^\infty f\ne0,\\
  S^{2p}\vee S^{4p-2} & \text{if }\Sigma^\infty f=0.
 \end{cases}
\]
\item[\textup{(2)}] For $j\geq2,$ the group
$\pi_j(P^{2p+2}(p^r)\vee P^{4p}(p^r))$
is a finite product of groups $\pi_j(P^m(p^r))$ with $m\geq6.$
\end{itemize}
\end{lemma}
\begin{proof}
\leavevmode
\begin{itemize}
\item[\textup{(1)}] Since $4p-3\leq2(2p)-2,$ we deduce from Freudenthal's theorem and
\eqref{eq:first-stem} the isomorphisms
\begin{equation}\label{eq:double-stable}
 \pi_{4p-3}(S^{2p})
   \xrightarrow[\cong]{\;\Sigma^\infty\;}\pi_{2p-3}\mathbb S
   \cong\mathbb Z/p .
\end{equation}
If $\Sigma^\infty f=0,$ then we have $\Sigma^2 f\simeq *$ and
$C_{\Sigma^2f}\simeq S^{2p}\vee S^{4p-2}.$
If $\Sigma^\infty f\ne0,$ we obtain from Notation~\ref{wpnota} and \eqref{eq:Th-two} the equivalence
$$\operatorname{cofib}(\Sigma^{2-2p}\Sigma^\infty J(i_*\mathbf x))\simeq\mathbb A_2.$$
By \eqref{eq:Th-operation} and \eqref{eq:Th-attaching}, we have
$\mathbb A_2\not\simeq\mathbb S\vee\Sigma^{2p-2}\mathbb S,$ so $\Sigma^\infty J(i_*\mathbf x)$ generates $\pi_{2p-3}\mathbb S.$
Choose $1\leq k<p$ with $\Sigma^\infty f=k\,\Sigma^\infty J(i_*\mathbf x).$
Since $(-)\circ k$ acts on $\pi_{4p-3}(S^{2p})$ by multiplication by $k,$
we deduce $\Sigma^2 f\simeq(\Sigma^2 J(i_*\mathbf x))\circ k$ from \eqref{eq:double-stable}.
The degree-$k$ map $k \colon S^{4p-3}\to S^{4p-3}$ is an equivalence, so we have $C_{\Sigma^2 f}\simeq\Sigma^2 W_p.$

\item[\textup{(2)}] The Moore spaces in \textup{(2)} and their finite wedges are already $p$-local.
Since $p^r\ne2,$ we obtain from \cite[Lemma~4.20]{ThFib} the splitting
\begin{equation}\label{eq:two-Moore-spaces}
 P^m(p^r)\wedge P^k(p^r)
   \simeq P^{m+k-1}(p^r)\vee P^{m+k}(p^r)
    \quad\text{for }m,k\geq4.
\end{equation}
Fix $j\geq2.$ We prove \textup{(2)} for $\bigvee_{\lambda\in I}P^{k_\lambda}(p^r)$
by descending induction on $a\geq5,$ simultaneously for all finite nonempty
ordered sets $I$ and all $k_\lambda$ with $\min_{\lambda\in I}(k_\lambda-1)=a.$
For $a>j,$ we have $\pi_j(\bigvee_{\lambda\in I}P^{k_\lambda}(p^r))=0.$
Otherwise, apply $\pi_{j-1}$ to the Hilton--Milnor decomposition of
$\Omega(\bigvee_{\lambda\in I}P^{k_\lambda}(p^r))$
\cite[Theorem~2.3]{BH}, as in \cite[Example~4.21]{ThFib}.
Each letter $\lambda$ contributes the summand $\pi_j(P^{k_\lambda}(p^r)).$
For a Lyndon word $\lambda_1\cdots\lambda_t$ of length $t\geq2,$
let $m_i=k_{\lambda_i}$ and apply $\pi_j$ to the decomposition
\begin{equation}\label{eq:HM-Moore}
 \Sigma\bigwedge_{i=1}^{t}P^{m_i-1}(p^r)
 \simeq
 \bigvee_{\ell=0}^{t-1}\bigvee^{\binom{t-1}{\ell}}
 P^{2+\sum_{i=1}^{t}(m_i-2)+\ell}(p^r).
\end{equation}
For $t=2,$ suspend \eqref{eq:two-Moore-spaces}. Smashing the summands in \eqref{eq:HM-Moore}
with $P^{m_{t+1}-1}(p^r)$ increases the top dimension by $m_{t+1}-2$
and $m_{t+1}-1$ in the two summands of \eqref{eq:two-Moore-spaces}, respectively.
Pascal's identity gives multiplicity $\binom{t}{\ell}$ at length $t+1.$
The bottom cell in \eqref{eq:HM-Moore} has dimension
$$1+\sum_i(m_i-2)\geq1+t(a-1)>a.$$ Thus only finitely many words with
$1+t(a-1)\leq j$ can contribute to $\pi_j,$ and induction applies to \eqref{eq:HM-Moore}.
Take $I=\{1,2\}$ with $k_1=2p+2$ and $k_2=4p.$\qedhere
\end{itemize}
\end{proof}

We use Lemma~\ref{lem:attachment} to determine when $\exp_p(P^4(p^r)\wedge C_f)<\infty$
and when $\mathcal Q^1(H^{2p-2}(C_f;\mathbb Z/p))\ne0.$

\begin{corollary}[Corollary~\ref{cor:attachment}]\label{cor:attachment-proof}
Let $p$ be a prime and $r$ an integer subject to~the~bounds
\[
\begin{array}{c|cccc}
 p&2&3&5&\geq7\\ \hline
 \rule{0pt}{11pt}r&\geq16&\geq11&\geq9&\geq8
\end{array}\,.
\]
For every map $f\colon S^{4p-5}\to S^{2p-2}$ we have the equivalence
\[
 \exp_p\big(P^4(p^r)\wedge C_f\big)=\infty\Longleftrightarrow
 \Sigma^\infty f\ne0\ \text{in }\pi_{2p-3}\mathbb S .
\]
For $p=2,$ take $\mathcal Q^1=\mathit{Sq}^2$,  the Steenrod square. For odd $p,$ let
$\mathcal Q^1$ denote the first Steenrod reduced power $P^1.$ We have the detection
criterion
\[
\begin{gathered}
 \Sigma^\infty f\ne0\ \text{in }\pi_{2p-3}\mathbb S
 \Longleftrightarrow\
 \bigl(\mathcal Q^1\colon H^{2p-2}(C_f;\mathbb Z/p)
     \to H^{4p-4}(C_f;\mathbb Z/p)\bigr)\ne0 .
\end{gathered}
\]

\end{corollary}
\begin{proof}
The equivalences in Lemma~\ref{lem:attachment}\textup{(1)} hold integrally after smashing with $P^2(p^r)$.
For connected CW complexes, $P^2(p^r)\wedge(-)$ takes $\mathbb Z_{(p)}$-homology
equivalences to integral homology equivalences by the reduced K\"unneth theorem.
Since $P^2(p^r)\wedge X$ is simply connected for every connected CW complex $X,$
we may apply Whitehead's theorem.
In both cases we compute $\mathcal Q^1$ on $C_f$ by applying mod $p$ cohomology
to the equivalence for $\Sigma^2 C_f$ in Lemma~\ref{lem:attachment}\textup{(1)}
before smashing with $P^2(p^r)$ and using stability.

If $\Sigma^\infty f\ne0,$ we obtain from Lemma~\ref{lem:attachment}\textup{(1)} the equivalences
$$P^4(p^r)\wedge C_f\simeq P^2(p^r)\wedge\Sigma^2 W_p\simeq K.$$
By Theorem~\ref{thm:main-proof}, we have $\exp_p(K)=\infty.$
By stability of $\mathcal Q^1$ and \eqref{eq:Th-operation}, we see that
$\mathcal Q^1(H^{2p-2}(C_f;\mathbb Z/p))\ne0.$

If $\Sigma^\infty f=0,$ we deduce from Lemma~\ref{lem:attachment}\textup{(1)} and
$P^2(p^r)\wedge S^m\simeq P^{m+2}(p^r)$ the splitting
\[
 P^4(p^r)\wedge C_f\simeq P^{2p+2}(p^r)\vee P^{4p}(p^r).
\]
Since $\mathcal Q^1(H^{2p}(S^{2p}\vee S^{4p-2};\mathbb Z/p))=0,$
we have $\mathcal Q^1(H^{2p-2}(C_f;\mathbb Z/p))=0$ by stability.
For $m\geq6$ and $p\ne3,$ we have the bound
$\exp_p(P^m(p^r))\leq p^{r+1}$ by \cite[immediately after Lemma~4.20]{ThFib}
and, for $p=2$ and $r\geq16,$ by \cite{Th08}.
For $p=3,$ Neisendorfer \cite[pp.~10, 480]{Ne10} proves that
$\exp_3(P^m(3^r))\leq3^{2r+1}$ for every $m\geq3.$
By Lemma~\ref{lem:attachment}\textup{(2)}, we know that
$p^{r+1}$ for $p\ne3$ and $3^{2r+1}$ for $p=3$ annihilate each factor
$\pi_j(P^m(p^r))$ in the product decomposition of $\pi_j(P^{2p+2}(p^r)\vee P^{4p}(p^r))$ for $j\geq2.$
Thus we obtain the bounds
\[
\begin{aligned}[b]
 \exp_2(P^4(2^r)\wedge C_f)&\leq2^{r+1}\leq2^{2r+4},&&\text{if }p=2,\\
 \exp_3(P^4(3^r)\wedge C_f)&\leq3^{2r+1},&&\text{if }p=3,\\
 \text{and}\quad \exp_p(P^4(p^r)\wedge C_f)&\leq p^{r+1}\leq p^{2r+1},&&\text{if }p>3.
\end{aligned}
\qedhere
\]
\end{proof}

\raggedbottom

\end{document}